\documentclass[12pt,reqno]{amsart}
\ifx\pdfsuppressptexinfo\undefined\else\pdfsuppressptexinfo=-1\fi
\usepackage{amsmath,amssymb,amsthm,enumitem,array}
\usepackage[a4paper,textwidth=442pt,textheight=672pt,centering,
            headheight=14pt,headsep=19pt,footskip=28pt]{geometry}
\usepackage{lmodern}
\usepackage{microtype}
\usepackage{xcolor}
\usepackage{booktabs,tikz-cd}
\definecolor{inkblue}{RGB}{25,64,108}
\tikzcdset{arrows={line width=.52pt},
           labels={font=\footnotesize,inner sep=.48ex}}
\usepackage[colorlinks,allcolors=inkblue,linktoc=all,bookmarksdepth=2,
            bookmarksopen,bookmarksopenlevel=1]{hyperref}
\usepackage{bookmark,hypcap}
\AtBeginDocument{%
  \abovedisplayskip=7pt plus 3pt minus 2pt
  \belowdisplayskip=7pt plus 3pt minus 2pt
  \abovedisplayshortskip=3pt plus 2pt minus 1pt
  \belowdisplayshortskip=4pt plus 2pt minus 1pt}
\makeatletter
\def\@settitle{%
  {\centering\normalfont\LARGE\bfseries\@title\par}}
\def\@setauthors{%
  \vspace{19pt}%
  {\centering\normalfont\large\scshape\author@andify\authors\authors\par}}
\renewenvironment{abstract}{%
  \global\setbox\abstractbox=\vtop\bgroup
  \normalfont\normalsize
  \advance\hsize by -3.2em \linewidth=\hsize
  \leftskip=0pt \rightskip=0pt
  \parindent=1.25em \parskip=3pt
  {\centering\scshape Abstract\par}\vskip 6pt\noindent\ignorespaces
}{\par\egroup}
\def\@setabstracta{\vspace{29pt}\moveright 1.6em\box\abstractbox}
\def\@secnumfont{\bfseries}
\renewcommand{\section}{\@startsection{section}{1}{\z@}%
  {-23pt plus 5pt minus 3pt}{11pt plus 2pt}%
  {\normalfont\large\bfseries\centering}}
\renewcommand{\subsection}{\@startsection{subsection}{2}{\z@}%
  {-15pt plus 3pt minus 2pt}{6pt plus 1pt}%
  {\normalfont\normalsize\bfseries\raggedright}}
\newcommand{\paperpart}[2]{%
  \clearpage\phantomsection
  \addcontentsline{toc}{part}{Part #1. #2}%
  {\centering\normalfont
   {\large\scshape Part #1\par}\vskip 6pt
   {\Large\bfseries #2\par}}%
  \nobreak\vskip 6pt}
\newcommand{\contentshead}[1]{%
  \hyperlink{contents.0}{\normalcolor\strut #1}}
\def\ps@paper{\ps@empty
  \def\@evenhead{\normalfont\footnotesize\rlap{\thepage}\hfil
    \contentshead{\scshape Liming Ma and Yipeng Wang}\hfil}
  \def\@oddhead{\normalfont\footnotesize\hfil
    \contentshead{\scshape Maximal curves and their automorphisms}\hfil\llap{\thepage}}}
\newcommand{\papercontents}{%
  \clearpage\thispagestyle{plain}\pdfbookmark[0]{Contents}{contents}%
  \begingroup
    \small
    \setcounter{tocdepth}{1}%
    \hypersetup{linkcolor=black}%
    \def\l@subsection##1##2{}%
    \def\l@section##1##2{%
      \par\addvspace{.5pt}\noindent##1\unskip\nobreak
      \leaders\hbox to .65em{\hss{\scriptsize\textcolor{black!45}{.}}\hss}\hfill
      \nobreak\makebox[1.9em][r]{##2}\par}%
    \def\tocsection##1##2##3{%
      \ifx\relax##2\relax\else\makebox[2.05em][r]{##2.}\enspace\fi
      ##3\enspace}%
    \def\l@part##1##2{\par\addvspace{7pt}%
      \noindent{\bfseries ##1}\par\nobreak\addvspace{3pt}}%
    \tableofcontents
  \endgroup
  \setcounter{tocdepth}{2}%
  \bookmarksetup{startatroot}%
  \par\nointerlineskip}
\makeatother
\setlist[enumerate,1]{beginpenalty=10000,label=\textup{(\roman*)},ref=\roman*,leftmargin=*}
\setlist[enumerate,2]{label=\textup{(\alph*)},ref=\alph*,leftmargin=*}
\numberwithin{equation}{section}
\newcommand{\F}{\mathbb F}
\newcommand{\PP}{\mathbb P}
\newcommand{\TT}{\mathbb T}
\newcommand{\HH}{\mathcal H}
\newcommand{\GK}{\mathcal{GK}}
\DeclareMathOperator{\ord}{ord}
\DeclareMathOperator{\Aut}{Aut}
\DeclareMathOperator{\orb}{orb}
\newtheorem{maintheorem}{Theorem}

\newtheorem{theorem}{Theorem}[section]
\newtheorem{lemma}[theorem]{Lemma}
\newtheorem{proposition}[theorem]{Proposition}
\newtheorem{corollary}[theorem]{Corollary}
\theoremstyle{definition}
\newtheorem{definition}[theorem]{Definition}
\theoremstyle{remark}

\newtheorem{example}[theorem]{Example}

\allowdisplaybreaks[1]
\newcommand{\qbinom}[2]{\genfrac{[}{]}{0pt}{}{#1}{#2}}
\DeclareMathOperator{\Tr}{Tr}
\DeclareMathOperator{\Nm}{Nm}

\begin{document}

\title[Maximal curves and their automorphisms]
{Maximal curves of large genus\\ or with many automorphisms}
\date{}

\author[Liming Ma]{Liming Ma}
\author[Yipeng Wang]{Yipeng Wang}
\address{School of Mathematical Sciences, University of Science and Technology of China,
Hefei, Anhui 230026, China}
\email[Liming Ma]{lmma20@ustc.edu.cn}
\email[Yipeng Wang]{jisunxingfu@mail.ustc.edu.cn}

\hypersetup{pdftitle={Maximal curves of large genus or with many automorphisms},
pdfauthor={Liming Ma and Yipeng Wang},
pdfkeywords={Maximal curves, Hermitian curve, Galois subcovers, genus spectrum, automorphism groups, wild ramification},
bookmarksnumbered=true}

\begin{abstract}
We classify maximal curves of large genus or with many automorphisms
in terms of Galois quotients of the Hermitian and
Giulietti--Korchm\'aros curves.

Let \(q=p^h\) and let \(X/\F_{q^2}\) be a maximal curve of
genus \(g\ge2\) with \(N(X)\) rational points.
For each integer \(2\le D\le q^{1/3}\), we prove that \(X\) is
a quotient of the Hermitian curve \(\HH_q\) by a subgroup of
order at most \(D\) if and only if
\[
 g>\frac{(q+1)^2}{2(D+1)}+\frac{(D-3)(q+1)}2+1.
\]

At the real endpoint \(D=q^{1/3}\), the bound is
\({g_*(q)=(q^{5/3}-2q+q^{2/3})/2}\). For \(q\ge125\), every
maximal curve of genus greater than \(g_*(q)\) is a Galois
subcover of \(\HH_q\). The genus \(g_*(q)\) occurs precisely when
\(q=a^3\), and then only for the Giulietti--Korchm\'aros curve
\(\GK_a\).

For \(q>2\), any separable cover \(f\colon\HH_q\to X\) of degree
at most \(q/3\) is Galois. Every separable cover \(\HH_q\to X\)
is then of the form \(f\circ\beta\) for some \(\beta\in\Aut(\HH_q)\).

Henceforth let \(q\ge125\). We classify the curves with
\({\lvert\Aut(X)\rvert>\sqrt q\,N(X)}\). Two families arise as
quotients of \(\HH_q\) by proper subgroups of the center of a
Sylow \(p\)-subgroup of \(\Aut(\HH_q)\) or by cyclic groups
generated by a homology of order less than \(q+1\). When \(q=a^3\),
a third family consists of the intermediate curves of the cyclic
cover \(\GK_a\to\HH_a\), including both endpoints.

Take \(\HH_q\) as a source and, when \(q=a^3\), also \(\GK_a\).
If \(2g>q\) and either \(g\ge g_*(q)\) or
\({\lvert\Aut(X)\rvert>\sqrt q\,N(X)}\), then \(X\) is a Galois
subcover of exactly one of these sources. A separable cover
between two curves in this class forces them to have the same
source and lifts to an automorphism of that source.
\end{abstract}

\pdfbookmark[0]{Abstract}{abstract}
\maketitle

\papercontents

\clearpage

\section{Introduction}\label{sec:introduction}

Let \(q=p^h\) be a prime power, \(k=\F_{q^2}\) and \(K\) an
algebraic closure of \(k\). Curves are smooth, projective and
geometrically irreducible. A curve \(X/k\) of genus \(g=g(X)\)
is \emph{maximal} if its number \(N(X)=\#X(k)\) of rational points
attains the Hasse--Weil bound
\[
                       N(X)=q^2+1+2qg .
\]
Among maximal curves over \(k\), the Hermitian curve
\(\HH_q:y^q+y=x^{q+1}\) uniquely attains the largest possible
genus \(q(q-1)/2\) \cite{Ihara1981,RS1994}.
By Serre's theorem \cite[Proposition~6]{Lachaud1987}, every curve
covered over \(k\) by a maximal curve is maximal. In particular,
all quotients of \(\HH_q\) are maximal. Yet for \(q=a^3\) with
\(a>2\), Giulietti and Korchm\'aros \cite[Theorems~1,~2 and~5]{GK2009}
constructed a maximal curve \(\GK_a\) that admits no cover by
\(\HH_q\).

How large must the genus or the automorphism group of a maximal
curve be to force a Galois cover by \(\HH_q\)? Which other curves
are needed as sources of covers? Given two quotients of the same
source, can we recover every separable cover between them from
the two subgroups?

For \(q\ge125\), every maximal curve of large genus or with many
automorphisms admits a Galois cover by \(\HH_q\) or, when
\(q=a^3\), by \(\GK_a\). In the range of Theorem~\ref{thm:main},
each curve has a unique source. Every separable cover between two
such curves lifts to an automorphism of their common source.

A \emph{cover} is a nonconstant morphism of curves, possibly
inseparable. Unless otherwise specified, covers and isomorphisms
are defined over \(k\). We call \(X\) a \emph{Galois subcover}
of \(B\) if there is a Galois cover \(B\to X\).
A \emph{Hermitian quotient} is a Galois subcover of \(\HH_q\).
In a presentation \(X\cong\HH_q/U\), the quotient map has
degree \(|U|\). Equations refer to smooth projective models.
\phantomsection\label{nt:unitary}%
We write \(\Aut(X)\) for the group of geometric automorphisms of
\(X\) and, for \(q>2\), \(A_q=\Aut(\HH_q)\cong\mathrm{PGU}(3,q)\).
Every automorphism of a maximal curve of genus at least two is
defined over \(k\) \cite[Theorem~3.10]{GSY}.

\subsection{Large genus}\label{sec:high}

How large can \(g(X)\) be for a maximal curve \(X\) that is not
a Hermitian quotient? For \(q\ge125\), we prove that
\(g(X)\le\tfrac12(q^{5/3}-2q+q^{2/3})\), with equality if and only
if \(q=a^3\) for some integer \(a\) and \(X\cong\GK_a\).

For \(q\ge7\), Korchm\'aros and Torres
\cite[Theorem~1 and Corollary~1]{KT2002} showed that a maximal
curve has genus greater than \((q^2-q+4)/6\) if and only if it is
a quotient of \(\HH_q\) by a subgroup of order at most two.
For every integer \(2\le D\le q^{1/3}\), we give a similar
characterization of the quotients by subgroups of order at most \(D\).

For each \(1\le d\le q^{1/3}\), the genera of quotients by subgroups
of order \(d\) lie in an interval of width less than \(q/2\) just
below \(q^2/(2d)\). These intervals are pairwise disjoint.
The first order to exclude is \(D+1\), suggesting a threshold near
\(q^2/(2(D+1))\). The main difficulty is to show that every maximal
curve above the threshold is a Hermitian quotient.

For real \(D\ge1\), put
\begin{equation}\label{eq:cut}
 T_D(q)=\frac{(q+1)^2}{2(D+1)}+\frac{(D-3)(q+1)}2+1 .
\end{equation}
As \(D\) increases from \(2\) to \(q^{1/3}\), the threshold decreases
from the Korchm\'aros--Torres bound \(T_2(q)\sim q^2/6\) to
\begin{equation}\label{eq:threshold}
 g_*(q)=T_{q^{1/3}}(q)=\tfrac12\big(q^{5/3}-2q+q^{2/3}\big)
       \sim\tfrac12 q^{5/3}.
\end{equation}
For \(q=a^3\) with \(a>2\), we have \(g_*(q)=g(\GK_a)\).

\begin{maintheorem}\label{th:main}
Let \(q\) be a prime power and let \(X/k\) be a maximal curve
of genus \(g\).
\begin{enumerate}
\item For every integer \(2\le D\le q^{1/3}\),
\[
 g>T_D(q)\quad\Longleftrightarrow\quad
 X\cong\HH_q/U\quad\text{for some }U\le A_q,\ |U|\le D .
\]
\item Suppose \(q\ge125\). If \(g>g_*(q)\), then \(X\) is a
Galois subcover of \(\HH_q\). We have \(g=g_*(q)\) if and only
if \(q=a^3\) for an integer \(a\) and \(X\cong\GK_a\).
\end{enumerate}
If \(g>T_D(q)\) in \textup{(i)} or \(g>g_*(q)\) in \textup{(ii)},
every presentation \(X\cong\HH_q/U\) satisfies
\[
                        |U|=\left\lfloor\frac{q^2}{2g}\right\rfloor .
\]
\end{maintheorem}

For a cube \(q=a^3\), part~\textup{(i)} with \(D=a\) gives the
strict inequality case of part~\textup{(ii)}. For other \(q\ge125\),
part~\textup{(ii)} extends the classification below
\(T_{\lfloor q^{1/3}\rfloor}(q)\).

For example, at \(q=125\) we have
\[
           T_6(125)=1324 < g(\GK_5)=1450=T_5(125).
\]
Extending part~\textup{(i)} to \(D=6\) would therefore make
\(\GK_5\) a quotient of \(\HH_{125}\), which is impossible.
The next two genera above \(1450\), namely \(1500\) and \(1550\),
both come from subgroups of order five (Example~\ref{ex:spectrum}).
For each prime power \(125\le q\le181\), Table~\ref{tab:upper-genera}
lists all genera from \(g_*(q)\) to the third largest genus and
gives the number of isomorphism classes at each genus.

Theorem~\ref{th:main}\textup{(i)} reduces the classification of
maximal curves of the largest genera to the study of small subgroups
of \(A_q\). Garcia, Stichtenoth and Xing \cite{GSX2000} computed
the genera of \(\HH_q/U\) for several families of subgroups \(U\le A_q\).

Korchm\'aros and Torres \cite[Remark~4]{KT2002} asked whether
the third largest genus determines a maximal curve up to
isomorphism. Beelen, Montanucci and Niemann
\cite[Theorem~1.1]{BMN} proved this for \(q=3^h\ge9\).
By considering subgroups of order at most four, we answer this
question affirmatively for every \(q\ge27\) and obtain a similar
result for the fourth largest genus (Section~\ref{sec:third-fourth}).

\begin{corollary}\label{cor:four-genera}
For \(q\ge27\) each of the three largest genera occurs for exactly
one isomorphism class of maximal curves. The same holds for the
fourth largest genus if \(q\ge64\), or if \(q\ge27\) and
\(q\not\equiv1\pmod3\).
\end{corollary}

\subsection{Rigidity of covers by the Hermitian curve}\label{sec:intro-maps}

When is a separable cover \(\HH_q\to X\) necessarily Galois?
When does it determine all the others? Here the degree can grow
linearly with \(q\), well beyond the bound \(q^{1/3}\) in
Theorem~\ref{th:main}\textup{(i)}.

\begin{maintheorem}\label{th:wide}
Let \(q>2\) and let \(X/k\) be maximal of genus at least two.
If a separable cover \(f\colon\HH_q\to X\) has degree at most
\(q/3\), then \(f\) is Galois. Every separable cover
\(\HH_q\to X\) is then of the form \(f\circ\beta\) for some
\(\beta\in A_q\).
\end{maintheorem}

Thus, for a quotient of degree at most \(q/3\), the isomorphism
class of \(X\) determines the subgroup up to conjugacy in \(A_q\).

By Lemma~\ref{lem:hermitian-degrees}, if \(2g(X)\ge3q\), then
every separable cover \(f\colon\HH_q\to X\) satisfies \({\deg f<q/3}\).

The degree bound has the correct order of magnitude even if
we ask only whether \(X\) is a Hermitian quotient.
For every \(q=3^{2n+1}\) with \(n\ge1\), there is a curve
admitting a separable cover of degree \(4q\) by \(\HH_q\) but
no Galois cover by \(\HH_q\). For \(n=1\) see
\cite[Theorem~C]{MWdecomp}. For \(n\ge2\), the construction of
Bartoli, Borges, Timpanella and Zini
\cite[Theorem~1.4, \S6.1 and Proposition~7.1]{BBTZ} gives
such a cover by composing maps of degrees \(q\) and \(4\).

For \(q>2\), a separable cover \(\HH_q\to X\) of degree \(d\)
is Galois whenever \(3(d-1)\le q\)
(Corollary~\ref{cor:diagonal-removal}).
Rigidity can already fail at \(3d=q+1\). For \(q=5\), a curve of
genus four admits Galois covers by \(\HH_5\) of degrees two and
three (Example~\ref{ex:rigidity-five}).

To describe covers between quotients, let \(U,V\) be finite
groups of \(k\)-automorphisms of a curve \(B/k\), with quotient
maps \(\pi_U\colon B\to B/U\) and \(\pi_V\colon B\to B/V\).
We allow either group to be trivial. Each right coset \(V\beta\)
with \(\beta\) a \(k\)-automorphism of \(B\) and
\(\beta U\beta^{-1}\le V\) determines a separable cover
\(f\colon B/U\to B/V\) of degree \(|V|/|U|\) by the rule
\begin{equation}\label{eq:cover-lifts}
       V\beta\longmapsto f,\qquad
       f\circ\pi_U=\pi_V\circ\beta .
\end{equation}
We then say that \(f\) \emph{lifts} to \(\beta\).
Since \(\pi_U\) is surjective, two automorphisms \(\beta,\beta'\)
give the same cover if and only if
\(\pi_V\circ\beta'=\pi_V\circ\beta\), that is,
\(\beta'\beta^{-1}\in V\). Thus the lifts of \(f\) form the
right coset \(V\beta\).
For \(B=\HH_q\) and \(|V|\le q/3\), these cosets parametrize
all separable covers \(\HH_q/U\to\HH_q/V\) bijectively
(Corollary~\ref{cor:hermitian-covers}).

\subsection{Many automorphisms}\label{sec:group-list}

For \(q=p\), Bartoli, Montanucci and Torres \cite{BMT} proved that
\(\lvert\Aut(X)\rvert>84(g-1)\) suffices for a maximal curve of
genus \(g\ge2\) to be a Galois subcover of \(\HH_q\).
No constant multiple of \(g-1\) suffices for all prime powers.
For \(a>2\), the curve \(\GK_a\) admits no cover by \(\HH_{a^3}\),
yet \(\lvert\Aut(\GK_a)\rvert\sim4g(\GK_a)^2\) as \(a\to\infty\)
\cite[Theorems~5 and~6]{GK2009}.

\phantomsection\label{nt:orbits}%
For a maximal curve \(X/k\) of genus at least two, we compare
\(\lvert\Aut(X)\rvert\) with \(N(X)\) by considering the action
of \(\Aut(X)\) on \(X(k)\). Write
\(\orb(X)=\#(\Aut(X)\backslash X(k))\) for the number of orbits.
Giulietti and Korchm\'aros \cite[Theorem~9.1]{GK2010}
in characteristic two and Tafazolian \cite[Theorem~1.1]{Ttrans}
in odd characteristic classified the maximal curves of genus at
least two with \(\orb(X)=1\).

If \(\orb(X)\le2\), some orbit has length at least \(N(X)/2\),
so \(\lvert\Aut(X)\rvert\ge N(X)/2\). For \(p\ge5\) and \(h\ge4\),
we prove that \(\orb(X)\le2\) is equivalent to
\({\lvert\Aut(X)\rvert>\sqrt q\,N(X)}\).

For every \(q\ge125\), we classify the maximal curves of genus
at least two satisfying this last inequality.
Two families come from the equation \(y^q+y=x^{q+1}\) of
\(\HH_q\) by translating \(y\) or scaling \(x\).

\phantomsection\label{nt:central-quotient}%
In \(k(\HH_q)\), the translations fixing \(x\) and sending
\(y\) to \(y+w\), with \(w\in Z=\ker\Tr_{k/\F_q}\), form the
center of a Sylow \(p\)-subgroup of \(A_q\).
For an additive subgroup \(W\le Z\),
we call \(\HH_q/W\) a \emph{central quotient}.
\phantomsection\label{nt:projection-degrees}%
The function \(x\) gives a map \(\HH_q/W\to\PP^1\) of degree
\(r=q/|W|\). Taking \(W=0\) gives \(\HH_q\) itself.

\phantomsection\label{nt:scalings}%
Write \(C_m\) for a cyclic group of order \(m\).
For \(1<m\mid q+1\), let \(C_m\) act by
\((x,y)\mapsto(\zeta x,y)\) with \(\zeta^m=1\). We call the
quotient by \(C_m\) or any of its conjugates a \emph{homology
quotient}. With \(z=x^m\), the equation is \(y^q+y=z^r\),
where \(r=(q+1)/m\) is the degree of the projection onto the
\(y\)-line. In both families we retain only \(r\ge2\), since \(r=1\)
gives genus~zero.

\phantomsection\label{nt:gk-tower}%
When \(q=a^3\), we regard \(\HH_a\) as a curve over
\(k=\F_{a^6}\) by extension of constants from \(\F_{a^2}\).
The third family consists of the intermediate curves of the
cyclic cover \(\GK_a\to\HH_a\).
In the model of Giulietti and Korchm\'aros \cite{GK2009},
the equations of \(\GK_a\) are
\begin{equation}\label{eq:gk-genus}
  y^a+y=x^{a+1},\qquad z^{a^2-a+1}=x^{a^2}-x .
\end{equation}
The projection \((x,y,z)\mapsto(x,y)\) has degree \(L=a^2-a+1\).
For \(d\mid L\), let \(C_d\) act by \(z\mapsto\lambda z\)
with \(\lambda^d=1\), fixing \(x,y\). The corresponding
quotient \(Z_{a,d}\) fits into the tower
\begin{equation}\label{eq:gk-tower}
 \GK_a \xrightarrow[\,d\,]{(x,y,z^d)}
 Z_{a,d}=\GK_a/C_d
 \xrightarrow[\,L/d\,]{(x,y)}
 \HH_a .
\end{equation}

Apart from \(\HH_q\), each curve in Table~\ref{tab:classification}
has two orbits on its rational points. The shorter orbit consists
of a single point for central quotients and of \(q+1\) points
in the other two families.

\begin{table}[htbp]
\caption{Maximal curves of genus at least two with
\(\lvert\Aut(X)\rvert>\sqrt q\,N(X)\) for \(q\ge125\)
and the orbits of \(\Aut(X)\) on \(X(k)\).}\label{tab:classification}
\centering\footnotesize
\renewcommand{\arraystretch}{1.32}
\setlength{\tabcolsep}{2.2pt}
\begin{tabular*}{\linewidth}{@{\extracolsep{\fill}}lcccc@{}}
\toprule
\(X\) & Parameter & \(2g(X)\) & \(\lvert\Aut(X)\rvert\) & Orbit lengths\\
\midrule
\multicolumn{5}{@{}l}{\textup{(a)} Source \(\HH_q\), \(\ r\ge2\)}\\
\(\HH_q\)& \(r=q\) & \(q(q-1)\) & \(q^3(q^2-1)(q^3+1)\) & \(q^3+1\)\\
\(\HH_q/W\)& \(r=q/|W|\)& \(q(r-1)\)&
\(q^2(q+1)r|F_W^\times|\)&\(1,\ q^2r\)\\
\(\HH_q/C_m\)&\(r=(q+1)/m\)&\((q-1)(r-1)\)&
\(q(q^2-1)r\)&\(q+1,\ q(q-1)r\)\\
\midrule
\multicolumn{5}{@{}l}{\textup{(b)} Source \(\GK_a\), \(\ q=a^3,\quad L=a^2-a+1,\quad t_d=(q+1)(a^2-1)/d\)}\\
\(Z_{a,d}\)&\(d\mid L\)&\(t_d-q+1\)&
\(qL t_d\)&\(q+1,\ qt_d\)\\
\bottomrule
\end{tabular*}
\par\smallskip
\begin{minipage}{\linewidth}
In \textup{(a)}, \(0\ne W<Z\) and \(1<m<q+1\) with \(m\mid q+1\).
The largest subfield of \(\F_q\) over which \(W\) is a vector space is
\(F_W=\{\lambda\in\F_q:\lambda W\subseteq W\}\).
Two such subgroups \(W\) give isomorphic quotients precisely when they
differ by a scalar in \(\F_q^\times\) (Corollary~\ref{cor:central-iso}).
In \textup{(b)}, \(Z_{a,1}=\GK_a\) and \(Z_{a,L}=\HH_a\).
For the formulas see Subsection~\ref{sec:three-families} and
Proposition~\ref{prop:table-actions}.
\end{minipage}
\end{table}

\begin{maintheorem}\label{thm:gap}
Let \(q\ge125\) and let \(X/k\) be maximal of genus at least two.
\begin{enumerate}
\item We have \(\lvert\Aut(X)\rvert>\sqrt q\,N(X)\) if and only if
\(X\) is isomorphic to a curve in Table~\ref{tab:classification}.
\item Suppose \(p\ge5\) and \(h\ge4\). Then
\begin{equation}\label{eq:orbit-criterion}
 \orb(X)\le2
 \quad\Longleftrightarrow\quad \lvert\Aut(X)\rvert>N(X)
 \quad\Longleftrightarrow\quad \lvert\Aut(X)\rvert>\sqrt q\,N(X).
\end{equation}
For every \(X\) outside Table~\ref{tab:classification} we have
\(\lvert\Aut(X)\rvert\le N(X)-1-q^{5/3}\).
As \(X\) varies over these curves, the values of
\(N(X)-1-\lvert\Aut(X)\rvert\) not exceeding \(q^2/2\) are precisely
\begin{equation}\label{eq:gap-values}
            q^{2-1/n},\qquad n\mid h,\quad n\ge3\text{ odd}.
\end{equation}
\end{enumerate}
\end{maintheorem}

Theorem~\ref{thm:mixed} gives equations for all curves attaining
the values in \eqref{eq:gap-values}. If the difference is
\(q^{2-1/n}\), then \(\Aut(X)\) has three orbits on \(X(k)\),
of lengths \(1\), \(q^{2-1/n}\) and \(\lvert\Aut(X)\rvert\).
The bound in part~\textup{(ii)} is sharp precisely when \(3\mid h\).

The curves \(\GK_a\) that rule out a linear bound in \(g\)
attain both bounds below.

\begin{corollary}\label{th:absolute}
Let \(q\ge125\) and let \(X/k\) be a maximal curve of genus
\(g\ge2\). If \(X\) is not a Hermitian quotient, then
\begin{equation}\label{eq:extreme-bounds}
 2g\le q^{5/3}-2q+q^{2/3},\qquad
 \lvert\Aut(X)\rvert\le q(q+1)^2(q^{1/3}-1).
\end{equation}
Equality in either inequality holds if and only if \(q=a^3\)
for an integer \(a\) and \(X\cong \GK_a\).
\end{corollary}

\subsection{Two source curves and lifting}\label{sec:intro-sources}

For \(q\ge125\), Theorems~\ref{th:main}\textup{(ii)} and
\ref{thm:gap}\textup{(i)} show that at most two sources suffice.
Is the source unique for each curve? Does every separable cover lift?

\begin{maintheorem}\label{thm:main}
Let \(q\ge125\). Consider the maximal curves \(X/k\) satisfying
\begin{equation}\label{range}
 2g(X)>q,\qquad
 \bigl(g(X)\ge g_*(q)\ \text{ or }\ \lvert\Aut(X)\rvert>\sqrt q\,N(X)\bigr).
\end{equation}
Take \(\HH_q\) as a source and, when \(q=a^3\), also \(\GK_a\).
\begin{enumerate}
\item Each \(X\) satisfying \eqref{range} is a Galois subcover
of exactly one of these sources.
\item Let \(Y\) and \(X\) satisfy \eqref{range}. A separable
cover \(Y\to X\) can exist only if they have the same source \(B\).
For any presentations \(Y=B/U\) and \(X=B/V\), the rule
\eqref{eq:cover-lifts} gives a bijection
\[
  \{V\beta:\beta\in\Aut(B),\ \beta U\beta^{-1}\le V\}
  \ \longrightarrow\
  \{\text{separable covers }Y\to X\}.
\]
\item For each such cover \(f\colon Y\to X\), every intermediate curve
satisfies \eqref{range}, as does the curve corresponding to the
Galois closure of \(k(Y)/f^*k(X)\).
\item If \(f\colon Y\to X\) is such a cover and
\(\lvert\Aut(X)\rvert>N(X)\), then
\(\lvert\Aut(Y)\rvert>\sqrt q\,N(Y)\) and \(f\) is Galois.
Its Galois group is either cyclic of order prime to \(p\) or
an elementary abelian \(p\)-group.
\end{enumerate}
\end{maintheorem}

For \(p\ge5\) and \(h\ge4\), \eqref{eq:orbit-criterion} allows us
to replace \(\lvert\Aut(X)\rvert>\sqrt q\,N(X)\) in
\eqref{range} by \(\orb(X)\le2\).

Fix a source \(B\). Two quotients \(B/U\) and \(B/V\) satisfying
\eqref{range} are isomorphic if and only if \(U\) and \(V\) are
conjugate in \(\Aut(B)\). Moreover,
\[
       \Aut(B/V)\cong N_{\Aut(B)}(V)/V
       \qquad\text{(Corollary~\ref{cor:maps-conjugacy}).}
\]

For \(q=125\), Figure~\ref{fig:cover-poset} shows the twenty
isomorphism classes in \eqref{range}, ordered by the existence
of a separable cover. The two degree-five quotients of \(\HH_{125}\)
have genera \(1500\) and \(1550\). There is a separable cover from
the former to the curve of genus \(250\) in the figure, but none
from the latter.

The restriction \(2g(X)>q\) excludes the unique hyperelliptic
curve with \(r=2\) in Table~\ref{tab:classification}\textup{(a)}
(central for even \(q\), a homology quotient for odd \(q\)).
This curve admits separable covers of two different degrees
from \(\HH_q\). For \(q=a^3\) the restriction also excludes
\(\HH_a=Z_{a,L}\), which is a Galois subcover of both sources
(Example~\ref{cor:exception}).

In fact, for \(a\ge5\), the only curve in the tower
\eqref{eq:gk-tower} covered by \(\HH_{a^3}\) is \(Z_{a,L}=\HH_a\)
(Theorem~\ref{th:gk-tower}\textup{(i)} and
Lemma~\ref{lem:hermitian-degrees}).
Tafazolian, Teher\'an-Herrera and Torres \cite[Theorem~4.4]{TTT}
ruled out covers of \(Z_{a,d}\) when \(d(d+1)<a\).
For \((a,d)=(5,3)\), Beelen, Drue, Montanucci and Zini
\cite[Example~5.3]{BDMZ} ruled out Galois covers.

More generally, for \(q=a^3\ge125\), let \(V\le\Aut(\GK_a)\)
and let \(\bar V\) be its image in \(\Aut(\HH_a)\).
If \(C_L\nleq V\) and \(3|\bar V|\le a\), then
\(\HH_q\) does not cover \(\GK_a/V\), even over \(K\).
For such \(V\), the rule \eqref{eq:cover-lifts} describes all
separable covers of \(\GK_a/V\) by quotients of \(\GK_a\)
(Proposition~\ref{prop:gk-small}).

\subsection{Recognition and counting}\label{sec:intro-spectrum}

The \emph{Frobenius orbit} of \(X\) consists of the
\(k\)-isomorphism classes of its conjugates under
\(\operatorname{Gal}(k/\F_p)\). All have the same genus and
isomorphic automorphism groups. Do these two invariants
determine the orbit?

Suppose \(q\ge125\). Among all maximal curves over \(k\) of genus
at least two, the abstract group \(\Aut(X)\) alone determines the
Frobenius orbit of \(X\) if \(\lvert\Aut(X)\rvert>q^3\), or if
\(p\ge5\), \(h\ge4\) and \(\lvert\Aut(X)\rvert>N(X)\)
(Corollary~\ref{cor:recognize}).

\phantomsection\label{sec:intro-statistics}%
Among all Galois quotients of \(\HH_q\) and, when \(q=a^3\), of
\(\GK_a\), only \(q^{o(1)}\) genera occur as \(q\to\infty\)
(Theorem~\ref{th:spectrum}).

Fix \(p\) and let \(h\to\infty\). Even in the range \eqref{range},
there are \(p^{\kappa_p h^2+O_p(h)}\) isomorphism classes,
where \(\kappa_p=5/9\) for odd \(p\) and \(\kappa_2=5/18\)
(Theorem~\ref{th:count} and Corollary~\ref{cor:count-range}).
For almost every such class \([X]\), the pair \((g(X),\Aut(X))\)
occurs on \(p^{\kappa_p h^2+O_p(h)}\) distinct Frobenius orbits
(Corollary~\ref{cor:typical-orbits}).

Write \(n=\lfloor h/3\rfloor\). For odd \(p\), a proportion
\(1-o(1)\) of the classes in \eqref{range} share the same two
invariants,
\[
       g(X)=\frac{q(q-1)}{2p^n},\qquad \Aut(X)\cong C_p^{2h-n}.
\]
Here \(\lvert\Aut(X)\rvert=q^2/p^n<N(X)\).
In characteristic two, at most \(\lfloor n/2\rfloor+1\) pairs
account for a proportion \(1-o(1)\) of the classes.

For almost every class \([X]\) in \eqref{range}, every separable
cover \(f\colon Y\to X\) with \(Y/k\) maximal is Galois and every
automorphism of \(X\) lifts along \(f\)
(Corollary~\ref{cor:typical-coverings}).

\subsection{Guide to the proofs}\label{sec:proof-ideas}

\begin{figure}[htbp]
\capstart
\centering
\hypersetup{linkcolor=black}
\begin{tikzpicture}[
    x=1pt,y=1pt,
    every node/.style={align=center,inner sep=5pt,outer sep=0pt,
                       font=\normalsize},
    dependency/.style={-{Stealth[length=5.3pt,width=4.6pt]},line width=.6pt,
                 shorten <=4pt,shorten >=4pt}]
  \node (L) at (0,164)
    {\textbf{\hyperref[lem:split]{Lemma~\ref*{lem:split}}}\\[2pt]
     Factorization into bilinear forms};
  \node (B) at (-126,54)
    {\textbf{\hyperref[th:wide]{Theorem~\ref*{th:wide}}}\\[2pt]
     Rigidity of covers\\
     \small\S\ref{sec:lift}~(\ref{sec:common-target})};
  \node (A) at (126,54)
    {\textbf{\hyperref[th:main]{Theorem~\ref*{th:main}}}\\[2pt]
     Large genus\\
     \small\S\S\ref{sec:dimension}--\ref{sec:cube-equality}~%
     (\ref{sec:classification}--\ref{sec:two-thresholds})};
  \node (Ci) at (-83,-54)
    {\textbf{\hyperref[thm:gap]{Theorem~\ref*{thm:gap}(i)}}\\[2pt]
     Many automorphisms\\
     \small\S\S\ref{sec:orbit}--\ref{sec:absolute}~(\ref{sec:norm-kernel})};
  \node (Cii) at (83,-54)
    {\textbf{\hyperref[thm:gap]{Theorem~\ref*{thm:gap}(ii)}}\\[2pt]
     Gap and orbit criterion\\
     \small\S\S\ref{sec:coordinates}--\ref{sec:mixed}~%
     (\ref{sec:extremal-orbits}--\ref{sec:orbit-criterion})};
  \node (D) at (0,-164)
    {\textbf{\hyperref[thm:main]{Theorem~\ref*{thm:main}}}\\[2pt]
     Uniqueness of the source and lifting of covers\\
     \small\S\S\ref{sec:maps}--\ref{sec:lifting}~%
     (\ref{sec:cyclic-descent}, \ref{sec:proof-main})};
  \draw[dependency] (L) -- (B);
  \draw[dependency] (L) -- (A);
  \draw[dependency] (B.east) -- (A.west);
  \draw[dependency] (B) -- (Ci);
  \draw[dependency] (A.south west) -- (Ci.north east);
  \draw[dependency] (Ci) -- (Cii);
  \draw[dependency] (Ci) -- (D);
  \draw[dependency,rounded corners=12pt] (B.west) -- (-208,54) |- (D.west);
  \draw[dependency,rounded corners=12pt] (A.east) -- (208,54) |- (D.east);
\end{tikzpicture}
\par\medskip
\caption{Dependencies among the main results.}\label{fig:guide}
\end{figure}
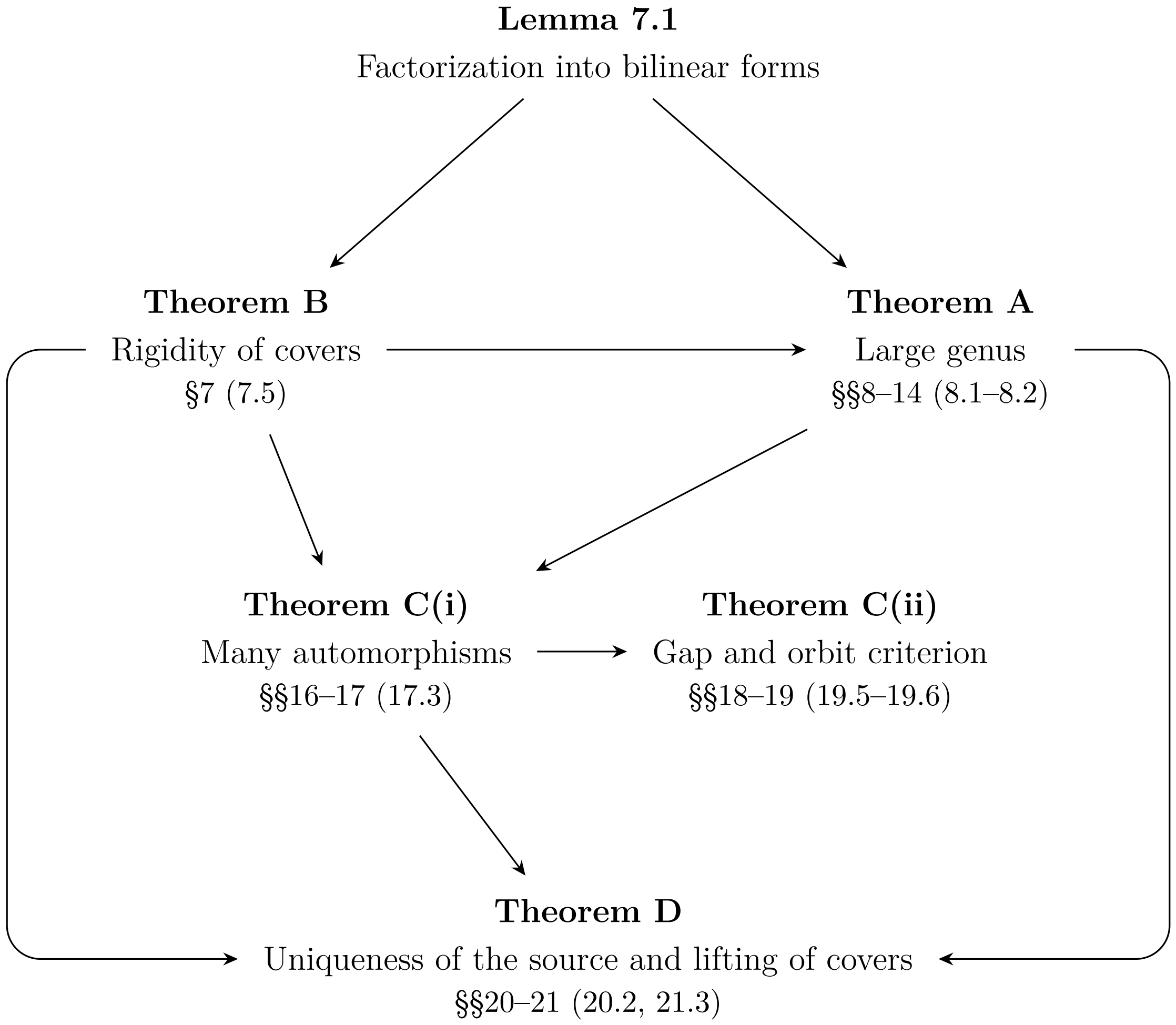

Part~I (Sections~\ref{sec:foundations}--\ref{sec:gonality}) develops
the results on Frobenius, ramification and pencils used throughout.
Figure~\ref{fig:guide} on page~\pageref{fig:guide} shows how the
main results of Parts~II--IV depend on one another. For each theorem,
the numbers in parentheses indicate where it is deduced.
Part~V (Sections~\ref{sec:groups}--\ref{sec:counts}) studies
recognition by the automorphism group, the genera of quotients
of the two sources and the number of isomorphism classes in
the range of Theorem~\ref{thm:main}.

Theorem~\ref{thm:main} uses only part~\textup{(i)} of
Theorem~\ref{thm:gap}, so readers interested in covers can
pass from Section~\ref{sec:absolute} to Section~\ref{sec:maps}.
The \hyperref[sec:notation-index]{index of notation} links symbols to their definitions.

\smallskip
\noindent\textit{Rigidity of covers.}
We prove Theorem~\ref{th:wide} first. Given separable covers
\(f,f'\colon\HH_q\to X\) with \(\deg f\le q/3\), we show that
each component of the correspondence \(f(P)=f'(Q)\)
is the graph of an automorphism \(\alpha\) with \(f=f'\circ\alpha\),
so \(f'=f\circ\alpha^{-1}\).
At a general pair \((P,Q)\) we construct a map from the tangent
line at \(P\) to the tangent line at \(Q\). Counting intersections
with multiplicity shows that this map has degree one.
We then apply Lemma~\ref{lem:split} to factor a form on
\(\PP^2\times\PP^2\) into bilinear forms of rank three.
Here the factors give the automorphisms of \(\HH_q\) whose graphs
make up the correspondence. Taking \(f'=f\) yields \(\deg f\)
automorphisms over \(X\), so \(f\) is Galois.
In Section~\ref{sec:incidence-jets} we use the same lemma to
recover \(\HH_q\) itself.

\smallskip
\noindent\textit{Constructing the cover.}
Korchm\'aros and Torres \cite{KT2001} use a subseries of the
complete Frobenius linear series to embed \(X\) as a curve of
degree \(q+1\) on a Hermitian variety. In the plane case
\(X\cong\HH_q\). Otherwise, let \(s\) be the least degree of
a surface containing a general projection of \(X\) to \(\PP^3\).
In Theorem~\ref{th:main}\textup{(i)}, the genus bound
\eqref{eq:halphen} for space curves gives \(s\le D\) when
\(g>T_D(q)\). The key point is that the degree \(s\) of this
surface is also the degree of a Galois cover \(\HH_q\to X\).

In Section~\ref{sec:dimension} we treat quadrics separately and
deduce Theorem~\ref{th:main} from Theorem~\ref{prop:existence}.
For \(s\ge3\), we lift the surface in \(\PP^3\) to a surface \(S\)
of the same degree containing \(X\) in its original embedding
(Section~\ref{sec:surfaces}). Let \(\pi\) be the arithmetic genus
of the pullback of a general hyperplane section of \(S\) to a
resolution of \(S\). When \(q\ge s^3\) or \(\pi\le(s/2-1)^2\),
we construct the cover in one of two ways
(Sections~\ref{sec:directions}--\ref{sec:incidence-jets}).

If \(\pi=0\), the complete Frobenius linear series embeds \(X\)
on a surface of minimal degree in \(\PP^{s+1}\).
If this surface is a scroll, its ruling induces a map \(X\to\PP^1\)
of degree \(m\) with \(sm\le q+1\). Some fiber is \(mP\) for
\(P\in X(k)\), so \(m\) is a nongap at \(P\).
Corollary~\ref{cor:nongap-projection} gives the cover.

If the surface of minimal degree is a Veronese surface, or if
\(\pi>0\), we use the special hyperplane sections
\(S_y=S\cap y^\perp\), where \(y\) ranges over the Frobenius
twist \(S^{(q)}\).
At each \(P\in X\), the tangent hyperplane to the Hermitian
variety at \(P\) meets \(X\) with multiplicity at least \(q\).
Using this contact and height estimates, we recover the sections
\(S_y\) from their tangent directions and show that the normalization
of a general \(S_y\) is isomorphic to \(\PP^1\).
We realize these sections as images of lines under a finite
morphism \(\PP^2\to S\). We pull back the relation \(x\in S_y\)
to \(\PP^2\times\PP^2\) and apply Lemma~\ref{lem:split} again.
One of the bilinear factors identifies a component of the inverse
image of \(X\) with \(\HH_q\).
The point count and the height bound for the tangent
line show that the resulting cover of degree \(s\) is separable.
Theorem~\ref{th:wide} then shows that it is Galois.

In the remaining case \(q<s^3\) and \(\pi>(s/2-1)^2\), the Gauss
map forces \(q=a^3\) and \(s=a+1\). Comparing the equations of
\(S\) and the ambient Hermitian surface shows that \(S\) is a
cone over \(\HH_a\) and identifies \(X\) with \(\GK_a\)
(Section~\ref{sec:cube-equality}).

\smallskip
\noindent\textit{Recovering the curve from the group action.}
To prove Theorem~\ref{thm:gap}\textup{(i)}, suppose that
\({\lvert\Aut(X)\rvert>\sqrt q\,N(X)}\). For \(g>g_*(q)\),
Theorems~\ref{th:main} and~\ref{th:wide} reduce the classification
to computing normalizers in \(A_q\). For \(g\le g_*(q)\), the
Hurwitz bound for tame automorphism groups shows that the Sylow
\(p\)-subgroups are nontrivial. Each fixes a unique point, and we show that these
points form a single orbit of length one or \(q+1\). If the
orbit has length one, \(X\) is a central quotient.

In Section~\ref{sec:absolute} we fix a point \(P\) in the orbit of
length \(q+1\) and choose a function whose only pole is \(P\), of
least possible positive order. A Sylow \(p\)-subgroup fixing \(P\)
acts on this function by translations. A faithful action gives a
homology quotient.
Otherwise a norm calculation over the fixed field of the kernel
recovers a Hermitian equation and identifies \(X\) with one of
the curves \(Z_{a,d}\) in \eqref{eq:gk-tower}.

For Theorem~\ref{thm:gap}\textup{(ii)}, suppose \(X\) lies outside
Table~\ref{tab:classification} and has at least \(N(X)-1-q^2/2\)
automorphisms. In Sections~\ref{sec:coordinates} and~\ref{sec:mixed}
we show that they fix a common point \(P\). Let \(S\) be a Sylow
\(p\)-subgroup of \(\Aut(X)\). From the splitting set of \(X\to X/S\)
and the first two ramification jumps of \(S\) at \(P\), we determine
the three orbit lengths on \(X(k)\). The splitting set of
\(X\to X/S_2\) then determines the model \eqref{eq:mixed-model}.

\smallskip
\noindent\textit{Separating the sources and lifting covers.}
For Theorem~\ref{thm:main}, bounds on the degrees of maps from
\(\HH_q\) and \(\GK_a\) first separate the two sources. For a
common source \(B\), lifting a separable cover \(f\colon B/U\to B/V\)
amounts to comparing \(f\circ\pi_U\) with \(\pi_V\).
For \(B=\HH_q\), Theorem~\ref{th:wide} suffices except for
the homology quotients with \(r=3\). For these quotients and
for the curves \(Z_{a,d}\) with \(d<L\), we first descend to an
automorphism of the base of a Kummer cover. We lift this
automorphism to \(\HH_q\) or \(\GK_a\), respectively, and
compare the two maps over the base.

\makeatletter
\begingroup
  \setlength{\@fptop}{0pt plus .8fil}
  \clearpage
\endgroup
\makeatother

\paperpart{I}{Frobenius, ramification and pencils}

The divisor \(qP+\Phi(P)\), where \(\Phi\) is the Frobenius over
\(k\), governs both the descent of covers in Section~\ref{sec:foundations}
and the fixed points of \(p\)-subgroups in Section~\ref{sec:models}.
Section~\ref{sec:orbits} describes the stabilizer of a rational
point on \(\HH_q\) and bounds the contribution of
each nonidentity automorphism to the degree of the different.

We then consider Galois covers of the line by maximal curves,
totally ramified at infinity and unramified elsewhere. Once we fix
the set of finite rational places that split completely,
Theorem~\ref{th:split-set} gives a unique largest cover whenever
such covers exist and describes all the others as its quotients.
The case where every finite
rational place splits completely leads to Theorem~\ref{th:gonality},
which characterizes the central quotients of \(\HH_q\) by their
gonality or by the Sylow \(p\)-subgroups of their automorphism groups.

\section{Frobenius, descent and heights}\label{sec:foundations}

We use the fundamental equivalence to prove descent for covers
of maximal curves with target of genus at least two.
For an embedding as in \eqref{eq:KT}, the same equivalence describes
the tangent hyperplane sections. Together with the heights of
Subsection~\ref{sec:form-heights}, these sections enter both the
comparison of covers in Section~\ref{sec:lift} and the study of
surfaces in Sections~\ref{sec:dimension}--\ref{sec:cube-equality}.

\phantomsection\label{nt:classes-base-change}%
We write \([X]\) for the \(k\)-isomorphism class of \(X\) and
\(X_F\) for its base change to an extension \(F/k\).

\begin{definition}\label{nt:aut-over}
A cover \(f\colon Y\to X\) over \(F\) is \emph{separable} or \emph{Galois}
if \(F(Y)/f^*F(X)\) has that property.
A nonconstant \(u\in F(Y)\) is a \emph{separating element} of
\(F(Y)/F\) if \(F(Y)/F(u)\) is separable \cite[p.~144]{Stichtenoth}.

Two covers \(f_i\colon Y_i\to X\) over \(F\) are
\emph{isomorphic over \(X\)} if \(f_1=f_2\circ\alpha\) for an
\(F\)-isomorphism \(\alpha\colon Y_1\to Y_2\).

An \(F\)-automorphism \(\widetilde\sigma\) of \(Y\) is a
\emph{lift} of an \(F\)-automorphism
\(\sigma\) of \(X\) if \(f\circ\widetilde\sigma=\sigma\circ f\).
The lifts of the identity form the group of automorphisms of \(Y\)
over \(X\),
\[
  \Aut_X(Y)=\{\beta\colon Y\xrightarrow{\sim}Y\text{ over }F
               \mid f\circ\beta=f\}.
\]
\end{definition}
The map \(\beta\mapsto(\beta^{-1})^*\) identifies \(\Aut_X(Y)\)
with the automorphism group of \(F(Y)\) over \(f^*F(X)\).
If \(f\) is Galois and \(U=\Aut_X(Y)\), then \(X\) is isomorphic
over \(F\) to \(Y/U\) and \(f^*F(X)=F(Y)^U\).
Conversely, the quotient map by a finite group \(U\) of
\(F\)-automorphisms is a Galois cover of degree \(|U|\).

We compose automorphisms as maps of curves. Our conventions for
commutators, pullback and the left action on functions are
\[
 [\sigma,\tau]=\sigma\tau\sigma^{-1}\tau^{-1},\qquad
 \sigma^*u=u\circ\sigma,\qquad
 \sigma\cdot u=(\sigma^{-1})^*u .
\]
Thus \((\sigma\tau)^*=\tau^*\sigma^*\) and
\(v_{\sigma P}(\sigma\cdot u)=v_P(u)\) at every place \(P\) of
\(F(Y)\), where \(v_P\) is the normalized valuation at \(P\).
For a divisor \(D\) on \(Y\), write \(\mathcal L(D)\) for its
Riemann--Roch space. For any \(F\)-automorphism \(\sigma\) of \(Y\) and \(u\in F(Y)^\times\)
we have
\[
 \operatorname{div}(\sigma\cdot u)=\sigma\operatorname{div}(u),\qquad
 \sigma\cdot\mathcal L(D)=\mathcal L(\sigma D).
\]

\subsection{The fundamental equivalence and tangent hyperplane sections}\label{sec:fundamental}

\phantomsection\label{nt:frobenius}%
For \(r\) a power of \(p\),
we use the following notation for Frobenius and its action on
coordinates and coefficients.
\[
 \begin{aligned}
 \Phi &\colon X\longrightarrow X,\quad x\longmapsto x^{[q^2]}
     &&\text{for a variety over }k,\\
 A^{[r]}&=(a_{ij}^{\,r}) &&\text{for a matrix }A=(a_{ij}),\\
 f^{(r)}&=\sum_I c_I^r T^I &&\text{for } f=\sum_I c_I T^I .
 \end{aligned}
\]
We also write \(\Phi\) for the base change of this morphism.
The superscript \([r]\) acts entrywise on vectors and matrices,
and \(V^{[r]}=\{v^{[r]}:v\in V\}\) for a vector subspace \(V\).
The twist \((r)\) raises coefficients to the \(r\)-th power in
rational functions and in the equations defining varieties and
morphisms. In particular, if
\(X\) is defined over \(k\) and \(\sigma\in\operatorname{Gal}(k/\F_p)\)
is given by \(\sigma(c)=c^r\), then \(X^{(r)}=X^\sigma\).
We call curves \(X,Y\) over \(k\) \emph{Frobenius conjugate} if
\(Y\cong X^\sigma\) over \(k\) for some such \(\sigma\).

Write \(T_xX\) for the Zariski tangent space and \(\TT_xX\)
for the embedded projective tangent space.

On a maximal curve \(C/k\) the fundamental equivalence
\cite[Corollaries~1.2 and~1.3]{FGT1997},
\cite[(1.2)]{KT2001}, \cite[(10.8)]{HKT2008} gives
\begin{equation}\label{eq:fundamental}
             qP+\Phi(P)\sim(q+1)P_0
             \qquad(P\in C(K),\ P_0\in C(k)).
\end{equation}
In particular the complete linear series \(\mathcal D=|(q+1)P_0|\)
is independent of \(P_0\). We call \(\mathcal D\) the
\emph{Frobenius linear series} of \(C\) and its projective dimension
\(\dim\mathcal D\) the \emph{Frobenius dimension} of \(C\).

We represent a projective point \(x\) by a nonzero vector, also
denoted by \(x\), and write \(x^\perp\) for the hyperplane
\(x\cdot U=\sum_i x_iU_i=0\).
By the embedding theorem of Korchm\'aros and Torres
\cite[Theorem~2.5, Remark~2.7, Theorem~3.6 and Lemma~4.2]{KT2001},
a linear subseries of \(\mathcal D\) embeds \(C\) over \(k\) as a
nondegenerate curve of degree \(q+1\) on a nondegenerate Hermitian
variety in \(\PP^m\). At each \(x\in C(K)\) the tangent
hyperplane to this variety cuts out \(qx+\Phi(x)\) on \(C\).
In suitable coordinates,
\begin{equation}\label{eq:KT}
  \sum_{i=0}^m X_i^{q+1}=0\quad\text{on }C,\qquad
  \operatorname{div}_C(x^{[q]}\cdot X)=qx+\Phi(x).
\end{equation}
Here \(m\) is the projective dimension of the chosen subseries,
so \(m\le\dim\mathcal D\).

Both \eqref{eq:KT} and \eqref{eq:fundamental} hold over any
algebraically closed extension \(F/K\). To see this for
\(x\in C(F)\setminus C(k)\), represent the embedding near \(x\)
by homogeneous coordinates \(z_i\) regular at \(x\), with \(z(x)=a\ne0\).
The function
\[
 a^{[q]}\cdot z=(a-z)^{[q]}\cdot z
\]
vanishes to order at least \(q\) at \(x\). The hyperplane also
contains \(\Phi(x)\), since \(a^{[q]}\cdot a^{[q^2]}=0\).
These two distinct points account for the full degree \(q+1\)
of the section \cite[Lemma~10.26]{HKT2008}.

Here and in Section~\ref{sec:lift} we use the Fermat model
\(U_0^{q+1}+U_1^{q+1}+U_2^{q+1}=0\) of \(H=\HH_q\)
\cite[(2.15)]{GSX2000}.
By \eqref{eq:KT}, the tangent line at \(x\in H(K)\) cuts out
the divisor
\begin{equation}\label{eq:tangent-section}
              \operatorname{div}_H(x^{[q]}\cdot U)=qx+\Phi(x).
\end{equation}

\subsection{Descent and degrees of covers}

Hu, Ma and Wang \cite[Proposition~3.2]{HMW2026} proved descent
for separable covers over \(K\). For arbitrary covers over \(K\)
see \cite[Proposition~3.1(i)]{MWmax}. In Section~\ref{sec:incidence-jets}
we need descent over a larger algebraically closed field.

\begin{lemma}\label{lem:descent}
Let \(X,C\) be maximal curves over \(k\) with \(g(C)\ge2\),
and let \(F/K\) be an algebraically closed extension.
Every cover \(f\colon X_F\to C_F\) descends to \(k\).
In particular, every isomorphism \(X_F\cong C_F\) descends to \(k\).
\end{lemma}
\begin{proof}
Fix \(Q\in X(k)\). Since
\(f_*\operatorname{div}(u)=\operatorname{div}(\Nm_f u)\) for
\(u\in F(X_F)^\times\) \cite[Chapter~I, \S5, Proposition~14]{SerreLF},
pushing \eqref{eq:fundamental} forward by \(f\) gives
\(qf(P)+f(\Phi_X P)\sim(q+1)f(Q)\) for \(P\in X(F)\).
Comparison with \eqref{eq:fundamental} on \(C_F\) at \(f(P)\)
and \(f(Q)\) gives
\[
 f(\Phi_X P)+\Phi_C f(Q)\sim\Phi_C f(P)+f(Q).
\]
Since \(g(C)\ge2\), some nonzero regular differential vanishes at
\(f(Q)\). For general \(P\) it does not vanish at \(\Phi_C f(P)\),
so the Riemann--Roch theorem gives
\(\dim\mathcal L(\Phi_C f(P)+f(Q))=\dim\mathcal L(f(Q))=1\).
The two divisors are therefore equal. Since \(\Phi_C f(P)\)
varies with \(P\), we have \(f(\Phi_X P)=\Phi_C f(P)\).

It follows that \(f\Phi_X=\Phi_C f=f^{(q^2)}\Phi_X\), so
\(f=f^{(q^2)}\). For any nonconstant \(t\in k(X)\), expand the
elements of \(f^*k(C)\) in a \(k(t)\)-basis of \(k(X)\) after
extending constants to \(F\). The twist fixes each coefficient
in \(F(t)\), so each lies in \(k(t)\). Hence \(f^*k(C)\subseteq k(X)\).
\end{proof}

\begin{lemma}\label{lem:hermitian-degrees}
Let \(C/k\) be maximal and let \(d\) be the separable degree of a
cover \(\HH_q\to C\). Then there is a separable cover
\(\HH_q\to C\) of degree \(d\), and
\begin{equation}\label{eq:reverse}
           q(q-d)\le 2dg(C)\le q^2-q+2d-2 .
\end{equation}
If \(g(C)\ge q\), then \(2dg(C)<q^2\).
\end{lemma}
\begin{proof}
Let \(p^j\) be the inseparable degree of the given cover.
The maximal separable subextension of \(k(\HH_q)/k(C)\) is
\(k(\HH_q)^{p^j}/k(C)\) \cite[Proposition~3.10.2(c)]{Stichtenoth}.
Since \(\HH_q\) is defined over \(\F_p\), the field
\(k(\HH_q)^{p^j}\) is \(k\)-isomorphic to \(k(\HH_q)\).
This gives the required separable cover. Counting rational points
and applying the Hurwitz genus formula to this cover give
\[
 q^3+1\le d(q^2+1+2qg(C)),\qquad d(2g(C)-2)\le q^2-q-2 .
\]
The first inequality gives \(2dg(C)\ge q(q-d)-(d-1)/q\).
For \(d\le q\) round up to obtain the lower bound in
\eqref{eq:reverse}. For \(d>q\) it is automatic. Finally, if
\(g(C)\ge q\), then
\[
  \frac{q-1}{q}\,2dg(C)\le d(2g(C)-2)<q(q-1).\qedhere
\]
\end{proof}

\subsection{Heights on curves}\label{sec:form-heights}

Let \(\Gamma\) be a smooth projective curve over \(K\).
We write \(v_Q\) for the normalized valuation at \(Q\), with
\(v_Q(0)=+\infty\). For a divisor \(D\), \(v_Q(D)\) is its coefficient
at \(Q\), and for a nonzero differential \(\omega\) we put
\(v_Q(\omega)=v_Q(\operatorname{div}(\omega))\).
\begin{definition}
For a nonzero tuple\label{def:height} \(A=(f_0,\ldots,f_r)\) over \(K(\Gamma)\)
put \(m_Q(A)=\min_i v_Q(f_i)\). The \emph{projective height} of the point
\(P=[A]\in\PP^r(K(\Gamma))\), viewed also as a morphism
\(\Gamma\to\PP^r\), is
\[
 h_\Gamma(P)=h_\Gamma(A)=-\sum_{Q\in\Gamma(K)}m_Q(A).
\]
A tuple over a local ring is \emph{primitive} if one of its entries
is a unit. For a polynomial or a tuple of polynomials we apply
these definitions to the single vector of all their coefficients.
\end{definition}
Since every principal divisor has degree zero, multiplying \(A\)
by any element of \(K(\Gamma)^\times\) leaves the sum unchanged.
For a linear form \(\ell\) over \(K\) with \(\ell(A)\ne0\),
the pullback of \(\ell=0\) has multiplicity
\(v_Q(\ell(A))-m_Q(A)\) at \(Q\), hence degree \(h_\Gamma(P)\).
For nonconstant \(f\), the height is the degree of the pole divisor,
\(h_\Gamma([1:f])=\deg((f)_\infty)=[K(\Gamma):K(f)]\)
\cite[Theorem~1.4.11]{Stichtenoth}.

\begin{lemma}\label{lem:form-heights}
\begin{enumerate}
\item Let \(F_0,\ldots,F_s\) be forms over \(K\) of bidegree
\((b,c)\). At a pair of projective points \(P,P'\) over
\(K(\Gamma)\) where the forms do not all vanish, we have
\[
 h_\Gamma([F_0(P,P'):\cdots:F_s(P,P')])
 \le b h_\Gamma(P)+c h_\Gamma(P').
\]
\item For nonzero polynomials \(F,G\) over \(K(\Gamma)\),
\begin{equation}\label{eq:form-height}
             h_\Gamma(FG)=h_\Gamma(F)+h_\Gamma(G).
\end{equation}
\item For distinct maps \(P=[1:u]\) and \(P'=[1:v]\) from
\(\Gamma\) to \(\PP^1\), their \emph{coincidence divisor}
\(\Delta\) satisfies
\[
 \Delta=\operatorname{div}(u-v)+(u)_\infty+(v)_\infty,\qquad
 \deg\Delta=h_\Gamma(P)+h_\Gamma(P').
\]
\end{enumerate}
\end{lemma}
\begin{proof}
At each \(Q\), scale the coordinate rows \(A,A'\) of \(P,P'\)
and the coefficient vectors of \(F,G\) separately to be primitive.
Then the \(F_j(A,A')\) are integral and the reduction of
\(FG\) is nonzero. Undoing the scalings gives
\[
 \min_j v_Q(F_j(A,A'))\ge b\,m_Q(A)+c\,m_Q(A'),\qquad
 m_Q(FG)=m_Q(F)+m_Q(G).
\]
Summing over \(Q\) gives \textup{(i)} and \textup{(ii)}.
For \textup{(iii)}, \(v_Q(\Delta)\) is \(v_Q(u-v)\) where both
functions are regular and \(v_Q(1/u-1/v)\) at a common pole.
If only one has a pole at \(Q\), the two maps have distinct values there.
\end{proof}

For a cover \(\Gamma'\to\Gamma\) of degree \(e\) over \(K\),
pullback multiplies heights by \(e\)
\cite[Corollary~3.1.14]{Stichtenoth}. Thus over a finite extension
of \(K(\Gamma)\) we can compute the height on the normalization
and divide by the extension degree to obtain the normalized height.

\section{Ramification and the wild orbit}\label{sec:models}

Let \(X/k\) be maximal of genus \(g\ge2\) and \(G\le\Aut(X)\)
with \(p\mid |G|\). Fix a Sylow \(p\)-subgroup \(S\) of order \(s\).
Combining the rational point count with the Hurwitz genus formula
relates the number of \(G\)-orbits on \(X(k)\) to the ramification
along the unique wild orbit.

\subsection{The wild orbit and the stabilizer of a point}\label{sec:wild-stabilizer}

\phantomsection\label{nt:places}%
We identify \(X(k)\) with the rational places of \(k(X)\) and
\(X(K)\) with the places of \(K(X)\). For a place \(P\) lying
over \(Q\), we write \(e(P\mid Q)\) and \(d(P\mid Q)\) for the
ramification index and the different exponent, respectively.
For \(R\in X(K)\) the stabilizer \(G_R\) is both the decomposition
group and the inertia group of \(R\) in \(K(X)/K(X)^G\).
If \(Q\) is the image of \(R\) on \(X/G\), then \(e(R\mid Q)=|G_R|\).
By the orbit--stabilizer theorem,
\[
                 |G\cdot R|=[G:G_R]=\frac{|G|}{e(R\mid Q)}.
\]
An orbit is \emph{long} if its length is \(|G|\) and \emph{short}
otherwise \cite[Section~2]{GK2010}. Thus \(G\cdot R\) is short
precisely when \(R\) ramifies.
A short orbit \(G\cdot R\) is \emph{wild} if \(p\mid |G_R|\)
and \emph{tame} otherwise. We call an orbit \emph{rational} if
it lies in \(X(k)\). By Lemma~\ref{lem:descent} it suffices that
one of its points be \(k\)-rational.

\begin{lemma}\label{lem:wild-orbit}
\begin{enumerate}
\item The group \(S\) fixes a unique point \(P\in X(k)\) and acts
freely on \(X(K)\setminus\{P\}\). The orbit \(\Omega=G\cdot P\)
is the unique wild orbit of \(G\). For some cyclic group \(C\)
of order \(\mu\) prime to \(p\),
\begin{equation}\label{eq:stabilizer}
 G_P=N_G(S)=S\rtimes C,\qquad
 |\Omega|=\frac{|G|}{s\mu}.
\end{equation}
\item The map \(\sigma P\mapsto\sigma S\sigma^{-1}\) identifies
\(\Omega\) with \(\operatorname{Syl}_p(G)\) as \(G\)-sets.
\end{enumerate}
\end{lemma}
\begin{proof}
Since \(N(X)\equiv1\pmod p\), \(S\) fixes a point \(P\in X(k)\).
If \(1\ne\sigma\in S\) fixes \(Q\ne P\), choose \(f\) with
\(\operatorname{div}(f)=qQ+\Phi(Q)-(q+1)P\) by \eqref{eq:fundamental}.
As \(\sigma\) commutes with \(\Phi\), the quotient
\(\sigma^*f/f\in K^\times\) has \(p\)-power order, so
\(f\in K(X)^{\langle\sigma\rangle}\). Total ramification at \(P\)
forces \(\ord(\sigma)\mid q+1\), a contradiction
(cf.~\cite[Proposition~3.12]{GSY}).
By Sylow's theorems, \(\Omega\) is the unique wild orbit.

The first ramification group at \(P\) is \(S\), and \(G_P/S\)
is cyclic of order prime to \(p\) \cite[Proposition~3.8.5(e)]{Stichtenoth}.
If \(\tau S\) generates \(G_P/S\), then \(C=\langle\tau^s\rangle\)
is a complement to \(S\) in \(G_P\).
Uniqueness of the fixed point gives \(N_G(S)=G_P\), whence
\[
 \Omega\simeq G/G_P=G/N_G(S)\simeq\operatorname{Syl}_p(G).\qedhere
\]
\end{proof}

Write \(S'=[S,S]\). For \(P_0\in\Omega\setminus\{P\}\) we denote
the pointwise stabilizer of \(P\) and \(P_0\) by
\(G_{P,P_0}=G_P\cap G_{P_0}\).

\phantomsection\label{nt:jumps}%
We use the lower numbering of the ramification groups.
For any point \(P\) with local parameter \(t\), write
\[
 i_P(\sigma)=v_P(\sigma\cdot t-t)=v_P(\sigma^*t-t)
 \qquad(\sigma\in G_P).
\]
The two valuations agree since \(\sigma\) fixes \(P\).
By \cite[Definition~3.8.4 and Proposition~3.8.5]{Stichtenoth},
the \(i\)-th ramification group at \(P\) is
\[
 G_i(P)=\{\sigma\in G_P:i_P(\sigma)\ge i+1\}\qquad(i\ge0).
\]
At the fixed point \(P\) of \(S\), write \(G_i=G_i(P)\).
Thus \(G_0=G_P\), \(G_1=S\) and \(S_i=S\cap G_i=G_i\)
for \(i\ge1\). A \emph{ramification jump} of \(S\) is an index
\(i\ge1\) with \(S_i\ne S_{i+1}\). We denote the first jump by \(D\).

If \(S\) is abelian, the Hasse--Arf theorem gives the congruence
\cite[p.~154]{Stichtenoth} (see also \cite[Chapter~IV, \S3]{SerreLF})
\begin{equation}\label{eq:hasse-arf}
 [S:S_j]\mid j-i\qquad\text{for consecutive jumps } i<j .
\end{equation}

\phantomsection\label{nt:tangent-character}%
Write \(\chi\) for the character of \(G_P\) on \(T_PX\), the
\emph{tangent character}. In the local parameter \(t\) we have
\[
 \tau^*t\equiv\chi(\tau)t,\qquad
 \tau\cdot t\equiv\chi(\tau)^{-1}t\pmod{t^2}
 \qquad(\tau\in G_P).
\]
Thus the character in \cite[(3.112)]{Stichtenoth}
is \(\chi^{-1}\). Since \(P\) and the action are defined over \(k\),
\(\chi\) takes values in \(k^\times\). As \(\ker\chi=G_1=S\),
its restriction to \(C\) is injective. Hence
\begin{equation}\label{eq:tame-order}
 \mu=|\chi(C)|\mid q^2-1.
\end{equation}

We use the following special case of \cite[Lemma~3.11(i)]{MWmax}.

\begin{lemma}\label{lem:pole-jump}
Let a finite \(p\)-group \(S\) act faithfully on a smooth curve
over \(K\) of any genus, fixing a point \(P\).
For \(1\ne\sigma\in S\) let \(j=i_P(\sigma)-1\ge1\).
If \(f\) has pole order \(n\) at \(P\), then
\begin{equation}\label{eq:pole-jump}
 v_P(\sigma^*f-f)\ge j-n,\qquad
 \text{with equality if }p\nmid n .
\end{equation}
\end{lemma}

\begin{lemma}\label{lem:quotient-jumps}
Let a finite \(p\)-group \(S\) act faithfully on a smooth curve
\(X\) over \(K\), fixing a point \(P\). Suppose \(J\triangleleft S\)
satisfies \(S_{m+1}\le J\le S_m\) for some \(m\ge1\).
Then the lower ramification groups at the image \(\bar P\) of
\(P\) on \(X/J\) satisfy
\[
                   (S/J)_i=S_iJ/J\qquad(i\ge0).
\]
In particular, if \(S\) has a single jump, then every nontrivial
quotient has the same single jump.
\end{lemma}
\begin{proof}
Since \(e(P\mid\bar P)=|J|\), applying
\cite[Chapter~IV, \S1, Proposition~3]{SerreLF} to the completions gives
\begin{equation}\label{eq:coset}
 i_{\bar P}(\sigma J)=\frac{1}{|J|}
      \sum_{\tau\in\sigma J}i_P(\tau)\qquad(\sigma\in S\setminus J).
\end{equation}
For \(i\le m\) we have \(J\le S_i\), whereas for \(i>m\) we have
\(S_i\le J\). Thus each coset \(\sigma J\ne J\) is either contained
in \(S_i\) or disjoint from it. Hence \(i_P\) is constant on
\(\sigma J\), so \(i_{\bar P}(\sigma J)=i_P(\sigma)\), as claimed.
\end{proof}

\subsection{Ramification jumps and rational orbits}\label{sec:jumps}

\begin{lemma}\label{lem:local}
Let \(S\rtimes C\) be the inertia group at a point \(P\) of a
Galois cover over \(K\), with wild inertia \(S\ne1\)
and \(|C|=\mu\) prime to \(p\). Let \(\chi\) be the tangent
character at \(P\).
\begin{enumerate}
\item For each positive jump \(i\), there is an embedding of
\(S_i/S_{i+1}\) into \((K,+)\) under which the conjugation
action satisfies, for \(\tau\in S\rtimes C\) and \(z\ne0\),
\begin{equation}\label{eq:character}
 \tau\cdot z=\chi(\tau)^{-i}z,\qquad
 |C\cdot z|=\frac{\mu}{\gcd(\mu,i)}.
\end{equation}
In particular,
\begin{equation}\label{pre:weight}
                   \mu\mid i\bigl(|S_i/S_{i+1}|-1\bigr).
\end{equation}
\item For \(\Delta=\sum_{i\ge1}(|S_i|-1)\) we have
\begin{equation}\label{pre:index}
 I:=\frac{\Delta}{\mu}
   =\sum_i |S_{i+1}|\,\frac{i(|S_i/S_{i+1}|-1)}\mu
   \in\mathbb Z_{>0},
\end{equation}
where the sum runs over the positive lower jumps.
In particular, if \(I=1\), then \(S\) has a single jump.
\end{enumerate}
\end{lemma}
\begin{proof}
For a local parameter \(t\) at \(P\), the coefficient \(z(\sigma)\)
of \(t^{i+1}\) in \(\sigma\cdot t-t\) gives the embedding
\cite[Proposition~3.8.5(f), (3.113)]{Stichtenoth}.
Comparing coefficients of \(t^{i+1}\) in
\((\tau\sigma\tau^{-1}-1)(\tau\cdot t)=\tau\cdot(\sigma\cdot t-t)\)
gives \(\chi(\tau)^{-1}z(\tau\sigma\tau^{-1})
=\chi(\tau)^{-i-1}z(\sigma)\).
The orbit length in \eqref{eq:character} therefore divides
\(|S_i/S_{i+1}|-1\). Summing by parts gives
\(\Delta=\sum_i i(|S_i|-|S_{i+1}|)\), hence \eqref{pre:index}.
By \eqref{pre:weight}, each summand in \eqref{pre:index} is a
positive integer, so \(I=1\) forces a single jump.
\end{proof}

Let \(\mathcal O_j\) be the tame short orbits of \(G\) on \(X\),
with ramification indices \(e_j\).

\begin{lemma}\label{lem:wild-quotient-genera}
Let \(\Delta\) be as in Lemma~\ref{lem:local}. For the quotient
by \(S\) we have
\begin{equation}\label{pre:hurwitz}
 \Delta=s-1+2g-2s\,g(X/S),\qquad s\,g(X/S)\le g .
\end{equation}
For the quotient by \(G\) we have
\begin{equation}\label{eq:hurwitz-full}
 \frac{2g-2}{|G|}=2g(X/G)-1+\frac{\Delta-1}{s\mu}
                       +\sum_j\left(1-\frac1{e_j}\right).
\end{equation}
If \(X/S\) has positive genus, then
\begin{equation}\label{eq:tame-genus-bound}
      s(\mu-2)\le4g,\qquad s\mu\le6g .
\end{equation}
\end{lemma}
\begin{proof}
Let \(Q_S\) and \(Q_G\) be the images of \(P\) on \(X/S\) and
\(X/G\), respectively. Hilbert's different formula
\cite[Theorem~3.8.7]{Stichtenoth} gives
\[
 d(P\mid Q_S)=s-1+\Delta,\qquad d(P\mid Q_G)=s\mu-1+\Delta.
\]
Thus \(\Delta\) is the wild part of the different exponent in
both covers. Only \(P\) ramifies in \(X\to X/S\). Applying the Hurwitz
genus formula \cite[Theorem~3.4.13]{Stichtenoth} to both covers
gives the identities in \eqref{pre:hurwitz} and \eqref{eq:hurwitz-full}.

Since \(\Delta\ge s-1\), the first identity gives \(s\,g(X/S)\le g\).
The action of \(C\) on \(X/S\) fixes the image of \(P\) and is
faithful since \(S\cap C=1\). As \(|C|\) is prime to \(p\),
Stichtenoth's bound \cite[Theorem~11.60]{HKT2008} gives
\(\mu\le4g(X/S)+2\le6g(X/S)\) when \(g(X/S)>0\).
This proves \eqref{eq:tame-genus-bound}.
\end{proof}

\begin{proposition}\label{prop:rational-orbits}
Let \(u_k\) be the number of \(G\)-orbits on \(X(k)\setminus\Omega\).
Then
\begin{equation}\label{eq:rational-orbits}
 \frac{N(X)+2g-2}{|G|}-\frac Is
   =2g(X/G)-1+u_k+
     \sum_{\mathcal O_j\cap X(k)=\varnothing}\left(1-\frac1{e_j}\right).
\end{equation}
If \(|\Omega|=s+1\), then
\begin{equation}\label{eq:orbit-balance}
 \frac{N(X)+2g-2}{|G|}-\frac Is
 =\frac{2g(X/S)}{\mu}-\frac{(s-q)(s+q+2g)}{|G|}.
\end{equation}
\end{proposition}
\begin{proof}
Add \(N(X)/|G|\) to \eqref{eq:hurwitz-full},
orbit by orbit. Each rational orbit outside \(\Omega\) now contributes
\(1\), since a stabilizer of order \(e\) gives
\((1-1/e)+1/e=1\), also for \(e=1\). The term
\((\Delta-1)/(s\mu)\) becomes \(\Delta/(s\mu)=I/s\) upon adding
\(|\Omega|/|G|\). This gives \eqref{eq:rational-orbits}.

If \(|\Omega|=s+1\), \eqref{pre:hurwitz} gives
\[
 N(X)+2g-2-(s+1)\Delta
   =2s(s+1)g(X/S)-(s-q)(s+q+2g).
\]
Divide by \(|G|=s(s+1)\mu\).
\end{proof}

\begin{corollary}\label{cor:short-orbits}
Suppose that the left side of \eqref{eq:rational-orbits} is less
than one, as is always the case when \(\Omega=X(k)\).
Then \(X/G\) is rational, \(u_k\le1\) and at most one short orbit
is disjoint from \(X(k)\). Let \(e_0\) be the ramification index
on this orbit, taking \(e_0=1\) if there is no such orbit. Then
\begin{equation}\label{eq:short-orbits}
             \frac{N(X)+2g-2}{|G|}-\frac Is=u_k-\frac{1}{e_0} .
\end{equation}
\end{corollary}
\begin{proof}
By \eqref{eq:rational-orbits}, \(g(X/G)=0\) and \(u_k\le1\).
The image of \(P\) is rational, so \(X/G\cong\PP^1\).
If \(u_k=1\), the sum in \eqref{eq:rational-orbits} is less than one.

If \(u_k=0\), then \(\Omega=X(k)\) and \(|G|=N(X)s\mu\).
Since \(g\ge2\), Ihara's bound gives \(q\ge3\). Thus
\[
 \frac{N(X)+2g-2}{|G|}-\frac Is
    =\frac{1-\Delta+(2g-2)/N(X)}{s\mu}
    \le\frac{2g-2}{s\mu N(X)}<\frac1{2q}\le\frac16 .
\]
Since \(\Delta\) is an integer and \(0<(2g-2)/N(X)<1\), this
quantity is nonzero. Thus the sum in \eqref{eq:rational-orbits}
cannot equal one. If it exceeded one, it would be at least
\(1/2+2/3\), again impossible.

In either case the sum is less than one. Since each term is at
least \(1/2\), there is at most one such orbit, giving
\eqref{eq:short-orbits}.
\end{proof}

\begin{lemma}\label{lem:orbit-nongaps}
Suppose \(|\Omega|=s+1\) and fix \(P_0\in\Omega\setminus\{P\}\).
Then we may take \(C=G_{P,P_0}\) in \eqref{eq:stabilizer}.

Suppose further that \(X/S\) is rational. Then \(k(X)^S=k(z)\)
for some \(z\) with
\begin{equation}\label{eq:orbit-coordinate}
 \operatorname{div}(z)=\sum_{Q\in\Omega\setminus\{P\}}Q-sP,\qquad
 c^*z=\chi(c)^{-s}z\quad(c\in C).
\end{equation}
The character \(\chi^{-s}\) has order \(\mu\) on \(C\).
Moreover, \(s\) and \(d=\gcd(s+1,q+1)\) are coprime nongaps at \(P\).
In particular, if \(s<q\), then \(2g\le(s-1)(d-1)<q\).
\end{lemma}
\begin{proof}
By Lemma~\ref{lem:wild-orbit}, \(S\) acts regularly on
\(\Omega\setminus\{P\}\). Thus \(G_P=S\rtimes G_{P,P_0}\).

Suppose \(X/S\) is rational. Choose a coordinate \(z\) on \(X/S\)
with a pole at the image of \(P\) and a zero at the image of \(P_0\).
The first identity in \eqref{eq:orbit-coordinate} follows by taking
conorms \cite[Proposition~3.1.9]{Stichtenoth}. Since \(C\) preserves
the divisor of \(z\), each \(c^*z\) is a scalar multiple of \(z\).
Comparing leading coefficients at \(P\) gives the second identity.
By \eqref{eq:tame-order} and \(\gcd(s,\mu)=1\), the character
\(\chi^{-s}\) has order \(\mu\) on \(C\).

The divisor of \(z\) gives the nongap \(s\) at \(P\) and
\((s+1)P\sim\sum_{Q\in\Omega}Q\). The sum is \(G\)-invariant,
so \((s+1)P\sim(s+1)P_0\). Together with \eqref{eq:fundamental} this
gives \(d(P-P_0)\sim0\), so \(d\) is a nongap coprime to \(s\).

If \(s<q\), then \(q/s\) is an integer and
\(d\mid(q+1)-(q/s)(s+1)=1-q/s\).
By the Weierstrass gap theorem \cite[Theorem~1.6.8]{Stichtenoth},
\(g\) is at most the number of gaps of \(\langle s,d\rangle\).
Thus \(2g\le(s-1)(d-1)<q\).
\end{proof}

\subsection{Abelian quotients of \texorpdfstring{\(p\)}{p}-groups}

\begin{lemma}\label{lem:one-point-genera}
Let a finite \(p\)-group \(H\) act faithfully on \(Y/K\), fixing
a point \(P\) and acting freely elsewhere. Then
\begin{equation}\label{eq:genus-one-point}
 2g(Y)-2|H|g(Y/H)=\sum_{j\ge2}(|H_j|-1)
   =\sum_{1\ne\sigma\in H}\bigl(i_P(\sigma)-2\bigr).
\end{equation}
For every subgroup \(J\le H\),
\begin{equation}\label{eq:subgroup-genus}
 2|J|g(Y/J)-2|H|g(Y/H)=
 \sum_{\sigma\in H\setminus J}\bigl(i_P(\sigma)-2\bigr).
\end{equation}
The right side is nonnegative and vanishes exactly when \(H_2\le J\).
\end{lemma}
\begin{proof}
Since \(H_0=H_1=H\), the Hurwitz genus formula and Hilbert's
different formula give \eqref{eq:genus-one-point}. Subtracting
the same identity for \(J\) gives \eqref{eq:subgroup-genus}.
Only the nonidentity elements of \(H_2\) contribute positive terms.
\end{proof}

\begin{lemma}\label{cor:abelian-tower}
Let a finite \(p\)-group \(S\) act faithfully on a curve \(Y/K\),
fixing a point and acting freely elsewhere. Let \(J\triangleleft S\)
with \(A=S/J\) abelian, and put \(T=Y/J\). Then
\[
 g(T)>0\quad\Longrightarrow\quad
  2g(Y)\ge2|J|g(T)\ge(1-1/p)|S|.
\]
\end{lemma}
\begin{proof}
By \eqref{eq:genus-one-point}, \(2g(Y)\ge2|J|g(T)\).
The action of \(A\) on \(T\) is free off the image of the fixed
point since the fibers of \(Y\to T\) are \(J\)-orbits.
Suppose \(g(T)>0\). If \(g(T/A)>0\), then \(2g(T)\ge2|A|\).
Otherwise \eqref{eq:genus-one-point} forces \(A_2\ne1\).
In the sum for \(2g(T)\) the first \([A:A_2]\) terms all equal
\(|A_2|-1\). This is immediate if \(A_2=A\), and otherwise
follows from \eqref{eq:hasse-arf} at the first two jumps. Thus
\[
 2g(T)\ge[A:A_2](|A_2|-1)
      =|A|(1-|A_2|^{-1})\ge(1-1/p)|A|.\qedhere
\]
\end{proof}

\section{The decomposition group and ramification on \texorpdfstring{\(\HH_q\)}{the Hermitian curve}}\label{sec:orbits}

Let \(q>2\). In the Hermitian function field \(k(\HH_q)=k(x,y)\),
\(y^q+y=x^{q+1}\), let \(P_\infty\) be the common pole of \(x\) and \(y\).
As in Section~\ref{sec:foundations}, we identify \(\sigma\in A_q\)
with the \(k\)-automorphism \(\sigma(f)=(\sigma^{-1})^*f\)
of \(k(\HH_q)\).

In the notation of \cite[(2.2)]{GSX2000}, \cite[Section~2.1]{BMXY2013}
and \cite[Section~1]{MX2019}, the decomposition group of \(P_\infty\) is
\[
 A(P_\infty)=(A_q)_{P_\infty}=\{[a,b,c]:a\in k^\times,\ b,c\in k,\ c^q+c=b^{q+1}\},
\]
where \(\sigma=[a,b,c]\) is given by
\begin{equation}\label{eq:action}
 \sigma(x)=ax+b,\qquad \sigma(y)=a^{q+1}y+ab^qx+c .
\end{equation}
\phantomsection\label{nt:decomposition}%
By the group law in \cite[(4.1)]{GSX2000}, the map
\(\rho\colon A(P_\infty)\to k^\times\), \([a,b,c]\mapsto a\),
is a homomorphism with section \(a\mapsto\delta_a=[a,0,0]\).
Its kernel \(U=A_1(P_\infty)\) is the first ramification group
at \(P_\infty\). For each \(b\in k\) there are \(q\) choices
of \(c\) in \([1,b,c]\), so \(|U|=q^3\) and
\(A(P_\infty)=U\rtimes k^\times\). Since \(A_q\) acts
transitively on the \(q^3+1\) rational places,
\begin{equation}\label{eq:unitary-order}
 |A_q|=\lvert\mathrm{PGU}(3,q)\rvert=q^3(q^2-1)(q^3+1).
\end{equation}
In particular \(U\) is a Sylow \(p\)-subgroup of \(A_q\).

\begin{lemma}\label{lem:pcore-conjugacy}
Let \(H\le A_q\) have nontrivial \(p\)-core
\(P=\mathrm O_p(H)\), its largest normal \(p\)-subgroup.
After conjugation, \(P=H\cap U\) and
\[
 H\le N_{A_q}(H)\le N_{A_q}(P)\le A(P_\infty),\qquad
 H/P\cong\rho(H)\le k^\times .
\]
Two subgroups of \(A(P_\infty)\) with nontrivial \(p\)-cores
can be conjugate in \(A_q\) only by an element of \(A(P_\infty)\).
\end{lemma}
\begin{proof}
Conjugate \(P\) into \(U\). By Lemma~\ref{lem:wild-orbit},
\(P_\infty\) is the only rational place fixed by \(P\), so
\(N_{A_q}(P)\le A(P_\infty)\). Since \(P\) is characteristic in
\(H\), we have \(N_{A_q}(H)\le N_{A_q}(P)\).
Now \(H\cap U\) is a normal \(p\)-subgroup of \(H\) containing \(P\),
so \(P=H\cap U=\ker(\rho|_H)\). The last assertion follows
since conjugation carries the unique fixed rational place of one
\(p\)-core to that of the other.
\end{proof}

\subsection{\texorpdfstring{\(p\)}{p}-subgroups of the decomposition group}\label{sec:unitary-subgroups}

The action on \(x\) gives a surjective homomorphism
\(\varphi\colon U\to(k,+)\), \([1,v,c]\mapsto v\), with kernel
\(Z(U)\). We identify \(Z(U)\) with \(Z=\ker\Tr_{k/\F_q}\) via
\([1,0,w]\mapsto w\). For \(P\le U\), we use the terminology of
\cite[Lemma~2.1 and Section~2.2]{MWdecomp} and the notation of
\cite[(3.3)--(3.4)]{GSX2000}. The translation space \(V\) and
the central space \(W\) of \(P\) are
\[
 V=\mathcal V_P=\varphi(P),\qquad W=\mathcal W_P=P\cap Z .
\]
The restriction of \(\varphi\) to \(P\) induces an isomorphism
\(P/W\cong V\). Write
\begin{equation}\label{eq:dims}
   a=\dim_{\F_p}V,\qquad b=\dim_{\F_p}W,\qquad
   j=a+b=\log_p|P|.
\end{equation}

\begin{lemma}\label{lem:unipotent-genus}
Let \(P\le U\) with \(b,j\) as in \eqref{eq:dims}.
In \(k(\HH_q)/k(\HH_q)^P\) only \(P_\infty\) can ramify.
The ramification groups there are
\[
 P_0=P_1=P,\qquad P_i=W\quad(2\le i\le q+1),\qquad P_{q+2}=1.
\]
In particular, the genus formula of Garcia, Stichtenoth and Xing
\cite[(3.8)]{GSX2000} gives
\begin{equation}\label{eq:p-genus}
 2g(\HH_q/P)=\frac{q(q-|W|)}{|P|}=\frac{q(q-p^b)}{p^j}.
\end{equation}
\end{lemma}
\begin{proof}
By \eqref{eq:action}, no nonidentity element of \(P\) fixes an affine
point. The ramification groups follow from \cite[(2.12)]{GSX2000},
and \eqref{eq:genus-one-point} gives \eqref{eq:p-genus}.
\end{proof}

Write \(\Nm\) for the norm from \(k\) to \(\F_q\).
By \eqref{eq:action} we have
\begin{equation}\label{eq:scalar-conjugation}
 \delta_\lambda^{-1}[1,v,c]\delta_\lambda
       =[1,\lambda v,\lambda^{q+1}c]\qquad(\lambda\in k^\times).
\end{equation}
Under \(U/Z\simeq(k,+)\), the commutator induces the alternating
\(\F_q\)-bilinear pairing
\begin{equation}\label{eq:comm}
 k\times k\longrightarrow Z,\qquad (v,w)\longmapsto
 [v,w]=vw^q-v^qw .
\end{equation}
\phantomsection\label{nt:abelian-E}%
Let \(E=\varphi^{-1}(\F_q)\), the subgroup used in the proof
of \cite[Theorem~3.2]{GSX2000} for odd \(p\).

\begin{lemma}\label{lem:abelian-subgroups-U}
\begin{enumerate}
\item We have \(Z=Z(U)=[U,U]\cong C_p^h\). The maximal abelian subgroups
of \(U\) are the inverse images of the \(\F_q\)-lines in \(k\), all
conjugate to \(E\) under \(k^\times\).
\item If \(p\) is odd, then \(U\) has exponent \(p\) and \(E\cong C_p^{2h}\).
If \(p=2\), then
\begin{equation}\label{eq:abelian-structure}
 [1,v,c]^2=[1,0,\Nm(v)]\quad([1,v,c]\in U),\qquad
 E^2=Z,\qquad E\cong C_4^h.
\end{equation}
\end{enumerate}
\end{lemma}
\begin{proof}
For \(v\ne0\), \eqref{eq:comm} gives \(\ker[v,\cdot]=\F_q v\).
Hence \([v,k]=Z\) by the rank--nullity theorem.
Since \(k^\times\) acts transitively on the lines by
\eqref{eq:scalar-conjugation}, this proves \textup{(i)}.

For odd \(p\), the exponent of \(U\) is \(p\) by \cite[(3.9)]{GSX2000},
so \(E\cong C_p^{2h}\). For \(p=2\), the square formula follows
from \eqref{eq:action}. Since \(\Nm(v)=v^2\) for \(v\in\F_q\),
we have \(E^2=Z=\F_q\). Thus \(|E|=4^h\) and \(|E^2|=2^h\),
giving \(E\cong C_4^h\).
\end{proof}

The central space \(W=P\cap Z\) need not be the center of \(P\).
For instance, \(E\cap Z=Z\) has order \(q\), whereas \(Z(E)=E\)
has order \(q^2\).

The existence criterion below is the case of trivial scalar
subgroup in \cite[Theorem~3.6]{BMXY2013}. For \(p=2\) see also
\cite[Theorem~3.3]{GSX2000}. The proof of \cite[Lemma~6.8]{MWdecomp}
constructs a complement in characteristic two. We count all such
complements in arbitrary characteristic.

\begin{lemma}\label{lem:unipotent-subgroups}
A pair of \(\F_p\)-subspaces \(V\le k\) and \(W\le Z\) arises
from a subgroup \(P\le U\) if and only if
\begin{equation}\label{eq:subgroup-criterion}
 \begin{cases}
  {[v,w]}\in W\ \text{for all }v,w\in V,&p\text{ odd},\\
  \{v^{q+1}:v\in V\}\subseteq W,&p=2 .
 \end{cases}
\end{equation}
Let \(U_V=\varphi^{-1}(V)\). For each such pair, the groups
\(P/W\) are precisely the complements to \(Z/W\) in \(U_V/W\). Their number is
\begin{equation}\label{eq:graphcount}
       \lvert\operatorname{Hom}_{\F_p}(V,Z/W)\rvert=p^{a(h-b)} .
\end{equation}
\end{lemma}
\begin{proof}
Such a \(P\) gives \(U_V/W=(P/W)\times(Z/W)\) by centrality
of \(Z\). Since \(P/W\cong V\), this forces \(U_V/W\) to be
elementary abelian. By \eqref{eq:comm} and
Lemma~\ref{lem:abelian-subgroups-U}\textup{(ii)}, this is equivalent to
\eqref{eq:subgroup-criterion}.
Conversely, under this condition
\begin{equation}\label{eq:subgroup-splitting}
  0\longrightarrow Z/W\longrightarrow U_V/W
       \longrightarrow V\longrightarrow0
\end{equation}
is an exact sequence of \(\F_p\)-spaces. Fix one splitting.
The desired \(P/W\) are the graphs of arbitrary linear maps
\(V\to Z/W\), giving \eqref{eq:graphcount}.
\end{proof}

\begin{lemma}\label{lem:unipotent-lift-orbits}
For \(P\le U\) we have
\begin{equation}\label{eq:lift-orbits}
 \varphi(N_U(P))=\{x\in k:[x,v]\in W\text{ for all }v\in V\}.
\end{equation}
If \(V\ne0\), then \(|N_U(P)|\le q^2|W|\).
\end{lemma}
\begin{proof}
Since \([U,P]\le Z\), an element \(u\in U\) normalizes \(P\)
if and only if \([u,P]\le P\cap Z=W\). This gives
\eqref{eq:lift-orbits} by \eqref{eq:comm}.
For \(0\ne v\in V\), the map \(x\mapsto[x,v]\) sends \(k\)
onto \(Z\) with kernel \(\F_q v\). Thus
\(\lvert\varphi(N_U(P))\rvert\le q|W|\), and \(|\ker\varphi|=q\)
gives the bound.
\end{proof}

\subsection{Contributions to the different}\label{sec:different}

A nonidentity projectivity of the plane fixing a line pointwise
and preserving every line through a point \(R\) is a
\emph{central collineation} with \emph{center} \(R\) and
\emph{axis} the fixed line. It is a \emph{homology} if \(R\) lies
off the axis and an \emph{elation} if \(R\) lies on it.
For example, write \(x=X/T\) and \(y=Y/T\) in homogeneous
coordinates \([X:Y:T]\) on the plane of \(\HH_q\). Each
nonidentity element of \(C_m\) in Subsection~\ref{sec:group-list}
is a homology with axis \(X=0\) and center \([1:0:0]\).
A point is \emph{isotropic} for the Hermitian form if it lies on
the corresponding Hermitian curve.

\begin{lemma}\label{lem:homology-normalizer}
Every homology in \(A_q\) has a nonisotropic center \(R\in\PP^2(k)\).
Its axis is the polar line \(R^{\perp_{\mathrm H}}\).
For each nonisotropic \(R\in\PP^2(k)\), the homologies in \(A_q\)
with center \(R\) form, together with the identity, a cyclic group
of order \(q+1\). Every nontrivial subgroup \(H\) of this group
is conjugate to \(C_{|H|}\) in \(A_q\), and
\[
 N_{A_q}(H)=(A_q)_R,\qquad |N_{A_q}(H)|=q(q-1)(q+1)^2 .
\]
\end{lemma}
\begin{proof}
The assertion about the center and axis follows from
\cite[Lemma~2.2]{MZ}. Since \(A_q\) acts transitively on the
nonisotropic points of \(\PP^2(k)\), we may take \(R=[1:0:0]\)
in the coordinates above. The axis is \(X=0\), so the group
consists of the maps
\((x,y)\mapsto(\zeta x,y)\) with \(\zeta^{q+1}=1\).

Every element normalizing \(H\) fixes the common center \(R\)
of its nonidentity elements.
Conversely, \((A_q)_R\) preserves the cyclic group and hence its
unique subgroup of order \(|H|\). The order of \((A_q)_R\) follows
from \eqref{eq:unitary-order}, since there are \(q^2(q^2-q+1)\)
nonisotropic points in \(\PP^2(k)\).
\end{proof}

For \(1\ne\sigma\in A_q\), let
\[
 i(\sigma)=\sum_{\substack{R\in\HH_q(K)\\ \sigma(R)=R}}i_R(\sigma).
\]
By Hilbert's different formula \cite[Theorem~3.8.7]{Stichtenoth},
the degree of the different of \(\HH_q\to\HH_q/H\) is
\(\sum_{1\ne\sigma\in H}i(\sigma)\).
We use the following consequences of the classification in
\cite[Lemma~2.2 and Theorem~2.3]{MZ}.

\begin{lemma}\label{lem:unitary-different}
For \(1\ne\sigma\in A_q\), we have \(i(\sigma)=q+2\) for an
elation, \(i(\sigma)=q+1\) for a homology and \(i(\sigma)\le3\)
otherwise. Every involution is a homology for odd \(p\) and
an elation for \(p=2\).
\end{lemma}

In the coordinates of \eqref{eq:action}, the elations in \(U\)
are precisely the elements \([1,0,c]\) with \(c\ne0\). Their
center is \(P_\infty\) and their axis is the tangent line there.
Each \(1\ne\sigma\in U\) fixes only \(P_\infty\) on \(\HH_q\),
so \(i(\sigma)=i_{P_\infty}(\sigma)\).

\section{Galois covers with prescribed splitting}\label{sec:splitting}

The function fields in Theorem~\ref{th:split-set} have bounded
degree over \(k(x)\). To show that there is a largest one, it
suffices to prove that the family is closed under composita.
The key step is to deduce maximality of the compositum from
ramification at infinity.

\subsection{The largest cover with a given splitting set}\label{sec:splitting-set}

We consider Galois covers \(X\to\PP^1_x\) totally ramified at
infinity and unramified elsewhere, including the identity.
We order them by inclusion of the corresponding function fields
in a fixed separable closure of \(k(x)\).
For \(t\in k\) let \(P_t\) be the zero of \(x-t\) in \(k(x)\).
The \emph{splitting set} of the cover is
\[
 \mathcal S_X=\{t\in k:P_t\text{ splits completely in }k(X)/k(x)\}.
\]
Let \(H=\operatorname{Gal}(k(X)/k(x))\). Since the extension is
Galois and \(P_t\) is unramified, \(P_t\) has a rational place
above it if and only if it splits completely. Counting also
the unique place above infinity gives
\begin{equation}\label{eq:splitting-count}
                    N(X)-1=|H|\,|\mathcal S_X|.
\end{equation}
For \(X\) maximal, Ihara's bound gives
\(q^2\le |H|\,|\mathcal S_X|=q^2+2qg(X)\le q^3\).

\begin{theorem}\label{th:split-set}
Fix \(\mathcal S\subseteq k\). Consider the Galois covers
\(X\to\PP^1_x\) totally ramified at infinity and unramified
elsewhere, with \(X\) maximal and \(\mathcal S_X=\mathcal S\).
If this family is nonempty, it has a unique largest cover
\(Y\to\PP^1_x\).

Let \(G=\operatorname{Gal}(k(Y)/k(x))\). The ramification group
\(G_{q+1}\) at infinity is central in \(G\) and elementary abelian.
The covers in the family are precisely
\[
                     Y/J\longrightarrow\PP^1_x,\qquad J\le G_{q+1}.
\]
The smallest one, \(Y/G_{q+1}\to\PP^1_x\), is the only one with
trivial \((q+1)\)-st lower ramification group.
\end{theorem}

In particular, if \(X\) is maximal and \(H_{q+1}=1\), the splitting
set \(\mathcal S_X\) determines the cover up to isomorphism over
\(\PP^1_x\). In Corollary~\ref{cor:mixed-splitting} we recover this
set from the action of a point stabilizer and in
Proposition~\ref{prop:mixed-recognize} we use it to identify the cover.

To prove closure under composita, we first determine which
quotients of a given cover are maximal and have the same splitting
set. The covering curve itself need not be maximal.

\begin{lemma}\label{lem:split-depth}\label{lem:splitting-quotient}
Let \(X\to\PP^1_x\) be a Galois cover with group \(H\), totally
ramified at infinity and unramified elsewhere. Then \(H\) is a
\(p\)-group. Suppose that for some \(J\triangleleft H\) the curve
\(X/J\) is maximal and \(\mathcal S_{X/J}=\mathcal S_X\).
Then the normal subgroups with these two properties are precisely
those satisfying
\[
                        H_{q+2}\le J\le H_{q+1}.
\]
In particular, if \(X\) is maximal, then \(H_{q+2}=1\).
\end{lemma}
\begin{proof}
The tame quotient \(X/H_1\to\PP^1_x\) is totally ramified at
infinity and unramified elsewhere. The Hurwitz genus formula gives
\(-2\le 2g(X/H_1)-2=-[H:H_1]-1\), so \(H=H_1\).

Let \(P\) be the place of \(X\) above infinity. For every
\(J\triangleleft H\) we have \(\mathcal S_X\subseteq\mathcal S_{X/J}\).
Thus \eqref{eq:splitting-count}, the Hasse--Weil bound and
\eqref{eq:genus-one-point} give
\[
 \begin{aligned}
 \frac{|H|\,|\mathcal S_X|}{q}
   &\le \frac{|J|}{q}\bigl(N(X/J)-1\bigr)
    \le |J|\bigl(q+2g(X/J)\bigr)\\
   &=q+2g(X)-\sum_{1\ne\sigma\in J}\bigl(i_P(\sigma)-q-2\bigr).
 \end{aligned}
\]
Equality throughout holds precisely when \(X/J\) is maximal and
\(\mathcal S_{X/J}=\mathcal S_X\). By hypothesis it holds for
some \(J\), hence for exactly those \(J\) maximizing the sum.
The summand is positive on \(H_{q+2}\setminus\{1\}\), zero on
\(H_{q+1}\setminus H_{q+2}\) and negative elsewhere in
\(H\setminus\{1\}\). Since \(H_{q+2}\) is normal, the maximum
is attained precisely for \(H_{q+2}\le J\le H_{q+1}\).
If \(X\) is maximal, take \(J=1\).
\end{proof}

\begin{lemma}\label{lem:split-compositum}
Let \(X_i\to\PP^1_x\), \(i=1,2\), be two covers in the family
of Theorem~\ref{th:split-set}. Then \(k(X_1)k(X_2)\) is the
function field of a cover in the same family.
\end{lemma}
\begin{proof}
Let \(L=k(X_1)k(X_2)\), \(G=\operatorname{Gal}(L/k(x))\)
and \(J_i=\operatorname{Gal}(L/k(X_i))\). By
\cite[Corollaries~3.9.3(a) and~3.9.7(a)]{Stichtenoth}, every
finite place of \(k(x)\) is unramified in \(L\), and \(P_t\)
splits completely in \(L\) for every \(t\in\mathcal S\).
Since \(\mathcal S\ne\varnothing\), the full constant field of
\(L\) is \(k\). Write \(L=k(Y)\).
As \(J_1\cap J_2=1\), the group \(G\) embeds in
\(G/J_1\times G/J_2\), a \(p\)-group by Lemma~\ref{lem:split-depth}.
A proper inertia group above infinity would lie in a normal
subgroup of \(G\) of index \(p\), giving an unramified cover of
the line of degree \(p\), contrary to \cite[Corollary~3.5.8]{Stichtenoth}.
Thus infinity is totally ramified, and
\(\mathcal S\subseteq\mathcal S_Y\subseteq\mathcal S_{X_1}=\mathcal S\).

Since \(Y/J_i=X_i\) is maximal with splitting set \(\mathcal S_Y\)
for \(i=1,2\), Lemma~\ref{lem:split-depth} gives
\(G_{q+2}\le J_1\cap J_2=1\). Applying the same criterion with
\(J=1\) shows that \(Y\) is maximal.
\end{proof}

\begin{proof}[Proof of Theorem~\ref{th:split-set}]
The degrees are bounded by \(q^3/|\mathcal S|\), so choose
\(Y\to\PP^1_x\) of greatest degree. Lemma~\ref{lem:split-compositum}
shows that \(k(Y)\) contains every field in the family.

By Lemma~\ref{lem:split-depth}, \(G_{q+2}=1\), so \(G_{q+1}\)
is central and elementary abelian by Lemma~\ref{lem:local}\textup{(i)}.
In particular, all its subgroups are normal in \(G\).
Lemma~\ref{lem:split-depth} therefore gives precisely the quotients
\(Y/J\) with \(J\le G_{q+1}\).
For each such \(J\), Lemma~\ref{lem:quotient-jumps} gives
\((G/J)_{q+1}=G_{q+1}/J\), proving the assertion about the
smallest cover.
\end{proof}

\subsection{Complete splitting and central quotients}\label{sec:split-central}

\begin{lemma}\label{lem:one-pole}
Let \(F\) be a function field over \(k\) or \(K\) and let
\(f\in F\) have pole divisor \(mQ\) with \(Q\) rational and \(p\nmid m\).
For \(b=p^a>1\) and \(\epsilon\in\{1,-1\}\), suppose \(Z^b-\epsilon Z\)
splits over the constant field of \(F\). Then \(L=F(y)\), where
\(y^b-\epsilon y=f\), is an elementary abelian extension of \(F\)
of degree \(b\), totally ramified at \(Q\) with a single jump \(m\)
and unramified elsewhere. Moreover, \(2g(L)=2b g(F)+(b-1)(m-1)\).
\end{lemma}
\begin{proof}
By \cite[Proposition~3.7.10]{Stichtenoth}, \(L/F\) has the stated
degree, ramification and genus, and the roots of \(Z^b-\epsilon Z\)
act by translations of \(y\). At the unique place above \(Q\),
\(y\) has pole order \(m\), so \eqref{eq:pole-jump} gives the jump \(m\)
for every nonidentity translation.
\end{proof}

By the ray class field description of Lauter
\cite[Theorem~2]{Lauter}, the Hermitian function field is the
largest abelian extension of \(k(x)\) of conductor dividing
\((q+2)\infty\) in which all finite rational places split
completely. Taking \(\mathcal S=k\) in Theorem~\ref{th:split-set}
gives the following criterion without assuming that the Galois
group is abelian.

\begin{lemma}\label{lem:split-central}\label{lem:ray-class}
Let \(X\to\PP^1_x\) be a nontrivial Galois cover with group \(H\),
totally ramified at infinity and unramified elsewhere. Suppose
every finite rational place splits completely, or equivalently
that \(N(X)-1=q^2|H|\). If \(X\) is maximal, then in the Hermitian
function field \(k(\HH_q)=k(x,y)\), \(y^q+y=x^{q+1}\), we have
\begin{equation}\label{eq:ray-class}
 k(X)=k(\HH_q)^W\quad\text{for some }W<Z=\ker\Tr_{k/\F_q},
\end{equation}
where \(w\in Z\) fixes \(x\) and sends \(y\) to \(y+w\).
Moreover, \(H\cong Z/W\) is elementary abelian and the only
lower jump is \(q+1\).
\end{lemma}
\begin{proof}
By Lemma~\ref{lem:one-pole}, the extension \(k(\HH_q)/k(x)\)
has group \(Z\) and a single jump \(q+1\). All finite rational
places split completely \cite[p.~139]{GSX2000}.
Its degree \(q\) attains the bound \(q^3/|k|\), so
Theorem~\ref{th:split-set} gives \eqref{eq:ray-class}.
The quotient \(H\cong Z/W\) has the same single jump by
Lemma~\ref{lem:quotient-jumps}.
\end{proof}

\begin{lemma}\label{lem:transitive-p}
Let \(X/k\) be maximal of genus \(g\ge2\).
If a \(p\)-subgroup \(U\le\Aut(X)\) fixes a point \(P\) and acts
transitively on \(X(k)\setminus\{P\}\), then \(X\) is isomorphic
to a central quotient of \(\HH_q\).
\end{lemma}
\begin{proof}
By Lemma~\ref{lem:wild-orbit}, \(U\) acts freely on
\(X(k)\setminus\{P\}\). Thus
\(|U|=N(X)-1=q(q+2g)\) is a power of \(p\) greater than \(q^2\).
Choose \(H\triangleleft U\) of index \(q^2\) and put \(Y=X/H\).
Since \(U/H\) acts freely off the image of \(P\), maximality of \(Y\)
and \eqref{eq:genus-one-point} give
\[
 \frac{2g(Y)}q=\frac{N(Y)-1}{q^2}-1\in\mathbb Z,\qquad
 0\le\frac{2g(Y)}q\le\frac{2g}{q|H|}=1-\frac1{|H|}<1 .
\]
Thus \(g(Y)=0\). Choose a generator \(x\) of \(k(Y)/k\) with
pole at the image of \(P\). Then \(k(X)/k(x)\) is Galois with
group \(H\), totally ramified at the pole of \(x\) and unramified
elsewhere. Since \(N(X)-1=q^2|H|\), Lemma~\ref{lem:split-central}
gives \(k(X)=k(\HH_q)^W\) for some \(W\le Z\).
\end{proof}

We now give an equation for these central quotients. Recall that
a polynomial \(L(T)=\sum_{i\ge0}a_iT^{p^i}\) is called
\emph{additive} and satisfies \(L(S+T)=L(S)+L(T)\)
\cite[(3.106)]{Stichtenoth}.
\phantomsection\label{nt:subspace-polynomial}%
For finite \(\F_p\)-subspaces \(D\le V\) of \(K\), we apply
\cite[Lemmas~3.1 and~3.5]{MWdecomp} over a finite extension of
\(k\) containing \(V\). The \emph{subspace polynomial}
\(B_D(T)=\prod_{v\in D}(T-v)\) is additive with nonzero constant
derivative. It induces an isomorphism \(V/D\cong B_D(V)\) and satisfies
\begin{equation}\label{eq:subspace-composition}
 B_{B_D(V)}\circ B_D=B_V .
\end{equation}

For \(W\le Z\), let \(A_W=B_{B_W(Z)}\), so that
\(A_W(B_W(T))=T^q+T\) and \(\deg A_W=q/|W|\).
By \cite[Proposition~3.4 and (6.1)]{MWdecomp} (see also \cite{GO2007}),
the fixed field of \(W\) is given by
\begin{equation}\label{eq:projections}
 k(\HH_q)^W=k(x,v),\qquad v=B_W(y),\qquad A_W(v)=x^{q+1}.
\end{equation}

\section{Gonality and Sylow \texorpdfstring{\(p\)}{p}-subgroups of maximal curves}\label{sec:gonality}

For a nonconstant function \(f\in K(X)\) the fibers of the
corresponding cover \(X_K\to\PP^1_K\) form a base-point-free
pencil of degree \(\deg f=\deg (f)_\infty=[K(X):K(f)]\).
Two nonconstant functions
\(f,g\) give the same pencil precisely when \(K(f)=K(g)\),
or equivalently when \(g=\alpha\circ f\) for some
\(\alpha\in\mathrm{PGL}_2(K)\). The \emph{geometric gonality}
\(\gamma(X)\) is the least index of a rational subfield \(K(f)\)
of \(K(X)\). We impose no Galois condition on \(K(X)/K(f)\)
and do not require \(f\) to be defined over \(k\).

We now characterize the central quotients among all maximal curves
of genus at least two.
Let \(S_X\) be a Sylow \(p\)-subgroup of \(\Aut(X)\).
Recall \(U=A_1(P_\infty)\) and \(Z=Z(U)\) from Section~\ref{sec:orbits}.

\begin{theorem}\label{th:gonality}
Let \(q=p^h>2\) and let \(X/k\) be maximal of genus \(g\ge2\). Then
\[
  2g\le q\bigl(\gamma(X)-1\bigr),\qquad
  |S_X/[S_X,S_X]|\le q^2 .
\]
The following conditions are equivalent.
\begin{enumerate}
\item \(X\) is isomorphic to a central quotient \(\HH_q/W\) with \(W<Z\).
\item \(2g=q\bigl(\gamma(X)-1\bigr)\).
\item \(|S_X|=N(X)-1\).
\item \(|S_X/[S_X,S_X]|=q^2\).
\end{enumerate}
In this case \(U/W\) is a Sylow \(p\)-subgroup of \(\Aut(\HH_q/W)\).
For \(W=0\) the pencils of least degree are exactly those cut out
by the lines through a point \(P\in\HH_q(K)\) after removing the
base point \(P\). For \(W\ne0\) there is a unique such pencil, induced
by \(x\) in \(y^q+y=x^{q+1}\).
\end{theorem}

The proofs that \textup{(ii)} and \textup{(iii)} imply
\textup{(i)} share a last step when \(\gamma(X)<q\).
A pencil of least degree in \textup{(ii)} and a subgroup of
\(S_X\) in \textup{(iii)} each give a Galois cover of the line
in which every finite rational place splits completely.
Lemma~\ref{lem:split-central} then identifies the central quotient.

\subsection{Abelian quotients of order \texorpdfstring{\(q^2\)}{q²}}

To prove the Sylow subgroup criterion in Theorem~\ref{th:gonality},
we bound the order of the abelianization of an arbitrary \(p\)-subgroup.

\begin{lemma}\label{lem:elementary-quotient}
Let \(q>2\) and let \(X/k\) be maximal of genus at least two.
For every \(p\)-subgroup \(G\le\Aut(X)\) we have \([G:G']\le q^2\).
If equality holds, then one of the following occurs.
\begin{enumerate}
\item \(G\) is abelian, \(X\cong\HH_q\) and \(G\) is not a Sylow
\(p\)-subgroup of \(\Aut(X)\).
\item \(G\) is nonabelian and is a Sylow \(p\)-subgroup of
\(\Aut(X)\) of order \(N(X)-1\).
\end{enumerate}
\end{lemma}
\begin{proof}
Suppose \([G:G']\ge q^2\). By Lemma~\ref{lem:wild-orbit},
\(G\) fixes a unique point \(P\in X(k)\) and acts freely elsewhere.

If \(|G|=q^2\), then \(G\) is abelian. Lemma~\ref{cor:abelian-tower}
gives \(2g(X)\ge(1-1/p)q^2>(q-1)^2/2\), so \(X\cong\HH_q\)
by \cite[eq.~\textup{(1)}]{KT2002} and \cite{RS1994}.
The Sylow \(p\)-subgroups of \(A_q\) have order \(q^3\)
by \eqref{eq:unitary-order}, giving \textup{(i)}.

Otherwise \(|G|\ge pq^2\). By Ihara's bound,
\(2g(X)\le q(q-1)<(1-1/p)|G|\), so Lemma~\ref{cor:abelian-tower}
gives \(g(X/G')=0\). Identify \(X/G'\) with \(\PP^1_x\)
so that \(P\) lies over infinity. Each \(G\)-orbit in
\(X(k)\setminus\{P\}\) has length \(|G|\), and each of the
\(q^2\) finite rational places of \(k(x)\) has at most \(|G'|\)
rational places above it. Hence
\[
 q^2|G'|\le |G|\le N(X)-1\le q^2|G'| .
\]
Thus \([G:G']=q^2<|G|\) and \(|G|=N(X)-1\).
Any Sylow \(p\)-subgroup containing \(G\) acts freely off \(P\)
by Lemma~\ref{lem:wild-orbit}, so its order cannot exceed \(|G|\).
This proves \textup{(ii)}.
\end{proof}

\subsection{Pencils of least degree and projection}

Let \(X/k\) be maximal of genus at least two and write
\(L=(q+1)P_0\) for \(P_0\in X(k)\). We work over \(K\) and take
projections in the embedding given by the complete series \(|L|\).
It is very ample since the subseries in \eqref{eq:KT} already
gives an embedding. For \(\HH_q\) this is the plane embedding.

A cover \(u\colon X_K\to\PP^1_K\) of least degree \(d\) need
not be defined over \(k\), so we cannot assume that
\(u(X(k))\subseteq\PP^1(k)\). Still, \(u(P)=u(\Phi(P))\)
for every \(P\in X(k)\).
Subtracting \(R=\sum_{P\in X(k)}P\) from the coincidence divisor
of \(u\) and \(u\circ\Phi\) leaves an effective divisor.
Its degree gives \(2g(X)\le q(d-1)\), and in the case of equality
its class helps locate a center of projection. We first compute
the class of \(R\).

\begin{lemma}\label{lem:rational-divisor}
Let \(R=\sum_{P\in X(k)}P\) and let \(K_X\) be a canonical
divisor over \(k\). Then \(R\sim(q+1)L+qK_X\).
For any geometric divisor \(B\) of degree \(e\),
\[
 qB+\Phi_* B\sim eL,\qquad qB+\Phi^*B\sim qeL .
\]
\end{lemma}
\begin{proof}
Choose \(f_0,\ldots,f_m\in\mathcal L(L)\) giving the embedding
\eqref{eq:KT}, and a differential \(\omega\) with \(\operatorname{div}(\omega)=K_X\).
Following the local calculation in \cite[Lemma~4.7]{KT2001}
and \cite[Lemma~10.30]{HKT2008}, consider the function
\[
 F=\sum_{i=0}^m f_i\left(\frac{df_i}{\omega}\right)^q .
\]
Take a local parameter \(t\) at \(P\) and set \(c=t^{v_P(L)}\).
Write \(z_i=cf_i=a_i+tw_i\), with \(a_i\in K\) and \(w_i\)
regular at \(P\). The \(a_i\) represent \(P\) since the chosen
subseries has no base points. Using \(\sum_i z_i^{q+1}=0\) to cancel the
terms in \(dc\), and \(dz_i/dt\equiv w_i\pmod t\), we get
\[
 c^{q+1}\left(\frac{\omega}{dt}\right)^q F
   =\sum_i z_i\left(\frac{dz_i}{dt}\right)^q
   \equiv \sum_i z_i w_i^q
   =-t^{-q}\sum_i a_i^q z_i\pmod{t^q}.
\]
By \eqref{eq:KT}, \(\sum_i a_i^q z_i\) has order \(q+1\)
at \(P\) if \(P\in X(k)\) and \(q\) otherwise. Thus
\[
 \operatorname{div}(F)=R-(q+1)L-qK_X .
\]

The first equivalence for \(B\) follows by linearity from
\eqref{eq:fundamental}. Apply it to the divisor \(B'\) with
\(\Phi_* B'=B\) and multiply by \(q\). Since \(\Phi^*B=q^2 B'\),
this gives the second equivalence.
\end{proof}

\begin{lemma}\label{lem:pencil-residual-divisor}
Let \(u\colon X_K\to\PP^1_K\) have degree \(d>0\). There is an effective
divisor \(E\) such that for any fibers \(D,D'\) of \(u\) and
\(u^{(q^2)}\), respectively,
\begin{equation}\label{eq:residual-pencil}
 \begin{gathered}
 \deg E=d-1+q\bigl(q(d-1)-2g(X)\bigr),\\
 K_X+D+D'-E\sim\bigl(2g(X)+q-1-(q-1)d\bigr)L .
 \end{gathered}
\end{equation}
\end{lemma}
\begin{proof}
The maps \(u\) and \(u\circ\Phi\) have different degrees and agree
at every point of \(X(k)\). By Lemma~\ref{lem:form-heights}\textup{(iii)}
their coincidence divisor is \(R+E\) with \(E\ge0\), and
\[
 E\sim D+\Phi^*D-R,\qquad \deg E=(q^2+1)d-N(X).
\]
This gives the first identity and recovers the point bound
of \cite[Lemma~3.1]{Najman}.
If \(D\) is the fiber of \(u\) over \(t\), then \(\Phi^*D\) is the fiber
of \(u\circ\Phi\) over \(t\), whereas \(\Phi_*D\) is the fiber of
\(u^{(q^2)}\) over \(t^{q^2}\). Thus \(D'\sim\Phi_*D\).
Since \(\Phi_*K_X=K_X\), Lemma~\ref{lem:rational-divisor} gives
\[
 \Phi^*D-D'\sim(q-1)dL,\qquad
 K_X+R\sim(q+1)(K_X+L)\sim(2g(X)+q-1)L .
\]
Substitution proves the second identity.
\end{proof}

\begin{lemma}\label{lem:pencil-center}
Let \(u\colon X_K\to\PP^1_K\) be a cover of least degree
\(d\). Then \(2g(X)\le q(d-1)\). If equality holds, there exists
\(P\in X(K)\) such that a general fiber of \(u\) is contained in
a line through \(P\).
\end{lemma}
\begin{proof}
Hyperplanes through a point of \(X\) give \(d\le\deg L-1=q\).
Since \(0<d-1<q\), the nonnegativity of \(\deg E\) in
\eqref{eq:residual-pencil} forces \(2g(X)\le q(d-1)\).

Suppose equality holds. For fibers \(D\) of \(u\) and \(D'\)
of \(u^{(q^2)}\), \eqref{eq:residual-pencil} gives
\[
 \deg E=d-1,\qquad (d-1)L-D\sim K_X+D'-E .
\]
Choose \(D'\) meeting \(E\), so that the
positive part of \(D'-E\) has degree between \(1\) and \(d-1\).
Removing one point \(P\) from this part leaves at most \(d-2\)
points, counted with multiplicity. Write
\[
 D'-E=P+\sum_{i=3}^{d} Q_i-C,\qquad C\ge0,\quad
 P\notin\operatorname{supp}C,
\]
where each \(Q_i\) is a point or the zero divisor.

Minimality makes \(u\) separable, so a general fiber \(D\) consists
of \(d\) distinct points, all different from \(P\). Choose any two
of them, \(A_1,A_2\), and pair the remaining points \(A_i\) with
the \(Q_i\). We obtain
\[
 (L-A_1-A_2)+\sum_{i=3}^{d}(L-Q_i-A_i)\sim K_X+P-C .
\]
Every effective divisor in this class contains \(P\), since
\(\mathcal L(K_X+P)=\mathcal L(K_X)\) by the Riemann--Roch theorem and
\(P\notin\operatorname{supp}C\).

For each \(i\ge3\), the linear series \(|L-Q_i|\) is base-point-free
since \(L\) is very ample. The morphism it defines is nonconstant,
so a general \(A_i\) has an image distinct from that of \(P\).
Thus some member of \(|L-Q_i-A_i|\) avoids \(P\).
It follows that every member of \(|L-A_1-A_2|\) contains \(P\).
Hence every hyperplane through \(A_1,A_2\) contains \(P\), so
\(P\in\overline{A_1A_2}\). Keeping \(A_1\) fixed and varying \(A_2\)
shows that \(D\) lies on the line through \(P\) and \(A_1\).
\end{proof}

\begin{lemma}\label{lem:collinear-pencil}
Suppose \(u\colon X_K\to\PP^1_K\) has least degree \(d\) and a general
fiber lies on a line through \(P\in X(K)\). Then projection from
\(P\) factors through \(u\), and \(d\mid q\). If \(d<q\), then
\(P\in X(k)\) and the pencil is \(|dP|\). This pencil is induced by a
Galois cover over \(k\), totally ramified at \(P\) and unramified
elsewhere.
\end{lemma}
\begin{proof}
Minimality makes \(u\) separable, so projection from \(P\),
constant on general fibers, factors through \(u\). The projection
is given by \(|L-P|\), which contains \((q-1)P+\Phi(P)\)
by \eqref{eq:fundamental}. Hence
\[
 (q-1)P+\Phi(P)=u^*B,\qquad B\ge0\ \text{on }\PP^1_K,\quad \deg B=q/d .
\]
Thus \(d\mid q\). If \(\Phi(P)\ne P\), its coefficient in
\(u^*B\) is one. The fiber through \(\Phi(P)\) must therefore
be \((d-1)P+\Phi(P)\). Since \(d>1\), this fiber contains
\(P\), so no other fiber occurs in \(u^*B\) and \(d=q\).

For \(d<q\) we obtain \(P\in X(k)\) and \(dP\) is a fiber.
Minimality gives \(\mathcal L((d-1)P)=K\), hence
\(\dim\mathcal L(dP)=2\).
Choose \(x\in k(X)\) with pole divisor \(dP\), so \(K(u)=K(x)\).

Since \(L-P\sim qP\), the projection is given by \(|qP|\).
As \(x\in\mathcal L(qP)\) and the projection factors through \(u\),
\[
 K(x)\subseteq K\bigl(\mathcal L(qP)\bigr)\subseteq K(u)=K(x).
\]
Thus \(x\) gives the projection from \(P\) onto the normalization
of its image. By \cite[Lemma~3.5]{MWmax}, this cover is Galois
over \(k\) and its group is an elementary abelian \(p\)-group
fixing \(P\). By Lemma~\ref{lem:wild-orbit}, the cover is
totally ramified at \(P\) and unramified elsewhere.
\end{proof}

\subsection{The equality cases and their consequences}

\begin{proof}[Proof of Theorem~\ref{th:gonality}]
Let \(S=S_X\) and write \(S'=[S,S]\).
By Lemma~\ref{lem:elementary-quotient}, \([S:S']\le q^2\).
Since \(S\) is Sylow, equality forces \(|S|=N(X)-1\).
This proves \textup{(iv)}\(\Rightarrow\)\textup{(iii)}.
Under \textup{(iii)}, the rational points other than the fixed
point form a single \(S\)-orbit by Lemma~\ref{lem:wild-orbit}.
Lemma~\ref{lem:transitive-p} then gives \textup{(i)}.

Conversely, on \(X=\HH_q/W\), \eqref{eq:p-genus} and \eqref{eq:comm}
give
\[
 |U/W|=q^3/|W|=N(X)-1,\qquad
 (U/W)^{\mathrm{ab}}\cong U/Z\cong(k,+).
\]
Thus \(U/W\) is Sylow by Lemma~\ref{lem:wild-orbit}, and its
abelianization has order \(q^2\). This proves
\textup{(i)}\(\Rightarrow\)\textup{(iv)}.

For the gonality bound take \(u\colon X_K\to\PP^1_K\) of degree
\(d=\gamma(X)\). By Lemma~\ref{lem:pencil-center}, \(2g\le q(d-1)\).

Assume equality. By Lemma~\ref{lem:collinear-pencil}, projection
from the point \(P\) of Lemma~\ref{lem:pencil-center} factors
through \(u\), and \(d\mid q\).

If \(d=q\), then \(2g=q(q-1)\), so the characterization of the
Hermitian curve by R\"uck and Stichtenoth \cite{RS1994} gives
\(X\cong\HH_q\).
Projection from \(P\) has degree \(q\), hence gives the pencil
of \(u\). Conversely, projection from any point of \(\HH_q\)
has degree \(q\).

If \(d<q\), the pencil is \(|dP|\). Choose a function
\(x\in k(X)\) with \((x)_\infty=dP\) as in
Lemma~\ref{lem:collinear-pencil}. The Galois extension
\(k(X)/k(x)\) is unramified away from the pole of \(x\).
As \(N(X)-1=dq^2\), Lemma~\ref{lem:split-central} gives
\(X\cong\HH_q/W\) with \(W<Z\). This proves
\textup{(ii)}\(\Rightarrow\)\textup{(i)}.

Conversely, the projection \(x\) on \(X=\HH_q/W\) has degree
\(q/|W|\), so \eqref{eq:p-genus} gives
\[
  2g=q(\deg x-1).
\]
Hence the gonality bound gives \(\gamma(X)=\deg x\), proving
\textup{(i)}\(\Rightarrow\)\textup{(ii)}.

Suppose now that \(W\ne0\) and let \(f\in K(X)\) have degree
\(r=q/|W|\le q/2\). Let \(P\) be the unique pole of \(x\).
Replacing \(f\) by \(1/f\) if necessary, we may assume that \(f\)
is regular at \(P\). By Lemma~\ref{lem:split-central}, the only
jump of \(Z/W\) at \(P\) is \(q+1\). If \(\sigma^*f\ne f\) for
some \(\sigma\in Z/W\), expanding \(f\) in a local parameter at \(P\)
gives
\[
 q+2=i_P(\sigma)\le v_P(\sigma^*f-f)
 \le\deg(\sigma^*f-f)_\infty\le 2r\le q,
\]
a contradiction. Thus \(f\in K(X)^{Z/W}=K(x)\). Since \(f\) and
\(x\) have the same degree, \(K(f)=K(x)\), proving uniqueness.
\end{proof}

\begin{corollary}\label{cor:central-iso}
Let \(W,W'\le Z\) and suppose that both central quotients
\(\HH_q/W\) and \(\HH_q/W'\) have genus at least two.
Every isomorphism between them lifts to an automorphism of
\(\HH_q\). Moreover,
\[
 \HH_q/W\cong\HH_q/W'
 \quad\Longleftrightarrow\quad
 W'=\lambda W\quad\text{for some }\lambda\in\F_q^\times .
\]
\end{corollary}
\begin{proof}
Let \(\alpha\colon\HH_q/W\to\HH_q/W'\) be such an isomorphism.
It is defined over \(k\) by Lemma~\ref{lem:descent}.
By \eqref{eq:p-genus}, \(|W|=|W'|\).
If \(W=W'=0\), both assertions are immediate. Otherwise, by
Theorem~\ref{th:gonality},
\(\alpha\) identifies the unique pencils of least degree over \(k\).
The induced projectivity fixes their only branch point, infinity,
giving the lower square.
\[
 \begin{tikzcd}[row sep=5mm,column sep=15mm]
 \HH_q \arrow[d,"\pi_W"'] \arrow[r,dashed,"\beta"] &
 \HH_q \arrow[d,"\pi_{W'}"]\\
 \HH_q/W \arrow[d,"x"']\arrow[r,"\alpha"] &
 \HH_q/W' \arrow[d,"x"]\\
 \PP_x^1 \arrow[r,"z\mapsto az+b"'] & \PP_x^1
 \end{tikzcd}
\]
Choose \(c\in k\) with \(c^q+c=b^{q+1}\) and take
\(\tau\in\Aut(\HH_q)\) with \(\tau^*=[a,b,c]\) in
\eqref{eq:action}. Then \(\tau^*x=ax+b\), so
\((\tau^*)^{-1}\alpha^*\) fixes \(k(x)\). By normality of
\(k(\HH_q)/k(x)\), it extends to an element
\(\delta\in\operatorname{Gal}(k(\HH_q)/k(x))\).
Taking \(\beta^*=\tau^*\delta\) completes the diagram.

Thus \(\beta W\beta^{-1}=W'\), so \(\beta\in A(P_\infty)\) by
Lemma~\ref{lem:pcore-conjugacy}. Since \(A_1(P_\infty)\) centralizes \(Z\)
and the norm \(k^\times\to\F_q^\times\) is surjective,
\eqref{eq:scalar-conjugation} gives precisely the scalar multiples
\(\lambda W\) as conjugates of \(W\) under \(A(P_\infty)\).
Conversely, conjugate subgroups give isomorphic quotients.
\end{proof}

The case \(m(r-1)=q\) below gives the conclusion conjectured by
Fuhrmann, Garcia and Torres in the remark after
\cite[Theorem~2.3]{FGT1997}. For earlier results under a
Galois hypothesis and on additive equations see \cite{AG2004,GO2007}.

\begin{corollary}\label{cor:nongap-projection}
Let \(X/k\) be maximal of genus at least two and Frobenius
dimension \(r\). If \(m\) is a positive nongap at a
rational point \(P\) and \(m(r-1)\le q+1\), then the only
possibilities are
\[
 \begin{array}{ccc}
 \toprule
 m(r-1)&2g(X)&\text{Model over }k\\
 \midrule
 q&q(m-1)&F(v)=u^{q+1}\\
 q+1&(q-1)(m-1)&u^q+u=v^m\\
 \bottomrule
 \end{array}
\]
Here \(F\in\F_q[T]\) is monic, additive and separable of degree
\(m\). In either case there is a Galois cover \(\HH_q\to X\)
of degree \(r-1\).
\end{corollary}
\begin{proof}
Write \(0=m_0(P)<m_1(P)<\cdots\) for the nongaps at \(P\).
Since \(P\) is rational, \(m_{r-1}(P)=q\) and \(m_r(P)=q+1\)
by \cite[Proposition~1.5\textup{(i), (iv)}]{FGT1997}.
As \(0,m,\ldots,(r-1)m\) are distinct nongaps,
\[
 q=m_{r-1}(P)\le (r-1)m\le q+1 .
\]
If \(m(r-1)=q+1\), apply \cite[Theorem~2.3]{FGT1997} and take
\((u,v)=(y,x^{r-1})\) on \(\HH_q\).

Suppose \(m(r-1)=q\). The nongaps at \(P\) up to \(q+1\)
are then precisely \(0,m,\ldots,(r-1)m,q+1\). Since they are
all generated by \(m\) and \(q+1\), \cite[Corollary~10.8]{HKT2008}
gives \(2g(X)=q(m-1)\).
Now \(\gamma(X)\le m\), so Theorem~\ref{th:gonality} gives
\(\gamma(X)=m\) and \(X\cong\HH_q/W\) with \(|W|=q/m=r-1\).
Take \(F=A_W\) in \eqref{eq:projections}.
The \(q\)-power map acts by negation on \(Z\), so it preserves
\(W\) and hence the root set \(B_W(Z)\) of \(F\).
\end{proof}

\paperpart{II}{Large genus and rigidity of covers by~the~Hermitian~curve}

A single separable cover \(\HH_q\to X\) of small degree
determines all separable covers of \(X\) by \(\HH_q\)
when \(g(X)\ge2\) (Theorem~\ref{th:wide}). The main difficulty
in Theorem~\ref{th:main} is to construct that first cover.
We recover it from a surface containing \(X\), with one exceptional
surface giving rise to \(\GK_a\). In Section~\ref{sec:third-fourth}
we apply Theorem~\ref{th:main}\textup{(i)} to quotients by
subgroups of orders three and four.

In the geometric arguments of this part we also consider curves
that need not be smooth, such as plane models and hyperplane
sections. For an integral curve \(B\) we distinguish the genus
\(g(B)\) of its normalization from its arithmetic genus \(p_a(B)\).


\section{Rigidity of covers by the Hermitian curve}\label{sec:lift}

We prove Theorem~\ref{th:wide} by studying correspondences on
the plane curve \(H=\HH_q\) of degree \(q+1\).
For two separable covers \(f,f'\colon H\to X\) of degrees \(d,d'\),
let \(Z=\{(x,y)\in H\times H:f(x)=f'(y)\}\).
Above a general point of \(X\) both covers are unramified.
The two projections of \(Z\) have total degrees \(d'\) and \(d\),
respectively, and are separable on every component.
\begin{equation}\label{eq:cover-product}
 \begin{tikzcd}[column sep=large,row sep=8mm]
 Z \arrow[r,"{\operatorname{pr}_2}"] \arrow[d,"{\operatorname{pr}_1}"'] &
     H \arrow[d,"{f'}"]\\
 H \arrow[r,"f"'] & X
 \end{tikzcd}
\end{equation}
As in Theorem~\ref{th:wide}, suppose \(X/k\) is maximal of genus
at least two and \(d\le q/3\).
Applying Lemma~\ref{lem:hermitian-degrees} first to \(f\) and
then to \(f'\) gives
\[
 2g(X)\ge\frac{q(q-d)}d\ge2q,\qquad
 d'<\frac{q^2}{2g(X)}\le\frac q2 .
\]
Thus \(d+d'<q\) and \(3\min(d,d')\le q\).

It suffices to show that every component of \(Z\) is the graph
of an automorphism of \(H\).

At a general pair \((x,y)\in Z\) we use the projections to construct
a map between the tangent lines at \(x\) and \(y\). We show that
this map is a projectivity. A factorization of the form attached
to \(Z\) then gives the required graphs.

\subsection{Bilinear factors}

Write \(T,U\) for homogeneous coordinates on two projective planes
over an algebraically closed field \(\Omega\). A bilinear form
\(T^{\mathsf t}MU\) of rank three identifies the first plane
with the dual of the second by \(T\mapsto[M^{\mathsf t}T]\).
We give a criterion for a bihomogeneous form to split into such
factors. We will apply it to a form defined by field norms in
Lemma~\ref{lem:projective-factors} and to the pullback of an incidence
relation in Lemma~\ref{lem:incidence-factors}.

\begin{lemma}
Let \(A(T,U)\)\label{lem:split} be a form of bidegree \((n,n')\)
on \(\PP^2_\Omega\times\PP^2_\Omega\), with no nonconstant factor
depending only on \(T\) or only on \(U\). Assume the following.
\begin{enumerate}
\item Under each projection the general fiber of \(A=0\) is
defined by a product of pairwise nonproportional linear forms.
\item For each irreducible factor \(F\) of \(A\), the lines occurring
as components of \(F(T,\cdot)=0\) are dense in the dual plane as
\(T\) varies over a dense open set.
\end{enumerate}
Then \(n=n'\) and \(A\) is a product of \(n\) distinct bilinear
forms of rank three.
\end{lemma}

\begin{proof}
Fix an irreducible factor \(F\) of \(A\). Let \(W\) be the closure of
the pairs \((T,L)\) with \(T\) general and \(L\) a line component of
\(F(T,\cdot)=0\). It is irreducible, being the closure of the image
of \(F=0\) under \((T,U)\mapsto(T,[\nabla_U F(T,U)])\).
By \textup{(i)} and \textup{(ii)}, both projections of \(W\) are
dominant and generically finite.

For general \(V\), let \(M\) be a line component of \(F(\cdot,V)=0\)
and take independent general points \(T,T'\) on \(M\). Each of
\((T,V)\) and \((T',V)\) varies in dimension three, hence is general
on \(F=0\). Thus \(V\) lies on unique line components \(L,L'\) of
\(F(T,\cdot)=0\) and \(F(T',\cdot)=0\), respectively.
If \(L=L'\), a general \(L\) allows only finitely many choices for
\(T,T'\). As \(V\in L\), this gives at most three parameters, whereas
\(V,T,T'\) vary in dimension \(2+1+1=4\). Hence \(L\ne L'\).
Since \(V\) is recovered as \(L\cap L'\), the pairs
\(((T,L),(T',L'))\) are dense in \(W\times W\).

As \(\overline{TT'}=M\), we have
\[
             F(\lambda T+\mu T',L\cap L')\equiv0 .
\]
By density this identity holds for all pairs in \(W\times W\)
with \(L\ne L'\). If \(F(\cdot,V)=0\) had a second line component
\(M'\), take independent general points \(T\in M\) and \(T'\in M'\).
The same dimension count gives \(L\ne L'\) and \(V=L\cap L'\).
The identity would then make \(\overline{TT'}\) a component of
\(F(\cdot,V)=0\), a contradiction. Thus \(\deg_TF=1\).

For a general pair in \(W\times W\), both \(L\cap L'\) and
\(\overline{TT'}\) are general in their respective planes.
Thus \textup{(ii)} holds with the variables interchanged, giving
\(\deg_UF=1\) as well. Each factor has rank three by \textup{(ii)},
and the factors are distinct by \textup{(i)}.
\end{proof}

\subsection{Correspondences on the Hermitian curve}

A \emph{correspondence} on \(H\) is a nonempty closed subset
\(Z\subset H\times H\) defined over \(k\) whose irreducible components over \(K\) have
dimension one and project onto both factors.
Write \(\widetilde Z\) for its normalization, and let
\begin{equation}\label{eq:correspondence-degrees}
 H\xleftarrow[\deg a=n']{\,a\,}\widetilde Z
   \xrightarrow[\deg b=n]{\,b\,} H
\end{equation}
be the two projections. Their degrees are the sums of the degrees
on the components. We assume that both maps are separable on each
component and that \(n+n'<q\). In \eqref{eq:cover-product}
we have \((n,n')=(d,d')\). Interchanging the two factors gives
the \emph{transpose} correspondence.
We use the tangent lines of \(H\) to express both projections
in terms of a single form.
\phantomsection\label{nt:plane-degree}%
Write \(N=\deg H=q+1\).

\begin{lemma}\label{lem:correspondence-form}
There is a form \(A(T,U)\) of bidegree \((n,n')\) over \(k\)
whose nonconstant factors all depend on both \(T\) and \(U\).
For general \(x,y\in H\) it satisfies
\begin{equation}\label{eq:norm-form}
 A(x,U)\propto\prod_{(x,y')\in Z}(y'\cdot U),\qquad
 A(T,y^{[q]})\propto\prod_{(x',y)\in Z}((x')^{[q]}\cdot T).
\end{equation}
Here \(\propto\) denotes equality up to a nonzero scalar.
The transpose correspondence has form
\(A^\vee(U,T)=A^{(q)}(T,U)\).
\end{lemma}

\begin{proof}
For \(y\in H\), let \(R_y(T)\) be the product of the tangent
line equations at the points of \(D_y=a_*b^*y\), with multiplicities.
By \eqref{eq:tangent-section},
\[
          \operatorname{div}_H R_y=qD_y+\Phi_*D_y .
\]
Fix \(y_0\in H(k)\). Since \(D_{y_0}\) is defined over \(k\),
we may take \(R_{y_0}\) over \(k\). With \(Y\) denoting the
coordinates on the second copy of \(H\), put
\[
 B(U)=\Nm_a b^*\!\left(\frac{Y\cdot U}{Y\cdot y_0^{[q]}}\right)
        \in k(H)[U],
\]
where \(\Nm_a\) is the product of the field norms over the
geometric components. Thus \(B\) is a form of degree \(n'\) in \(U\).
The \(q^2\)-power Frobenius permutes the components, so
\(a_*b^*\Phi(y)=\Phi_*D_y\).
Applying \(\operatorname{div}(\Nm_a u)=a_*\operatorname{div}(u)\)
on each geometric component gives
\[
 \operatorname{div} B(y^{[q]})
    =qD_y+\Phi_*D_y-ND_{y_0}
    =\operatorname{div}_H(R_y/R_{y_0}).
\]

Since \(n'<N\), no nonzero form of degree \(n'\) vanishes on \(H\).
Thus the evaluations at \(y^{[q]}\) for general \(y\in H\) span
the dual of the space of forms of degree \(n'\) in \(U\).
Since \(B(y^{[q]})\propto R_y/R_{y_0}\), interpolation expresses
each coefficient of \(B(U)\) as \(R/R_{y_0}\) on \(H\) for
some form \(R(T)\) of degree \(n\).
As \(n<N\), this form is unique and hence defined over \(k\).
Taking these numerators as coefficients gives \(A(T,U)\).
Evaluating the norm over a general \(x\) gives the first identity
in \eqref{eq:norm-form}. The divisor equality and uniqueness
give \(A(T,y^{[q]})\propto R_y(T)\), proving the second.
A factor in \(U\) alone would give a fixed linear factor
\(y_*\cdot U\) for general \(x\), contrary to finiteness of \(b\).
The second product similarly excludes a factor in \(T\) alone.

Since \(A^{(q^2)}=A\), taking \(q\)-th roots of the coefficients
in the second identity of \eqref{eq:norm-form} and \(q\)-th powers
in the first gives \eqref{eq:norm-form} for the transpose with
\(A^\vee(U,T)=A^{(q)}(T,U)\).
\end{proof}

\subsection{Maps between the tangent lines}

Write \(L_x=\TT_xH\). Let \(z\in\widetilde Z\) lie above a
general pair \((x,y)\) on a component of \(Z\). In a local
parameter \(t\) at \(z\), write the projections as \(x(t),y(t)\),
normalizing one homogeneous coordinate in each to \(1\).
Both projections are unramified at \(z\). By \eqref{eq:tangent-section},
\(x(t)\) and \(y(t)\) lie on \(L_x\) and \(L_y\), respectively,
modulo \(t^q\).

\begin{lemma}\label{lem:tangent-maps}
The map
\begin{equation}\label{eq:tangent-gradient}
 \gamma\colon L_x\dashrightarrow\PP^2,\qquad
 T\longmapsto[\nabla_U A(T,y^{[q]})]
\end{equation}
defines a morphism \(L_x\to L_y\) of degree at most \(n\) satisfying
\begin{equation}\label{eq:tangent-match}
                 \gamma(x(t))\equiv y(t)\pmod{t^q} .
\end{equation}
Here the congruence is in projective coordinates.
\end{lemma}
\begin{proof}
For a general pair \((x,y)\) on any component of \(Z\), we have
\((x,\Phi(y))\notin Z\). Otherwise \((x(t),y(t)^{[q^2]})\) would
parametrize a branch of \(Z\) with ramification indices \(1\) and
\(q^2\), whereas both projections are unramified at a general point.

The second product in \eqref{eq:norm-form} contains
\(x^{[q]}\cdot T\), the equation of \(L_x\). Euler's identity for
homogeneous polynomials in \(U\) gives
\[
 y^{[q]}\cdot\nabla_U A(T,y^{[q]})=n'A(T,y^{[q]})=0
 \qquad(T\in L_x).
\]
Since \(a\) is unramified over \(x\), the first product in
\eqref{eq:norm-form} gives over \(K[[t]]\)
\[
 A(x(t),U)=(y(t)\cdot U)B(t,U),\qquad B(0,y^{[q]})\ne0 .
\]
The nonvanishing follows from \(H\cap L_y=qy+\Phi(y)\) and
\((x,\Phi(y))\notin Z\). As \(y(t)\cdot y^{[q]}\equiv0\pmod{t^q}\),
differentiation in \(U\) gives
\[
 \nabla_U A(x(t),y^{[q]})\equiv B(t,y^{[q]})y(t)\pmod{t^q}.
\]
This proves \eqref{eq:tangent-match}. Canceling common factors
in \eqref{eq:tangent-gradient} gives the stated degree bound.
\end{proof}

\begin{lemma}\label{lem:projective-factors}
Suppose that for a general pair \((x,y)\) on each component of \(Z\)
there is a projectivity \(L_x\to L_y\) satisfying
\eqref{eq:tangent-match}. Then \(n=n'\) and
\[
 A(T,U)=\prod_{i=1}^n T^{\mathsf t}M_iU,\qquad
 M_i\in\mathrm{GL}_3(K).
\]
The components of \(Z\) are the graphs of the automorphisms
of \(H\) induced by \(x\mapsto M_i^{\mathsf t}x\).
\end{lemma}
\begin{proof}
Represent such a projectivity \(\delta\colon L_x\to L_y\)
by linear forms. For \(V\in K^3\) the form
\(A(T,\delta(T)\times V)\) on \(L_x\) vanishes to order at
least \(q\) at \(x\), since \(y(t)\cdot U\) divides \(A(x(t),U)\)
and \(\delta(x(t))\equiv y(t)\pmod{t^q}\) in projective coordinates.
Since its degree is \(n+n'<q\), it vanishes identically.
Varying \(V\) gives
\[
            \delta(T)\cdot U\mid A(T,U)
                         \qquad(T\in L_x).
\]
The \(n'\) choices of \(y\) give distinct factors at \(x\), hence
at a general point of \(L_x\). As the tangent lines cover the
plane, \(A(T,\cdot)=0\) is a union of \(n'\) distinct lines for
general \(T\). The inverse projectivities satisfy
\eqref{eq:tangent-match} for the transpose. Applying the same
argument to \(A^\vee\) and undoing the Frobenius twist shows
that \(A(\cdot,U)=0\) is a union of \(n\) distinct lines for
general \(U\).

Write \(A=\prod_j F_j\) with \(F_j\) irreducible. Fix one factor
\(F\) and choose a linear factor \(y\cdot U\) of \(F(x,U)\).
For the corresponding projectivity \(\delta\), we have
\(\prod_j F_j(T,\delta(T)\times V)\equiv0\) as a polynomial
in the coordinates of \(T\in L_x\) and \(V\).
Since the polynomial ring is a domain, one factor vanishes
identically, say \(F_j(T,\delta(T)\times V)\).
At \(T=x\) this gives \(y\cdot U\mid F_j(x,U)\). As \(y\cdot U\)
is simple in \(A(x,U)\), we have \(F_j=F\).
Thus \(\delta(T)\cdot U\mid F(T,U)\) along \(L_x\), and the dual point
\(\delta(T)\) runs through \(L_y\). As \(x\) varies, so does
\(y\) by finiteness of the projections. The lines \(L_y\)
therefore sweep out a dense subset of the dual plane.
Lemma~\ref{lem:split} now gives the required factorization.
For general \(x\), comparison with \eqref{eq:norm-form} gives
\[
        \{y:(x,y)\in Z\}=\{M_i^{\mathsf t}x:1\le i\le n\}.
\]
Thus each projectivity preserves \(H\), and their graphs exhaust \(Z\).
\end{proof}

\subsection{Intersections of the tangent lines}\label{sec:nonlinear}

To show that the maps in \eqref{eq:tangent-gradient} are
projectivities, we count the common zeros of their coordinate
forms at the intersections of the tangent lines.

\begin{proposition}\label{prop:linear-correspondences}
Let \(q>2\) and let \(Z\subset H\times H\) be a correspondence
over \(k\). Suppose the two projections from its normalization
are finite of degrees \(n'\) and \(n\) and separable on each component.
If \(n+n'<q\) and \(3\min(n,n')\le q\), then \(n=n'\) and
\(Z\) is the union of the graphs of \(n\) distinct elements
of \(A_q\).
\end{proposition}

Write \(K(H)=K(u,v)\) with \(1+u^{q+1}+v^{q+1}=0\) and put
\(y=(1,u,v)\). Let \(x_1,\ldots,x_n\) be the distinct first coordinates
above \(y\) in a finite separable splitting field \(L/K(y)\) for
the second projection. To differentiate the product in
\eqref{eq:products} with respect to \(P_1=u^q\), we work in \(F=L^q\).
Put \(P=y^{[q]}\) and \(X_i=x_i^{[q]}\). The \(q\)-th power map
identifies \(L/K(y)\) with \(F/K(P)\), so the latter extension is
separable.
The line \(L_i=V(X_i\cdot T)\) is tangent to \(H\) at \(x_i\),
and \eqref{eq:norm-form} gives
\begin{equation}\label{eq:products}
        A(T,P)\ \propto\ \prod_{i=1}^{n}(X_i\cdot T).
\end{equation}
Use the height \(h\) on the smooth projective curve with
function field \(F\), as in Definition~\ref{def:height}.

On \(L_i\), the gradient in \eqref{eq:tangent-gradient} consists
of three forms of degree \(n\). To reduce their degree to one it
suffices to cancel the divisor
\[
 \sum_{j\ne i}(L_i\cap L_j)
\]
of degree \(n-1\). At a point common to exactly \(r\) lines this
requires vanishing to order \(r-1\). We prove this under a height
hypothesis that holds when \(Z\) is the union of a single
\(\operatorname{Gal}(K/k)\)-orbit of geometric components.

\begin{lemma}\label{lem:tangent-multiplicity}
Suppose \(3n'\le q\) and \(h(X_i)=(n'/n)h(P)\) for every \(i\).
If precisely \(r\ge2\) of the lines \(L_i\) pass through \(\xi\), then
every entry of \(G(T)=\nabla_U A(T,P)\) vanishes to order at least
\(r-1\) at \(\xi\).
\end{lemma}
\begin{proof}
Since \(1+P_1^{q+1}+P_2^{q+1}=0\)
and \(F/K(P)\) is separable, \(P_1\) is a separating element
of \(F/K\). On \(F\) take \(\partial=d/dP_1\)
\cite[Proposition~4.1.4]{Stichtenoth}.
Differentiating \(P^{[q]}\cdot P=0\) gives
\(P^{[q]}\cdot\partial P=0\). As \(\partial P_0=0\), the vectors
\(P,\partial P\) span \((P^{[q]})^\perp\).

Represent \(\xi\) by \(X_i\times X_k\) for two distinct lines
\(L_i,L_k\) through \(\xi\). For \(V\in K^3\) write
\(G(\xi+tV)=\sum_j B_j(V)t^j\).
Let \(c\in F^\times\) be the proportionality factor in \eqref{eq:products}.
Differentiate with \(T\) fixed, so that
\[
 P\cdot G(T)=n'A(T,P),\qquad
 \partial P\cdot G(T)=\partial\!\left(c\prod_i(X_i\cdot T)\right)
\]
by Euler's identity in \(U\) and the chain rule. Now put \(T=\xi+tV\).
The product is divisible by \(t^r\) and each term of its derivative
by \(t^{r-1}\), since at most one factor has been differentiated.
For \(j<r-1\) it follows that
\[
 B_j(V)\in\langle P,\partial P\rangle^\perp=F P^{[q]} .
\]

The cross product gives \(h(\xi)\le2n'h(P)/n\).
The entries of \(B_j(V)\) have
bidegree \((n-j,n'-1)\) in \((\xi,P)\). For \(j<r-1\) a
nonzero \(B_j(V)\) would therefore give
\[
 qh(P)=h(B_j(V))\le(n-j)h(\xi)+(n'-1)h(P)
                 \le(3n'-1)h(P)<qh(P)
\]
by Lemma~\ref{lem:form-heights}\textup{(i)}.
Since \(K\) is infinite, each such coefficient vanishes
identically in \(V\), proving the multiplicity bound.
\end{proof}

\begin{proof}[Proof of Proposition~\ref{prop:linear-correspondences}]
We may treat one \(\operatorname{Gal}(K/k)\)-orbit of geometric
components at a time.
Its union is defined over \(k\), and both degrees can only decrease.
We retain the notation \(Z,n,n'\) for this union and its degrees.
Interchanging the factors if necessary, take \(n'\le n\), so
\(3n'\le q\). By Lemma~\ref{lem:projective-factors} it suffices
to prove that the map \(\gamma\) of Lemma~\ref{lem:tangent-maps}
has degree one at a general pair on each component.

The \(q^2\)-power Frobenius permutes the components transitively.
If there are \(e\) components, each has projection degrees \(n'/e,n/e\).
For the component with function field \(K(x_i,y)\), put
\(F_i=K(x_i,y)^q=K(X_i,P)\).
Since \(H\) has degree \(q+1\), the tower law gives
\[
 \frac{h(X_i)}{h(P)}
 =\frac{[F:K(X_i)]}{[F:K(P)]}
 =\frac{[F_i:K(X_i)]}{[F_i:K(P)]}
 =\frac{n'/e}{n/e}=\frac{n'}{n}.
\]

Lemma~\ref{lem:tangent-multiplicity} now gives the required
common zeros on \(L_i\), counted with multiplicity. After
cancellation in \eqref{eq:tangent-gradient},
\[
 1\le\deg\gamma\le n-\sum_{j\ne i}(L_i\cdot L_j)=1,
\]
where the lower bound follows from \eqref{eq:tangent-match}
since \(y(t)\) is nonconstant modulo \(t^q\).
\end{proof}

\subsection{Covers of a common target}\label{sec:common-target}

\begin{proof}[Proof of Theorem~\ref{th:wide}]
Let \(f\colon H\to X\) be a separable cover of degree \(d\le q/3\),
and let \(f'\colon H\to X\) be any separable cover of degree \(d'\).
By the estimates following \eqref{eq:cover-product},
\(d+d'<q\) and \(3\min(d,d')\le q\).
Proposition~\ref{prop:linear-correspondences} therefore gives
\[
 Z=\bigcup_{i=1}^{d}\Gamma_{\alpha_i},\qquad
 f=f'\circ\alpha_i\quad(1\le i\le d)
\]
for distinct \(\alpha_i\in A_q\). Hence \(f'=f\circ\alpha_1^{-1}\).
Taking \(f'=f\) gives \(d\) distinct elements of \(\Aut_X(H)\),
so \(f\) is Galois.
\end{proof}

\begin{corollary}\label{cor:hermitian-covers}
Let \(q>2\) and let \(U,V\le A_q\) with \(|V|\le q/3\).
Under \eqref{eq:cover-lifts}, the separable covers
\(\HH_q/U\to\HH_q/V\) correspond bijectively to the right cosets
\(V\beta\) with \(\beta\in A_q\) and \(\beta U\beta^{-1}\le V\).
The two quotients are isomorphic if and
only if \(U\) and \(V\) are conjugate in \(A_q\). For \(U=V\)
we have the exact sequence
\begin{equation}\label{eq:normalizer-quotient}
 1\longrightarrow V\longrightarrow N_{A_q}(V)
   \longrightarrow\Aut(\HH_q/V)\longrightarrow 1 .
\end{equation}
\end{corollary}
\begin{proof}
By \eqref{eq:reverse}, \(g(\HH_q/V)\ge q\). Given a separable
cover \(f\colon\HH_q/U\to\HH_q/V\), we apply Theorem~\ref{th:wide}
to \(\pi_V\) and \(f\circ\pi_U\) to obtain \(\beta\in A_q\) such that
\[
                  \pi_V\circ\beta=f\circ\pi_U .
\]
Since \(\pi_V\circ\beta\) is \(U\)-invariant, we have
\(\beta U\beta^{-1}\le V\). The lifts of \(f\) thus form the
right coset \(V\beta\) as in \eqref{eq:cover-lifts}.
As \(\deg f=|V|/|U|\), the cover is an isomorphism exactly
when \(\beta U\beta^{-1}=V\). For \(U=V\) the homomorphism
sending \(\beta\in N_{A_q}(V)\) to the induced automorphism
of \(\HH_q/V\) gives \eqref{eq:normalizer-quotient}.
\end{proof}

By Lemma~\ref{lem:descent}, Theorem~\ref{th:wide} also holds for
separable covers over \(K\).

The Galois assertion by itself holds under a weaker degree bound.

\begin{corollary}\label{cor:diagonal-removal}
Let \(q>2\) and let \(f\colon\HH_q\to X\) be a separable cover of
degree \(d\) over \(k\). If \(3(d-1)\le q\), then \(f\) is Galois.
\end{corollary}
\begin{proof}
Assume \(d>1\). Omit the diagonal component of
\eqref{eq:cover-product} for \(f'=f\). The remaining correspondence
has both projection degrees equal to \(d-1\). Since \(2(d-1)<q\),
Proposition~\ref{prop:linear-correspondences} gives \(d-1\) distinct
nonidentity automorphisms over \(X\), so \(\lvert\Aut_X(\HH_q)\rvert=d\).
\end{proof}

\begin{example}\label{ex:rigidity-five}
On the Fermat model \(x^6+y^6=1\) of \(\HH_5\), take \(t=x^3+2y^3\), so that
\(t^{-1}=x^3-2y^3\) and \(t^2-t^{-2}=8(xy)^3\).
Choose \(\eta\in\F_{25}^\times\) with \(\eta^4=-1\).
Since \((2txy/\eta)^3=\eta^{-3}(t^5-t)=(\eta t)^5+\eta t\),
the two models of \(\HH_5\) give the following covers of a common target.
\[
 \begin{tikzcd}[column sep=21mm]
 \{x^6+y^6=1\}
 \arrow[r,"{(2txy/\eta,\,\eta t)}","\deg 3"']&
 \{U^3=Y^5+Y\}&
 \{X^6=Y^5+Y\}\arrow[l,"{(X^2,\,Y)}"',"\deg 2"]
 \end{tikzcd}
\]
The right map is the quotient by \(X\mapsto-X\). By
Lemma~\ref{lem:unitary-different} and the Hurwitz genus formula,
the target has genus four.

On the left, \(2x^3=t+t^{-1}\) gives \(2\deg t=3\deg x=18\).
The function \(Y\) has degree three on the target and pulls back
to \(\eta t\). Thus the left map has degree \(9/3=3\).
It is Galois, since the three automorphisms
\((x,y)\mapsto(\zeta x,\zeta^{-1}y)\) with \(\zeta^3=1\)
fix both \(t\) and \(xy\).
The two Galois covers have different degrees, so
\(3d\le q+1\) does not suffice in Theorem~\ref{th:wide}.
For the characterization of this maximal curve by its genus see
\cite[Theorem~3.1]{FGT1997}.
\end{example}

When \(3\mid q+1\), the quotient map
\(\HH_q\to\{u^q+u=z^3\}\) has degree \((q+1)/3\),
just above the bound in Theorem~\ref{th:wide}.
For \(q\ge125\) we use the degree-three map given by \(u\) on
this homology quotient to recover all separable covers from
\(\HH_q\) (Lemma~\ref{lem:maps-hermitian}\textup{(i)}).


\section{Genus thresholds and subgroup orders}\label{sec:dimension}

Throughout Sections~\ref{sec:dimension}--\ref{sec:cube-equality},
let \(C/k\) be a maximal curve of genus \(g\ge2\) embedded in
\(\PP^m\) as in \eqref{eq:KT}, with degree \(N=q+1\).
General projections and hyperplane sections are taken over \(K\).

If \(m=2\), we have \(C=\HH_q\) and set \(s=1\).
For \(m\ge3\), let \(C_0\subset\PP^3\) be a general linear
projection of \(C\), taking \(C_0=C\) if \(m=3\).
For \(m>3\) the projection center has dimension \(m-4\), whereas
the secant variety of \(C\) has dimension at most three. A general
center therefore misses this variety, including all tangent lines,
so the projection embeds \(C\). Let \(s\) be the least degree of
a surface containing \(C_0\).
The genus bound for space curves in arbitrary characteristic
\cite[Theorem~1.1 and p.~154]{MS2020} gives
\begin{equation}\label{eq:halphen}
       2g-2\le\frac{N^2}{j}+(j-4)N
              \qquad(1\le j\le s,\ N>j(j-1)).
\end{equation}
For an integer \(D\ge1\), take \(j=D+1\) in \eqref{eq:halphen}.
If \(N>D(D+1)\), then
\[
 s\ge D+1\quad\Longrightarrow\quad
 2g-2\le\frac{N^2}{D+1}+(D-3)N=2T_D(q)-2 .
\]
Thus \(g>T_D(q)\) forces \(s\le D\). The next theorem turns this
bound on \(s\) into a bound on the degree of a Galois cover by
\(\HH_q\), with one possible exception. We first deduce
Theorem~\ref{th:main} from Theorem~\ref{prop:existence}, which
we prove in Sections~\ref{sec:surfaces}--\ref{sec:cube-equality}.

\begin{theorem}\label{prop:existence}
Let \(C/k\) be a maximal curve of genus \(g\ge2\).
Fix a nondegenerate embedding \(C\subset\PP^m\) over \(k\)
as in \eqref{eq:KT}, of degree \(q+1\), with \(m\ge3\).
Let \(s\) be the least degree of a surface containing a general
projection of \(C\) to \(\PP^3\) over \(K\).
\begin{enumerate}
\item If \(3\le s\le q^{1/3}\) and \(2g>(s-1)(s-2)\), then
there is a Galois cover \(\HH_q\to C\) of degree \(s\).
\item Suppose \(s\ge6\), \(s^3<2q<2s^3\) and \(2g-2>(3s-5)(q+1)\).
Assume also that at least one of the following holds.
\begin{equation}\label{eq:surface-range}
 \begin{array}{ll}
 \textup{(a)} & g\ge g_*(q),\\
 \textup{(b)} & s\ge11\ \text{ and }\ s^2(s+\sqrt s+2)\le2q .
 \end{array}
\end{equation}
Then there is a Galois cover \(\HH_q\to C\) of degree \(s\)
unless \(q=a^3\), \(s=a+1\) and \(C\cong \GK_a\).
\end{enumerate}
\end{theorem}

\subsection{Classification by subgroup order}\label{sec:classification}

For an integer \(D\ge2\) and \(q\ge2D^2\), the inequality
\(g>T_D(q)\) bounds both \(s\) and the degree of every separable
cover \(\HH_q\to C\) by \(D\). Under the hypotheses of
Theorem~\ref{th:main}\textup{(i)}, the genus determines the order
of the subgroup. Its conjugacy class can still vary
\cite[Theorem~1.2\textup{(Ia), (Id)}]{GaK}.

\phantomsection\label{nt:genus-spectrum}%
The \emph{genus spectrum} \(\mathcal G_q\) is the set of genera of
maximal curves over \(k\). Write its elements in decreasing order
\(\gamma_1>\gamma_2>\cdots\).
\phantomsection\label{nt:degree-genus}%
For each integer \(d\ge1\) write
\(\mathcal G_q(d)=\{g(\HH_q/U):U\le A_q,\ |U|=d\}\)
and define the interval
\begin{equation}\label{eq:genus-interval}
 I_d=[L_d,R_d]=
 \left[\frac{q(q-d)}{2d},\,1+\frac{q^2-q-2}{2d}\right].
\end{equation}
By \eqref{eq:reverse}, the genus of the target of any separable
cover of degree \(d\) from \(\HH_q\) lies in \(I_d\). In particular,
\(\mathcal G_q(d)\subset I_d\).

\begin{lemma}\label{lem:numerical-degree}
Let \(D\ge2\) be an integer with \(q\ge2D^2\), and let
\(\HH_q\to C\) be a separable cover of degree \(d\).
If \(g>T_D(q)\), or if \(g=T_D(q)\) and \(D>2\), then \(d\le D\).
Whenever \(d\le D\), we have
\begin{equation}\label{eq:order}
   \frac{q^2}{d+1}<2g<\frac{q^2}{d},\qquad
   d=\left\lfloor\frac{q^2}{2g}\right\rfloor .
\end{equation}
\end{lemma}
\begin{proof}
If \(d>D\), then \(g\le R_d\le R_{D+1}\), whereas
\[
  2(D+1)\bigl(T_D(q)-R_{D+1}\bigr)=(q+1)D(D-2).
\]
For \(d\le D\) we have \(q\ge2D^2>d(d+1)\), so
\[
 \frac{q^2}{d+1}<\frac{q(q-d)}d\le 2g
 \le\frac{q^2-q+2d-2}{d}<\frac{q^2}d .
\]
Equivalently, \(d<q^2/(2g)<d+1\), which gives \eqref{eq:order}.
\end{proof}

We use the classical genus formulas for smooth curves on quadrics
\cite[Chap.~IV, Remark~6.4.1(c), (d)]{Hartshorne}.

\begin{lemma}\label{lem:quadric-cover}
If \(q\ge8\) and \(s=2\), then \(g=\lfloor(q-1)^2/4\rfloor\)
and \(C\) is the quotient of \(\HH_q\) by an involution.
\end{lemma}
\begin{proof}
By minimality of \(s\), the quadric containing \(C_0\) is integral.
If it is a cone, the smooth curve \(C_0\) of degree \(q+1\)
has genus \(\lfloor(q-1)^2/4\rfloor\).
On a smooth quadric, let \(a\le b\) be the degrees of the
maps \(C_0\to\PP^1\) induced by the two rulings. Then \(a+b=q+1\) and
\(g=(a-1)(b-1)\). Since \(\gamma(C)\le a\),
Lemma~\ref{lem:pencil-center} gives
\[
  2(a-1)(q-a)=2g\le q(\gamma(C)-1)\le q(a-1).
\]
As \(a>1\), we obtain \(q\le 2a\le q+1\), giving the same genus.

By the Hurwitz genus formula and Lemma~\ref{lem:unitary-different},
the quotient of \(\HH_q\) by any involution has this genus.
Uniqueness up to isomorphism follows from Korchm\'aros and Torres
\cite[Theorem~1]{KT2002} (see also
\cite[Theorem~10.48\textup{(vi), (v)}]{HKT2008}).
\end{proof}

\begin{lemma}\label{lem:surface-reduction}
Let \(D\ge2\) be an integer with \(q\ge2D^2\).
If \(g>T_D(q)\), then either \(C\cong \HH_q/U\)
for some \(U\le A_q\) with \(|U|=s\le D\), or
\[
 q^{1/3}<s\le D,\qquad 2g-2>(3s-5)(q+1) .
\]
\end{lemma}
\begin{proof}
For \(m=2\) take \(U=1\). Suppose \(m\ge3\).
Since \(q+1>D(D+1)\), the bound \eqref{eq:halphen} with
\(j=D+1\) rules out \(s\ge D+1\). Now \(2\le s\le D\) and
\[
 \frac{2g-2}{q+1}>\frac{q+1}{D+1}+D-3>3D-5\ge3s-5,
\]
where the second inequality uses \(q+1>2(D^2-1)\).
In particular \(2g>(s-1)(s-2)\).
For \(s=2\) apply Lemma~\ref{lem:quadric-cover}, since \(q\ge8\).
For \(3\le s\le q^{1/3}\) apply
Theorem~\ref{prop:existence}\textup{(i)}. In each case we obtain
a quotient by a subgroup of order \(s\).
\end{proof}

\begin{proof}[Proof of Theorem~\ref{th:main}\textup{(i)}]
Here \(q\ge D^3\ge2D^2\), so Lemma~\ref{lem:surface-reduction} gives
\(C\cong \HH_q/U\) with \(|U|\le D\) whenever \(g>T_D(q)\).
Conversely, the lower endpoint in \eqref{eq:genus-interval} satisfies
\begin{equation}\label{eq:degree-lower-cut}
 2D(D+1)\bigl(L_D-T_D(q)\bigr)=q(q-D^3)+D^2(q-D)>0 .
\end{equation}
Thus \(d\le D\) implies \(g\ge L_d\ge L_D>T_D(q)\).
The order formula follows from \eqref{eq:order}.
\end{proof}

\begin{corollary}\label{cor:degree-intervals}
Let \(2\le D\le q^{1/3}\) be an integer. The intervals
\(I_1,\ldots,I_D\) are pairwise disjoint and
\begin{equation}\label{eq:genus-decomposition}
 \mathcal G_q\cap(T_D(q),\infty)
       =\bigsqcup_{d=1}^D\mathcal G_q(d).
\end{equation}
For \(1\le d\le D\), a maximal curve has genus in \(I_d\) if
and only if it is isomorphic to \(\HH_q/H\) for some \(H\le A_q\)
of order \(d\). For \(2\le d\le D\) we have
\begin{equation}\label{eq:spectrum-thresholds}
 \mathcal G_q\cap I_d=\mathcal G_q(d)
      =\mathcal G_q\cap(T_d(q),T_{d-1}(q)] .
\end{equation}
Each interval has width less than \(q/2\), and the gap between
\(I_{d+1}\) and \(I_d\) is \(\asymp q^2/d^2\) for \(1\le d<D\).
\end{corollary}
\begin{proof}
By \eqref{eq:genus-interval},
\[
 R_d-L_d=\frac{(d-1)(q+2)}{2d}<\frac q2,\qquad
 L_d-R_{d+1}=\frac{q^2-d^2(q+2)}{2d(d+1)}
               \asymp\frac{q^2}{d^2}.
\]
Thus the intervals are disjoint, with gaps \(\gg q^{4/3}\).
They all lie above \(T_D(q)\) by \eqref{eq:degree-lower-cut}.
Theorem~\ref{th:main}\textup{(i)} and \eqref{eq:reverse} now give
\eqref{eq:genus-decomposition} and the assertion about curves
of genus in \(I_d\).

For \(d\ge3\), apply \eqref{eq:genus-decomposition} with upper
limits \(d\) and \(d-1\) and take the set difference.
By Lemma~\ref{lem:unitary-different} and the Hurwitz genus formula,
the quotient of \(\HH_q\) by any involution has genus
\(\lfloor(q-1)^2/4\rfloor=\lfloor T_1(q)\rfloor\).
This and \(g(\HH_q)>T_1(q)\) give \eqref{eq:spectrum-thresholds}
for \(d=2\).
\end{proof}

\subsection{The Giulietti--Korchm\'aros genus and a lower threshold}\label{sec:two-thresholds}

\begin{proof}[Proof of Theorem~\ref{th:main}\textup{(ii)}]
Suppose \(q\ge125\) and \(g\ge g_*(q)\). To include the
endpoint, take \(D=\lfloor t\rfloor+1\) with \(t=q^{1/3}\).
Since \(t\ge5\), we have \(t<D\le6t/5\), hence
\(2D^2<D^3/2<q\). By \eqref{eq:cut},
\[
 2\bigl(T_t(q)-T_D(q)\bigr)
   =(D-t)(q+1)\left(\frac{q+1}{(t+1)(D+1)}-1\right)>0 .
\]
Thus \(g\ge g_*(q)=T_t(q)>T_D(q)\), and
Lemma~\ref{lem:numerical-degree} gives the order formula for
every presentation \(C\cong\HH_q/U\).

In the second case of Lemma~\ref{lem:surface-reduction} the only
integer in \(t<s\le D\) is \(s=D\). Consequently
\[
 s\ge6,\qquad s^3<2q<2s^3,\qquad 2g-2>(3s-5)(q+1).
\]
Since \(g\ge g_*(q)\), Theorem~\ref{prop:existence}\textup{(ii)}
applies with \eqref{eq:surface-range}\textup{(a)}. We obtain a
Galois cover of degree \(s\) unless \(q=a^3\) and \(C\cong\GK_a\).

It remains to identify the curves at equality. If \(g=g_*(q)\),
then \((q+1)q^{2/3}=2g+2q\), so \(q=a^3\) for an integer \(a\ge5\).
A presentation \(C\cong\HH_q/U\) would give
\[
 g=T_a(q)\ \Longrightarrow\ |U|\le a\
 \Longrightarrow\ g>T_a(q)
\]
by Lemma~\ref{lem:numerical-degree} at equality and then
part~\textup{(i)}. This leaves only \(\GK_a\), which is maximal
of genus \(g_*(q)\) by \cite{GK2009}.
\end{proof}

For every embedding as in \eqref{eq:KT}, the proof of
Theorem~\ref{th:main} gives a Galois cover \(\HH_q\to C\) of degree
\(s\) when \(g>T_D(q)\) in \textup{(i)} or \(g>g_*(q)\) in \textup{(ii)}.
Thus the least surface degree is \(s=\lfloor q^2/(2g)\rfloor\)
by \eqref{eq:order}. At the endpoint \(g=g_*(q)\) with \(q\ge125\),
we have \(q=a^3\) and \(C\cong\GK_a\). The preceding proof
rules out the first alternative of Lemma~\ref{lem:surface-reduction}
for \(D=a+1\), so \(a<s\le a+1\) and hence \(s=a+1\).
By \eqref{eq:threshold}, \(q^2/(a+1)<2g_*(q)<q^2/a\).

Condition~\textup{(b)} of \eqref{eq:surface-range} extends the
classification below \(g_*(q)\). For \(q\ge1000\) set
\begin{equation}\label{eq:extended-cutoff}
 D_0(q)=\max\{j\in\mathbb Z_{\ge1}:j^2(j+\sqrt j+2)\le2q\}.
\end{equation}

\begin{corollary}\label{cor:extended-genus}
Let \(q\ge1000\) and let \(C/k\) be a maximal curve of genus \(g\).
If \(T_{D_0(q)}(q)<g<g_*(q)\), then \(C\) is a Hermitian quotient,
and every presentation \(C\cong\HH_q/U\) satisfies
\[
       |U|=\left\lfloor\frac{q^2}{2g}\right\rfloor\le D_0(q).
\]
\end{corollary}
\begin{proof}
For \(D=D_0(q)\) we have \(D\ge11\) and \(2D^2<D^3/2<q\).
In the second case of Lemma~\ref{lem:surface-reduction},
\(10\le q^{1/3}<s\le D\). Hence \(s\ge11\) and
\[
 s^3<s^2(s+\sqrt s+2)\le D^2(D+\sqrt D+2)\le2q<2s^3.
\]
This verifies \eqref{eq:surface-range}\textup{(b)} and the degree
bounds in Theorem~\ref{prop:existence}\textup{(ii)}.
The inequality \(g<g_*(q)\) excludes the exception.
In either case Lemma~\ref{lem:numerical-degree} gives the order formula.
\end{proof}

By maximality of \(D=D_0(q)\) in \eqref{eq:extended-cutoff},
\(D^3<2q<(D+1)^2(D+3+\sqrt{D+1})=D^3+O(D^{5/2})\).
Hence \(D=(2q)^{1/3}+O(q^{1/6})\), and \eqref{eq:cut} gives
\[
  T_D(q)=2^{-4/3}q^{5/3}+O(q^{3/2}).
\]


\section{The surface containing the curve and its hyperplane sections}\label{sec:surfaces}

We begin the proof of Theorem~\ref{prop:existence}.
Through Section~\ref{sec:cube-equality} we assume the hypotheses
of part~\textup{(i)} or part~\textup{(ii)} of that theorem.
In particular,
\[
                 q>s^3/2,\qquad 2g>(s-1)(s-2).
\]
When \(q<s^3\), we refer to the two cases in \eqref{eq:surface-range}.
In case~\textup{(b)} we have
\[
             \frac{q}{s^2}\ge\frac{s+\sqrt s}{2}+1
                        >\frac{s+5}{2} .
\]

\subsection{Lifting a surface from a general projection}\label{sec:surface-lifting}

In this subsection \(N\) denotes the degree of the embedded
curve and need not equal \(q+1\).

\begin{proposition}\label{lem:surface-lift}
Let \(C\subset\PP^m\) be a smooth integral nondegenerate curve
of degree \(N\) and genus \(g(C)\) over an algebraically closed
field, with \(m\ge3\). Let \(s\) be the least degree of a surface containing
a general projection of \(C\) to \(\PP^3\). Suppose \(N>s^3\), or
\[
               N>s^3/2,\qquad 2g(C)-2>(3s-5)N .
\]
Then \(C\) lies on a unique integral surface of degree \(s\)
in \(\PP^m\) and on none of smaller degree.
\end{proposition}

The genus hypothesis enters only in dimension four. We compare
the height of the tangent line to \(C\) with the degrees of the
equations cutting out \(C\) locally.

The height of a line or plane over \(K(\Gamma)\) is the
projective height of its Pl\"ucker point (Definition~\ref{def:height}).
The following formula will also be used in Section~\ref{sec:test}.

\begin{lemma}\label{lem:tangent-height-map}
Let \(x\colon\Gamma\to\PP^m\) be a morphism from a smooth
projective curve with \(dx\ne0\), and let \(E\) be the zero
divisor of \(dx\). If \(B\) is the Pl\"ucker point of the tangent
line at the generic point of the image, then
\begin{equation}\label{eq:tangent-height-map}
 h_\Gamma(B)=2h_\Gamma(x)+2g(\Gamma)-2-\deg E .
\end{equation}
\end{lemma}
\begin{proof}
For a homogeneous coordinate row \(x=(x_i)\) and a nonzero
differential \(\omega\) on \(\Gamma\), the tangent line has
Pl\"ucker coordinates
\[
 B=\left((x_i\,dx_j-x_j\,dx_i)/\omega\right)_{i<j}.
\]
At \(P\) choose \(x_\ell\) of least valuation and put \(u_i=x_i/x_\ell\).
Then
\[
 x_i\,dx_j-x_j\,dx_i=x_\ell^2(u_i\,du_j-u_j\,du_i).
\]
All \(u_i\) are integral at \(P\), and \(u_\ell=1\). Thus the minimum
order of the expressions in parentheses is \(\min_j v_P(du_j)=v_P(E)\).
It follows that
\[
 m_P(B)=2m_P(x)+v_P(E)-v_P(\omega).
\]
Summing over \(P\) gives \eqref{eq:tangent-height-map}, since
\(\deg\operatorname{div}(\omega)=2g(\Gamma)-2\)
\cite[Corollary~1.5.16 and Remark~4.3.7(b)]{Stichtenoth}.
\end{proof}

\begin{lemma}\label{lem:surface-base-locus}
Under the hypotheses of Proposition~\ref{lem:surface-lift} with
\(m=4\), the base locus of the degree-\(s\) hypersurfaces through
\(C\) contains an integral surface.
\end{lemma}
\begin{proof}
Otherwise three general members cut out a complete intersection
\(Z\) containing \(C\). If \(e\) is the multiplicity of \(C\) in
\(Z\), then
\[
 N\le eN\le\deg Z=s^3<2N .
\]
Thus \(e=1\) and the second hypothesis of the proposition holds.
At a general point of \(C\) the Jacobian of the three equations
has rank three and its kernel represents the tangent line.
The signed complementary \(3\times3\) minors therefore represent
its Pl\"ucker point \(B\). They have degree \(3(s-1)\), and
\(E=0\) in \eqref{eq:tangent-height-map} since \(C\) is embedded.
Lemma~\ref{lem:form-heights}\textup{(i)} gives
\[
  2N+2g(C)-2=h_C(B)\le3(s-1)N,
\]
contrary to \(2g(C)-2>(3s-5)N\).
\end{proof}

We record two consequences of B\'ezout's theorem for
general projections.

\begin{lemma}\label{lem:surface-projection}
Let \(C\subset\PP^m\) be a smooth integral curve of degree \(N\)
over an algebraically closed field, with \(m\ge3\). Let \(C_0\)
be its image under a general projection \(\pi\) to \(\PP^3\).
Let \(s\ge1\) be an integer.
\begin{enumerate}
\item If \(N>s(s-1)\), every integral surface of degree at most
\(s\) through \(C_0\) in \(\PP^3\) is smooth at the generic point
of \(C_0\). For any fixed integral surface \(V\subset\PP^m\)
of degree at most \(s\) through \(C\), the map \(V\to\pi(V)\)
is an isomorphism over a neighborhood of that point.
\item If \(N>s^2\), at most one integral surface of degree at
most \(s\) in \(\PP^m\) contains \(C\).
\end{enumerate}
\end{lemma}
\begin{proof}
The projection embeds \(C\), so \(\deg C_0=N\). If a surface
as in \textup{(i)} were singular along \(C_0\), intersecting it
with a nonzero partial derivative of its equation would give
\(N\le s(s-1)\) by B\'ezout's theorem.

A general projection maps a fixed integral surface \(V\) finitely
and birationally onto a surface of the same degree. Indeed, the
center misses \(V\), so the map is finite. At a fixed smooth point
\(P\in V\), the center also misses \(\TT_PV\) and the union of
the lines joining \(P\) to other points of \(V\), whose closure
has dimension at most three.
Thus the fiber over \(\pi(P)\) consists of one reduced point.
Since the degree of a finite map is at most the length of any
fiber, the map is birational. It is an isomorphism over the
smooth locus of \(\pi(V)\) by normality, proving \textup{(i)}.

For a fixed \(P\notin V\) the center misses the join of \(P\)
and \(V\), so \(\pi(P)\notin\pi(V)\). Thus two distinct integral
surfaces through \(C\) have distinct images under a general
projection. If both have degree at most \(s\), B\'ezout's theorem gives
\(N\le s^2\), proving \textup{(ii)}.
\end{proof}

\begin{proof}[Proof of Proposition~\ref{lem:surface-lift}]
Either hypothesis gives \(N>s^2\). For a general projection \(\pi\)
to \(\PP^3\), write \(C_0=\pi(C)\). By minimality of \(s\),
a surface \(W\) of degree \(s\) through \(C_0\) is integral.
A surface of smaller degree through \(C\) would project onto
one of smaller degree through \(C_0\). By
Lemma~\ref{lem:surface-projection}, \(W\) is unique and smooth
at the generic point of \(C_0\), and there is at most one
integral surface of degree \(s\) through \(C\). It remains to
prove existence for \(m\ge4\).

For \(m=4\), take an integral surface \(V\) in the base locus of the
degree-\(s\) hypersurfaces through \(C\)
by Lemma~\ref{lem:surface-base-locus}.
For a general projection the cone over \(W\) with vertex at the
center of projection belongs to this linear system. Thus \(V\)
projects onto \(W\) and \(\deg V=s\).
If \(P\in C\setminus V\), a general projection would give
\(\pi(P)\notin\pi(V)=W\), a contradiction. Thus \(C\subset V\).

For \(m>4\), choose general coordinates
\(X=(X_0,\ldots,X_3),Y_1,\ldots,Y_{m-3}\).
Each projection to \((X,Y_i)\) embeds \(C\) in \(\PP^4\) on a
unique surface \(V_i\) of degree \(s\). Once the span of
\(X_0,\ldots,X_3,Y_i\) is fixed, the four forms \(X_0,\ldots,X_3\)
span a general hyperplane in it. Thus the induced projection
\(\pi_i\colon V_i\to W\) is finite and birational.
Since \(W_{\rm sm}\) is normal, every \(\pi_i\) is an isomorphism
over \(W_{\rm sm}\). Write its inverse as \(X\mapsto[X:Y_i(X)]\).
On any chart \(X_j=1\) these inverses have the same first four
coordinates, so they give a single morphism
\[
 W_{\rm sm}\longrightarrow\PP^m,\qquad
 X\longmapsto [X:Y_1(X):\cdots:Y_{m-3}(X)] .
\]
Let \(V\) be the closure of its image. Every point of \(V\)
satisfies the equations of each \(V_i\) in the coordinates
\((X,Y_i)\). If \(X=0\), these equations force every \(Y_i=0\),
since the projection center misses \(V_i\). Thus \(V\) projects
birationally onto \(W\) from a disjoint center and has degree \(s\).
At the generic point of \(C_0\) the inverses of the \(\pi_i\)
recover the generic point of \(C\). Hence \(C\subset V\).
\end{proof}

\subsection{Hyperplane sections defined by the incidence relation}\label{sec:incidence-sections}

Returning to the maximal curve \(C\) of degree \(N=q+1\),
we have \(N>s^3\) in part~\textup{(i)} of
Theorem~\ref{prop:existence}. In part~\textup{(ii)} we have
\(N>s^3/2\) and \(2g-2>(3s-5)N\).
Proposition~\ref{lem:surface-lift} therefore gives a unique
integral surface \(S\subset\PP^m\) of degree \(s\) through \(C\).
Uniqueness gives descent to \(k\). Put \(Y=S^{(q)}\) and \(C'=C^{(q)}\).
Twisting again gives \(S\) and \(C\), since \(k=\F_{q^2}\).
The relative Frobenius morphisms
\[
 C\xrightarrow{\ \rho\ }C'\xrightarrow{\ \varphi\ }C,\qquad
 \rho(x)=x^{[q]},\qquad \varphi(y)=y^{[q]}
\]
satisfy \(\varphi\circ\rho=\Phi\). Regard \(Y\) as a subvariety
of \((\PP^m)^\vee\) via the pairing \(y(x)=\sum_{i=0}^m y_i x_i\).
\phantomsection\label{nt:incidence}%
The equation \(y(x)=0\) cuts out the \emph{incidence divisor}
\(I\subset S\times Y\). Its fibers under the two projections are
\[
          Y_x=Y\cap x^\perp,\qquad S_y=S\cap y^\perp .
\]
Both projections are flat, since the equation cuts out a Cartier
divisor on each fiber of the corresponding projection of the product
\cite[Proposition~11.3.7]{EGAIV3}. We first restrict the incidence
equation to \(C\times C'\), then to \(C\times Y\).

\begin{lemma}\label{lem:incidence-graphs}
On \(C\times C'\) the incidence divisor is
\begin{equation}\label{eq:incidence}
    (y(x)=0)=\Gamma_\rho+{}^t\Gamma_\varphi .
\end{equation}
For a general \(y\in C'(K)\) the fiber is \(qP+\varphi(y)\), where
\(\rho(P)=y\). For a general \(x\in C(K)\) the fiber over \(x\)
has \(\rho(x)\) as a simple point.
\end{lemma}
\begin{proof}
By \eqref{eq:KT} and its Frobenius twist,
\[
 \rho(x)(x)=\sum_i x_i^{q+1}=0,\qquad
 y(\varphi(y))=\sum_i y_i^{q+1}=0 .
\]
Thus the incidence divisor contains \(\Gamma_\rho\) and
\({}^t\Gamma_\varphi\). Their degrees over \(C\) are \(1,q\),
and over \(C'\) they are \(q,1\). Since every hyperplane section
has degree \(q+1\), there is no residual divisor.
The graphs meet only where \(\varphi(\rho(x))=\Phi(x)=x\).
The assertions about the fibers now follow since \(\rho\) and
\(\varphi\) are purely inseparable of degree \(q\).
\end{proof}

For the next two lemmas we work over \(K\) and assume
\(N>s(s-1)\) and \(2g>(s-1)(s-2)\).

\begin{lemma}\label{lem:incidence-integral}
The restriction \(D=I|_{C\times Y}\) is integral and finite flat
of degree \(N\) over \(Y\). Moreover, \(S\) and \(Y\) are smooth
at the generic points of \(C\) and \(C'\), respectively.
\end{lemma}
\begin{proof}
Since \(C\) spans its ambient space, the incidence equation
cuts out an effective Cartier divisor of degree \(N\) on every
fiber of \(C\times Y\to Y\). As for \(I\to Y\), this implies
that \(D\to Y\) is flat. It is finite because it is proper and quasi-finite.
Since \(N>s(s-1)\), Lemma~\ref{lem:surface-projection}\textup{(i)}
gives smoothness of \(S\) and \(Y\) at the generic points of
\(C\) and \(C'\), respectively.

Since \(D\to Y\) is finite flat, each irreducible component of
\(D\) maps onto \(Y\) and hence contains at least one of the
two graphs in \eqref{eq:incidence}. At a general point of each
graph the incidence equation has nonzero differential even on
\(C\times C'\). Thus \(D\) is smooth there. It follows that
each graph lies on just one component and \(D\) is generically
reduced. By flatness over \(Y\) it remains to prove irreducibility.

If \(D\) were reducible, it would have two components, one for
each graph. By Lemma~\ref{lem:incidence-graphs}, the fiber of
the component containing \({}^t\Gamma_\varphi\) over a general
\(y\in C'\) would consist of the simple point \(\varphi(y)\).
Since the degree of a finite map is at most the length of any
fiber, this component would map birationally onto \(Y\), giving
a rational map
\[
    Y\dashrightarrow C,\qquad y\longmapsto x(y),\qquad y(x(y))=0 .
\]
Let \(B\) be the normalization of a general hyperplane section
\(Y\cap L\). This integral section spans \(L\). Indeed, if a
linear form vanishes on the section, its quotient by a defining
form of \(L\) is regular on \(Y\), hence constant. The two forms
are therefore proportional since \(Y\) is nondegenerate.
If \(B\) mapped to a point \(x_0\in C\), then \(Y\cap L\subset x_0^\perp\),
so \(L=x_0^\perp\), contrary to the generality of \(L\).
Thus \(B\) maps onto \(C\). By the Hurwitz genus formula and
factorization through the relative Frobenius
\cite[Corollary~3.5.7 and Proposition~3.10.2(c)]{Stichtenoth},
we have \(g\le g(B)\). A general projection gives a birational
plane model of degree \(s\)
\cite[Theorem~7.23 and Remark~7.24]{HKT2008}, whence
\[
               g\le g(B)\le(s-1)(s-2)/2<g .\qedhere
\]
\end{proof}

\begin{lemma}\label{lem:integral}
The section \(Y_x\) is geometrically integral both for general
\(x\in S\) and for general \(x\in C\). In the latter case it is
smooth at \(\rho(x)\). The same conclusions hold for \(S_y\)
with \(Y,C',\varphi\) in place of \(S,C,\rho\).
\end{lemma}
\begin{proof}
Let \(x\) be the generic point of \(C\). By
Lemma~\ref{lem:incidence-integral}, the fiber \(Y_x\) of \(D\to C\)
is integral and \(Y\) is smooth at the generic point of \(C'\).
By Lemma~\ref{lem:incidence-graphs}, \(x^\perp\) meets \(C'\)
transversely at \(\rho(x)\). Thus \(\rho(x)\) is a smooth
rational point of \(Y_x\) over \(F=K(C)\). Expansion in a local
parameter \(t\) at this point embeds \(F(Y_x)\) in \(F((t))\).
By coefficient comparison the induced map
\(\overline F\otimes_F F(Y_x)\to\overline F((t))\) is injective.
Hence \(Y_x\) is geometrically integral.
Since \(I\to S\) is flat and projective, geometric integrality holds
on an open neighborhood of \(x\) in \(S\)
\cite[Th\'eor\`eme~12.2.4(viii)]{EGAIV3}, hence at a general point
of both \(C\) and \(S\). Twisting gives the assertion for \(S_y\).
\end{proof}

\subsection{Tangent maps, heights and the Chow form}\label{sec:chow}

By Lemma~\ref{lem:integral} and flatness over \(S\), the incidence
divisor \(I\subset S\times Y\) is integral. We ask when the
tangent line to \(S_y\) at a fixed
point \(x\) determines \(y\in Y_x\).

\begin{definition}\label{nt:direction-map}
Let \(V=K^{m+1}\). For a smooth point \(x\in S\), write \(U_x\subset V\)
for the three-dimensional subspace with \(\PP(U_x)=\TT_x S\).
The lines through \(x\) in the embedded tangent plane \(\TT_xS\)
form a pencil, naturally identified with \(\PP(T_xS)\).
Taking kernels identifies \(\PP((U_x/Kx)^*)\)
with this pencil. For general \(x\) on \(S\) or on \(C\), the
\emph{tangent map at \(x\)} for the family of sections \(S_y\)
through \(x\) is
\begin{equation}\label{eq:integral-slope}
  \sigma_x\colon Y_x\dashrightarrow\PP((U_x/Kx)^*),\qquad
                   y\longmapsto[y|_{U_x}].
\end{equation}
It sends \(y\) to \(\TT_xS_y=\TT_xS\cap y^\perp\) whenever
\(y|_{U_x}\ne0\).
\end{definition}

In Section~\ref{sec:directions} we use the Chow form of \(Y\)
to construct a rational inverse to \(\sigma_x\) for general \(x\)
on \(S\) or \(C\) when \(q\ge s^3\) or the sectional genus
\(\pi\) on a resolution of \(S\) satisfies \(\pi\le(s/2-1)^2\)
(Subsection~\ref{sec:sectional-genus}). The remaining case occurs
only in \(\PP^3\) and is treated in Section~\ref{sec:cube-equality}.

We use the heights of Definition~\ref{def:height}.
\phantomsection\label{nt:tangent-vectors}%
Write \(A_x\in\bigwedge^3 V\) for a Pl\"ucker vector of
\(\TT_xS\), the exterior product of a basis of \(U_x\).
For \(x\in C\) let \(B_x\in\bigwedge^2 V\) be a Pl\"ucker vector
of \(\TT_xC\). Put \(\ell=h_C(B_x)\).

\phantomsection\label{nt:resolution}%
Let \(X\to S\) be the composite of the minimal resolution of the
normalization of \(S\) with the normalization map
\cite[Theorem on p.~151 and Remarks~A and~C on p.~155]{Lipman1978}.
This resolution is projective, and no fiber contains a smooth rational
curve of self-intersection \(-1\). Write \(H\) for the pullback of
the hyperplane class to \(X\).
From here through Section~\ref{sec:cube-equality} we identify
the curve \(C\) with its strict transform on the surface \(X\).
The strict transform maps finitely and birationally to the smooth curve
\(C\), hence isomorphically. We compute \(h_H\) on the
normalization of a general hyperplane section.

\begin{lemma}\label{lem:tangent-heights}
The tangent lines to \(C\) have height
\begin{equation}\label{eq:tangent-degree}
                 \ell=2N+2g-2 .
\end{equation}
The tangent planes to \(S\) satisfy
\begin{equation}\label{eq:integral-heights}
 h_C(A_x)\le(s-1)N,\qquad h_H(A_x)\le(s-1)s .
\end{equation}
\end{lemma}
\begin{proof}
Apply Lemma~\ref{lem:tangent-height-map} to the embedding of \(C\),
for which \(h_C(x)=N\) and \(E=0\).

Along \(C\) or a general hyperplane section, the tangent planes
and their limits sweep out a set of dimension at most three. The center
of a general projection \(P\colon\PP^m\dashrightarrow\PP^3\)
misses this set, so the induced linear system on Pl\"ucker
coordinates has no base points along either curve.
By Lemma~\ref{lem:surface-projection}\textup{(i)}, the projected
surface \(G=0\) of degree \(s\) is smooth at the generic point
of the projected curve \(P(C)\).
Thus for \(\Gamma=C,H\), Lemma~\ref{lem:form-heights}\textup{(i)} gives
\[
 h_\Gamma(A_x)=h_\Gamma\bigl(\nabla G(P(x))\bigr)
             \le (s-1)h_\Gamma(x).
\]
Here \(h_C(x)=N\) and \(h_H(x)=s\).
\end{proof}

The linear subspaces of codimension three in \(\PP(V^*)\)
meeting \(Y\) form a hypersurface in the Grassmannian
\cite[Introduction]{ES2003}. Write these subspaces as
\(\Pi^\perp\) for planes \(\Pi\subset\PP(V)\). Fix a homogeneous
polynomial \(\mathcal R\) of degree \(s\) in the Pl\"ucker coordinates
of \(\Pi\) representing the \emph{Chow form} of \(Y\), the equation
of this hypersurface. Thus for \(B=x\wedge w\ne0\),
\begin{equation}\label{eq:chow-product}
   \mathcal R(B\wedge v)=0
     \quad\Longleftrightarrow\quad
     y(v)=0\ \text{for some }y\in Y_x\cap w^\perp .
\end{equation}
For general \(x\) on \(C\) or \(S\), the integral curve \(Y_x\)
spans \(x^\perp\). Hence \(Y_x\cap w^\perp\) has length \(s\)
whenever \(x\wedge w\ne0\). By \eqref{eq:chow-product}, over
an algebraic closure we have
\[
 \mathcal R(B\wedge v)=c\prod_{y\in Y_x\cap w^\perp}y(v)^{m_y},
 \qquad c\ne0,\quad m_y\ge1,\quad \sum_y m_y=s ,
\]
where the product runs over geometric points. For general \(w\)
there are \(s\) distinct points, so all \(m_y=1\).

For a line of the pencil represented by \(B=x\wedge w\), complete
\(x,w\) to a basis \(x,w,w'\) of \(U_x\). Replacing \(v\) by
\(v+zw'\) changes each factor to \(y(v)+zy(w')\).
Since \(y(x)=y(w)=0\), this factor depends on \(z\) exactly
when \(y|_{U_x}\ne0\). Then \(\sigma_x(y)\) is the given line.
We will recover \(y\) by proving that the product has degree
one in \(z\) for a general line. We start with the factor
\(\rho(x)(v)\) supplied by the tangent line of \(C\).

\begin{lemma}\label{lem:chow-height}
At the generic point \(x\) of \(C\) the specialized Chow form factors as
\begin{equation}\label{eq:chow-residual}
             \mathcal R(B_x\wedge v)=\rho(x)(v)R_x(v).
\end{equation}
The residual form \(R_x\) of degree \(s-1\) satisfies
\begin{equation}\label{eq:heightlow}
      qN+h_C(R_x)\le s\ell\le\bigl(q+(s-1)^2\bigr)N .
\end{equation}
In particular,
\begin{equation}\label{eq:tangent-range}
 \frac{s^2}{2}<\frac qs\le\frac\ell N
      \le\frac{q+(s-1)^2}{s}<\frac q{s-2}.
\end{equation}
Every linear factor \(y(v)\) of \(R_x(v)\) over \(\overline{K(C)}\)
satisfies \(y\in Y\). It vanishes on \(U_x\) if
\(h_C(y)+h_C(A_x)<\ell\), and at least one factor meets this bound.
\end{lemma}
\begin{proof}
By \eqref{eq:KT}, \(\TT_xC\subset\rho(x)^\perp\). Taking
\(B=B_x\) in \eqref{eq:chow-product} gives \eqref{eq:chow-residual}.
Since \(\rho(x)=x^{[q]}\), the linear factor has height
\(q h_C(x)=qN\). Lemma~\ref{lem:form-heights}\textup{(i), (ii)} gives
\[
  qN+h_C(R_x)
   = h_C(\rho(x)(v))+h_C(R_x)
   = h_C(\mathcal R(B_x\wedge v))\le s h_C(B_x).
\]
Since \(N>s(s-1)\), taking \(j=s\) in \eqref{eq:halphen} gives
\(\ell=2N+2g-2\le N^2/s+(s-2)N\) by \eqref{eq:tangent-degree}.
This proves \eqref{eq:heightlow} since \(N=q+1\).
Now \eqref{eq:tangent-range} follows from
\((s-2)(s-1)^2<s^3<2q\).

Work over a splitting field of \(R_x\) with normalized heights
as in Subsection~\ref{sec:form-heights}. For each linear factor \(y(v)\),
\eqref{eq:chow-product} gives \(y\in Y\) and \(\TT_xC\subset y^\perp\).
If \(y|_{U_x}\ne0\), then \(\TT_xC=\TT_xS\cap y^\perp\).
The Pl\"ucker coordinates of this line are bilinear in \(A_x\)
and \(y\), so \(\ell\le h_C(A_x)+h_C(y)\).
For a factor of least height, Lemma~\ref{lem:form-heights}\textup{(ii)}
and \eqref{eq:integral-heights}, \eqref{eq:heightlow}, \eqref{eq:tangent-range}
give
\[
 h_C(y)+h_C(A_x)\le\frac{h_C(R_x)}{s-1}+h_C(A_x)
                \le2(s-1)N<\ell .\qedhere
\]
\end{proof}

\subsection{Sectional genus}\label{sec:sectional-genus}

On the smooth surface \(X\) we have \(H^2=s\) and \(H\cdot C=N=q+1\).
A divisor \(D\) is \emph{nef} if \(D\cdot B\ge0\) for every
integral curve \(B\subset X\). Write \(K_X\) for a canonical
divisor on \(X\) and \(p_a(B)\) for the arithmetic genus of \(B\).
By the adjunction formula,
\[
                  2p_a(B)-2=(K_X+B)\cdot B .
\]

A general hyperplane section of \(S\) is integral and spans its
hyperplane. It avoids the images of the curves contracted by
\(X\to S\), so its pullback is irreducible and generically reduced.
As a Cartier divisor on the smooth surface \(X\), this pullback has
no embedded points and is therefore integral.
\phantomsection\label{nt:sectional}%
Its arithmetic genus \(\pi=p_a(H)\) is the \emph{sectional genus}
of \((X,H)\) \cite[Introduction]{Fujita}. It is independent of the
resolution. We always compute \(\pi\) on \(X\), even when \(S\)
is nonnormal. By the adjunction formula,
\((K_X+3H)\cdot H=2\pi-2+2s\). Thus the bound
\begin{equation}\label{eq:section-small}
 \pi\le(s/2-1)^2
\end{equation}
is equivalent to \((K_X+3H)\cdot H\le s^2/2\).
We use this bound to improve \eqref{eq:integral-heights} when \(q<s^3\).

\begin{lemma}\label{lem:gap-chow}
\begin{enumerate}
\item If \(m\ge4\), then \eqref{eq:section-small} holds.
\item Let \(t\ge1\) be an integer. If \(K_X+tH\) is effective, then it is nef.
\item For \(m\ge3\), the divisor \(L=K_X+3H\) is nef and
\[
 h_C(A_x)\le L\cdot C,\qquad
 h_H(A_x)\le L\cdot H=2\pi-2+2s .
\]
\end{enumerate}
\end{lemma}

\begin{proof}
For \(m\ge4\), a general projection to \(\PP^3\) maps the pullback
of a general hyperplane section finitely and birationally onto a
nonplanar curve \(B\) of degree \(s\). The arithmetic genus cannot
decrease under this projection. Since \(B\) is nonplanar and
\(s>2\), \cite[Theorem~1.1 and p.~154]{MS2020} applies with \(j=2\),
giving
\[
          2\pi-2\le2p_a(B)-2\le s^2/2-2s .
\]

For \textup{(ii)}, suppose \(K_X+tH\) is effective and
\((K_X+tH)\cdot B<0\) for some integral curve \(B\).
Then \(B^2<0\), and the adjunction formula gives
\[
        0>(K_X+tH)\cdot B=2p_a(B)-2-B^2+tH\cdot B .
\]
Since \(t\ge1\) and \(H\) is nef, we have \(p_a(B)=H\cdot B=0\)
and \(B^2=-1\), contrary to the choice of \(X\).

Take local coordinates \(u,w\) on \(X\) and a local lift \(a\)
of \(X\to\PP^m\). For another lift \(a'=\lambda a\) and coordinates
\(u',w'\), the chain rule gives
\[
 a'\wedge a'_{u'}\wedge a'_{w'}
  =\lambda^3\det\!\left(\frac{\partial(u,w)}{\partial(u',w')}\right)
   a\wedge a_u\wedge a_w .
\]
Thus the Pl\"ucker coordinates of the tangent plane are sections
of \(L=K_X+3H\). In particular, \(L\) is effective and hence nef
by \textup{(ii)}. Restricting these sections to \(C\) and to the
pullback of a general hyperplane section of \(S\) gives the height
bounds in \textup{(iii)}.
\end{proof}

We will compare intersections with \(C\) and \(H\) both here and
in Section~\ref{sec:test}. Put \(\epsilon=\sqrt{1-sC^2/N^2}\),
which is real by the Hodge index theorem
\cite[Chap.~V, Theorem~1.9 and Remark~1.9.1]{Hartshorne}.

\begin{lemma}\label{lem:index-comparison}
Let \(D\) be a nef divisor on \(X\) and \(a=D\cdot H\).
If \(a=0\), then \(D\) is numerically trivial. If \(a>0\), then for
every \(\delta\ge\epsilon\) we have
\begin{equation}\label{eq:index10}
 \left|D\cdot C-\frac{Na}s\right|+
       \frac{\delta N}{2a}D^2\le\frac{\delta Na}s .
\end{equation}
\end{lemma}
\begin{proof}
The negative intersection pairing is positive definite on
\(H^\perp\) modulo numerical equivalence. If \(a=0\), then
\(D\in H^\perp\) and \(D^2\ge0\), so \(D\) is numerically trivial.
For \(a>0\), the classes \(C-(N/s)H\) and \(D-(a/s)H\) in
\(H^\perp\) have squared norms \(\epsilon^2 N^2/s\) and
\(a^2/s-D^2\). The Cauchy--Schwarz inequality and
\(\sqrt{1-u}\le1-u/2\) for \(0\le u\le1\) give
\[
 \left|D\cdot C-\frac{Na}s\right|
 \le \epsilon\frac{Na}s\sqrt{1-sD^2/a^2}
 \le \delta\frac{Na}s\left(1-\frac{sD^2}{2a^2}\right).\qedhere
\]
\end{proof}

We will use the following consequence with \(\nu=3\) for the
tangent planes and with \(\nu=1\) in Section~\ref{sec:test}.

\begin{corollary}\label{cor:adjoint-comparison}
Suppose \(D=K_X+\nu H\) is nef and \(D\cdot H\le A\). Then
\begin{equation}\label{eq:height-square}
 \begin{aligned}
 0\le\frac{h_C(R_x)}N\le\frac{s\ell}N-q
   &=1+(2-\nu)s+\frac{sD\cdot C}N-N\epsilon^2\\
   &\le1+(2-\nu)s+(1+\epsilon)A-N\epsilon^2\\
   &\le1+(2-\nu)s+A+\frac{A^2}{4N}.
 \end{aligned}
\end{equation}
In case~\textup{(a)} of \eqref{eq:surface-range} put \(t=q^{1/3}\).
Then
\begin{equation}\label{eq:threshold-height}
 \frac{\ell}{N}=\frac{2q+2g}{N}\ge\frac{2q+2g_*(q)}{N}=t^2,
 \qquad \frac{s\ell}N-q\ge t^2(s-t).
\end{equation}
\end{corollary}
\begin{proof}
By the adjunction formula and the definition of \(\epsilon\),
\[
 \ell=C^2+D\cdot C+(2-\nu)N,\qquad sC^2=N^2(1-\epsilon^2).
\]
Substitute in \eqref{eq:heightlow}. Lemma~\ref{lem:index-comparison}
with \(\delta=\epsilon\) gives \(sD\cdot C\le(1+\epsilon)NA\),
also when \(D\cdot H=0\). Now \(A\epsilon-N\epsilon^2\le A^2/(4N)\)
gives \eqref{eq:height-square}. For \eqref{eq:threshold-height}
use \(2q+2g_*(q)=q^{5/3}+q^{2/3}=Nt^2\).
\end{proof}

\subsection{From the tangent line to the tangent plane}

\begin{lemma}\label{lem:tangent-extension}
Let \(Q(x,A,w)\) be a polynomial on
\(V\times\bigwedge^3 V\times V\), homogeneous of degrees
\(a,b,c\) in the three arguments. Suppose
\[
       aN+(b+c)h_C(A_x)<\ell,\qquad
       as+(b+c)h_H(A_x)<N .
\]
If \(Q(x,A_x,w)=0\) for every \(w\in\TT_xC\) at a general
\(x\in C\), then \(Q(x,A_x,w)=0\) for every \(w\in\TT_xS\)
both for general \(x\in C\) and for general \(x\in S\).
\end{lemma}

\begin{proof}
For \(z\in\bigwedge^2 V^*\), define the contraction
\(\iota_z A_x\in U_x\) by
\[
 \alpha(\iota_z A_x)=(z\wedge\alpha)(A_x)
 \qquad(\alpha\in V^*).
\]
The map \(z\mapsto\iota_z A_x\) surjects onto
\(U_x\). In a basis adapted to \(\TT_xC\subset\TT_xS\) we have
\begin{equation}\label{eq:contraction}
                 B_x\wedge\iota_z A_x=z(B_x)A_x .
\end{equation}
Consider \(F_x(z)=Q(x,A_x,\iota_z A_x)\) over \(K(C)\).
By \eqref{eq:contraction} and the hypothesis,
\[
 z(B_x)=0\quad\Longrightarrow\quad B_x\wedge\iota_z A_x=0
           \quad\Longrightarrow\quad F_x(z)=0 .
\]
Thus \(z(B_x)\) divides \(F_x(z)\). The coefficients of \(F_x\)
have bidegree \((a,b+c)\) in \(x,A_x\). If \(F_x\ne0\), then
Lemma~\ref{lem:form-heights}\textup{(i), (ii)} gives
\[
 \ell=h_C(z(B_x))\le h_C(F_x)\le aN+(b+c)h_C(A_x)<\ell .
\]
Hence \(F_x\) vanishes identically along \(C\).

A general hyperplane section meets \(C\) in \(N\) distinct
points where \(A_x\) is defined and \(F_x=0\).
With \(x,A_x\) locally primitive on its normalization, we have
\(m_Q(F_x)\ge1\) at each such point \(Q\).
If \(F_x\) were nonzero on the section, these \(N\) common
zeros would give, by Definition~\ref{def:height},
\[
  0\le h_H(F_x)\le as+(b+c)h_H(A_x)-N<0 .
\]
Thus \(F_x=0\) at a general point of \(S\).
Surjectivity of \(z\mapsto\iota_z A_x\) proves the assertion
on both \(C\) and \(S\).
\end{proof}


\section{Birationality of the tangent maps and the sectional genus}\label{sec:directions}

\begin{proposition}\label{prop:cover-case}
Under the hypotheses of either part of Theorem~\ref{prop:existence},
there is a Galois cover \(\HH_q\to C\) of degree \(s\) if
\begin{equation}\label{eq:cover-range}
       q\ge s^3 \qquad\text{or}\qquad \pi\le(s/2-1)^2 .
\end{equation}
\end{proposition}

Proposition~\ref{prop:cover-case} implies
Theorem~\ref{prop:existence}\textup{(i)} and reduces
part~\textup{(ii)} to the case where \eqref{eq:cover-range} fails,
which forces \(m=3\) by Lemma~\ref{lem:gap-chow}\textup{(i)}.

To prove Proposition~\ref{prop:cover-case} we assume
\eqref{eq:cover-range} throughout
Sections~\ref{sec:directions}--\ref{sec:incidence-jets}.
We first show that the tangent maps are birational. In sectional
genus zero the complete Frobenius linear series places \(C\) on a
surface of minimal degree. For a scroll, a totally ramified fiber
of the ruling on \(C\) gives the nongap needed to apply
Corollary~\ref{cor:nongap-projection} in Subsection~\ref{sec:zero}.
In the Veronese case
and in positive sectional genus, we study the local expansions of
\(S_y\) in Sections~\ref{sec:finite-jets} and~\ref{sec:test}.
Their regularity yields a finite morphism \(\PP^2\to S\), which we
restrict to a Hermitian curve in Section~\ref{sec:incidence-jets}.

\subsection{A rational inverse to the tangent map}

For a line of the pencil represented by \(B=x\wedge w\),
choose \(w'\in U_x\) with \(B\wedge w'=A_x\). Write
\[
 \mathcal R\bigl(B\wedge(v+zw')\bigr)
 =\mathcal R(B\wedge v+zA_x)=\sum_{i=0}^s z^i\mathcal R_i(B,v).
\]
The degree in \(z\) counts, with multiplicity, the factors
\(y(v)+z y(w')\) with \(y|_{U_x}\ne0\). To recover \(y\) from
a general line, we show that this degree is one. We first prove
that the terms of degree at least two vanish for the tangent line
to \(C\) and then extend these identities to the whole pencil.

Each coefficient of \(\mathcal R_i(x\wedge w,v)\) in \(v\)
has multidegree \((s-i,i,s-i)\) in \(x,A_x,w\). Hence for
all \(i\ge1\) it suffices to verify the height conditions of
Lemma~\ref{lem:tangent-extension} with \(a=s-1\) and \(b+c=s\).
When \(q<s^3\), we need the following estimates in both cases
of \eqref{eq:surface-range}.

\begin{lemma}\label{lem:adjoint-height}
Suppose \(q<s^3\). Then
\begin{equation}\label{eq:heights}
 \frac{2q}{s^2}>s+\sqrt{s+1},\qquad
 \frac{\ell}{N}>s-1+\frac{s^2}{2}\left(1+\frac1{\sqrt{s+1}}\right).
\end{equation}
In case~\textup{(a)} of \eqref{eq:surface-range} we also have
\(t=q^{1/3}>s-\tfrac12\).
\end{lemma}
\begin{proof}
In case~\textup{(b)}, \(2q/s^2\ge s+\sqrt s+2>s+\sqrt{s+1}\).
By \eqref{eq:tangent-range},
\[
 \frac\ell N\ge\frac qs\ge s+\frac{s^2}2\left(1+\frac1{\sqrt s}\right),
\]
which gives the second bound.

In case~\textup{(a)}, the divisor \(L=K_X+3H\) is nef and
\(L\cdot H\le s^2/2\) by \eqref{eq:cover-range} and
Lemma~\ref{lem:gap-chow}\textup{(iii)}. Applying \eqref{eq:height-square}
with \((\nu,A)=(3,s^2/2)\) and using \eqref{eq:threshold-height}
and \(2N>s^3\), we get
\[
 t^2(s-t)\le 1-s+\frac{s^2}2+\frac{s^4}{16N}
            <1+\frac{s^2}2-\frac{7s}8<\frac12(s-\tfrac12)^2 .
\]
Since \(u^2(s-u)\) decreases for \(u>2s/3\) and \(t>2s/3\),
we obtain \(t>s-\tfrac12\). Thus \(2q/s^2>2s-3\ge s+\sqrt{s+1}\).
For the second bound use \(\ell/N\ge t^2\) and
\[
 \frac{2((s-\tfrac12)^2-s+1)}{s^2}-1
       =1-\frac4s+\frac5{2s^2}>\frac1{\sqrt{s+1}} .
\]
The middle expression increases for \(s\ge6\), and the inequality
holds at \(s=6\).
\end{proof}

We now verify the two height conditions and bound the height of
\(R_x\) to single out the factor \(\rho(x)(v)\) in
\eqref{eq:chow-residual}.

\begin{lemma}\label{lem:direction-heights}
For the tangent plane we have
\begin{equation}\label{eq:pencil-heights}
 (s-1)N+s h_C(A_x)<\ell,\qquad (s-1)s+s h_H(A_x)<q .
\end{equation}
The residual form satisfies \(h_C(R_x)+h_C(A_x)<\ell\).
\end{lemma}
\begin{proof}
Suppose first that \(q\ge s^3\). By \eqref{eq:integral-heights}
and \eqref{eq:tangent-range},
\[
 s-1+s\frac{h_C(A_x)}N\le s^2-1<\frac qs\le\frac\ell N,\qquad
 (s-1)s+s h_H(A_x)\le s^3-s<q .
\]
Also \(h_C(R_x)\le(s-1)^2N\) by \eqref{eq:heightlow}, so
\[
 h_C(R_x)+h_C(A_x)\le s(s-1)N<\ell .
\]

Suppose \(q<s^3\). By \eqref{eq:cover-range} and
Lemma~\ref{lem:gap-chow}\textup{(iii)}, \(L=K_X+3H\) is nef and
\(h_H(A_x)\le L\cdot H\le s^2/2\). Since \(s\ge6\),
\eqref{eq:heights} gives
\[
 (s-1)s+s h_H(A_x)\le s(s-1)+s^3/2
 <\frac{s^2}2\bigl(s+\sqrt{s+1}\bigr)<q .
\]
To bound \(L\cdot C\), first bound \(\epsilon\). In
\eqref{eq:height-square} take \((\nu,A)=(3,s^2/2)\) and retain
the term \(1-s\). Using \eqref{eq:heights} again gives
\[
 (s+\sqrt{s+1})\epsilon^2\le\frac{2N}{s^2}\epsilon^2
       \le 1-\frac{2(s-1)}{s^2}+\epsilon
       <\frac{s}{s+1}+\epsilon .
\]
If \(\epsilon\ge1/\sqrt{s+1}\), the two terms on the left are
at least \(s/(s+1)\) and \(\epsilon\), respectively.
Thus \(\epsilon<1/\sqrt{s+1}\), and Lemmas~\ref{lem:gap-chow}\textup{(iii)}
and~\ref{lem:index-comparison} give
\[
 h_C(A_x)\le L\cdot C\le(1+\epsilon)\frac{Ns}2
                   <\frac{Ns}2\left(1+\frac1{\sqrt{s+1}}\right).
\]
The second bound in \eqref{eq:heights} now gives
\((s-1)N+sL\cdot C<\ell\). Finally, \eqref{eq:height-square}
with \(\nu=3\) and \(h_C(A_x)\le(s-1)N\) yield
\[
 h_C(R_x)+h_C(A_x)\le s L\cdot C-N^2\epsilon^2<\ell .\qedhere
\]
\end{proof}

\begin{lemma}\label{lem:chow-pencil}
For general \(x\) on \(C\) or \(S\) and every \(B\) representing
a line of the pencil, \(\mathcal R_i(B,v)=0\) for \(i\ge2\).
\end{lemma}

\begin{proof}
At the generic point \(x\) of \(C\), Lemmas~\ref{lem:form-heights}\textup{(ii)}
and~\ref{lem:direction-heights} give, for every linear factor \(y(v)\)
of \(R_x(v)\),
\[
 h_C(y)+h_C(A_x)
     \le h_C(R_x)+h_C(A_x)<\ell .
\]
Thus every factor vanishes on \(U_x\) by Lemma~\ref{lem:chow-height}.
For \(B_x\wedge w'=A_x\) we obtain \(R_x(v+zw')=R_x(v)\),
so \eqref{eq:chow-residual} gives
\begin{equation}\label{eq:chow-linear}
 \mathcal R(B_x\wedge v+zA_x)=
                \bigl(\rho(x)(v)+z\rho(x)(w')\bigr)R_x(v).
\end{equation}

For \(i\ge1\), the multidegrees computed above and
\eqref{eq:pencil-heights} allow us to apply
Lemma~\ref{lem:tangent-extension} to each coefficient in \(v\).
We obtain
\begin{equation}\label{eq:chow-extend}
 \mathcal R_i(B_x,v)\equiv0\ \text{on }C
 \quad\Longrightarrow\quad
 \mathcal R_i(B,v)\equiv0\ \text{for all lines of the pencil}
\end{equation}
at general \(x\) on \(C\) or \(S\). For \(i\ge2\) the premise
holds by \eqref{eq:chow-linear}.
\end{proof}

\begin{proposition}\label{prop:integral}
The tangent map \(\sigma_x\) is birational both for general
\(x\in S\) and for general \(x\in C\). In the latter case
\[
 \rho(x)|_{U_x}\ne0,\qquad \sigma_x(\rho(x))=\TT_xC .
\]
The same assertions hold with \(Y,C',\varphi\) in place of \(S,C,\rho\).
In particular, the normalizations of the generic fibers of \(I\to S\)
and \(I\to Y\) are \(\PP^1_{K(S)}\) and \(\PP^1_{K(Y)}\), respectively.
\end{proposition}

\begin{proof}
The restrictions of \(y\in Y_x\) span \((U_x/Kx)^*\), since
\(Y_x\) spans \(x^\perp\). Thus \(\sigma_x\) is nonconstant.
For general \(y\in Y_x\), let \(B=x\wedge w\) represent
\(\sigma_x(y)\) and choose \(w'\) with \(B\wedge w'=A_x\).
Then \(y(x)=y(w)=0\) and \(y(w')\ne0\).
By \eqref{eq:chow-product} and Lemma~\ref{lem:chow-pencil},
\[
 y(v)+z y(w')\mid\mathcal R_0(B,v)+z\mathcal R_1(B,v).
\]
Substitute \(z=-y(v)/y(w')\). Since \(\mathcal R_0(B,v)\ne0\),
we obtain \(\mathcal R_1(B,v)\ne0\) and
\begin{equation}\label{eq:chow-inverse}
           \frac{y(v)}{y(w')}=
                  \frac{\mathcal R_0(B,v)}{\mathcal R_1(B,v)} .
\end{equation}
Evaluating \eqref{eq:chow-inverse} on a general basis of \(V\)
recovers the homogeneous coordinates of \(y\) in the dual basis
as rational functions of \(B\), giving the inverse of \(\sigma_x\).

If \(\mathcal R_1(B_x,v)\) vanished for general \(x\in C\),
\eqref{eq:chow-extend} with \(i=1\) would force it to vanish
on the entire pencil. Thus for \(B_x\wedge w'=A_x\),
\[
             0\ne\mathcal R_1(B_x,v)=\rho(x)(w')R_x(v)
\]
by \eqref{eq:chow-linear}. Thus \(\rho(x)|_{U_x}\ne0\), and
\(\sigma_x(\rho(x))=\TT_xC\) by \eqref{eq:KT}. Twisting by \(q\)
gives the assertions for \(Y\). The two birational maps to the
respective pencils identify the normalizations of the generic fibers.
\end{proof}

\subsection{The tangent lift and the sectional genus}\label{sec:tangent-lift}

We next bound the sectional genus using the tangent directions
to the curves \(S_y\) as \(y\) varies. By the adjunction formula, the
intersection numbers needed below are
\begin{equation}\label{eq:sectional-data}
  e=-K_X\cdot H=s-2\pi+2,\qquad
  d=(K_X+3H)\cdot H=3s-e.
\end{equation}
For general \(y\in Y\) let \(J\) be the normalization of the strict
transform of \(S_y\) on \(X\). Write \(f\colon J\to X\) for the
composite of the normalization map and the inclusion of the strict
transform in \(X\).

For a smooth surface \(Z\), write \(p_Z\colon\PP(T_Z)\to Z\)
for the projectivized tangent bundle, whose fibers parametrize
lines in the tangent spaces.
The \emph{tangent lift} of \(f\) is the morphism
\(\widehat f\colon J\to\PP(T_X)\) given wherever \(df_t\ne0\) by
\[
             \widehat f(t)=(f(t),df_t(T_tJ)).
\]
Since \(f\) is birational onto its image, \(df\) is generically
nonzero. Properness gives a unique extension to all of \(J\).

\begin{lemma}\label{lem:tangent-family}
For general \(y\in Y\) we have \(J\simeq\PP^1\), \(f_*J\sim H\),
and \(f(J)\) meets \(C\) transversely in \(N\) points.
Over a smooth open subset \(Y^\circ\subset Y\), the maps \(f\)
and \(\widehat f\) fit into a commutative diagram
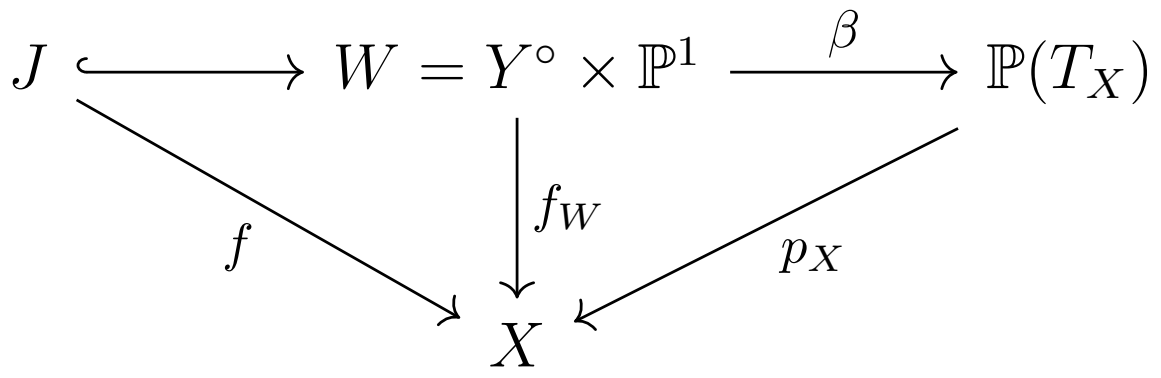
\begin{equation}\label{eq:tangent-family}
 \begin{tikzcd}[column sep=large,row sep=large]
 J \arrow[r,hook]\arrow[dr,"f"']&
 W=Y^\circ\times\PP^1\arrow[r,"\beta"]\arrow[d,"f_W"]&
 \PP(T_X)\arrow[dl,"p_X"]\\
 & X &
 \end{tikzcd}
\end{equation}
in which \(\beta|_J=\widehat f\). The tangent maps at the points
of \(Y^\circ\) identify \(W\) with \(\PP(T_{Y^\circ})\), and
\(\beta\) is birational.
\end{lemma}
\begin{proof}
Proposition~\ref{prop:integral} gives \(J\simeq\PP^1\). For general
\(y\in Y\), the section \(S_y\) avoids the images of the contracted
curves, so \(f_*J\sim H\). The strict transform may be singular,
and its arithmetic genus \(p_a(f_*J)=\pi\) need not vanish.
For the incidence divisor \(D\subset C\times Y\),
Lemma~\ref{lem:incidence-integral} gives
\([K(D):K(Y)]=N=q+1\), prime to \(p\). Hence \(D\to Y\) is
generically \'etale. For general \(y\), \(S_y\) therefore meets
\(C\) in \(N\) distinct points, all in the smooth locus of \(S\).

Over \(K(Y)\) the tangent map at \(y\) identifies the normalization
of \(S_y\) with \(\PP(T_yY)\) by Proposition~\ref{prop:integral}.
By properness \(f\) and \(\widehat f\) extend over this entire
projective line. Spreading out over a smooth open subset
\(Y^\circ\subset Y\) where \(T_Y\) is trivial gives
\eqref{eq:tangent-family} with \(W\simeq\PP(T_{Y^\circ})\).
At a general point of \(I\) the two tangent maps give
\[
 (y,\TT_yY_x)\ \longleftarrow\ (x,y)\
                 \longrightarrow\ (x,\TT_xS_y),
\]
where the lines are viewed as tangent directions.
Both maps are birational by Proposition~\ref{prop:integral}.
Composing the inverse of the first with the second gives \(\beta\).
\end{proof}

We call \(\beta\) the tangent lift of \(f_W\) along the fibers of
\(W\to Y^\circ\).

\phantomsection\label{nt:jacobian}%
On a general fiber \(J\) of \(W\to Y^\circ\), let \(D_J\) be the
zero divisor of \(df\) and put \(r=\deg D_J\). In local coordinates
\(u,w\) on \(X\), its multiplicity at \(P\in J\) is
\[
 v_P(D_J)=\min\{v_P(d(u\circ f)),v_P(d(w\circ f))\}.
\]
Take local coordinates \(a,b\) on \(Y^\circ\). Write \(\tau,t\)
for the slopes in the two tangent planes, so that \(dw-\tau\,du\)
and \(db-t\,da\) annihilate the respective tangent directions.

\begin{lemma}\label{lem:tangent-jacobian}
On these charts we have
\begin{equation}\label{eq:contact-factor}
           \beta^*(dw-\tau\,du)=A(db-t\,da)
\end{equation}
for a regular function \(A\). Its local zero divisors define
an effective divisor \(E\) on \(W\). The zero divisor of the
Jacobian determinant of \(\beta\), which we denote by
\(R=\operatorname{div}(\det d\beta)\), equals \(2E\), and
\begin{equation}\label{eq:jac-family}
             R\cdot J=2E\cdot J=2(e-3-r).
\end{equation}
In particular \(2\pi\le s-1-r\).
\end{lemma}
\begin{proof}
At a general point \((x,y)\in I\) the forms \(y\cdot dx\) on
\(S\) and \(x\cdot dy\) on \(Y\) have kernels \(T_xS_y\) and
\(T_yY_x\), respectively. On \(I\) they satisfy
\(y\cdot dx=-x\cdot dy\) by differentiation of \(y(x)=0\).
Thus the two forms in \eqref{eq:contact-factor} are proportional.
Evaluating on \(\partial_b\) gives
\(A=\beta^*(dw-\tau\,du)(\partial_b)\), so \(A\) is regular.
The forms change by units on overlaps, hence the local zero
divisors of \(A\) agree. For either form \(\omega\), the three-form
\(\omega\wedge d\omega\) is a local volume form. Hence
\[
 (A\omega)\wedge d(A\omega)=A^2\omega\wedge d\omega
 \qquad\Longrightarrow\qquad R=2E,
\]
also in characteristic two.

Fix a nonzero rational two-form \(\eta\) on \(X\). On a general
fiber \(J\) consider the differential
\[
 \xi(v)=\eta\bigl(df(v),df_W(\partial_b)\bigr),\qquad v\in T_J ,
\]
where we lift \(\partial_b\) using the product structure of \(W\).
Locally write \(\eta=h\,du\wedge dw\), choosing \(u,w\) so that
\(\tau\) is finite. Then \(d(u\circ f)\) has local zero divisor
\(D_J\). At finite \(t\), \eqref{eq:contact-factor} gives
\(\xi=(h\circ f)A\,d(u\circ f)\). At infinity the form
\(da-t^{-1}db\) takes the value \(-t^{-1}\) on \(\partial_b\),
giving one additional zero. Thus
\[
 \operatorname{div}(\xi)=f^*\operatorname{div}(\eta)+D_J+E|_J+[\infty].
\]
Taking degrees on \(J\simeq\PP^1\) gives
\(-2=-e+r+E\cdot J+1\) by \eqref{eq:sectional-data} and
\cite[Corollary~1.5.16]{Stichtenoth}, proving \eqref{eq:jac-family}.
Since \(E\) is effective, \(e\ge3+r\), or \(2\pi\le s-1-r\).
\end{proof}

\begin{corollary}\label{cor:rational-surface}
The surface \(X\) is rational over \(K\).
\end{corollary}
\begin{proof}
For general \(x_0\in S\), the normalization \(B\) of \(Y_{x_0}\)
is \(\PP^1\) by Proposition~\ref{prop:integral}. Let \(z\) be a rational
parameter on \(B\) and consider the induced map
\(B\times\PP^1_t\dashrightarrow X\) given by \(f_W\).
Since the sections \(Y_{x_0}\) sweep out \(Y\) and \(\beta\) is
birational, \(A\ne0\) at a general point of this product.
On the chart where \(\tau\) is finite, \(w_t=\tau u_t\), so
\(u_t\ne0\) since \(f\) is birational onto its image.
The normalization map is generically an immersion, so \(a_z,b_z\)
do not both vanish. By \eqref{eq:contact-factor},
\[
 \det\frac{\partial(u,w)}{\partial(t,z)}
      =u_t A(b_z-t a_z)\ne0 .
\]
Thus \(K(z,t)/K(X)\) is finite and separable, and \(X\) is
rational by \cite[Theorem~9.2]{Liedtke}.
\end{proof}

\begin{corollary}\label{cor:adjoint-positive}
If \(\pi\ge1\), then \(K_X+H\) is nef and no line on \(S\)
passes through its geometric generic point.
\end{corollary}
\begin{proof}
Corollary~\ref{cor:rational-surface} and the Serre duality theorem give
\(H^1(X,K_X)=0\).
For a general integral member \(B\in |H|\), the adjunction exact sequence gives
\[
 H^0(X,K_X+H)\twoheadrightarrow H^0(B,\omega_B),
 \qquad h^0(B,\omega_B)=\pi .
\]
Thus \(K_X+H\) is effective and hence nef by
Lemma~\ref{lem:gap-chow}\textup{(ii)}. A line through the
geometric generic point would give a covering family of lines.
The strict transform \(F\) of a general member maps isomorphically
to the line and moves, so \(F^2\ge0\). This contradicts
\((K_X+H)\cdot F=-1-F^2\).
\end{proof}

\subsection{Sectional genus zero}\label{sec:zero}

A nondegenerate integral surface in \(\PP^{s+1}\) has degree at
least \(s\). For \(s\ge3\), the surfaces attaining this bound
over \(K\) are the rational normal scrolls, including cones, and
the Veronese surface in \(\PP^5\) for \(s=4\) \cite{EH1987}.
We show that when \(\pi=0\) the complete Frobenius linear series
\(\mathcal D=|(q+1)P_0|\), with \(P_0\in C(k)\), embeds \(C\)
on a surface of minimal degree.

\begin{lemma}\label{lem:minimal-degree}
If \(\pi=0\), then \(g>q\) and \(\dim\mathcal D=s+1\).
The embedding of \(C\) defined by the Frobenius linear series
has image on a surface \(S_0\subset\PP^{s+1}\) of minimal degree
\(s\) defined over \(k\).
\end{lemma}
\begin{proof}
A general member \(B\in|H|\) is integral of arithmetic genus zero.
Thus \(B\simeq\PP^1\) and \(\deg\mathcal O_B(H)=H^2=s\).
Since \(X\) is rational by Corollary~\ref{cor:rational-surface},
\(H^1(X,\mathcal O_X)=0\). Restriction gives
\[
 0\longrightarrow K\longrightarrow H^0(X,H)
   \longrightarrow H^0(\PP^1,\mathcal O_{\PP^1}(s))\longrightarrow0 .
\]
Also \(H\) is nef and \(H\cdot(H-C)=s-N<0\), so
\(H^0(X,H-C)=0\). Restricting to \(C\) now gives
\[
 s+2=h^0(X,H)\le h^0(C,\mathcal O_C(1))=1+\dim\mathcal D.
\]
Here \(q\ge3s^2\), since \(q\ge s^3\) for \(3\le s\le5\)
and \(q>s^3/2\) otherwise. By \eqref{eq:tangent-range},
\[
          2g=\ell-2q\ge\frac{q(q+1-2s)}s>\frac{q^2}{s+1}.
\]
In particular \(g>q\). The Castelnuovo bound
\(2g\le q^2/(\dim\mathcal D-1)\) \cite[Corollary~10.25]{HKT2008}
forces \(\dim\mathcal D=s+1\).

Consequently the complete linear system \(|H|\) on \(X\) restricts
to the complete linear series \(\mathcal D\) on \(C\).
A subsystem already maps \(X\) birationally
onto \(S\), so \(|H|\) maps \(X\) birationally onto a nondegenerate
surface \(S_0\subset\PP^{s+1}\) of degree \(H^2=s\).
Since \(N>s^2\), Lemma~\ref{lem:surface-projection}\textup{(ii)}
shows that \(S_0\) is the unique integral surface of degree \(s\)
through the image of \(C\). Every Galois conjugate of \(S_0\)
over \(k\) contains this image,
so \(S_0\) is defined over \(k\).
\end{proof}

Suppose that \(S_0\) is a scroll and let \(a\) be the degree
of the cover \(\psi\colon C\to\PP^1\) induced by its ruling.
Following Tafazolian
\cite[Lemma~4.3 and Propositions~4.4 and~5.2]{T2026}, we show
that some fiber is \(aP\) with \(P\in C(k)\) and that
\(sa\le q+1\). Corollary~\ref{cor:nongap-projection} then applies.
For another identification of the quotient when \(sa=q\), see
\cite[Proposition~7.8]{T2026}.

\begin{lemma}\label{lem:collinear-fiber}
In the embedding defined by the complete series \(\mathcal D\),
let \(D\) be an effective divisor on \(C\) defined over \(k\).
Suppose every hyperplane through a line \(L\) cuts out a divisor
containing \(D\). If \(\deg D>2\), then \(D\) is a sum of distinct
\(k\)-rational points or
\(D=(\deg D)P\) for some \(P\in C(k)\).
\end{lemma}
\begin{proof}
The support of \(D\) lies on \(L\). If it contains a nonrational
point \(P\), it also contains \(\Phi(P)\ne P\).
By \eqref{eq:fundamental} a hyperplane cuts out \(qP+\Phi(P)\).
It contains \(L\), the line through these two points, so
\[
            P+\Phi(P)\le D\le qP+\Phi(P).
\]
Frobenius invariance forces \(D=P+\Phi(P)\), a contradiction.
Thus all points of \(D\) are rational. If \(D\ge2P\), every
hyperplane through \(L\) contains \(\TT_PC\), so \(L=\TT_PC\).
The hyperplane cutting out \((q+1)P\) contains \(L\), giving
\(D\le(q+1)P\).
\end{proof}

\begin{lemma}\label{lem:scroll-ruling}
Suppose \(\pi=0\) and \(S_0\) is a rational normal scroll over
\(K\), possibly a cone. Its ruling induces a separable cover
\(\psi\colon C\to\PP^1\) of degree \(a\) over \(k\) with a fiber
\(aP\) for some \(P\in C(k)\). There is a Galois cover
\(\HH_q\to C\) of degree \(s\).
\end{lemma}
\begin{proof}
Since \(s\ge3\), the ruling is unique and descends to \(k\).
Its base is a form of \(\PP^1\) over a finite field, hence
isomorphic to \(\PP^1_k\). The ruling gives a nonconstant rational
function on \(C\), hence a morphism \(\psi\colon C\to\PP^1_k\)
even at the vertex of a cone.

Write \(L_t\) for the ruling line over \(t\). For \(Q\in\PP^1(k)\),
choose defining linear forms for \(L_t\) regular near \(Q\) and
still independent at \(Q\). At each \(P\) above \(Q\), evaluate
them on local homogeneous coordinates of \(C\). They vanish
identically for \(t=\psi\), so their specializations at \(Q\)
vanish to order at least \(e(P\mid Q)\). Hence every hyperplane
through \(L_Q\) cuts out a divisor containing \(\psi^*Q\).

By Theorem~\ref{th:gonality}, \(2g\le q(a-1)\), so \(a>2\)
since \(g>q\) by Lemma~\ref{lem:minimal-degree}.
By Lemma~\ref{lem:collinear-fiber}, each \(Q\in\PP^1(k)\)
either splits completely in \(k(C)/k(\psi)\) or satisfies
\(\psi^*Q=aP\) for some \(P\in C(k)\). Since
\(\#C(k)=q^2+1+2qg>q^2+1\), at least one \(Q\) splits completely.
Thus \(\psi\) is separable.

Let \(n\) count the totally ramified rational places of \(k(\psi)\).
Counting the two types of fibers and applying the Hurwitz genus
formula \cite[Theorem~3.4.13 and Corollary~3.5.6]{Stichtenoth} give
\[
 \#C(k)=n+a(q^2+1-n),\qquad 2g-2\ge -2a+n(a-1).
\]
Using \(2g\le q(a-1)\) for the lower bound on \(n\), we obtain
\[
 1\le n=q^2+1-\frac{2qg}{a-1}\le 2+\frac{2g}{a-1}.
\]
The last inequality gives \((q^2-1)(a-1)\le 2g(q+1)\).
Combining this with the Castelnuovo bound
\cite[Corollary~10.25]{HKT2008} for \(\dim\mathcal D=s+1\) gives
\[
 (q-1)(a-1)\le 2g\le\frac{(2q-s)^2}{4s},
 \qquad sa\le q+1+\frac{(s-2)^2}{4(q-1)}<q+2,
\]
since \(q\ge3s^2\). Thus \(sa\le q+1\). As \(n\ge1\), some fiber
is \(aP\) with \(P\in C(k)\), so \(a\) is a nongap at \(P\).
Since \(a(\dim\mathcal D-1)=as\le q+1\),
Corollary~\ref{cor:nongap-projection} gives the required Galois cover.
\end{proof}

\begin{lemma}\label{lem:genuszero}
Suppose \(\pi=0\) and \(S_0\) is not a rational normal scroll
over \(K\). Then \(S_0\) is a Veronese surface over \(K\),
\(s=4\), \(p\ne2\), \(r=0\), and no line on \(S\) passes through
its geometric generic point.
\end{lemma}
\begin{proof}
By Lemma~\ref{lem:minimal-degree} and the classification recalled
above, \(S_0\) is a Veronese surface and \(s=4\). Thus \(H\) is
the pullback of a conic under \(X\to S_0\simeq\PP^2\) over \(K\),
so \(H\cdot C=q+1\) is even. The subsystem defining \(X\to S\)
has the same hyperplane
pullback \(H\). A line through the geometric generic point of \(S\)
would have strict transform of \(H\)-degree one, contradicting
the divisibility of \(H\) by two.
Finally, the integral curve \(f_*J\sim H\) has arithmetic genus zero,
hence is smooth. Thus \(df\) is nowhere zero and \(r=0\).
\end{proof}


\section{Possible poles of the expansion coefficients}\label{sec:finite-jets}

To complete the proof of Proposition~\ref{prop:cover-case} we assume
through Section~\ref{sec:incidence-jets} that either \(\pi>0\) or
\(\pi=0\) and \(S_0\) is a Veronese surface.
In both cases no line on \(S\) passes through its geometric generic
point by Corollary~\ref{cor:adjoint-positive} or Lemma~\ref{lem:genuszero}.

Let \((x,y)\) be the generic point of \(I\). For fixed \(x\)
the tangent map \(y\mapsto\TT_x S_y\) is birational by
Proposition~\ref{prop:integral}. We study how the expansion
of \(S_y\) at \(x\) varies with this tangent direction.

Choose general affine coordinates \(u,w\) in the ambient space.
They give \'etale coordinates on an open subset of \(S\) meeting
\(C\). Over \(K(I)\), the point \(x\) is a smooth rational point
of \(S_y\). For variable \(P\in S_y\)
the functions \(\Delta u=u(P)-u(x)\) and \(\Delta w=w(P)-w(x)\)
are both local parameters at \(x\). The slope \(\tau=dw/du\)
of \(\TT_xS_y\) and its reciprocal
\(\tau^*=1/\tau\) are coordinates on the two affine charts of
\(\PP(T_xS)\). In the completed local ring of \(S_y\) at \(x\)
we have
\begin{equation}\label{eq:graphseries}
 \Delta w=\tau\Delta u+\sum_{j\ge2}c_j(\tau)(\Delta u)^j,\qquad
 \Delta u=\tau^*\Delta w+\sum_{j\ge2}c_j^*(\tau^*)(\Delta w)^j .
\end{equation}
By the two tangent maps, \(K(I)=K(S)(\tau)=K(S)(\tau^*)\)
is also a rational function field in one variable over \(K(Y)\).
Regularity of the order-\(j\) coefficients on their respective
charts means precisely
\[
             c_j\in K(S)[\tau],\qquad c_j^*\in K(S)[\tau^*].
\]

In Section~\ref{sec:incidence-jets} we construct a map regular
at the origin sending the lines \(z'=\tau z\) to the sections
\(S_y\). On such a line a homogeneous term of degree \(i\) has
the form \(z^i f_i(\tau)\) with \(\deg f_i\le i\). The identity
\(f_i(\tau)=\tau^i g_i(1/\tau)\) on the overlap forces this bound
when both \(f_i\) and \(g_i\) are polynomials
(Lemma~\ref{lem:origin-series}).

Suppose a pole occurs. We bound the degree of the pole divisor
at the first such order \(j\), then show that \(2j\le s\).
Together these bounds exclude poles in the Veronese case.
For \(\pi>0\) we shall also specialize \(x\) to \(C\)
in Section~\ref{sec:test}.

\subsection{A rational parameter on the normalization}\label{sec:section-coordinate}

Let \(\eta_x\) be the birational inverse of the tangent map
\(\sigma_x\) in \eqref{eq:integral-slope}. We write
\(\eta_x(\tau)\) for its value at the line of slope \(\tau\).
Choose vector representatives of \(x=x(u,w)\) and
\(y=\eta_x(\tau)\), setting one nonzero coordinate of each equal
to \(1\). Subscripts denote partial derivatives with respect to
\(u,w,\tau\) over \(K\).
Write \(h=\Delta u\), \(c_1=\tau\), and use
\eqref{eq:graphseries} to parametrize \(S_y\) at \(x\) by
\[
 x(h)=x(u+h,w(h)),\qquad w(h)=w+\sum_{i\ge1}c_i h^i .
\]

A \emph{rational parameter} on the normalization of \(S_y\) is a
generator of its function field over the ground field. Any two
rational parameters differ by a fractional linear transformation,
a fact we use in Subsection~\ref{sec:pole-reduction}.
We need a rational parameter that is also a local parameter at \(x\).
At a finite slope where the first pole occurs at order \(j\), its
expansion in \(h\) must be regular in the slope through order \(j-1\).

\begin{lemma}\label{lem:section-coordinate}
Over \(K(I)\), the function
\begin{equation}\label{eq:projective-coordinate}
             T(P)=\frac{P\cdot y_\tau}{P\cdot y_w}
                      \qquad(P\in S_y)
\end{equation}
is a rational parameter on the normalization of \(S_y\).
It satisfies
\begin{equation}\label{eq:pencil-change}
        T(x(h))=\frac{\partial_\tau w(h)}{\partial_w w(h)}
                    =h+O(h^2).
\end{equation}
\end{lemma}
\begin{proof}
Since \(\eta_x\) is birational, \(y,y_\tau\) are linearly
independent. Differentiating \(x\cdot y=0\) gives
\[
 x\cdot y_\tau=0,\qquad x\cdot y_w=-x_w\cdot y\ne0,
\]
since the vertical direction \(x_w\) is not tangent to \(S_y\).
Thus \(y,y_\tau,y_w\) span the vector space underlying
\(\TT_yY\). In the dual coordinates corresponding to
\(y_\tau,y_w\) modulo \(K(I)y\), the tangent map at \(y\) is
\[
           \sigma_y(P)=[P\cdot y_\tau:P\cdot y_w]
                       =[T(P):1].
\]
Proposition~\ref{prop:integral} gives its birationality, so
\(T\) is a rational parameter on the normalization of \(S_y\).
Differentiating \(x(h)\cdot y=0\) with \(h\) fixed gives
\[
 x(h)\cdot y_i=-\bigl(x_w(u+h,w(h))\cdot y\bigr)\partial_i w(h)
                          \qquad(i=\tau,w).
\]
The common factor is a unit at \(h=0\). Taking the ratio and
using \(\partial_\tau w(h)=h+O(h^2)\) and
\(\partial_w w(h)=1+O(h^2)\) gives \eqref{eq:pencil-change}.
\end{proof}

\subsection{The pole divisor}

At the first order at which a pole occurs, its multiplicity in
each tangent direction is independent of the coordinates.

\begin{lemma}\label{lem:pole-coordinate-change}
Suppose \(j\ge2\) and all coefficients of order less than \(j\)
in \eqref{eq:graphseries} are regular in their respective charts.
For a change of \'etale coordinates \((u,w)\mapsto(u',w')\), set
\[
  a=u'_u+\tau u'_w,\qquad
  \tau'=\frac{w'_u+\tau w'_w}a .
\]
On \(a\ne0\) the coefficient of order \(j\) transforms by
\begin{equation}\label{eq:jet-change}
    c'_j=\frac{u'_u w'_w-u'_w w'_u}{a^{j+1}}\,c_j+G_j,
\end{equation}
where \(G_j\) is regular. In particular, the pole divisors of
\(c_j\) and \(c_j^*\) on their respective affine charts agree on
the overlap and define an effective divisor \(B_j\) on
\(\PP(T_xS)\), independent of the coordinates.
\end{lemma}
\begin{proof}
We have \(\Delta u'=ah+O(h^2)\) and
\[
  \Delta w'-\tau'\Delta u'=\sum_{k\ge2} c_k'(\Delta u')^k .
\]
Comparing coefficients of \(h^i\) for \(2\le i\le j\) gives
\[
  a^i c_i'=(w'_w-\tau' u'_w)c_i+F_i,\qquad
  w'_w-\tau' u'_w=\frac{u'_u w'_w-u'_w w'_u}{a}.
\]
Here \(F_i\) involves only the coordinate change and coefficients
of orders less than \(i\) in the two systems. On \(a\ne0\),
induction gives regularity of \(c_i'\) for \(i<j\), then
\eqref{eq:jet-change} with \(G_j=F_j/a^j\) regular.
The Jacobian determinant is a unit since both coordinate systems
are \'etale. Thus the pole orders agree, in particular for
\((u',w')=(w,u)\) on the overlap \(\tau\ne0\).
\end{proof}

For the rest of this section suppose that \(j\) is the least
index for which \(c_j\) or \(c_j^*\) has a pole on its chart.
Thus \(B_j\ne0\).

Taking the Frobenius twist of \eqref{eq:tangent-family} by \(q\) and using
\(S^{(q^2)}=S\) gives
\[
 S^\circ\times\PP^1_\tau
       \xrightarrow{\ \beta'\ }\PP(T_{X^{(q)}})
       \longrightarrow X^{(q)} .
\]
Here \(S^\circ\) is a smooth open subset of \(S\), and the composite
\(f'\) lifts \(y=\eta_x(\tau)\) to the resolution of \(Y\).
Let \(D'\) be the divisorial part of the zero scheme of the
differential of \(f'\) along the fibers. Let \(E'\) be the zero
divisor of the local factor \(A'\) in the twist of
\eqref{eq:contact-factor},
\[
          (\beta')^*(da_1-t\,da_0)=A'(dw-\tau\,du).
\]
Here the local coordinates \(a_0,a_1\) on \(X^{(q)}\) are chosen
so that the slope \(t\) is finite. Recall that \(e=s-2\pi+2\)
and \(r=\deg D_J\). On the generic fiber \(J'=\PP(T_xS)\),
the definition of \(D_J\) and \eqref{eq:jac-family} give
\[
  D'\cdot J'=r,\qquad E'\cdot J'=e-3-r .
\]

\begin{lemma}\label{prop:bounds-pole}
The degree \(b=\deg B_j\) satisfies
\[
 1\le b\le
 \begin{cases}
 r & \text{if } p\nmid j,\\
 e-3-r & \text{if } p\mid j.
 \end{cases}
\]
In particular, \(b\le e-3\), and \(b\le s-3\) if \(\pi>0\).
\end{lemma}
\begin{proof}
As \(x(h)\) moves along \(S_y\), the slope becomes
\(\dot w(h)=dw(h)/dh\) but the point \(y\) stays fixed.
Thus the lift \(f'\) satisfies
\begin{equation}\label{eq:fixed-branch}
  f'(u+h,w(h),\dot w(h))=f'(u,w,\tau).
\end{equation}
At a finite slope expand both coordinates \(a_k\circ f'\) in
\eqref{eq:fixed-branch}. The first possible contributions of
\(c_j\) come from \(c_jh^j\) in \(w(h)\) and \(jc_jh^{j-1}\)
in \(\dot w(h)\). If \(p\mid j\), the latter vanishes and we
must retain \((j+1)c_{j+1}h^j\) in \(\dot w(h)\).
In each row below, all terms other than those displayed involve
only lower coefficients \(c_i\), \(i<j\). Hence the displayed
vector is regular.
\begin{equation}\label{eq:jet-pole-bounds}
 \begin{array}{cclc}
 \toprule
 \text{Case}&\text{Coefficient}&\text{Terms with }i\ge j&\text{Pole bound}\\
 \midrule
 p\nmid j & [h^{j-1}] & j c_j\,\partial_\tau f' & B_j\le D'|_{J'}\\
 p\mid j  & [h^j] & c_j\,\partial_w f'
                      +(j+1)c_{j+1}\,\partial_\tau f' & B_j\le E'|_{J'}\\
 \bottomrule
 \end{array}
\end{equation}
Let \(P\) be a finite pole of \(c_j\). In the first row,
\(j\) is a unit, so
\[
 -v_P(c_j)\le\min_{k=0,1}v_P\bigl(\partial_\tau(a_k\circ f')\bigr)
   =v_P(D'|_{J'}).
\]
In the second row, the pullback formula for
\(\omega=da_1-t\,da_0\) gives
\(\omega(\partial_\tau f')=0\) and \(\omega(\partial_w f')=A'\).
Applying \(\omega\) eliminates \(c_{j+1}\), so \(c_jA'\) is
regular and \(-v_P(c_j)\le v_P(E'|_{J'})\).
Interchanging \(u,w\) covers the other chart.
Taking degrees gives the bounds since \(0\le r\le e-3\) and
\(e-3=s-2\pi-1\) by \eqref{eq:jac-family} and \eqref{eq:sectional-data}.
\end{proof}

\subsection{Reduction at a pole}\label{sec:pole-reduction}

\begin{lemma}\label{lem:first-pole-power}
Suppose \(j>2\). Then \(p\mid j\). For each closed
point \(P\) in the support of \(B_j\), the valuation \(v_P\)
of \(K(I)=K(S)(\tau)\) restricts nontrivially to \(K(Y)\).
\end{lemma}

\begin{proof}
Fix \(P\) in the support of \(B_j\). Interchanging \(u,w\) if
necessary, we may assume that \(P\) is a finite pole of \(c_j\).
Expanding \(w\) on the same section at \(x(h)\) gives
\[
 j c_j=[hz^{j-1}]w(h+z)
      =[h]c_{j-1}\bigl(u+h,w(h),\dot w(h)\bigr).
\]
Since \(j>2\), both \(c_{j-1}\) and \(c_2\) lie in \(K(S)[\tau]\).
As \(w(h)=w+\tau h+O(h^2)\) and \(\dot w(h)=\tau+2c_2h+O(h^2)\),
the right side is regular at \(P\). Thus \(p\mid j\).

The second row of \eqref{eq:jet-pole-bounds} now gives
\(B_j\le E'|_{J'}\). By the twist of Lemma~\ref{lem:tangent-jacobian},
the zero divisor of \(\det d\beta'\) is \(2E'\), so this determinant
vanishes at \(P\).

At a general pair \((x,y)\in I\), the map \(\beta\) in
\eqref{eq:tangent-family} sends \((y,\TT_yY_x)\) to \((x,\TT_xS_y)\).
Since \(S^{(q^2)}=S\) and the incidence equation \(x\cdot y=0\)
is symmetric, twisting by \(q\) reverses the roles of the two
tangent maps. Thus \(\beta'\) is the rational inverse of \(\beta\)
after identifying the surfaces with their resolutions on smooth
open subsets.

Suppose \(v_P\) is trivial on \(K(Y)\). Then \(\beta'(P)\) lies
over the generic point of \(Y\). By Lemma~\ref{lem:tangent-family},
\(\beta\) is defined on the entire pencil over this point.
Hence \(\beta\circ\beta'\) is the identity on a neighborhood of
\(P\). This forces \(d\beta'\) to be invertible at \(P\), a
contradiction.
\end{proof}

For \(j>2\) we now reduce a parametrization of \(S_y\) at a pole
\(R\) of \(c_j\). Interchanging \(u,w\) if necessary, we may assume
that \(R\) is finite. Extend \(v_R\) to a valuation \(v\) on an
algebraic closure of \(K(I)\), and let \(L\) be the algebraic closure
of \(K(Y)\) in this field. Write \(\kappa\) for the residue field of
\(v|_L\). Bars denote reduction with respect to \(v\).

\begin{lemma}\label{lem:reduced-section}
Suppose \(j>2\). There is a rational parameter \(\xi\) on
the normalization of \(S_y\) over \(L\) with \(v(\xi)=0\) and \(\bar\xi\)
transcendental over \(\kappa\). In this coordinate the parametrization
\(x=P(\xi)\) reduces to a nonconstant map
\[
 \bar P\colon\PP^1_\kappa\longrightarrow D\subset S_\kappa,
 \qquad \bar P(\bar\xi)=\bar x,\qquad
 \deg D\ge2,\quad (\deg\bar P)\deg D\le s .
\]
\end{lemma}
\begin{proof}
By Lemma~\ref{lem:first-pole-power} there is an \(\alpha\in L^\times\)
with \(v(\alpha)>0\). Together with \(\alpha\), lifts of a
transcendence basis of \(\kappa/K\) are algebraically independent
over \(K\). Dividing a nontrivial polynomial relation by the lowest
power of \(\alpha\) occurring in it and reducing would give a
nontrivial polynomial relation among the elements of the
transcendence basis. Thus
\(\operatorname{trdeg}_K\kappa\le\operatorname{trdeg}_K L-1=1\).
The residue map embeds \(K(S)\) since \(v\) is trivial on it.
Thus some affine coordinate \(x_i\) of \(x\) has transcendental
residue over \(\kappa\). Let \(t\) be a rational parameter on the
normalization of \(S_y\) over \(L\). The group \(v(L^\times)\)
is a nonzero divisible subgroup of \(\mathbb Q\), hence equals
\(\mathbb Q\). Factoring \(x_i\in L(t)\) over \(L\) and scaling
each factor, we obtain
\[
 x_i=c\prod_\nu \xi_\nu^{m_\nu},\qquad
 \xi_\nu=\lambda_\nu(t-\alpha_\nu),\qquad
 v(\xi_\nu)=0,\quad m_\nu\in\mathbb Z .
\]
Here \(c,\lambda_\nu\in L^\times\), \(\alpha_\nu\in L\) and
\(v(c)=v(x_i)=0\). Reducing this identity shows that some
\(\xi=\xi_\nu\) has transcendental residue.

Write \(x=P(\xi)\) using a primitive tuple of binary forms
\(P_0,\ldots,P_m\) of degree \(s\) over the valuation ring of \(v|_L\).
Since \(\bar\xi\) is transcendental over \(\kappa\), the reduced
forms do not all vanish at \(\bar\xi\).
Canceling their greatest common divisor
\(G\) gives \(\bar P(\bar\xi)=\bar x\). The image \(D\) is a curve
since \(\bar x_i\) is transcendental over \(\kappa\). Pulling back
a general hyperplane gives
\[
                  (\deg\bar P)\deg D=s-\deg G\le s .
\]
No line on \(S\) passes through \(\bar x\), even after extending
scalars, since \(\bar x\) is generic on \(S\) over \(K\).
Thus \(\deg D\ge2\).
\end{proof}

\begin{lemma}\label{lem:first-pole-index}
If a coefficient of either expansion has a pole on its chart,
the first such index satisfies \(j\le s/2\).
\end{lemma}

\begin{proof}
In the Veronese case \(s=4\), and for \(\pi>0\) we have
\(s\ge4\) by Lemma~\ref{prop:bounds-pole}. This settles \(j=2\).
For \(j>2\), take \(P,\xi,D\) as in Lemma~\ref{lem:reduced-section}.
Since \(\deg D\ge2\) and \((\deg\bar P)\deg D\le s\), it suffices
to show that the inseparable degree of \(\bar P\) is at least \(j\).

In an affine chart containing \(\bar x\), the power series
\(P(\xi+Z)\) is integral and reduces to \(\bar P(\bar\xi+Z)\).
Set \(h(Z)=u(P(\xi+Z))-u(x)\). Here \(h'(0)\ne0\)
since \(u-u(x)\) is a local parameter. If \(h'(0)\) were a unit,
the inverse series \(Z(h)\) would be integral. Substitution into
\(w(P(\xi+Z))-w(x)\) would give \(v(c_j)\ge0\), contrary to
our choice of pole. Thus \(v(h'(0))>0\).

The valuation ring of the finite pole in \(K(I)\) is a localization
of \(K(S)[\tau]\), stable under \(\partial_w,\partial_\tau\).
Hence \(T(x(h))=h+O(h^2)\) in \eqref{eq:pencil-change} has integral
coefficients through order \(j-1\), as does its inverse.
Substitution of \(h=h(Z)\) preserves integrality through this
order. Since \(T\) and \(\xi\) are rational parameters over
\(\overline{K(I)}\), the resulting series is fractional linear
in \(Z\), with
\[
 T(P(\xi+Z))=\frac{h'(0)Z}{1-\lambda Z}
            =\sum_{i\ge1}h'(0)\lambda^{i-1}Z^i .
\]
For \(\lambda\ne0\), the valuations of the first \(j-1\) coefficients
form an arithmetic progression with
\[
 v(h'(0))>0,\qquad v(h'(0))+(j-2)v(\lambda)\ge0.
\]
Thus all coefficients of degrees \(1,\ldots,j-2\) reduce to zero.
This also holds for \(\lambda=0\). Applying the inverse series
gives \(\overline{h(Z)}\equiv0\pmod{Z^{j-1}}\).
Since \(h(0)=0\), only the coefficients of order at most \(j-2\)
in \eqref{eq:graphseries} enter modulo \(Z^{j-1}\), and these
are integral. Reducing gives
\[
 (u,w)\bigl(\bar P(\bar\xi+Z)\bigr)
     \equiv (u,w)(\bar x)\pmod{Z^{j-1}} .
\]
Since \(L\) is algebraically closed, its residue field \(\kappa\)
is perfect. The differentials of the local coordinates \(u,w\)
at \(\bar x\) span the one-dimensional space of differentials
of \(\kappa(D)/\kappa\). Hence one of them, say \(dU\), is nonzero
and \(U\) is a separating element of \(\kappa(D)/\kappa\).
Write \(U\circ\bar P=G^{p^\nu}\) with \(G'\ne0\). Then \(p^\nu\)
is the inseparable degree of \(\bar P\)
\cite[Proposition~3.10.2(c), (d)]{Stichtenoth}. Since \(\bar\xi\)
is transcendental over \(\kappa\), the first nonconstant term
of \(G(\bar\xi+Z)^{p^\nu}\) is \(G'(\bar\xi)^{p^\nu}Z^{p^\nu}\).
Thus \(p^\nu\ge j-1>1\). By Lemma~\ref{lem:first-pole-power},
\(p\mid j\), so \(p^\nu\ne j-1\). Hence \(p^\nu\ge j\).
\end{proof}

\begin{corollary}\label{cor:first-pole-range}
If a coefficient of either expansion has a pole in its affine
chart, then \(\pi>0\) and at the first such index
\[
             s\ge4,\qquad 2\le j\le s/2,\qquad 1\le b\le s-3 .
\]
\end{corollary}
\begin{proof}
In the Veronese case \(s=4\), \(r=0\) and \(p\ne2\) by
Lemma~\ref{lem:genuszero}. Lemma~\ref{prop:bounds-pole} would force
\(p\mid j\), whereas Lemma~\ref{lem:first-pole-index} gives
\(j\le2\). Thus \(\pi>0\), and the bounds follow from the same
two lemmas.
\end{proof}


\section{Regularity in every tangent direction}\label{sec:test}

\begin{proposition}\label{prop:finite-jets}
For every \(i\ge2\) the coefficients in \eqref{eq:graphseries} satisfy
\[
       c_i\in K(S)[\tau],\qquad c_i^*\in K(S)[\tau^*].
\]
At a geometric generic point \(x\) of \(S\), each series can
therefore be specialized at every slope in its chart of
\(\PP(T_xS)\). On the overlap the two specialized series are
inverse to each other under composition.
\end{proposition}

\phantomsection\label{nt:pole-degrees}%
Suppose \(j\) is the first index at which \(c_j\) or \(c_j^*\)
has a pole on its chart. By Corollary~\ref{cor:first-pole-range},
\[
  \pi>0,\qquad s\ge4,\qquad 2\le j\le s/2,\qquad 1\le b=\deg B_j\le s-3 .
\]
When we specialize to the generic point of \(C\), the numerator
and denominator of \(c_j\) may acquire a common factor. Let
\(b_C\) be the degree of the pole divisor on the pencil after
cancellation, as in \eqref{eq:cancel}.

We count common zeros with multiplicity on two curves.
On the normalization \(J\) of a general \(S_y\), each of the
\(N=q+1\) points above \(C\) contributes at least \(b-b_C\).
After cancellation on \(C\), we evaluate the resulting denominator
at the tangent direction of \(C\) and count its zeros. We express
both bounds in terms of heights by computing the determinant of
a multiplication map. The Jacobian divisor of the tangent lift
bounds these heights. The count on \(J\) will give \(b_C>b/2\),
so we can use the count on \(C\) to deduce
\[
  \frac{\ell}{N}<10s-28,\qquad \ell=2N+2g-2,
\]
contrary to Lemma~\ref{lem:polar-numerics}.

\subsection{Comparison of heights on the two curves}

For each fixed rational map \(\psi\colon X\dashrightarrow\PP^l\)
over \(K\), compute \(h_C(\psi)\) on the strict transform of \(C\)
and \(h_J(\psi)\) via \(f\colon J\to X\) in \eqref{eq:tangent-family}
for general \(y\in Y\). The open set of such \(y\) may depend on
\(\psi\). We choose \(y\) simultaneously for the finitely many
maps used below.

To compare tangent planes we use the morphism \(\iota\) defined
by the complete system \(|H|\). Its composite \(M\) with the
Gauss map of \(\iota(X)\) has Pl\"ucker coordinates
\[
 M=[a\wedge a_u\wedge a_w]
\]
for a local lift \(a\) of \(\iota\). The use of the complete system
will give \(h_J(M)=d=(K_X+3H)\cdot H=3s-e\).

Recall \(\epsilon=\sqrt{1-sC^2/N^2}\) from \eqref{eq:index10}
and put \(\theta=2/(s+2)\).

\begin{lemma}\label{lem:polar-numerics}
We have
\[
  2N>s^2(s+4),\qquad \frac{\ell}{N}\ge 10s-28 .
\]
Moreover, \(\epsilon<\theta\) and \(N\theta>2d\).
\end{lemma}

\begin{proof}
If \(q\ge s^3\) or condition~\textup{(b)} of \eqref{eq:surface-range}
holds, then \(2N>s^2(s+4)\) since \(s\ge4\). By \eqref{eq:tangent-range},
\[
     \frac{\ell}{N}\ge\frac qs
       \ge\min\{s^2,s(s+5)/2\}\ge10s-28 ,
\]
since \(s^2-10s+28=(s-5)^2+3\) and
\(s(s+5)-2(10s-28)=(s-7)(s-8)\ge0\) for integral \(s\).

Since \(\pi>0\), \(K_X+H\) is nef by Corollary~\ref{cor:adjoint-positive}.
Also \(e\ge3+r\) by \eqref{eq:jac-family}.
Thus \((K_X+H)\cdot H=s-e\le s-3\).
In case~\textup{(a)}, we have \(t=q^{1/3}>s-\tfrac12\) by
Lemma~\ref{lem:adjoint-height}. Taking \((\nu,A)=(1,s-3)\)
in \eqref{eq:height-square} and using \eqref{eq:threshold-height},
we get
\[
 t^2(s-t)\le2s-2+\frac{(s-3)^2}{4N}
   <2s-2+\frac1{12}\le\frac{(s-\tfrac12)^2}3<\frac{t^2}3 ,
\]
where \(2N>s^3\) and \(s\ge6\). Thus \(t>s-\tfrac13\),
so \(2N>2(s-\tfrac13)^3>s^2(s+4)\)
and \(\ell/N\ge t^2>(s-\tfrac13)^2>10s-28\).

In all cases \eqref{eq:height-square} with \((\nu,A)=(1,s-3)\) gives
\(N\epsilon^2\le2s-2+(s-3)\epsilon\). Since
\[
 N\theta^2-2s+2-(s-3)\theta
      >\frac{2(s+10)}{(s+2)^2}>0 ,
\]
we have \(\epsilon<\theta\) and \(N\theta>(s+2)(s-1)\ge2d\).
\end{proof}

\begin{lemma}\label{lem:compare10}
For every rational map \(\psi\colon X\dashrightarrow\PP^l\) we have
\[
 h_C(\psi)\le(1+\theta)\frac Ns h_J(\psi).
\]
For \(M\) we also have
\[
 h_J(M)=d,\qquad h_C(M)\ge(1-\theta)\frac Ns d.
\]
Moreover, the locus where \(d\iota\) drops rank has finite image
in \(S\). In particular, \(d\iota\) is injective along \(f(J)\)
for general \(y\in Y\).
\end{lemma}

\begin{proof}
For a general integral \(B_0\in|H|\), restriction gives the exact sequence
\[
 H^0(X,H)\longrightarrow H^0(B_0,H)\longrightarrow
 H^1(X,\mathcal O_X)=0
\]
by Corollary~\ref{cor:rational-surface}. Since
\(\deg H|_{B_0}=s\ge2\pi+1\) by \eqref{eq:jac-family},
\(\iota|_{B_0}\) is a closed immersion
\cite[\href{https://stacks.math.columbia.edu/tag/0H2V}{Tag~0H2V}]{Stacks}.
As \(B_0\) is the pullback of a hyperplane,
\(\ker d\iota_x\subseteq T_xB_0\) for \(x\in B_0\), hence
\(\ker d\iota_x=\ker d(\iota|_{B_0})_x=0\). The locus where
\(d\iota\) drops rank thus misses a general member of \(|H|\).
Its image in \(S\) is finite and a general \(S_y\) avoids it. The Pl\"ucker coordinates
of \(M\) are therefore sections of \(\omega_X\otimes\mathcal O_X(3H)\)
without a common zero on \(J\), giving \(h_J(M)=d\).

Let \(D\) be the moving part of the linear system defining
\(\psi\), and \(F\) the fixed divisor of its restriction to \(C\).
Then \(D\) is nef and \(f(J)\) avoids the base points. For two
general members \(D_1,D_2\) we have \(F\subset D_1\cap D_2\)
as schemes, whence
\[
 h_J(\psi)=D\cdot H,\qquad
 D\cdot C-D^2\le h_C(\psi)=D\cdot C-\deg F\le D\cdot C .
\]
If \(D\cdot H=0\), Lemma~\ref{lem:index-comparison} gives
\(D\equiv0\). Otherwise \eqref{eq:index10} with \(\delta=\theta>\epsilon\)
gives \(D\cdot C\le(1+\theta)(N/s)D\cdot H\). For \(\psi=M\)
use the lower bound in \eqref{eq:index10} with \(D\cdot H=d\).
By Lemma~\ref{lem:polar-numerics}, \(\theta N>2d\), so
\[
 h_C(M)\ge (1-\theta)\frac{Nd}s+
              \left(\frac{\theta N}{2d}-1\right)D^2
       \ge (1-\theta)\frac{Nd}s .\qedhere
\]
\end{proof}

\subsection{Specialization of the coefficients to the curve}\label{sec:specialization}

Let \(x\) be the generic point of \(C\). By
Lemma~\ref{lem:incidence-integral}, the local ring
\(A=\mathcal O_{S,C}\) is a discrete valuation ring with residue
field \(K(C)\). A bar now denotes reduction modulo its maximal
ideal. For general \(u,w\), the restriction of \(u\) to \(C\)
is a separating element of \(K(C)/K\), and
\(\tau_C=dw/du\) is the slope of \(\TT_x C\). We write
\(D_u^{(i)}w=[h^i]w(u+h)\) for the corresponding Hasse derivative on \(C\)
\cite[Definition~5.78 and Remark~5.79]{HKT2008}.

\begin{lemma}\label{lem:slope-specialization}
Each \(c_i\) is regular at the tangent direction \((x,[T_xC])\)
in \(\PP(T_X)\), and
\begin{equation}\label{eq:tangent-value}
    \bar c_i(\tau_C)=D_u^{(i)}w\qquad(1\le i<q).
\end{equation}
For \(i<j\) we have \(c_i\in A[\tau]\). We can write
\(c_j=P_j/Q\) in lowest terms over \(A[\tau]\) with \(Q\)
monic of degree \(b\) and \(\bar Q(\tau_C)\ne0\).
\end{lemma}

\begin{proof}
Choose \(w'\) locally with \(B\wedge w'=A_x\).
For a general basis of \(V\),
the denominators in \eqref{eq:chow-inverse} are nonzero at \(B_x\)
by \eqref{eq:chow-linear} and Proposition~\ref{prop:integral}.
Hence \((x,B)\mapsto\eta_x(B)\) is regular at \((x,B_x)\)
and \(\eta_x(B_x)=\rho(x)\). In the local ring
\(\mathcal O=\mathcal O_{\PP(T_X),(x,[T_xC])}\) write the
equation of the section as
\[
 F(h,Z)=x(u+h,w+Z)\cdot\eta_x(\tau)=0 .
\]
Here \(F(0,0)=0\) and \(F_Z(0,0)\) reduces to
\(x_w\cdot\rho(x)\ne0\). Thus the equation has a unique solution
\(Z=\sum_{i\ge1}c_i h^i\) in \(h\mathcal O[[h]]\).
On \(C\), \eqref{eq:KT} gives intersection multiplicity \(q\)
with \(\rho(x)^\perp\) at \(x\). Thus the specialization \(\bar F\)
at \((x,\tau_C)\) satisfies
\[
 \bar F\bigl(h,w(u+h)-w(u)\bigr)\equiv0\pmod{h^q}.
\]
Uniqueness modulo \(h^q\) gives \eqref{eq:tangent-value}.

Since \(A[\tau]\) is factorial and each \(c_i\) is regular at
\((x,\tau_C)\), its denominator in lowest terms over \(A[\tau]\)
is nonzero there. For \(i<j\) this denominator is constant in
\(\tau\) by minimality of \(j\), hence a unit of \(A\).
Write \(c_j=P_j/Q\) in lowest terms over \(A[\tau]\).
Homogenizing \(Q\) gives a primitive binary form of degree \(b\)
over \(A\) defining \(B_j\).
Its reduction has only finitely many
zeros. By Lemma~\ref{lem:pole-coordinate-change} we may choose
the direction at infinity away from them. The leading coefficient
of \(Q\) is then a unit, so we can take \(Q\) monic of degree \(b\).
\end{proof}

Reduce \(P_j,Q\) coefficientwise to \(K(C)[\tau]\). Since
\(Q\) is monic, \(\deg\bar Q=b\). After canceling the common
factor, the denominator of \(\bar c_j\) has degree
\begin{equation}\label{eq:cancel}
       b_C=\deg(\bar Q/Q_0)=b-\deg Q_0,\qquad
       Q_0=\gcd(\bar P_j,\bar Q).
\end{equation}
By the same argument in the other affine chart and \eqref{eq:jet-change},
the denominators after cancellation define the same pole divisor
on the overlap.

\subsection{Heights of the coefficient vectors}\label{sec:denom-heights}

Work on either \(\Gamma=J\) or \(\Gamma=C\), with the map to
\(X\) given by \(f\) or the inclusion, respectively.
Write \(F=K(\Gamma)\) and choose a lift \(x\) of the image under
\(\iota\) of the generic point of \(\Gamma\). Then \(h_\Gamma(x)\)
is the degree of the pullback of \(H\) to \(\Gamma\).
Put \(d_\Gamma=h_\Gamma(M)\) and let \(\ell_\Gamma\) be the height
of the tangent line to the image of \(\Gamma\) under \(\iota\).
Let \(a\) be the degree of the pole divisor of the order-\(j\)
coefficients on the pencil at the generic point of \(\Gamma\),
after cancellation. We use the second row only when \(b_C>0\).
\begin{equation}\label{eq:two-curves}
\begin{array}{c@{\qquad}cccc}
 \toprule
 \Gamma & h_\Gamma(x) & d_\Gamma & \ell_\Gamma & a\\
 \midrule
 J & s & d & 2s-2-r & b\\
 C & N & h_C(M) & \ell & b_C\\
 \bottomrule
\end{array}
\end{equation}
For the first row, \(d\iota\) is injective along \(f(J)\)
by Lemma~\ref{lem:compare10}. Thus
\(d(\iota\circ f)\) has zero divisor \(D_J\), and
\eqref{eq:tangent-height-map} gives \(\ell_J=2s-2-r\).
For general \(y\), \(f(J)\) meets the open set where the numerator
and denominator are coprime. Since \(\iota|_C\) is an embedding
of degree \(N\), \eqref{eq:tangent-height-map} gives
\(\ell_C=2N+2g-2=\ell\) for this embedding as well.

Fix \'etale coordinates \(u_0,w_0\) on \(X\) with the direction at
infinity outside the pole divisor. Let \(e_1=x_{u_0}\), \(e_2=x_{w_0}\),
differentiating a local lift before restriction to \(\Gamma\).
The tangent plane has Pl\"ucker vector \(M=x\wedge e_1\wedge e_2\).
The pencil of lines through \(x\) in this plane is \(\PP(G)\), where
\[
 G=\langle x\wedge e_1,x\wedge e_2\rangle_F .
\]
\phantomsection\label{nt:pole-forms}%
Let \(Q_\Gamma\) be a binary form of degree \(a\) over \(F\)
whose zero divisor on \(\PP(G)\) is this pole divisor.
In the coordinates of \eqref{eq:cancel} we have
\[
 Q_C(1,\tau)\propto\frac{\bar Q(\tau)}{Q_0(\tau)},\qquad
 \deg Q_C=b_C,\qquad \deg Q_J=b .
\]
For the Pl\"ucker vector \(\mathbf s\in G\) of the tangent line to
the curve we have \(Q_\Gamma(\mathbf s)\ne0\). This follows from
dominance of \(\beta\colon W\to\PP(T_X)\) for general \(J\), and from
Lemma~\ref{lem:slope-specialization} for \(C\).

To compare heights on \(J\) and \(C\) by Lemma~\ref{lem:compare10},
we vary the coordinates so that the resulting coefficient tuples
define rational maps on \(X\). On restriction to \(C\) we retain
the common factor \(Q_0\) until we have compared heights.
Let \(\mathbf L=(L_0,L_1,L_2)\) be a variable triple of sections
of \(H\), regarded as linear forms on the ambient space of
\(\iota(X)\). Use coordinates \(u=L_1/L_0,\ w=L_2/L_0\) and write
\(c_j^{\mathbf L}\) for the corresponding coefficient.
In the indicated basis of \(G\) let \(B\) have rows
\(p_\nu=(L_0\wedge L_\nu)|_G\) for \(\nu=1,2\). Thus
\[
 \begin{pmatrix}du\\dw\end{pmatrix}
 =\frac{B}{L_0(x)^2}\begin{pmatrix}du_0\\dw_0\end{pmatrix},\qquad
 \mu=(L_0\wedge L_1\wedge L_2)(M),\qquad
 \lambda=\det B=L_0(x)\mu .
\]
The direction of slope \(t\) is represented by
\(v(t)=\operatorname{adj}(B)(1,t)^{\mathsf t}\), since
\(Bv(t)=\lambda(1,t)^{\mathsf t}\).
In particular \(v=v(0)=(p_{22},-p_{21})^{\mathsf t}\) depends
only on \(L_0,L_2\). It suffices to work at slope zero.
Indeed, replacing \(L_2\) by \(L_2-tL_1\) replaces \(w\) by \(w-tu\)
and \(v\) by \(v(t)\), leaving \(\mu\) unchanged. At slope \(t\)
this subtracts the linear term \(t\Delta u\) in \eqref{eq:graphseries}
and leaves all higher coefficients unchanged.

The factor \(Q_\Gamma(v)\) clears the poles in the direction
variable. To clear the denominators arising from the change
of parameter we also use the factor \(\mu^{2j-2}\), as the
next lemma shows. Set
\begin{equation}\label{eq:polar-heights}
 \mathcal Q=Q_\Gamma(v),\qquad
 \mathcal D_j=\mu^{2j-2}\mathcal Q,\qquad
 \mathcal P_j=\mathcal D_j c_j^{\mathbf L}(0).
\end{equation}

\begin{lemma}\label{lem:polar-polynomials}
The expressions in \eqref{eq:polar-heights} are polynomials in
\(\mathbf L\) over \(K(\Gamma)\), homogeneous in \(L_2\) of degrees
\[
 \deg_{L_2}\mathcal Q=a,\qquad
 \deg_{L_2}\mathcal D_j=a+2j-2,\qquad
 \deg_{L_2}\mathcal P_j=a+2j-1 .
\]
\end{lemma}

\begin{proof}
The claims for \(\mathcal Q,\mathcal D_j\) follow from their
definitions. For \(\mathcal P_j\), write \(R=F[\mathbf L]\)
and \(v=(v_1,v_2)^{\mathsf t}\). The entries of \(v\) are
relatively prime minors of two independent variable rows on
the tangent plane. Hence
\[
 R_1\cap R_2=R,\qquad R_i=R[1/v_i].
\]
Over \(R_1\) take \(\Delta u_0=v_1z\) and use the first expansion
in \eqref{eq:graphseries} with slope \(v_2/v_1\).
Over \(R_2\) take \(\Delta w_0=v_2z\) and use the second
expansion with slope \(v_1/v_2\). In either chart we have
\[
 (\Delta u_0,\Delta w_0)^{\mathsf t}=vz+O(z^2),\qquad
 \Delta u_0,\Delta w_0\in zR_i[z]+Q_\Gamma(v)^{-1}z^jR_i
                                      \pmod{z^{j+1}},
\]
since \(Q_\Gamma\) clears the poles at order \(j\).
For a fixed local lift \(x=(x_k)\) of \(\iota\), expand the
\(x_k\) in the local coordinates \(u_0,w_0\). In
\(\Delta L_\nu=\sum_k L_{\nu k}\Delta x_k\), only the linear
terms of these expansions can involve increments of order \(j\)
modulo \(z^{j+1}\). Thus the same bound holds for \(\Delta L_\nu\).

Replace \(z\) by \(\lambda z\), where \(\lambda=L_0(x)\mu\).
For \(\nu=1,2\) this gives
\[
 A_\nu(z)=\frac{\Delta(L_\nu/L_0)}{\mu^2}
         =\frac{L_0(x)\Delta L_\nu-L_\nu(x)\Delta L_0}
           {\lambda^2(1+\Delta L_0/L_0(x))} .
\]
Since \(Bv=\lambda(1,0)^{\mathsf t}\), we have
\((A_1,A_2)=(z,0)+O(z^2)\). In degree \(k\ge2\) the substitution
supplies \(\lambda^k\), canceling \(\lambda^2\) in the denominator,
and \(\Delta L_0/L_0(x)\) has integral coefficients through degree
\(j-1\). Hence for every \(i,\nu\in\{1,2\}\),
\[
 [z^k]A_\nu\in R_i\quad(k<j),\qquad
 Q_\Gamma(v)[z^j]A_\nu\in R_i .
\]
Since \(A_2\) has no linear term, only the terms of
\(A_1^{-1}\) of degree \(<j\) enter the coefficient of degree \(j\)
in the composite. Using \(\Delta u=\mu^2A_1\), \(\Delta w=\mu^2A_2\)
in \eqref{eq:graphseries} now gives
\[
 Q_\Gamma(v)[Z^j]A_2(A_1^{-1}(Z))
 =Q_\Gamma(v)\mu^{2j-2}c_j^{\mathbf L}(0)
 =\mathcal P_j\in R_1\cap R_2=R .
\]
Scaling \(L_2\) scales \(c_j^{\mathbf L}(0)\) by the same factor,
giving the last degree.
\end{proof}

\phantomsection\label{nt:coefficient-heights}%
By Lemma~\ref{lem:polar-polynomials} we may define
\[
 U_\Gamma=h_\Gamma(\mathcal Q),\qquad
 W_\Gamma=h_\Gamma(\mathcal D_j,\mathcal P_j)
\]
using the coefficients in the variable triple \(\mathbf L\).
At each place \(P\) of \(\Gamma\), make the pair
\((\mathcal D_j,\mathcal P_j)\) primitive by a common scaling.
The minimum valuation of the coefficients of the scaled
\(\mathcal D_j\) defines the multiplicity at \(P\) of an
effective divisor \(F_\Gamma\).

\begin{lemma}\label{lem:coefficient-heights}
We have
\begin{equation}\label{eq:vertical-cost}
 \deg F_\Gamma=W_\Gamma-U_\Gamma-(2j-2)d_\Gamma .
\end{equation}
Moreover, if \(b_C>0\), then
\begin{equation}\label{eq:compare-coeff}
 U_C\le(1+\theta)\frac Ns U_J,\qquad
 W_C\le(1+\theta)\frac Ns W_J.
\end{equation}
\end{lemma}

\begin{proof}
The coefficients of \(\mu\) are, up to sign and repetition,
the Pl\"ucker coordinates of \(M\), so \(h_\Gamma(\mu)=d_\Gamma\).
By \eqref{eq:form-height},
\[
 W_\Gamma-\deg F_\Gamma
 = h_\Gamma(\mathcal D_j)
 = (2j-2)h_\Gamma(\mu)+h_\Gamma(\mathcal Q)
 = (2j-2)d_\Gamma+U_\Gamma .
\]

Suppose \(b_C>0\). The vector spanning \(\ker p_2\) in \(G\)
and the form \(\mu\) change under a change of lifts or basis
only by scalars independent of \(\mathbf L\). Thus the projective
coefficient tuples of \(\mathcal Q\) and
\((\mathcal D_j,\mathcal P_j)\) define rational maps on \(X\).
On a general \(J\) they give the tuples above.

At the generic point of \(C\), take \(u_0,w_0\) to be the coordinates
of Lemma~\ref{lem:slope-specialization} and homogenize its monic
denominator \(Q\). For a variable triple the coordinate change
remains invertible after reduction and the direction \(v\)
avoids the zeros of \(\bar Q\). Thus \(c_j^{\mathbf L}(0)\)
specializes. By \eqref{eq:cancel} the two tuples specialize,
up to scalars, to
\[
 Q_0(v)\mathcal Q_C,\qquad
 Q_0(v)(\mathcal D_{j,C},\mathcal P_{j,C}),
\]
where \(\mathcal Q_C=Q_C(v)\), the subscript \(C\) denotes the
forms after cancellation and \(Q_0\) is homogenized.
By \eqref{eq:form-height} and
Lemma~\ref{lem:compare10},
\[
 U_C+h_C(Q_0(v))\le(1+\theta)\frac Ns U_J,\qquad
 W_C+h_C(Q_0(v))\le(1+\theta)\frac Ns W_J .
\]
Dropping the common nonnegative term proves \eqref{eq:compare-coeff}.
\end{proof}

\subsection{Evaluating the denominator at the tangent direction}

For a general triple \(\mathbf L\), substitute \(L_2-tL_1\) for
\(L_2\) in \(\mathcal Q,\mathcal P_j\). The resulting polynomials in \(F[t]\) are
\begin{equation}\label{eq:polar-pair}
    D(t)=Q_\Gamma(v(t)),\qquad A(t)=\mu^{2j-2}D(t)c_j^{\mathbf L}(t).
\end{equation}
We choose the direction at infinity off the poles, so \(\deg D=a\).
The polynomials are coprime since \(D\) records the exact pole
orders. At the tangent slope \(\tau=p_2(\mathbf s)/p_1(\mathbf s)\)
we have \(v(\tau)=\operatorname{adj}(B)B\mathbf s/p_1(\mathbf s)
=\lambda\mathbf s/p_1(\mathbf s)\). By homogeneity,
\begin{equation}\label{eq:tangent-eval}
 D(\tau)=\left(\frac{\lambda}{p_1(\mathbf s)}\right)^aQ_\Gamma(\mathbf s).
\end{equation}

At each place \(P\) of \(\Gamma\), let \(\mathcal O_P\) denote
the valuation ring. Choose \(\gamma_P,\zeta_P\in F^\times\)
making the coefficient tuples of \(\gamma_P\mathcal Q\) and
\(\zeta_P(\mathcal D_j,\mathcal P_j)\) primitive, respectively.
Thus
\[
 \sum_P v_P(\gamma_P)=U_\Gamma,\qquad
 \sum_P v_P(\zeta_P)=W_\Gamma .
\]
Recall the minimum valuation \(m_P\) from
Definition~\ref{def:height}, taken in ambient coordinates for
\(x,M,\mathbf s\). Set \(D_P=\gamma_P D\), \(A_P=\zeta_P A\),
and let \(f_P\) be a local equation of \(F_\Gamma\).

\begin{lemma}\label{lem:tangent-evaluation}
For each \(P\), choose a general triple \(\mathbf L\) over \(K\),
possibly depending on \(P\).
\begin{enumerate}
\item We have \(D_P,A_P\in\mathcal O_P[t]\) and \(\tau\in\mathcal O_P\).
The leading coefficient of \(D_P\) is a unit, and
\(A_P=f_PD_Pc_j^{\mathbf L}\) up to a factor in \(\mathcal O_P^\times\).
\item The orders \(v_P(D_P(\tau))\) define an effective divisor
\(E_\Gamma\) independent of the local choices, with
\begin{equation}\label{eq:local-EF}
 \begin{aligned}
 v_P(E_\Gamma)&=v_P(Q_\Gamma(\mathbf s))-m_P(\mathcal Q)
       +a\bigl(m_P(x)+m_P(M)-m_P(\mathbf s)\bigr),\\
 v_P(F_\Gamma)&=m_P(\mathcal D_j)-m_P(\mathcal D_j,\mathcal P_j).
 \end{aligned}
\end{equation}
In particular,
\begin{equation}\label{eq:height-coeff}
             \deg E_\Gamma=U_\Gamma+a(\ell_\Gamma-h_\Gamma(x)-d_\Gamma).
\end{equation}
\end{enumerate}
\end{lemma}
\begin{proof}
At \(P\) choose a triple satisfying
\begin{equation}\label{eq:good-triple}
 \begin{alignedat}{2}
 v_P(L_0(x))&=m_P(x), &\qquad v_P(\mu)&=m_P(M),\\
 v_P(p_1(\mathbf s))&=m_P(\mathbf s), &\qquad v_P([t^a]D_P)&=0 .
 \end{alignedat}
\end{equation}
For each of the first three equalities, scale the corresponding
tuple to be primitive. The equality holds where the resulting
polynomial in \(\mathbf L\) is nonzero modulo the maximal ideal.
The same applies to the last equality since
\([t^a]D_P=(-1)^a\gamma_P\mathcal Q(L_0,L_1,L_1)\)
and \(\mathcal Q\) is independent of its middle argument.
These four nonempty open sets intersect. Since
\(v_P(p_2(\mathbf s))\ge m_P(\mathbf s)\), the slope \(\tau\)
is integral. Substitution of \(L_2-tL_1\) in the primitive tuples
gives \(D_P,A_P\in\mathcal O_P[t]\).

The second identity in \eqref{eq:local-EF} follows from the
definition of \(F_\Gamma\). By \eqref{eq:polar-heights} and
\eqref{eq:good-triple}, it gives
\[
 v_P(F_\Gamma)=v_P\bigl(\zeta_P\mu^{2j-2}/\gamma_P\bigr),
\]
which proves the relation in \textup{(i)}.

The first identity in \eqref{eq:local-EF} follows from
\eqref{eq:tangent-eval}, since
\(v_P(\gamma_P)=-m_P(\mathcal Q)\) and
\(v_P(\lambda)=m_P(x)+m_P(M)\). In particular, the orders
defining \(E_\Gamma\) are independent of the triple. Summing the
first identity in \eqref{eq:local-EF} over \(P\) gives
\eqref{eq:height-coeff}, since \(\sum_P v_P(Q_\Gamma(\mathbf s))=0\).
\end{proof}

\subsection{Counting common zeros on the two curves}

For each \(P\in\Gamma\), choose a triple as in \eqref{eq:good-triple}.
Let \(M_P\) be the matrix of multiplication by \(A_P\) modulo
\(D_P\) in the basis \(1,t,\ldots,t^{a-1}\). Its entries lie in
\(\mathcal O_P\) since the leading coefficient of \(D_P\) is a unit.
As \(D,A\) are coprime, \(\det M_P\ne0\). Put \(z_P=v_P(\det M_P)\).

\begin{lemma}\label{lem:cancel-J}
The integers \(z_P\) are independent of the local choices and satisfy
\begin{equation}\label{eq:polar-length}
 \sum_P z_P=(a+j+1)U_\Gamma+aW_\Gamma-a(a+2j-1)(h_\Gamma(x)+d_\Gamma).
\end{equation}
\end{lemma}
\begin{proof}
In the fixed coordinates \(u_0,w_0\) write
\[
 Q(z)=Q_\Gamma(1,z)=\kappa\prod_{i=1}^a(z-z_i),\qquad
 A_0(z)=Q(z)c_j^0(z),
\]
where \(c_j^0\) is the corresponding coefficient and the roots
are counted with multiplicity. Since \(Q\) clears the exact pole
orders, \(A_0\) is a polynomial coprime to \(Q\).

For a general triple \(\mathbf L\), put
\[
 \alpha=p_{11}+p_{12}z,\qquad
 t=\frac{p_{21}+p_{22}z}{\alpha}.
\]
Write \(\alpha_i,t_i\) for the values at \(z_i\). Then
\(\alpha_i\ne0\) and \(D(t)=\kappa\prod_i\bigl(\alpha_i(t-t_i)\bigr)\)
by \eqref{eq:polar-pair}. Over a splitting field, multiplication
by \(t\) modulo \(D_P\) has characteristic polynomial
\(\prod_i(T-t_i)\). In a basis in which its matrix is upper
triangular, multiplication by \(A_P\) has diagonal entries
\(A_P(t_i)\). Thus
\(\det M_P=\zeta_P^a\prod_i A(t_i)\).

Under the change of slope we have
\(D(t)=(\lambda/\alpha)^a Q(z)\). Since the Jacobian matrix
is \(B/L_0(x)^2\), \eqref{eq:jet-change} gives
\[
 c_j^{\mathbf L}(t)
   =\frac{\lambda L_0(x)^{2j-2}}{\alpha^{j+1}}c_j^0(z)+G_j(z),
\]
where \(G_j\) is regular at the \(z_i\) by minimality of \(j\).
Multiply by \(\mu^{2j-2}D(t)\) and set \(z=z_i\).
As \(\lambda=L_0(x)\mu\),
we obtain \(A(t_i)=\lambda^{a+2j-1}\alpha_i^{-a-j-1}A_0(z_i)\).
Taking the product gives
\[
 \det M_P=
 \frac{\zeta_P^a\lambda^{a(a+2j-1)}}{([t^a]D)^{a+j+1}}\,
 \kappa^{a+j+1}\prod_i A_0(z_i).
\]
The product \(\prod_i A_0(z_i)\) lies in \(F^\times\) by symmetry
and is independent of \(\mathbf L\). By \eqref{eq:good-triple},
\[
 v_P([t^a]D)=-v_P(\gamma_P),\qquad
 v_P(\lambda)=m_P(x)+m_P(M).
\]
This proves independence of the local choices. The factor
\(\kappa^{a+j+1}\prod_i A_0(z_i)\) is a fixed element of \(F^\times\),
so its valuations sum to zero. Summing over \(P\) gives
\eqref{eq:polar-length}.
\end{proof}

\begin{corollary}\label{lem:polar-intersections}
On \(J\) we have
\begin{equation}\label{eq:J-count}
 (1-b_C/b)N
   \le W_J+\left(1+\frac{j+1}{b}\right)U_J-(b+2j-1)(s+d).
\end{equation}
If \(b_C>0\), then on \(C\) we have
\begin{equation}\label{eq:comparison-final}
 \ell+(b_C+2j-2)(N+d_C)
   \le W_C+\left(1+\frac j{b_C}\right)U_C .
\end{equation}
\end{corollary}
\begin{proof}
Over the discrete valuation ring \(\mathcal O_P\) with residue
field \(K\), the Smith normal form of \(M_P\) gives
\[
 z_P=v_P(\det M_P)=\dim_K\operatorname{coker} M_P
     =\dim_K\bigl(\mathcal O_P[t]/(D_P,A_P)\bigr),
\]
where the last equality follows from the definition of \(M_P\)
as multiplication by \(A_P\) modulo \(D_P\).

The cancellation in \eqref{eq:cancel} persists with the same
degrees on a nonempty open subset of \(C\).
By Lemma~\ref{lem:tangent-family}, for general \(y\) the curve
\(f(J)\) meets \(C\) transversely at \(N\) points of this open set.
At each point \(P\) above them on \(J\), choose the triple
in \eqref{eq:good-triple} so that the coordinate change remains
invertible at \(P\) and the direction at infinity avoids the zeros
of the specialized denominator.
By \eqref{eq:cancel} and \eqref{eq:jet-change}, the specialization
of \(c_j^{\mathbf L}\) has denominator of degree at most \(b_C\)
in lowest terms. By Lemma~\ref{lem:tangent-evaluation}\textup{(i)},
\(\bar A_P/\bar D_P\) is a scalar multiple of this specialization,
possibly zero. Since \(\deg\bar D_P=b\), reduction modulo the
maximal ideal gives
\[
 z_P\ge\dim_K\bigl(K[t]/(\bar D_P,\bar A_P)\bigr)
     =\deg\gcd(\bar D_P,\bar A_P)\ge b-b_C .
\]
Summing over these \(N\) points and applying \eqref{eq:polar-length}
on \(J\) gives \eqref{eq:J-count}.

Suppose \(b_C>0\). At each \(P\in C\) take the triple in
\eqref{eq:good-triple} with \(L_0(P)\ne0\) and \(u-u(P)\) a local
parameter. This is possible since \(\iota|_C\) is an embedding.
As \(j\le s/2<q\), Lemmas~\ref{lem:slope-specialization}
and~\ref{lem:tangent-evaluation}\textup{(i)} give
\[
 c_j^{\mathbf L}(\tau)=D_u^{(j)}w\in\mathcal O_P,\qquad
 A_P(\tau)\in D_P(\tau)\mathcal O_P .
\]
Thus evaluation at \(\tau\) induces a surjection
\[
 \mathcal O_P[t]/(D_P,A_P)\longrightarrow
             \mathcal O_P/(D_P(\tau)).
\]
Taking dimensions gives
\(z_P\ge v_P(D_P(\tau))=v_P(E_C)\). Summing over \(C\) and
using \eqref{eq:polar-length} and \eqref{eq:height-coeff} gives
\eqref{eq:comparison-final}.
\end{proof}

\subsection{Bounds from the Jacobian divisor}

It remains to bound \(U_J,W_J\). The Jacobian divisor \(R\)
of the tangent lift \(\beta\colon W\to\PP(T_X)\) in
\eqref{eq:tangent-family} bounds the order of vanishing of the
pullback of a primitive polynomial in the slope.

\begin{lemma}\label{lem:slope-order}
Let \(T\subset W\) be a prime divisor whose image in \(X\)
is dense in a curve \(B\). Choose a slope coordinate \(\tau\)
on \(\PP(T_X)\) over the generic point of \(B\), finite at the
generic point of \(\beta(T)\). For every primitive
polynomial \(F\in\mathcal O_{X,B}[\tau]\) we have
\begin{equation}\label{eq:jac-local}
       \ord_T(F)\le(\deg_\tau F)\ord_T(R).
\end{equation}
\end{lemma}

\begin{proof}
Write \(v=\ord_T\) and \(Z=\overline{\beta(T)}\). If \(Z\)
is a divisor, then \(Z=p_X^{-1}(B)\) and primitivity gives
\(v(F)=0\). Otherwise \(Z\) has codimension two. On the fiber
over the generic point of \(B\), primitivity gives a nonzero
polynomial \(\bar F\), so the multiplicity \(m_0\) of \(F\)
along \(Z\) satisfies \(m_0\le\deg\bar F\le\deg_\tau F\).

For a center of codimension two we prove \(v(F)\le m_0v(R)\)
by induction on \(v(R)\)
(cf.~\cite[Lemma~6.2]{Zhuang} in characteristic zero).
Blow up the center near its smooth generic point. Since the
pulled-back ideal is principal at the generic point of \(T\),
the map from \(W\) lifts locally. Let \(R'\) be its Jacobian
divisor. For local coordinates \(x,y,z\) with center \(x=y=0\), take
the chart \(t=y/x\) after interchanging \(x,y\) if necessary.
Since \(dx\wedge dy\wedge dz=x\,dx\wedge dt\wedge dz\), the
exceptional divisor \(E\) and strict transform \(F'\) satisfy
\[
 v(F)=m_0v(E)+v(F'),\qquad 0\le v(R')=v(R)-v(E)<v(R) .
\]
On the exceptional line above the generic point of \(Z\),
the strict transform is cut out by the nonzero initial form of
degree \(m_0\). If the new center is divisorial it is \(E\), so
\(v(F')=0\). Otherwise its multiplicity in \(F'\) is at most \(m_0\).
Induction gives \(v(F')\le m_0v(R')\), hence
\(v(F)\le m_0(v(E)+v(R'))=m_0v(R)\).
\end{proof}

Let \(D_f\) be the divisorial part of the zero scheme of the
differential of \(f_W\) along the fibers of \(W\to Y^\circ\).
Thus \(D_f|_J=D_J\). To control the two terms in
\eqref{eq:local-EF}, we first estimate the orders at the prime
divisors \(T\) of \(W\) dominating \(Y^\circ\). Such a \(T\)
cannot map to a point of \(S\), since a general \(S_y\) avoids
any fixed point.

\begin{lemma}\label{lem:fiber-order}
Let \(v=\ord_T\) for such a divisor \(T\), and take a general
triple \(\mathbf L\) with slope \(\tau\) given by \(\beta\).
Then
\[
             v(c_j^{\mathbf L}(\tau))\ge-(2j-2)v(D_f).
\]
\end{lemma}
\begin{proof}
By Lemma~\ref{lem:compare10},
\(d\iota\) has rank two at the image of the generic point of \(T\).
Thus for a general triple, \(u,w\) are \'etale coordinates there
and \(\tau\) is finite. Choose an affine coordinate \(t\) on
the \(\PP^1\)-factor of \(W\) finite at the generic point of \(T\).
The increments along the fiber under \(t\mapsto t+z\) belong to
\(z\mathcal O_{W,T}[[z]]\) and satisfy
\[
   \Delta u(z)=\alpha z+O(z^2),\qquad
   \Delta w(z)=\tau\alpha z+O(z^2),\qquad v(\alpha)=v(D_f).
\]
Thus \(U(z)=\Delta u(\alpha z)/\alpha^2\) and
\(V(z)=\Delta w(\alpha z)/\alpha^2\) have integral coefficients.
The inverse \(U^{-1}\) does as well, since \(U(z)=z+O(z^2)\).
By \eqref{eq:graphseries},
\[
 [Z^j]V(U^{-1}(Z))=\alpha^{2j-2}c_j^{\mathbf L}(\tau)
     \in\mathcal O_{W,T} .
\]
Taking valuations proves the bound.
\end{proof}

\begin{lemma}\label{lem:jacobian-divisor-bounds}
On a general fiber \(J\) we have
\begin{equation}\label{eq:jac-two}
 E_J\le b(R+D_f)|_J,\qquad
 E_J+F_J\le\bigl((b+2j-1)R+(2j-2)D_f\bigr)|_J .
\end{equation}
\end{lemma}
\begin{proof}
Apply \eqref{eq:local-EF} on \(W\) with the direction given by
\(\beta\). After removing common divisorial factors, the remaining
base loci have codimension at least two and miss a general fiber
\(J\). The resulting divisors restrict to \(E_J,F_J\), so it
suffices to compare orders at each prime divisor \(T\) dominating
\(Y^\circ\).

Write \(v=\ord_T\) and let \(\eta\) be the image in \(X\) of the
generic point of \(T\). It is the generic point of \(X\) or of
a curve, so the finite base loci on \(X\) do not intervene.
For a general triple choose a primitive equation \(Q_T(t)\) of the
pole divisor over \(\mathcal O_{X,\eta}\). Scale the pair
\((\mathcal D_j,\mathcal P_j)\) to be primitive over this ring
and let \(f_T\) generate the ideal of coefficients of the scaled
\(\mathcal D_j\).
By Lemma~\ref{lem:tangent-evaluation}\textup{(ii)} the orders contributing to
\(E_J\) and \(E_J+F_J\) are respectively
\[
                v(Q_T(\tau)),\qquad v(f_T Q_T(\tau)).
\]

If \(T\) dominates \(X\), then \(f_T\) is a unit. Since \(\beta\)
is birational, \(v\) is the valuation of a closed point of the
generic fiber \(\PP^1_{K(X)}\) of \(\PP(T_X)\to X\). The
denominator has degree \(b\) and records the exact pole order, so
by Lemma~\ref{lem:fiber-order}
\[
 v(Q_T(\tau))=\max\{0,-v(c_j^{\mathbf L}(\tau))\}
             \le\min\{b,(2j-2)v(D_f)\}.
\]
If this order is positive, \(v(D_f)\ge1\). Hence the order is
bounded both by \(b\,v(D_f)\) and by \((2j-2)v(D_f)\).

If \(T\) lies over a curve, substitute \(L_2-tL_1\) for \(L_2\)
in the primitive pair \((\mathcal D_j,\mathcal P_j)\) of
\eqref{eq:polar-heights}. Up to a common unit this gives
\[
 \bigl(f_TQ_T(t),\ f_TQ_T(t)c_j^{\mathbf L}(t)\bigr)
             \in\mathcal O_{X,\eta}[t]^2 .
\]
For a general triple at least one entry is a unit at \(t=0\),
hence primitive. Both degrees are at most \(b+2j-1\) by
Lemma~\ref{lem:polar-polynomials}. Apply Lemma~\ref{lem:slope-order}
to \(Q_T\) and to a primitive entry. Together with
Lemma~\ref{lem:fiber-order} this gives
\[
 \begin{aligned}
 v(Q_T(\tau))&\le b\,v(R),\\
 v(f_TQ_T(\tau))&\le (b+2j-1)v(R)+\max\{0,-v(c_j^{\mathbf L}(\tau))\}\\
            &\le (b+2j-1)v(R)+(2j-2)v(D_f).
 \end{aligned}
\]
This proves \eqref{eq:jac-two}.
\end{proof}

\begin{lemma}\label{lem:jac-poles}
The heights on \(J\) satisfy
\[
 U_J\le b(3s-4),\qquad W_J\le b(3s-4)+(2j-1)(4s-6)-2s .
\]
\end{lemma}
\begin{proof}
By \eqref{eq:height-coeff}, \eqref{eq:vertical-cost} and the
first row of \eqref{eq:two-curves},
\[
 \deg E_J=U_J+b(s-2-r-d),\qquad
 \deg F_J=W_J-U_J-(2j-2)d .
\]
Substitute these expressions in \eqref{eq:jac-two}, using
\(D_f\cdot J=r\), \(R\cdot J=2(e-3-r)\) from \eqref{eq:jac-family}
and \(d=3s-e\). We obtain
\[
 U_J\le b(2s+e-4),\quad
 W_J\le b(2s+e-4-r)+(2j-1)(3s+e-6-r)-d-r .
\]
Since \(\pi>0\), we have \(e=s-2\pi+2\le s\) and \(d\ge2s\).
\end{proof}

\subsection{Regularity of the local expansions}\label{sec:regularity-end}

\begin{proof}[Proof of Proposition~\ref{prop:finite-jets}]
We first show that \(2b_C>b\). In \eqref{eq:J-count} use \(s+d\ge3s\)
and Lemma~\ref{lem:jac-poles} to obtain
\[
  2(1-b_C/b)N\le 2(3s-8)b+2(5s-16)j+4
   \le 11s^2-50s+52<N .
\]
Here \(b\le s-3\), \(2j\le s\), and the strict inequality follows
from \(2N>s^2(s+4)\) in Lemma~\ref{lem:polar-numerics}, since
\(s^2(s+4)-2(11s^2-50s+52)=(s-8)^2(s-2)+4(s+6)\).
As \(b_C\) is an integer, \(2b_C>b\) gives both
\[
 b_C\ge\frac{b+1}2,\qquad
 \frac b{b_C}\le\frac{2b}{b+1}\le\frac{2(s-3)}{s-2}.
\]

Now \(b_C>0\), so we can use the count on \(C\).
By Lemma~\ref{lem:compare10} and \(d\ge2s\),
\(d_C\ge (1-\theta)Nd/s\ge 2(1-\theta)N\).
Thus \eqref{eq:comparison-final} and \eqref{eq:compare-coeff} give
\[
 \frac{s\ell}{N}+(b_C+2j-2)(3-2\theta)s
 \le(1+\theta)\left[W_J+\left(1+\frac j{b_C}\right)U_J\right].
\]
Apply Lemma~\ref{lem:jac-poles} and the two bounds just obtained
for \(b_C\) and \(b/b_C\). This gives
\[
 \begin{gathered}
 \frac{s\ell}{N}
 \le (1+\theta)\left[
    \left(2b+\frac{2(s-3)}{s-2}j\right)(3s-4)
     +(2j-1)(4s-6)-2s\right]\\
 {}-\left(\frac{b+1}2+2j-2\right)(3-2\theta)s .
 \end{gathered}
\]
Since \(2(s-3)/(s-2)\ge1\), the coefficients of \(b,j\) on the
right are at least \(9s/2-8\) and \(5s-16\), respectively.
Both are positive for \(s\ge4\), so we may substitute
\(b=s-3\) and \(j=s/2\). With \(\theta=2/(s+2)\) we conclude
\[
  \frac{s\ell}{N}\le s(10s-28)
   -\frac{3\bigl((s-2)^2(s-6)^2+16\bigr)}{2(s^2-4)}<s(10s-28),
\]
contrary to Lemma~\ref{lem:polar-numerics}.

All coefficients are therefore regular in their respective
charts. Formal inversion identifies the graphs on the overlap
and commutes with truncation and extension of scalars.
\end{proof}


\section{Constructing a Galois cover by the Hermitian curve}\label{sec:incidence-jets}

We apply Proposition~\ref{prop:finite-jets} first to \(S_y\)
at \(x\), then to \(Y_P\) at \(y\). The first application gives
a rational map \(\nu\colon\PP^2\dashrightarrow S\) taking the pencil
of lines through the origin to the sections \(S_y\) through \(x\).
The second lets us deform such a line as \(y\) moves off \(Y_x\).
We show that \(\nu\) is finite of degree \(s\). After a linear
change of coordinates it restricts to a separable cover
\(\HH_q\to C\) of degree \(s\), which is Galois by
Theorem~\ref{th:wide}.

\subsection{A finite morphism from the plane}

Work over \(K_0=\overline{K(S)}\) and let \(x\) be the corresponding
geometric generic point of \(S\). The birational inverse \(\eta_x\) of the
tangent map \(\sigma_x\) extends to the normalization map
\(\eta_x\colon\PP^1\to Y_x\). For general \(\tau\) the section
\(S_{\eta_x(\tau)}\) is the unique \(S_y\) through \(x\) with
slope \(\tau\) in the coordinates of Section~\ref{sec:finite-jets}.
We realize this family as the images of lines through the origin
\(o\) of the affine plane with coordinates \(z,z'\).

The following criterion lets us test regularity at \(o\) in the
two affine charts of the pencil.

\begin{lemma}\label{lem:origin-series}
Let \(f\in K_0(z,z')\). If the two expansions
\[
 f(z,\tau z)=\sum_{i\ge0}f_i(\tau)z^i,\qquad
 f(\tau^*z',z')=\sum_{i\ge0}g_i(\tau^*)(z')^i
\]
have coefficients in \(K_0[\tau]\) and \(K_0[\tau^*]\), respectively,
then \(f\) is regular at \(o\).
\end{lemma}
\begin{proof}
Substituting \(z'=\tau z\) and \(\tau^*=1/\tau\) gives
\[
 f_i(\tau)=\tau^i g_i(1/\tau)
 \quad\Longrightarrow\quad \deg f_i\le i
 \quad\Longrightarrow\quad z^if_i(z'/z)\in K_0[z,z']_i ,
\]
where the subscript denotes the homogeneous part of degree \(i\).
Summing gives \(H=\sum_{i\ge0}z^if_i(z'/z)\in K_0[[z,z']]\).
Writing \(f=A/B\) in lowest terms gives \(A=BH\) in this ring.
If \(B(o)=0\), take a branch \(z=z_1(t),\,z'=z_2(t)\) of \(B=0\)
at \(o\). Both series have zero constant term, so substitution gives
\(A(z_1(t),z_2(t))=0\). Thus \(A\) and \(B\) share a component
\cite[Theorem~7.6]{HKT2008}, a contradiction.
\end{proof}

\begin{lemma}\label{lem:plane-origin}
There is a rational map \(\nu\colon\PP^2\dashrightarrow S\), regular
and \'etale at \(o\), which sends \(o\) to \(x\) and maps the
general line \(z'=\tau z\) birationally onto \(S_{\eta_x(\tau)}\).
\end{lemma}

\begin{proof}
For \(y=\eta_x(\tau)\), let \(T,T^*\) be the rational parameters
on the normalization of \(S_y\) given by Lemma~\ref{lem:section-coordinate}
in the two charts of the pencil. We adjust them so that the new
parameters satisfy \(z'=\tau z\).

Put \(h=\Delta u\). By \eqref{eq:pencil-change} and
Proposition~\ref{prop:finite-jets}, we have
\[
 T=h+\alpha(\tau)h^2+\cdots,\qquad
 T^*=\Delta w+\alpha^*(\tau^*)(\Delta w)^2+\cdots,
\]
with all coefficients polynomial in the indicated slope.
Since \(\Delta w=\tau h+c_2(\tau)h^2+\cdots\), the functions
\(1/T^*\) and \(1/(\tau T)\) have the same principal part
\(1/(\tau h)\) at \(x\). Neither has another pole on the
normalization, so their difference equals its constant term in \(h\),
\[
 \frac1{T^*}-\frac1{\tau T}
   =\frac{\alpha(\tau)}{\tau}-\frac{c_2(\tau)}{\tau^2}
     -\alpha^*(1/\tau)\in K_0[\tau,\tau^{-1}].
\]
Separating positive and nonpositive powers of \(\tau\), write
this Laurent polynomial as \(A(\tau)/\tau-B(\tau^*)\) with
\(A,B\in K_0[t]\).
The rational parameters defined by
\[
 \frac1z=\frac1T+A(\tau),\qquad
 \frac1{z'}=\frac1{T^*}+B(\tau^*)
\]
then satisfy \(z'=\tau z\). Sending \((z,\tau z)\) to the point
of \(S_y\) with parameter \(z\) defines \(\nu\).

The changes \(T\mapsto z\) and \(T^*\mapsto z'\) have linear
coefficient one. Formal inversion in the two charts therefore gives
\[
 \Delta u\in z+z^2K_0[\tau][[z]],\qquad
 \Delta w\in z'+(z')^2K_0[\tau^*][[z']].
\]
By \eqref{eq:graphseries} and Proposition~\ref{prop:finite-jets},
each of \(\Delta u,\Delta w\) has expansions in both rings.
Since \(u,w\) are \'etale coordinates at \(x\), the same holds
for the pullback of each affine coordinate regular near \(x\).
Lemma~\ref{lem:origin-series} gives regularity at \(o\).
The constant and linear terms give \(\nu(o)=x\) and
\begin{equation}\label{eq:linear}
       (u\circ\nu-u(x),w\circ\nu-w(x))
                 \equiv(z,z')\pmod{(z,z')^2}.
\end{equation}
Hence \(\nu\) is \'etale at \(o\).
\end{proof}

\begin{proposition}\label{prop:plane}
Over \(K_0\) the map \(\nu\) of Lemma~\ref{lem:plane-origin} has
the following properties.
\begin{enumerate}
\item It is a finite morphism of degree \(s\) with
\(\nu^*\mathcal O_S(1)\simeq\mathcal O_{\PP^2}(s)\).
\item For general \(y'\in Y\), the inverse image \(\nu^{-1}(S_{y'})\)
is a union of \(s\) distinct lines.
\end{enumerate}
\end{proposition}

By \eqref{eq:linear}, \(\nu\) is dominant and generically separable.
Write \(\nu=[F_0:\cdots:F_m]\) with no common factor, and let
\(B\) be the finite set of base points. A general line through
\(o\) avoids \(B\) and maps birationally onto a curve of degree
\(s\) by Lemma~\ref{lem:plane-origin}. Thus each \(F_i\) has
degree \(s\). For \(y'\in Y\) write
\[
             G_{y'}(U)=\sum_{i=0}^m y'_i F_i(U).
\]
For generic \(y'\) we will find a simple linear factor of \(G_{y'}\)
over a completion of \(K_0(Y)\). Its conjugates will give all \(s\)
lines in \textup{(ii)} and rule out base points in \textup{(i)}.

\subsection{The inverse image of \texorpdfstring{\(S_{y'}\)}{S(y')} for general \texorpdfstring{\(y'\in Y\)}{y' in Y}}

For general \(y=\eta_x(\tau)\in Y_x\), the line \(z'=\tau z\)
lies on \(G_y=0\). We deform this line as \(y\) moves off \(Y_x\)
by applying Proposition~\ref{prop:finite-jets} with \(S\) and \(Y\)
interchanged.

To expand the hyperplane sections \(Y_P\) near \(Y_x\), choose
coordinates near the generic point of \(Y_x\) by setting
\[
        a(y')=\frac{x\cdot y'}{x_w\cdot y'},\qquad
        b(y')=-\frac{x_u\cdot y'}{x_w\cdot y'} .
\]
The pair \((a,b)\) gives \'etale coordinates since \(a=0\) cuts out \(Y_x\) and
\(b(\eta_x(\tau))=\tau\).
For independent parameters \(\tau,\lambda\) over \(K_0\), put
\[
 y=\eta_x(\tau),\qquad P=\nu(1/\lambda,\tau/\lambda).
\]
Thus \(y\in Y_x\cap Y_P\).

\begin{lemma}\label{lem:dual-expansion}
At \(y\) the function \(a\) is a local parameter on \(Y_P\), and
the expansion of \(b\) on this curve has the form
\begin{equation}\label{eq:dual}
        b=\tau+\sum_{i\ge1}d_i(\tau,\lambda)a^i,\qquad
                         d_i\in K_0(\tau)[\lambda].
\end{equation}
\end{lemma}
\begin{proof}
Let \(J\) be the normalization of \(S_y\) over \(K_0(\tau)\).
By Lemma~\ref{lem:plane-origin} and Proposition~\ref{prop:integral},
the composite
\[
 \PP^1_\lambda\xrightarrow{\ \sim\ }J
       \xrightarrow{\ \sim\ }\PP(T_yY),\qquad
 \lambda\longmapsto P\longmapsto [T_yY_P]
\]
identifies \(\PP^1_\lambda\) with the pencil of tangent directions
at \(y\). The point \(\lambda=\infty\)
corresponds to \(P=x\), hence to the direction \(da=0\) of \(Y_x\).
Thus in the affine charts the isomorphism has the form
\(db/da=\alpha\lambda+\beta\) with \(\alpha\ne0\).
In particular, \(a\) is a local parameter on \(Y_P\) for general \(P\).

Over \(K\) the pair \((x,y)\) is generic on \(I\). Since
\(I\to Y\) is dominant, \(y\) is generic on \(Y\) over \(K\).
We may therefore apply Proposition~\ref{prop:finite-jets} with
\(S\) and \(Y\) interchanged. After extending scalars to
\(K_0(\tau)\), we pass to the \'etale coordinates \((a,b)\)
by \eqref{eq:jet-change}. In the chart \(da\ne0\) the coefficients
of the expansion of \(b\) are thus polynomial in \(db/da\),
hence in \(\lambda\).
\end{proof}

\begin{lemma}\label{lem:simple-line}
Let \(y'\) be the generic point of \(Y\) over \(K_0\).
Over the completion of \(K_0(Y)\) at the valuation defined by \(Y_x\),
the form \(G_{y'}\) has a linear factor of multiplicity one.
\end{lemma}

\begin{proof}
At the generic point of \(Y_x\), \(a\) is a uniformizer.
Since \(b|_{Y_x}\) is inverse to \(\eta_x\) on a dense open set,
reduction identifies \(L=K_0(b)\) with the residue field
\(K_0(Y_x)\). Thus
\[
 \widehat{\mathcal O}_{Y,Y_x}=L[[a]],\qquad
 K_0(Y)\hookrightarrow L((a)).
\]
To invert \eqref{eq:dual}, write \(t=b+\sum_{n\ge1}t_n(\lambda)a^n\).
The equation \(b=t+\sum_{i\ge1}d_i(t,\lambda)a^i\) gives
\[
 t_n(\lambda)=-[a^n]\sum_{i=1}^n d_i(t,\lambda)a^i .
\]
The right side uses only \(t_1,\ldots,t_{n-1}\).
Since the denominators of \(d_i(\tau,\lambda)\) lie in
\(K_0[\tau]\) and are nonzero at \(\tau=b\), induction gives
\(t_n\in L[\lambda]\).

Substituting \(\tau=t\) in \eqref{eq:dual} recovers \(y'\) by
uniqueness of the formal lift in the \'etale coordinates \(a,b\).
Thus \(y'\in Y_{\nu([\lambda:1:t])}\), since
\((1/\lambda,t/\lambda)\) has homogeneous coordinates
\([\lambda:1:t]\). In other words,
\[
 G(\lambda,t,a)=0,\qquad
 G(\lambda,T,a)=\sum_i F_i(\lambda,1,T)y'_i .
\]
Choose lifts with \((F_i(1,0,0))_i=x\) and \(y'\bmod a=\eta_x(b)\).
Then \(G\in L[[a]][\lambda,T]\) has total degree at most \(s\)
in \(\lambda,T\). By \eqref{eq:linear} and \(x\cdot\eta_x(b)=0\),
\[
 [\lambda^{s-1}]G(\lambda,T,0)
    =(x_u+Tx_w)\cdot\eta_x(b)
    =(T-b)x_w\cdot\eta_x(b).
\]
The last equality uses the definition of \(b\), for which
\(x_w\cdot\eta_x(b)\ne0\). Thus \(\deg_\lambda G_T(\lambda,b,0)=s-1\).

We show by induction that each \(t_n\) is affine linear in
\(\lambda\). Put \(t_{<n}=b+\sum_{1\le i<n}t_i(\lambda)a^i\).
Comparing coefficients of \(a^n\) in \(G(\lambda,t,a)=0\) gives
\[
  G_T(\lambda,b,0)t_n(\lambda)=-[a^n]G(\lambda,t_{<n},a).
\]
By induction \(t_{<n}\) has degree at most one in \(\lambda\),
so the right side has degree at most \(s\). As the factor of
\(t_n\) on the left has degree \(s-1\), we get \(\deg_\lambda t_n\le1\)
whenever \(t_n\ne0\).

Thus \(t\in L[[a]]+\lambda L[[a]]\), and \(T-t\) is a linear
factor of \(G\) over \(L((a))\) in the chart \([\lambda:1:T]\).
It is simple since \(G_T(\lambda,t,a)\) is nonzero modulo \(a\).
\end{proof}

\begin{proof}[Proof of Proposition~\ref{prop:plane}]
Let \(F=K_0(Y)\) and let \(y'\) be the generic point of \(Y\)
over \(K_0\). Since \(G_{y'}(1,0,0)=x\cdot y'\ne0\), we may
scale \(G_{y'}\) to a monic polynomial \(G\) of degree \(s\) in \(U_0\).
Let \(Z\) be an indeterminate. For any root \(\xi\) of
\(G(T,Z,1)\), the point \(U=[\xi:Z:1]\) lies off the finite
set \(B\). Since \(y'\) lies on the curve \(Y_{\nu(U)}\),
\[
 3=\operatorname{trdeg}_{K_0}K_0(U,y')
   \le \operatorname{trdeg}_{K_0}K_0(U)+1\le3 .
\]
Thus \(U\) is generic in the plane. By dominance of \(\nu\) and
Lemma~\ref{lem:integral}, \(Y_{\nu(U)}\) is geometrically integral,
and \(y'\) is its generic point over \(K_0(U)\).
For another root \(\xi'\), the \(K_0(Z)\)-isomorphism
\(\xi\mapsto\xi'\) identifies the two curves.
It therefore extends to their function fields by fixing the
coordinates of \(y'\). Thus all roots are conjugate over \(F(Z)\).

The line of Lemma~\ref{lem:simple-line} misses \([1:0:0]\),
so it gives a simple root \(b_1Z+b_2\) of \(G(T,Z,1)\).
Both coefficients are algebraic over \(F\), since
\(G(b_1,1,0)=G(b_2,0,1)=0\).
Taking the conjugates of this simple root and homogenizing gives
\[
       G(U)=\prod_{i=1}^{s}(U_0-b_{i1}U_1-b_{i2}U_2)
\]
with \(s\) distinct lines conjugate over \(F\).

If \(P\in B\), one of these lines passes through \(P\).
As \(P\) is defined over \(K_0\), all \(s\) lines then pass
through \(P\). In coordinates with \(P=[1:0:0]\), the form
\(G_{y'}\) is therefore independent of \(U_0\). As \(y'\) is
generic and \(Y\) spans its ambient space, the same holds for
every \(F_i\), contradicting dominance of \(\nu\).
Hence \(B=\varnothing\) and \(\nu^*\mathcal O_S(1)\simeq
\mathcal O_{\PP^2}(s)\). No curve is contracted, so \(\nu\)
is finite. By generic separability, two general hyperplanes
\(H_1,H_2\) cut \(S\) transversely in \(s\) points over which
\(\nu\) is \'etale. B\'ezout's theorem now gives
\[
        s\deg\nu=(\nu^*H_1)\cdot(\nu^*H_2)=s^2 ,
\]
proving \textup{(i)}.

For \textup{(ii)}, the products of \(s\) linear forms constitute
a closed subset of the projective space of degree-\(s\) forms,
as the image of \(((\PP^2)^\vee)^s\) under multiplication.
Those with a repeated factor form the closed image of the union
of the pairwise diagonals. Pulling back these two closed sets
under \(y'\mapsto[G_{y'}]\) shows that the factorization into
distinct lines at the geometric generic point persists for general \(y'\).
\end{proof}

\subsection{Bilinear factors and descent}\label{sec:bic}

In Lemma~\ref{lem:projective-factors} each bilinear factor gave the
graph of an automorphism of \(\HH_q\). Here one factor identifies
a Hermitian curve in the inverse image of \(C\).
The following change of variables, also used in
Section~\ref{sec:cube-equality}, is the matrix form of
\cite[Corollary~2.7]{ChengForms}.

\begin{lemma}\label{lem:frobenius-basis}
Let \(\Omega\) be an algebraically closed field of characteristic
\(p\) and let \(r>1\) be a power of \(p\). For any
\(M\in\mathrm{GL}_l(\Omega)\), a linear change of variables
takes the polynomial \((X^{[r]})^{\mathsf t}MX\) to
\(\sum_{i=1}^l X_i^{r+1}\). Equivalently,
\begin{equation}\label{eq:frobenius-basis}
 \mathrm{GL}_l(\Omega)
  =\bigl\{(P^{[r]})^{\mathsf t}P:P\in\mathrm{GL}_l(\Omega)\bigr\}.
\end{equation}
\end{lemma}
\begin{proof}
For an invertible matrix \(M\), the orbit map
\(P\mapsto(P^{[r]})^{\mathsf t}MP\) has invertible differential
\(W\mapsto MW\) at the identity, since \(r>1\).
Every orbit therefore contains a nonempty open subset of
\(\mathrm{GL}_l\). Irreducibility gives a single orbit.
\end{proof}

Write \(\nu=[F_0:\cdots:F_m]\) as in Proposition~\ref{prop:plane}.
Pulling back the equation of \(I\) to the product of two
planes over \(K_0\) gives the form
\begin{equation}\label{eq:plane-incidence}
        B(T,U)=\nu^{(q)}(T)\cdot\nu(U)
              =\sum_{i=0}^m F_i^{(q)}(T)F_i(U).
\end{equation}

\begin{lemma}\label{lem:incidence-factors}
The form \(B\) factors as
\[
 B(T,U)=\prod_{j=1}^s T^{\mathsf t}M_jU,\qquad
 M_j\in\mathrm{GL}_3(K_0),
\]
with the \(M_j\) pairwise nonproportional.
\end{lemma}

\begin{proof}
To apply Lemma~\ref{lem:split} to \(B\) of bidegree \((s,s)\),
write its two families of fibers as
\[
 \{U:B(T,U)=0\}=\nu^{-1}(S_{\nu^{(q)}(T)}),\qquad
 \{T:B(T,U)=0\}=(\nu^{(q)})^{-1}(Y_{\nu(U)}).
\]
Since \(S,Y\) are nondegenerate and \(\nu,\nu^{(q)}\) are surjective,
no fiber is the whole plane. Thus \(B\) has no factor depending
only on \(T\) or only on \(U\). Proposition~\ref{prop:plane}\textup{(ii)}
and its twist by \(q\) show that the general fibers in both families
are unions of distinct lines.

For general \(T\), let \(L\) be a line in \(B(T,\cdot)=0\).
The map \(\nu\) is finite and the section \(S_{\nu^{(q)}(T)}\)
is integral by Lemma~\ref{lem:integral}. As this section spans its
hyperplane, we have
\[
       \nu(L)=S_{\nu^{(q)}(T)},\qquad
       \langle\nu(L)\rangle=\nu^{(q)}(T)^\perp .
\]
Thus \(L\) determines \(\nu^{(q)}(T)\), leaving only finitely
many choices for \(T\). For each irreducible factor of \(B\),
the pairs \((T,L)\) arising from that factor form a family of
dimension two, since there are finitely many lines and at least
one for each general \(T\). Its image in the dual plane also has
dimension two. Lemma~\ref{lem:split} now gives the stated factorization.
\end{proof}

\begin{proposition}\label{prop:plane-quotient}
Under the hypotheses of Proposition~\ref{prop:cover-case}, suppose
that either \(\pi>0\) or \(\pi=0\) and \(S_0\) is a Veronese surface.
Then there is a Galois cover \(\HH_q\to C\) of degree \(s\) over \(k\).
\end{proposition}

\begin{proof}
Use the factorization of Lemma~\ref{lem:incidence-factors}.
Let \(\Gamma\) be a reduced irreducible component of
\(\nu^{-1}(C)\) dominating \(C\). On \(\Gamma\), equations
\eqref{eq:KT} and \eqref{eq:plane-incidence} give
\[
       0=\sum_{i=0}^m F_i(U)^{q+1}
        =B(U^{[q]},U)
        =\prod_{j=1}^s (U^{[q]})^{\mathsf t}M_jU .
\]
By irreducibility we may assume that the first factor vanishes
on \(\Gamma\). By \eqref{eq:frobenius-basis}, write
\(M_1=(P^{[q]})^{\mathsf t}P\) with \(P\in\mathrm{GL}_3(K_0)\).
In the coordinates \(V=PU\), the first factor is
\(\sum_i V_i^{q+1}\). Its zero locus is a smooth irreducible
plane curve, so \(P(\Gamma)=\HH_q\).

Restricting \(\nu\circ P^{-1}\) to \(\HH_q\) gives a cover
\(f\colon\HH_q\to C\) over \(K_0\).
Since \(\deg\HH_q=\deg C=q+1\),
Proposition~\ref{prop:plane}\textup{(i)} gives \(\deg f=s\).
By Lemma~\ref{lem:descent}, \(f\) descends to \(k\).
Let \(d\) be its separable degree.
Combining Lemma~\ref{lem:hermitian-degrees} with
\eqref{eq:tangent-degree} and \eqref{eq:tangent-range} gives
\[
 \frac qd\le\frac{2q+2g}{q+1}=\frac{\ell}{N}<\frac q{s-2}.
\]
Thus \(d\ge s-1\). Since \(d\mid s\) and \(s\ge3\), we have \(d=s\).
Since \(3s\le q\), Theorem~\ref{th:wide} shows that \(f\) is Galois.
\end{proof}

\begin{proof}[Conclusion of the proof of Proposition~\ref{prop:cover-case}]
For \(\pi=0\), Lemma~\ref{lem:scroll-ruling} gives the required
cover in the scroll case, and Lemma~\ref{lem:genuszero} leaves
only the Veronese case. Proposition~\ref{prop:plane-quotient}
gives the cover in the Veronese case and when \(\pi>0\).
\end{proof}

This proves Theorem~\ref{prop:existence}\textup{(i)} and
part~\textup{(ii)} whenever \eqref{eq:section-small} holds,
in particular for \(m\ge4\).


\section{The Hermitian cone and the Giulietti--Korchm\'aros curve}\label{sec:cube-equality}

We finish Theorem~\ref{prop:existence}\textup{(ii)} in the range
\[
  \pi>(s/2-1)^2,\qquad s\ge6,\qquad s^3/2<q<s^3 .
\]
By Lemma~\ref{lem:gap-chow}\textup{(i)} we have \(m=3\). Write
\(S=V(F)\), where \(F\in k[X_1,\ldots,X_4]\) is irreducible of
degree \(s\), and set \(Y=S^{(q)}\). We work over \(K\).
We will show that \(\deg S^\vee=s\) and use the equality case
of the next proposition to determine \(S\).

\subsection{Tangent plane sections and the degree of the dual variety}

For this subsection let \(S=V(F)\subset\PP^3\) be any integral surface of
degree \(s\ge4\) over an algebraically closed field \(K\) of
characteristic \(p>0\). The dual variety \(S^\vee\) is the closure,
with its reduced structure, of the image of the Gauss map
\(\gamma(P)=[\nabla F(P)]\) on the smooth locus.
This is a curve or a surface, since a fixed tangent plane would
contain \(S\). We compute \(h_H\) on the normalization of a
general plane section. Voloch \cite[\S2, Theorem~1]{VolochPlanar}
studies surfaces for which every tangent line at a smooth point
meets the surface there with multiplicity at least three, under
an additional hypothesis on the singular locus.

\begin{proposition}\label{prop:dual-degree}
If the tangent plane section at a general point of \(S\) has
multiplicity greater than \(s/2\) there, then
\[
                        \deg S^\vee\le s .
\]
Equality holds precisely when \(s-1\) is a power of \(p\) and
\(S\) is projectively equivalent over \(K\) to one of
\[
         X_1^s+X_2^s+X_3^s+X_4^s=0,\qquad
         X_1^s+X_2^s+X_3^s=0 .
\]
\end{proposition}

For the surface containing \(C\), we will deduce the multiplicity
hypothesis from the contact of \(C\) with planes through \(\TT_PC\).
We then prove \(S^\vee\subseteq Y\) and treat the cases
\(\dim S^\vee=1,2\) separately. Only the cone can contain \(C\).

Throughout this section let \(j=\lfloor s/2\rfloor\) and let \(a\)
be the smallest positive power of \(p\) greater than \(j\).
Write
\[
 F_i(P;Z)=[t^i]F(P+tZ)
\]
for the polar form of bidegree \((s-i,i)\). In particular,
\(F_1(P;Z)=dF_P(Z)\). We first bound the height of the Gauss map.
In the case of equality we will obtain the matrix expression
\eqref{eq:dual-matrix} for \(F\).

We use Hasse derivatives both for a local equation of the surface
and for \(F\). Recall that \(x_1,\ldots,x_t\) form a \(p\)-basis
of a function field \(E/K\) if the monomials \(x^u\) with
\(0\le u_i<p\) form a basis of \(E\) over \(E^p\).
Iteration gives the analogous basis over
\(E^a\) with \(0\le u_i<a\). For a multi-index \(v\), \(D^{(v)}f\)
is the coefficient of \(Z^v\) in the formal expansion of \(f\)
under \(x_i\mapsto x_i+Z_i\).

\begin{lemma}\label{lem:hasse-linear}
Let \(x_1,\ldots,x_t\) be a \(p\)-basis of a function field \(E/K\),
and let \(D^{(v)}\) denote the corresponding Hasse derivatives.
For \(j\ge2\) and \(a\) the least power of \(p\) greater than \(j\),
every \(f\in E\) satisfies
\[
 D^{(v)}f=0\quad(2\le |v|\le j)
 \quad\Longrightarrow\quad
 f\in E^a+\sum_{i=1}^t E^a x_i .
\]
\end{lemma}
\begin{proof}
Write \(f=\sum_{0\le u_i<a}c_u^a x^u\) with \(c_u\in E\).
For \(|v|\le j<a\) the expansion
\[
 D^{(v)}f=\sum_{u\ge v}\binom uv c_u^a x^{u-v}
\]
has distinct basis monomials over \(E^a\). Hence if \(c_u\ne0\),
then \(\binom uv=0\) in \(K\) whenever \(2\le |v|\le j\).
For \(1<p^e<a\), taking \(v=p^e e_i\) is allowed since
\(p^e\le a/p\le j\). Thus \(\binom{u_i}{p^e}=0\) in \(K\), so
the corresponding base-\(p\) digit of \(u_i\) vanishes.
Hence every \(u_i<p\). The derivatives of order two give
\(\binom{u_i}{2}=0\) for all \(i\) and \(u_i u_k=0\) for
\(i\ne k\), whence \(|u|\le1\).
\end{proof}

\begin{lemma}\label{lem:gap-contact}
Under the hypothesis of Proposition~\ref{prop:dual-degree},
the rational map \(\gamma\) factors through the relative Frobenius morphism
\(S\to S^{(a)}\) and \(h_H(\gamma)\le as\).
Moreover, there is a dense open subset \(U\subset S\) such that
\[
                  h_B(\gamma)\le a\deg B
\]
for every integral curve \(B\subset S\) meeting \(U\), with \(h_B\)
computed on its normalization.
\end{lemma}

\begin{proof}
Choose affine coordinates \(x,y,z\) with \(F_z\ne0\) in
the function field \(E=K(S)\). Then \(x,y\) form a separating
transcendence basis and hence a \(p\)-basis of \(E/K\).
Solve \(F=0\) formally for \(z\) at the generic point. The
restriction of the tangent plane equation to \(S\) has order
at least \(j+1\), so
\[
 z(x+U,y+V)-z-z_xU-z_yV\in (U,V)^{j+1}.
\]
By Lemma~\ref{lem:hasse-linear} we may write
\(z=z_0+xz_1+yz_2\) with \(z_i\in E^a\). Thus
\[
 \gamma=[z_x:z_y:-1:z-xz_x-yz_y]=[z_1:z_2:-1:z_0]
           \in(\PP^3)^\vee(E^a),
\]
which gives the Frobenius factorization.

For \(1\le i\le j\), \(F_i(P;Z)\) vanishes on the plane
\(F_1(P;Z)=0\) at a general \(P\), so \(F_1\mid F_i\) in \(E[Z]\).
Every nonzero \(F_i\) stays nonzero over \(E\) since
\(\deg_P F_i=s-i<s\). Choose a dense open subset \(U\) of the
affine chart of \(S\) where all these nonzero \(F_i\) remain
nonzero as forms in \(Z\) and the coefficients of their quotients
by \(F_1\) are regular.

Let \(B\subset S\) be an integral curve meeting \(U\).
Applying Lemma~\ref{lem:form-heights}\textup{(i), (ii)} on the
normalization of \(B\) gives
\begin{equation}\label{eq:polar-degree}
 h_B(\gamma)+h_B(F_i/F_1)=h_B(F_i)\le(s-i)\deg B
                  \qquad(1\le i\le j,\ F_i\ne0).
\end{equation}
If \(a\ge s\), taking \(i=1\) gives \(h_B(\gamma)\le a\deg B\).
If \(a<s\), take \(i=s-a\), so \(1\le i\le j<a\). Before
restricting to \(S\), we have the polynomial identity
\[
 F_{s-a}(P;P)=[t^{s-a}](1+t^a)(1+t)^{s-a}F(P)=F(P).
\]
Thus \(F_{s-a}\ne0\), and \eqref{eq:polar-degree} again gives
\(h_B(\gamma)\le a\deg B\). In particular, a general plane
section \(H\) gives \(h_H(\gamma)\le as\).
\end{proof}

\begin{lemma}\label{lem:polar-equality}
Under the hypothesis of Proposition~\ref{prop:dual-degree},
if \(h_H(\gamma)=as\), then \(s=a+1\) and there is a matrix
\(A\) over \(K\) such that
\begin{equation}\label{eq:dual-matrix}
 \nabla F=A^{\mathsf t}X^{[a]},\qquad F=(X^{[a]})^{\mathsf t}AX .
\end{equation}
\end{lemma}

\begin{proof}
By \eqref{eq:polar-degree} with \(B=H\) and \(i=1\), we have
\(as\le s(s-1)\). Hence \(1\le s-a\le j\), and
\(F_{s-a}(P;P)=F(P)\) as in Lemma~\ref{lem:gap-contact}.
Taking \(i=s-a\) now gives
\[
   as+h_H(F_{s-a}/F_1)\le as .
\]
The quotient has height zero, so its coefficient ratios are
constant on general plane sections. Two such sections meet
where the ratios are defined, so the constants agree. Thus
\(F_{s-a}/F_1\) is proportional over \(K(S)\) to a fixed form
\(R(Z)\) over \(K\).

Divisibility by \(R\) imposes linear conditions on the coefficients
of \(F_{s-a}\) in \(Z\). These give polynomials in \(P\) of
degree \(a<s\) vanishing on \(S\), hence polynomial identities.
Setting \(Z=P\) gives
\[
 R(P)\mid F_{s-a}(P;P)=F(P),\qquad \deg R=s-a-1<s .
\]
Irreducibility forces \(\deg R=0\), or \(s=a+1\).

If \(F_i\ne0\) for some \(2\le i\le j\), \eqref{eq:polar-degree}
would give \(as\le s(s-i)<as\). Thus \(F_i=0\) for all these \(i\).
The coefficients of \(F_i(P;Z)\) in \(Z\) are the Hasse derivatives
of \(F\) of total order \(i\). By Lemma~\ref{lem:hasse-linear} applied to
\(X_1,\ldots,X_4\) in \(K(X_1,\ldots,X_4)\), the exponents of each
monomial of \(F\), reduced modulo \(a\), sum to at most one.
Since \(\deg F=a+1\), every monomial has the form \(X_i^a X_k\).
This gives \eqref{eq:dual-matrix}.
\end{proof}

\begin{proof}[Proof of Proposition~\ref{prop:dual-degree}]
Take the \(a\)-th roots of the coordinate ratios of \(\gamma\).
By Lemma~\ref{lem:gap-contact} they give a rational map
\(\beta\) on \(S\) of height \(h=h_H(\gamma)/a\le s\).
The closure \(T\) of its image satisfies \(T^{(a)}=S^\vee\),
so \(\deg T=\deg S^\vee\).

If \(T\) is a curve, a general plane section \(H\) of \(S\)
meets two distinct general fibers of \(\beta\), so it dominates
\(T\). Hence \(h=\deg(\beta|_H)\deg T\ge\deg T\).

Suppose \(T\) is a surface. Shrink the open set \(U\) of
Lemma~\ref{lem:gap-contact} so that \(\beta\) is defined on \(U\).
Then \(\beta(U)\) contains a dense open subset of \(T\).
For a general plane \(\Pi\) in the target, some component of
\((\beta|_U)^{-1}(\Pi)\) therefore dominates the integral curve
\(T\cap\Pi\).
Let \(B\) be its reduced closure in \(S\).
A general plane section \(H\) of \(S\) meets \(B\) in \(\deg B\)
distinct points of \(U\). All lie in \((\beta|_H)^*\Pi\), so
\(\deg B\le h\). Since \(B\) meets \(U\), Lemma~\ref{lem:gap-contact}
gives
\[
 \deg T\le\deg(\beta|_B)\deg T=h_B(\beta)
          =\frac{h_B(\gamma)}a\le\deg B\le h .
\]
Thus \(\deg S^\vee=\deg T\le h\le s\) in both cases.

Equality forces \(h_H(\gamma)=as\). Lemma~\ref{lem:polar-equality} gives
\(s=a+1\) and the matrix representation \eqref{eq:dual-matrix}.
Since \(\deg S^\vee>1\), the rank of \(A\) is at least three.
In rank three, \(\gamma\) is projection from a point followed
by Frobenius and a projectivity. Its image in the plane has
degree \(s>1\), so it is a curve. The closure of a general fiber of the
projection is therefore a line through the center. Thus \(S\) is a cone. Taking its vertex as
the last coordinate point makes \(F\) independent of \(X_4\),
leaving an invertible \(3\times3\) block.

In either rank, Lemma~\ref{lem:frobenius-basis} gives the stated
equation.

Conversely, if \(s-1\) is a power of \(p\), then \(a=s-1\).
In suitable coordinates write \(F=\sum_{i=1}^r X_i^{a+1}\) with
\(r=3\) or \(4\). Since \((X_i+Z_i)^a=X_i^a+Z_i^a\), the tangent
plane section at a smooth point has multiplicity at least
\(a>s/2\) there. The Gauss map raises the first \(r\) coordinates
to the \(a\)-th power, with last coordinate zero when \(r=3\).
Thus \(S^\vee\) is the Fermat hypersurface of degree \(s\)
in the corresponding dual coordinate space \(\PP^{r-1}\).
\end{proof}

\subsection{The dual variety of the surface containing the curve}

Return to the curve \(C\) of degree \(N=q+1\) on the surface
\(S\), with \(Y=S^{(q)}\).
By Lemma~\ref{lem:surface-projection}\textup{(i)}, \(S\) is
smooth at the generic point of \(C\).

\begin{lemma}\label{lem:plane-order}
Let \(0,1,\epsilon_2,\epsilon_3\) be the generic order sequence of the
linear series cut out on \(C\) by planes. Then \(\epsilon_2\ge s-2\).
\end{lemma}
\begin{proof}
Suppose \(i=\epsilon_2\le s-3\). By \eqref{eq:KT}, at a general
point \(P\) a plane cuts out \(qP+\Phi(P)\). Since \(i<q\),
we have \(\epsilon_3=q\). At every \(P\in C(k)\) the last order
is \(q+1\), again by \eqref{eq:KT}. Thus each rational point
occurs with multiplicity at least one in the ramification divisor
\(R\) of the series \cite[Theorem~1.5]{SV1986}. Hence
\[
 q^2+1+2qg=\#C(k)\le\deg R=4N+(1+i+q)(2g-2).
\]
Since \(N=q+1\) and \(\ell=2N+2g-2\), this gives
\[
 qN\le 3N+(i+1)(2g-2)<(i+1)\ell\le(s-2)\ell,
\]
contrary to \eqref{eq:tangent-range}.
\end{proof}

\begin{lemma}\label{lem:dual-containment}
At a general point \(P\in S\) the tangent plane section
has multiplicity at least \(j+1\). Moreover \(S^\vee\subseteq Y\).
\end{lemma}

\begin{proof}
At a general \(P\in C\), the least intersection multiplicity at
\(P\) of \(C\) with a plane containing \(\TT_PC\) is \(\epsilon_2\).
By Lemma~\ref{lem:plane-order}, \(\epsilon_2\ge s-2>j\).
Choose affine coordinates with
\(P\) at the origin and \(\TT_PC\) the first coordinate axis.
The local parametrization \((t,O(t^{j+1}),O(t^{j+1}))\) gives
\(F(P+tV)\equiv0\pmod{t^{j+1}}\) for the first coordinate
vector \(V\). By homogeneity this holds with \(V\) replaced by
\(\lambda P+\mu V\). Thus \(F_i(P;Z)=0\) on \(\TT_PC\)
for \(1\le i\le j\).

Apply Lemma~\ref{lem:tangent-extension} to
\(Q(P,A,Z)=F_i(P;Z)\), of degrees \((s-i,0,i)\).
By \eqref{eq:integral-heights} and \eqref{eq:tangent-range},
both height conditions follow from
\[
 (s-i)+i(s-1)=s+(s-2)i\le s^2/2<\min\{\ell/N,N/s\}.
\]
Consequently \(F_i(P;Z)=0\) on \(\TT_PS\) for all \(1\le i\le j\)
at a general \(P\in S\), proving the multiplicity bound.

At the generic point \(x\) of \(C\), Lemma~\ref{lem:chow-height}
gives \(y\in Y\) with \(\TT_xS\subseteq y^\perp\). Since \(m=3\),
these planes coincide, so \(\gamma(x)=y\in Y\).
Divide \(\nabla F\) by an entry nonzero at \(x\) to obtain a
representative \(u\) of \(\gamma\). Then \(F^{(q)}(u)\) vanishes
along \(C\) to order at least \(a\), since it belongs to \(K(S)^a\)
by Lemma~\ref{lem:gap-contact}. Clearing the denominator preserves
this order. Since \(a\ge2\) and \(2N>s^3\), if
\(F^{(q)}(\nabla F)\) did not vanish identically on \(S\),
B\'ezout's theorem would give the contradiction
\[
                 s^2(s-1)\ge aN\ge2N>s^3 .
\]
Hence \(F^{(q)}(\nabla F)\) vanishes on \(S\), or equivalently
\(S^\vee\subseteq Y\).
\end{proof}

When the image of the Gauss map is a curve, its fibers determine
the vertex of the surface.

\begin{lemma}\label{lem:dual-curve-cone}
If \(\dim S^\vee=1\), then \(S\) is a cone with vertex
\(v\in\PP^3(k)\) off the ambient Hermitian surface.
Moreover \(S^\vee=Y\cap v^\perp\)
has degree \(s\).
\end{lemma}
\begin{proof}
The locus where the multiplicity bound of
Lemma~\ref{lem:dual-containment} fails has dimension at most one,
so it meets a general fiber of \(\gamma\) in at most finitely many points. For general
\(\Pi\in S^\vee\), let \(D\) be any curve component of
\(\overline{\gamma^{-1}(\Pi)}_{\mathrm{red}}\).
A general point \(P\) of \(D\) is smooth on \(D\) and lies on no
other component of \(S\cap\Pi\). Hence the multiplicity of \(D\)
in \(S\cap\Pi\) equals the multiplicity of the tangent plane
section at \(P\), which is at least \(j+1\). Thus
\[
  (j+1)\deg\overline{\gamma^{-1}(\Pi)}_{\mathrm{red}}
    \le s < 2(j+1).
\]
The reduced closure of the general fiber is therefore a single
line \(L_\Pi\).

If \(S^\vee\) were a line, its planes would form a pencil
through a fixed line. Since \(P\in\gamma(P)\), the Gauss map
would be projection from this line. Its coordinates would then
be given by two linear forms, so \(h_H(\gamma)\le s\).
By Lemma~\ref{lem:gap-contact} a nonconstant affine coordinate
of \(\gamma\) is \(f^a\) for some \(f\in K(S)\). The rational map
\(f\colon X\dashrightarrow\PP^1\) is defined off finitely many
points since \(X\) is smooth. The pullback \(H\) of a general
plane section is integral by Subsection~\ref{sec:sectional-genus},
avoids these points and maps nontrivially under the projection.
Thus
\[
             0<a\deg(f|_H)=h_H(\gamma)\le s<2a .
\]
Hence \(f|_H\colon H\to\PP^1\) is finite of degree one. Since
\(\PP^1\) is normal, this map is an isomorphism, contrary to
\(p_a(H)=\pi>(s/2-1)^2\).

For fixed general \(\Pi\), the line \(M=\Pi\cap\Pi'\) varies
with \(\Pi'\in S^\vee\), since these planes do not form a pencil.
The plane curve \(S\cap\Pi\) contains only finitely many lines,
so \(M\not\subset S\) for general \(\Pi'\).
If \(M\cap L_\Pi\) and \(M\cap L_{\Pi'}\) were distinct, each
would contribute at least \(j+1\) to \(M\cap S\), giving
\(s\ge2(j+1)>s\).

Thus two general lines of the ruling meet at a point \(v\).
Any line meeting both lies in their plane or passes through
\(v\). As the ruling covers \(S\), a general line passes through
\(v\). The cone has a unique vertex, so \(v\) is defined over \(k\).
Every tangent plane to the cone contains \(v\), so
\(S^\vee\subseteq v^\perp\) in the dual space. Thus
\(S^\vee\subseteq Y\cap v^\perp\) by Lemma~\ref{lem:dual-containment}.
If \(v^{[q]}\in v^\perp\), this plane section through the vertex
of \(Y\) would be a union of lines, forcing \(S^\vee\) to be a
line. Thus \(\sum_i v_i^{q+1}\ne0\).
The section misses the vertex and is therefore an integral plane
curve of degree \(s\). It follows that \(S^\vee=Y\cap v^\perp\).
\end{proof}

\begin{proposition}\label{prop:gap-gauss}
The surface \(S\) attains equality in Proposition~\ref{prop:dual-degree}.
We have \(s=a+1\), \(q=a^3\), and \eqref{eq:dual-matrix} holds
with \(A\) over \(k\). In rank three the vertex is a \(k\)-point
off the ambient Hermitian surface.
\end{proposition}

\begin{proof}
If \(\dim S^\vee=2\), Lemma~\ref{lem:dual-containment} gives
\(S^\vee=Y\). If \(\dim S^\vee=1\), use Lemma~\ref{lem:dual-curve-cone}.
In both cases \(\deg S^\vee=s\).
Proposition~\ref{prop:dual-degree} and \eqref{eq:dual-matrix}
now give \(s=a+1\), with \(A\) over \(k\) since \(F\) is.
Finally \(a\ge5\) and
\[
        1/2<q/a^3<(1+1/a)^3<2 ,
\]
so the two powers of \(p\) coincide.
\end{proof}

\subsection{Simultaneous diagonalization of the two forms}

\begin{lemma}\label{lem:simultaneous}
Let \(r=\operatorname{rank} A\). In suitable unitary coordinates
over \(k\), the equations of \(S\) and the ambient Hermitian surface
are respectively
\[
  \sum_{i=1}^{r} X_i^{a+1}=0,\qquad
  \sum_{i=1}^{4} X_i^{q+1}=0.
\]
\end{lemma}

\begin{proof}
In rank three the vertex of \(S\) lies off the ambient Hermitian surface
by Proposition~\ref{prop:gap-gauss}. We can therefore choose an
orthonormal basis over \(k\) for the Hermitian form in which the
last vector represents the vertex.
In either rank \(F\) involves only the first \(r\) coordinates.
By \eqref{eq:frobenius-basis}, a linear change \(P\) of these coordinates
over \(K\) gives the two forms
\[
 F=(X^{[a]})^{\mathsf t}X,\qquad
 G=(X^{[q]})^{\mathsf t}BX+\sum_{i>r}X_i^{q+1},
\]
where \(B=(P^{[q]})^{\mathsf t}P\) and \(X\) is the column of
the first \(r\) coordinates.

We show that \(B\) is scalar. At the generic point \(x\) of \(C\)
we seek a point of small height in the tangent plane to \(G=0\).
Evaluating \(X\) at \(x\) and using \(q=a^3\), we have
\[
 0=F(x)^{a^2}=(X^{[q]})^{\mathsf t}X^{[a^2]} .
\]
Thus we take \(w=B^{-1}X^{[a^2]}\), appending a zero coordinate
if \(r=3\). Then \(\nabla G(x)\cdot w=0\) and \(h_C(w)\le a^2N\).
If \([w]\notin\TT_xC\), then \([w]\) and \(\TT_xC\) span the
tangent plane to \(G=0\) at \(x\). Its height is \(qN\), since
\(\nabla G(x)\) is an invertible linear transform of \(x^{[q]}\).
By Lemma~\ref{lem:form-heights}\textup{(i)} and \eqref{eq:tangent-range},
\[
 qN=h_C(B_x\wedge w)\le\ell+a^2N
    <\left(\frac{a^3}{a-1}+a^2\right)N<qN
\]
since \(a\ge5\). Hence \([w]\in\TT_xC\subset\TT_xS\).

Choose \(M\) with \(M^{[a]}=B^{-1}\) and write
\(R(X)=X^{\mathsf t}MX^{[a]}\). Then
\[
 0=\nabla F(x)\cdot w=(X^{[a]})^{\mathsf t}B^{-1}X^{[a^2]}=R(X)^a .
\]
Thus \(R\) vanishes on \(C\). Since \(\deg R=a+1=s\),
Proposition~\ref{lem:surface-lift} gives \(R\in K^\times F\).
Comparing the coefficients of
\(X_iX_j^a\) shows that \(M\), and hence \(B\), is scalar.

Rescaling \(P\) multiplies \(B\) by a \((q+1)\)-st power and
preserves the zero locus of \(F\). We may thus take
\((P^{[q]})^{\mathsf t}P=I_r\). Then
\((P^{[q^2]})^{\mathsf t}=(P^{[q]})^{-1}=P^{\mathsf t}\),
so this unitary change of coordinates is defined over \(k\).
\end{proof}

\begin{proof}[Conclusion of the proof of Theorem~\ref{prop:existence}\textup{(ii)}]
With \(r\) as in Lemma~\ref{lem:simultaneous}, put \(\delta=r-3\)
and write
\(J_b(T,U,V)=V^bT+VT^b-U^{b+1}\).
Over \(\F_{a^2}\) a change of the first three coordinates puts
\(\sum_{i=1}^3 X_i^{a+1}\) into \(-J_a\). Since the \(a\)-power
and \(q\)-power maps agree on this field, the two equations become
\[
       J_a(T,U,V)=\delta Z^{a+1},\qquad J_q(T,U,V)=Z^{q+1}.
\]
On \(T\ne0\), write \((x,y,z)=(U/T,V/T,Z/T)\). Applying
\(u\mapsto u^{a^2}-u^a+u\) to \(y^a+y=x^{a+1}+\delta z^{a+1}\)
and using \(y^q+y=x^{q+1}+z^{q+1}\), we obtain
\[
 (x^{a^2}-x)^{a+1}+\delta(z^{a^2}-z)^{a+1}
                   =(1-\delta)z^{q+1}.
\]
If \(r=4\), then \(\delta=1\), so
\(z^{a^2}-z=\lambda(x^{a^2}-x)\) for some \(\lambda\) with
\(\lambda^{a+1}=-1\). Hence \(\lambda\in\F_{a^2}\) and
\(z-\lambda x\in\F_{a^2}\), contrary to the nondegeneracy of \(C\)
(cf.~\cite[Lemma~4.4 and the example following it]{Cheng}).

Thus \(r=3\) and \(\delta=0\). Put \(L=a^2-a+1\), so
\(q+1=L(a+1)\), and write \(\mu_m\) for the group of \(m\)-th
roots of unity in \(K\). Since \(x\) is nonconstant, we have
\(z^L/(x^{a^2}-x)\in\mu_{a+1}\). The \(L\)-th power map sends
\(\mu_{q+1}\subset k\) onto \(\mu_{a+1}\), so scaling \(z\) over
\(k\) gives \(z^L=x^{a^2}-x\). Since the projection
\(\GK_a\to\HH_a\) has degree \(L\), the equations in
\eqref{eq:gk-genus} give \(C\cong\GK_a\) over \(k\).
\end{proof}


\section{The third and fourth largest genera}\label{sec:third-fourth}

For \(q\ge7\), Korchm\'aros and Torres
\cite[Corollary~1 and Remark~4]{KT2002} determined the third
largest genus
\begin{equation}\label{eq:third-genus}
             \gamma_3=\left\lfloor\frac{q^2-q+4}{6}\right\rfloor
\end{equation}
and posed the uniqueness question recalled in
Subsection~\ref{sec:high}. Beelen, Montanucci and Vicino
\cite{BMV2,BMV1,BMV0} studied the known examples of genus
\(\gamma_3\).
We apply Theorem~\ref{th:main}\textup{(i)} with \(D=3\) and,
when \(q\equiv1\pmod3\) and \(q\ge64\), also with \(D=4\).
The proof identifies the conjugacy classes of subgroups giving
the genera in the theorem below.

\begin{theorem}\label{th:third}
Let \(q\ge27\).
\begin{enumerate}
\item Up to isomorphism there is a unique maximal curve of genus
\(\gamma_3\). It is isomorphic to \(\HH_q/U\) for a cyclic
subgroup \(U\le A_q\) of order three.
\item If \(q\not\equiv1\pmod3\) or \(q\ge64\), there is also a
unique maximal curve of genus \(\gamma_4\) up to isomorphism.
It is isomorphic to \(\HH_q/U\) for a cyclic subgroup \(U\le A_q\).
Table~\ref{tab:fourth} gives \(\gamma_4\) and \(|U|\).
\end{enumerate}
\end{theorem}

\begin{table}[htbp]
\caption{The fourth largest genus, the order of the cyclic subgroup
and the third gap \(\gamma_3-\gamma_4\) in
Theorem~\ref{th:third}\textup{(ii)}.}\label{tab:fourth}
\centering
\renewcommand{\arraystretch}{1.15}
\begin{tabular*}{.94\linewidth}{@{\extracolsep{\fill}}cccc@{}}
\toprule
\(q\bmod 3\) & \(\gamma_4\) & \(|U|\) & \(\gamma_3-\gamma_4\)\\
\midrule
\(0\) & \(q(q-3)/6\) & \(3\) & \(q/3\)\\
\(1\) & \(\lfloor(q^2-2q+5)/8\rfloor\) & \(4\) & \(\lfloor(q+1)^2/24\rfloor\)\\
\(2\) & \((q^2-q-2)/6\) & \(3\) & \(1\)\\
\bottomrule
\end{tabular*}
\end{table}

Korchm\'aros and Torres \cite[pp.~589--590]{KT2002} observed
that the third gap is one for \(q\equiv2\pmod3\). In this case
we prove uniqueness at both ends of the gap. For \(3\mid q\)
they gave an upper bound of order \(q\) for the gap.
In characteristic three, Abd\'on and Torres
\cite[Theorem~1]{AT2005} characterized the curve of genus
\(q(q-3)/6\) for \(q\ge27\) up to a possible exception involving
a nonreflexive space curve of degree \(q+1\). We prove
uniqueness at this genus and show that it is \(\gamma_4\).

For \(q\equiv1\pmod3\) and \(q\ge64\), cyclic quotients of
genus \(\lfloor(q^2-2q+5)/8\rfloor\) were known
\cite[Remark~6]{KT2002} (see also \cite[Proposition~8.3]{T2026}).
Tafazolian \cite[Theorem~1.2 and Corollary~8.5]{T2026} excluded
all genera strictly between this value and \((q^2-2q+3)/6\).
We prove uniqueness at \(\gamma_4\) and exclude the remaining range
\[
                 (q^2-2q+3)/6\le g<\gamma_3 .
\]

Suppose first that \(\sigma\) has order \(d\in\{3,4\}\) prime
to \(p\). Then \(\sigma\) is semisimple and \(i(\sigma)\) counts
its fixed points on \(\HH_q\). A repeated eigenvalue gives a
homology, already covered by Lemma~\ref{lem:unitary-different}.

\begin{lemma}\label{lem:tame-small-orders}
Let \(q>2\) and \(d\in\{3,4\}\) with \(p\nmid d\).
Consider the cyclic subgroups \(\langle\sigma\rangle\) of order
\(d\) in \(A_q\) for which a representative of \(\sigma\) has
three distinct eigenvalues. Each applicable row below gives
one conjugacy class of these subgroups, and the list is complete.
\[
 \begin{array}{llc}
 \text{Condition} & \text{Generator} & i(\sigma)\\
 \midrule
 q\equiv-1\pmod d & \operatorname{diag}(1,\zeta,\zeta^{-1}) &0\\
 q\equiv1\pmod d & (x,y)\mapsto(\zeta x,\zeta^2y) &2\\
 d=3,\ 3\mid q+1 & [X:Y:Z]\mapsto[Y:Z:\lambda X] &3
 \end{array}
\]
Here \(\zeta\) has order \(d\), and \(\lambda\) in the last
row is a noncube in \(\mu_{q+1}\). The first and last rows use
Fermat coordinates and the second uses \(y^q+y=x^{q+1}\).
\end{lemma}
\begin{proof}
Choose a unitary representative \(A\) of \(\sigma\), so that
\(A^d=\lambda I\) for some \(\lambda\in\mu_{q+1}\).
For \(d=4\), the involution \(\sigma^2\) is a homology with
nonisotropic center \([e]\) and axis \(e^{\perp_{\mathrm H}}\)
by Lemmas~\ref{lem:unitary-different} and~\ref{lem:homology-normalizer}.
Since \(\sigma\) commutes with \(\sigma^2\), we have \(Ae=ce\)
with \(c^{q+1}=1\).
Replacing \(A\) by \(c^{-1}A\) gives \(Ae=e\) and
\(A^2|_{e^{\perp_{\mathrm H}}}=-I\). For \(d=3\) and
\(\lambda\in\mu_{q+1}^3\), scale \(A\) so that \(A^3=I\).
In both cases the three distinct eigenvalues are
\(1,\zeta,\zeta^{-1}\) with \(\zeta\) of order \(d\).

For eigenvectors \(e_u,e_v\) over \(K\) with eigenvalues \(u,v\),
invariance of the pairing \(\langle a,b\rangle=\sum_i a_i^q b_i\)
in Fermat coordinates gives
\[
 (1-u^qv)\langle e_u,e_v\rangle=0 .
\]
Thus the eigenline for \(1\) is nonisotropic.
If \(q\equiv-1\pmod d\), the three eigenlines are mutually
orthogonal and nonisotropic. An orthonormal eigenbasis gives the
first row. If \(q\equiv1\pmod d\), the other two eigenlines
are isotropic. Scale the eigenvectors over \(k\) so that
\(\langle e_1,e_1\rangle=-1\) and
\(\langle e_\zeta,e_{\zeta^{-1}}\rangle=1\). In the ordered basis
\((e_1,e_\zeta,e_{\zeta^{-1}})\) the equation becomes
\(Y^qZ+YZ^q=X^{q+1}\), giving the second row on \(Z=1\).
Thus the first two rows have \(i(\sigma)=0\) and \(2\),
respectively.

Finally suppose \(d=3\) and \(\lambda\notin\mu_{q+1}^3\).
Then \(3\mid q+1\), and every eigenvalue \(u\) satisfies
\[
 u^{q+1}=\lambda^{(q+1)/3}\in\mu_3\setminus\{1\}.
\]
Taking \(v=u\) in the pairing identity shows that all three
eigenlines are isotropic, so \(i(\sigma)=3\). None is defined
over \(k\), since \(u\in k\) would give \(u^{q+1}\in\F_q^\times\)
and \(3\nmid q-1\). The matrix in the last row has cube
\(\lambda I\) and realizes this case.

The wild orbit of \(A_q\) on \(\HH_q\) is \(\HH_q(k)\).
By Corollary~\ref{cor:short-orbits}, all these nonrational
fixed points lie in a single tame short orbit. Their stabilizers
are conjugate and cyclic \cite[Proposition~3.8.5(e)]{Stichtenoth},
so their unique subgroups of order three are conjugate.
\end{proof}

\begin{lemma}\label{lem:order-three}
Let \(q\ge27\) and consider the quotients \(\HH_q/U\).
\begin{enumerate}
\item For \(|U|=3\) the largest genus is \(\gamma_3\).
If \(q\equiv1\pmod3\), this is the only genus.
Otherwise the second largest genus is \(q(q-3)/6\) for \(3\mid q\)
and \(\gamma_3-1\) for \(q\equiv2\pmod3\).
\item For \(|U|=4\) the largest genus is \(\lfloor(q^2-2q+5)/8\rfloor\).
\end{enumerate}
For each pair of order and genus listed above, the subgroups
\(U\) are cyclic and form a single conjugacy class in \(A_q\).
\end{lemma}
\begin{proof}
For degree three see \cite[Theorem~2.1 and Proposition~2.3]{CKT2000}.
We treat both degrees together, including \(3\mid\gcd(q+1,q^2-q+1)\).
Write \(d=|U|\) and \(g=g(\HH_q/U)\).
By Lemma~\ref{lem:unitary-different}, every involution contributes
\(i_2=q+1+\mathbf 1_{p=2}\) to the degree of the different.
If \(U\) is cyclic, put \(f=i(\sigma)\) for either generator
\(\sigma\). If \(U\) is a Klein four group, put \(f=i_2\).
The different has degree \((d-3)i_2+2f\), so the Hurwitz genus formula gives
\[
 2dg=
 \begin{cases}
   q^2-q+4-2f, &d=3,\\
   q^2-2q+5-\mathbf 1_{p=2}-2f, &d=4 .
 \end{cases}
\]
Thus maximizing \(g\) for fixed \(d\) amounts to minimizing \(f\).

If \(p\mid d\), conjugate \(U\) into \(A_1(P_\infty)\).
By Lemmas~\ref{lem:unipotent-genus}
and~\ref{lem:abelian-subgroups-U}\textup{(ii)}, every \(\sigma=[1,v,c]\)
with \(v\ne0\) has order \(d\) and \(i(\sigma)=2\).
These elements are conjugate. By \eqref{eq:scalar-conjugation}, the scalars
\(\delta_\lambda\) act transitively on the nonzero values of \(v\).
For fixed \(v\ne0\), conjugation by \(A_1(P_\infty)\) varies \(c\)
over its entire coset modulo \(Z\), since \([v,k]=Z\)
by \eqref{eq:comm}.
The nonidentity elements \([1,0,c]\) are elations. They are
conjugate by surjectivity of the norm and contribute \(q+2\).

If \(p\nmid d\), Klein four groups and groups generated by a
homology give \(f=q+1\). By Lemma~\ref{lem:homology-normalizer},
a homology of order \(d\) exists precisely when \(d\mid q+1\).
Combining these cases with Lemma~\ref{lem:tame-small-orders} gives
the possible values of \(f\) for \(d=3\) and its minimum for \(d=4\).
\[
 \setlength{\arraycolsep}{5pt}
 \renewcommand{\arraystretch}{1.15}
 \begin{array}{c|ccc}
 q\bmod 3 &0&1&2\\ \hline
 f\ (d=3)&\{2,q+2\}&\{2\}&\{0,3,q+1\}
 \end{array}
 \qquad
 \begin{array}{c|ccc}
 q\bmod 4 &0&1&3\\ \hline
 \min f\ (d=4)&2&2&0
 \end{array}
\]
For \(d=3\), the least \(f\) gives \eqref{eq:third-genus}.
The next genus is lower by \((q+2-2)/3=q/3\) for \(3\mid q\)
and by \((3-0)/3=1\) for \(q\equiv2\pmod3\).
For \(d=4\), the stated floor follows from
\[
 0\le\mathbf 1_{p=2}+2\min f\le5<8 .
\]
In each case the subgroups attaining the specified genus
are cyclic and conjugate.
\end{proof}

\begin{proof}[Proof of Theorem~\ref{th:third} and Corollary~\ref{cor:four-genera}]
Uniqueness for \(\gamma_1\) and \(\gamma_2\) is due to
R\"uck and Stichtenoth \cite{RS1994} and Korchm\'aros and Torres
\cite[Theorem~1]{KT2002}, respectively.
Since \(\mathcal G_q(1)=\{\gamma_1\}\) and
\(\mathcal G_q(2)=\{\gamma_2\}\), Corollary~\ref{cor:degree-intervals}
and Lemma~\ref{lem:order-three} give
\(\gamma_3=\max\mathcal G_q(3)\) and
\[
 \gamma_4=
 \begin{cases}
  \max(\mathcal G_q(3)\setminus\{\gamma_3\}),&q\not\equiv1\pmod3,\\
  \max\mathcal G_q(4),&q\equiv1\pmod3,\ q\ge64 .
 \end{cases}
\]
In each case Lemma~\ref{lem:order-three} gives one conjugacy class
of subgroups for each genus, hence one isomorphism class of quotients.

It remains to compute the gap for \(q\equiv1\pmod3\).
Since \(\gamma_3=q(q-1)/6\) and \((q+1)^2\equiv1,4\) or \(16\pmod{24}\),
\[
 \gamma_3-\gamma_4
 =\left\lceil\frac{(q+1)^2-16}{24}\right\rceil
 =\left\lfloor\frac{(q+1)^2}{24}\right\rfloor .\qedhere
\]
\end{proof}


\paperpart{III}{Maximal curves with many automorphisms}

In every characteristic we classify the maximal curves with
\({\lvert\Aut(X)\rvert>\sqrt q\,N(X)}\). For \(p\ge5\)
and \(h\ge4\), lowering the threshold to \(N(X)\) gives the same
curves. For curves outside Table~\ref{tab:classification}, we obtain
a sharp lower bound for \(N(X)-\lvert\Aut(X)\rvert\) by studying
the action of a Sylow \(p\)-subgroup on the rational places.


\section{Normalizers and the size of the wild orbit}\label{sec:orbit}

We prove Theorem~\ref{thm:gap}\textup{(i)} together with the
following classification by group order.

\begin{theorem}\label{thm:group}
Let \(q\ge125\). The maximal curves \(X/k\) of genus at least two with
\(\lvert\Aut(X)\rvert>q^3\) are precisely
\begin{enumerate}
\item the central quotients \(\HH_q/W\) with \(r=q/|W|\ge2\)
      and the homology quotients \(\HH_q/C_m\) with \(r=(q+1)/m\ge2\)
      in Table~\ref{tab:classification}\textup{(a)},
\item when \(q=a^3\), the curves \(Z_{a,d}\) with \(d\mid a^2-a+1\)
      and \(d<a\).
\end{enumerate}
\phantomsection\label{nt:hyperelliptic}%
Of these curves, only the quotient with \(r=2\) in \textup{(i)}
is hyperelliptic. Up to isomorphism it is given by
\[
                   E_q:\qquad v(1-v)=t^{q+1}.
\]
\end{theorem}

Throughout the classification \(q\ge125\) and \(X/k\) is maximal
of genus \(g(X)\ge2\). A normalizer estimate settles the range
\(g(X)>g_*(q)\). For the remaining curves we determine the length
of the wild orbit by comparing the stabilizers of points on the
rational orbits.

\subsection{The three families}\label{sec:three-families}
The two families in Table~\ref{tab:classification}\textup{(a)}
can be treated using subgroups of their automorphism groups.
For part~\textup{(b)} we use the exact group order.

\begin{lemma}\label{lem:listed-quotients}
Let \(X\) be a central or homology quotient in
Table~\ref{tab:classification}\textup{(a)} with \(r\ge2\).
Then \(2g(X)\) is \(q(r-1)\) or \((q-1)(r-1)\), respectively, and
\begin{equation}\label{eq:two-lower}
 \lvert\Aut(X)\rvert\ge
 \begin{cases}
 q^2(q+1)r & \text{for a central quotient},\\
 q(q^2-1)r & \text{for a homology quotient}.
 \end{cases}
\end{equation}
Both lower bounds exceed \(q^3\) and are
at least \(q(q+1)(2g(X)+q-1)\).
\end{lemma}
\begin{proof}
For \(X=\HH_q/W\), \eqref{eq:p-genus} gives \(2g(X)=q(r-1)\).
Since \(W\le Z(U)\), the group \(U=A_1(P_\infty)\) centralizes \(W\).
By \eqref{eq:scalar-conjugation}, so does every \(\delta_\lambda\)
with \(\Nm(\lambda)=1\). The group they induce on \(X\) has order
\(q^3(q+1)/|W|=q^2(q+1)r\).

For \(X=\HH_q/C_m\), each nonidentity element of \(C_m\) fixes
exactly the \(q+1\) points where its axis meets \(\HH_q\).
The Hurwitz genus formula gives \(2g(X)=(q-1)(r-1)\).
By Lemma~\ref{lem:homology-normalizer}, the normalizer of \(C_m\)
has order \(q(q-1)(q+1)^2\) and acts on \(X\) with kernel \(C_m\).
Dividing by \(m=(q+1)/r\) gives the second bound.
The comparisons follow by substitution.
\end{proof}

\begin{lemma}\label{lem:tower-orders}
For \(q=a^3\) and \(d\mid L=a^2-a+1\), the quotient of
\(\GK_a\) in \eqref{eq:gk-tower} has the model
\begin{equation}\label{eq:gk-quotient-model}
 Z_{a,d}:\qquad v^a+v=u^{a+1},\qquad z^{L/d}=u^{a^2}-u .
\end{equation}
The projection \(Z_{a,d}\to\HH_a\) has degree \(L/d\).
If \(d<L\), it is totally ramified over \(\HH_a(\F_{a^2})\)
and unramified elsewhere. For every \(d\mid L\) we have
\begin{gather}
 2g(Z_{a,d})-2=(q+1)\left(\frac{a^2-1}{d}-1\right),\label{eq:genus-gk-quotient}\\
 \lvert\Aut(Z_{a,d})\rvert=\frac{q(q+1)^2(a-1)}d
                =L(N(Z_{a,d})-q-1).\label{eq:cyclic-order}
\end{gather}
In particular \(\lvert\Aut(Z_{a,d})\rvert>q^3\) if and only if \(d<a\).
\end{lemma}
\begin{proof}
The model follows by taking the \(d\)-th power of the last
coordinate on \(\GK_a\). The function \(u^{a^2}-u\) on \(\HH_a\)
has simple zeros at the \(q\) affine \(\F_{a^2}\)-rational points
and a pole of order \(q\) at infinity. For \(d<L\), the degree
and ramification follow from the formulas for Kummer extensions
\cite[Proposition~3.7.3(a), (b)]{Stichtenoth}, since \(L/d\mid q+1\).
The Hurwitz genus formula
\[
 2g(Z_{a,d})-2=\frac Ld\bigl(a(a-1)-2\bigr)
                  +(q+1)\left(\frac Ld-1\right)
\]
simplifies to \eqref{eq:genus-gk-quotient}.

For \(d<L\), take \(n=3\) and \(s=d\) in
\cite[Theorem~1.1]{MTZ}, with \(a\) in place of their \(q\).
This gives the group order in \eqref{eq:cyclic-order}, first
computed for \(d=1\) in \cite[Theorem~6]{GK2009}. For \(d=L\) use
the order of \(\Aut(\HH_a)\). The second equality in \eqref{eq:cyclic-order}
follows from maximality and \eqref{eq:genus-gk-quotient}.
Finally,
\[
 \lvert\Aut(Z_{a,d})\rvert>q^3\quad\Longleftrightarrow\quad
 d<(a-1)(1+1/q)^2 ,
\]
and the right endpoint lies strictly between \(a-1\) and \(a\).
\end{proof}

For every maximal \(X\) of genus at least two,
\(N(X)>(q+1)^2\) and \(q/(q^{1/3}+1)>\sqrt q\). Hence
\begin{equation}\label{eq:point-comparison}
 \frac{q+1}{q^{1/3}+1}\bigl(N(X)-q-1\bigr)
    >\frac{q}{q^{1/3}+1}N(X)>\sqrt q\,N(X).
\end{equation}
Since \(N(X)-q-1=q(2g(X)+q-1)\), the left side is less than
both bounds in \eqref{eq:two-lower}. For \(q=a^3\) the prefactor
is \(L\), so by \eqref{eq:cyclic-order} the left side equals
\(\lvert\Aut(X)\rvert\) for every \(X=Z_{a,d}\) with \(d\mid L\).
This proves sufficiency in
Theorems~\ref{thm:gap}\textup{(i)} and~\ref{thm:group}.

\begin{lemma}\label{lem:small-genus-quotients}
Let \(q\ge125\) and let \(X\) be a curve in Table~\ref{tab:classification}.
Then \(2g(X)\le q\) if and only if \(X\cong E_q\) or, when
\(q=a^3\), \(X\cong\HH_a\). The quotients with \(r=2\) in
part~\textup{(a)} are all isomorphic to \(E_q\), and the corresponding
quotient maps \(\HH_q\to E_q\) have degree \(\lceil q/2\rceil\).
\end{lemma}
\begin{proof}
In Table~\ref{tab:classification}\textup{(a)}, Lemma~\ref{lem:listed-quotients}
gives \(2g(X)\le q\) precisely when \(r=2\). In part~\textup{(b)},
a proper divisor \(d\) of the odd integer \(L=a^2-a+1\) satisfies
\((a^2-1)/d>L/d\ge3\), so \(2g(Z_{a,d})>q\) by \eqref{eq:genus-gk-quotient}.
Only \(Z_{a,L}=\HH_a\) remains, with \(2g=a(a-1)<q\).

Suppose \(r=2\). For odd \(q\) we have \(m=(q+1)/2\).
In the Fermat model \(u^{q+1}+w^{q+1}=1\), the quotient by
\(C_m\) has coordinates \(u^m,w\). Putting \(u^m=2v-1\) and
\(w=2t\) gives \(v(1-v)=t^{q+1}\).

For even \(q\) we have \(|W|=q/2\). By trace duality and
\eqref{eq:scalar-conjugation}, all index-two subgroups of \(Z=\F_q\) are
conjugate under the scalar automorphisms \(\delta_\lambda\).
For \(W=\ker\Tr_{\F_q/\F_2}\), the quotient has coordinates
\(t=x\) and \(v=\sum_{i=0}^{h-1}y^{2^i}\), with
\(v^2+v=y^q+y=t^{q+1}\).
\end{proof}

\subsection{Normalizers of subgroups of the unitary group}\label{sec:normalizers}

\begin{proposition}\label{prop:large-normalizer}
Let \(q\ge125\) and let \(X/k\) be maximal of genus \(g>g_*(q)\).
Then \(X\cong\HH_q/H\) for some \(H\le A_q\). For every such
presentation we have
\begin{equation}\label{eq:large-quotient-degree}
 d=|H|<(2q)^{1/3},\qquad \Aut(X)\cong N_{A_q}(H)/H .
\end{equation}
If \(X\) lies outside Table~\ref{tab:classification}\textup{(a)}, then
\[
           \lvert\Aut(X)\rvert\le2(q+1)^2<\min\{g^2,N(X)/2\}.
\]
Equality in the first inequality holds precisely when \(3\mid q+1\)
and \(H\) is conjugate in the Fermat model to
\(\langle\operatorname{diag}(1,\omega,\omega^2)\rangle\)
for a primitive cube root \(\omega\).
\end{proposition}

When \(\mathrm O_p(H)=1\), we bound the normalizer using triangles
in \(\PP^2(K)\) or pairs of elements of order \(p\) in \(H\).
Otherwise the normalizer stabilizes the unique point of \(\HH_q\)
fixed by \(\mathrm O_p(H)\).

The next two lemmas hold for every \(q>2\).
In Fermat coordinates the polar line \(R^{\perp_{\mathrm H}}\) of
\(R\in\PP^2(k)\) has equation \(R^{[q]}\cdot X=0\).

\begin{lemma}\label{lem:homology-centers}
Suppose every nonidentity element of \(H\le A_q\) is a homology.
If two of them have distinct centers, then \(p\ne2\) and \(H\)
is conjugate to the Klein four group of coordinate sign changes
in the Fermat model.
\end{lemma}
\begin{proof}
Choose matrices \(M_R,M_S\) representing two homologies with
distinct centers \(R,S\), normalized to act as the identity on the
two-dimensional subspaces defining their axes. In
\(M_RM_S-I=(M_R-I)M_S+(M_S-I)\), the images of the two summands
are the distinct one-dimensional subspaces \(R,S\) of \(k^3\).
Consequently
\[
 \ker(M_RM_S-I)=\ker(M_R-I)\cap\ker(M_S-I),\qquad
 \operatorname{im}(M_RM_S-I)=\langle R,S\rangle .
\]
The product is a homology with a one-dimensional \(1\)-eigenspace.
Its other eigenspace is therefore \(\langle R,S\rangle\), so
\(M_RM_S\) fixes \(S\) projectively. Thus \(M_R\) fixes \(S\),
proving \(R\perp S\) by Lemma~\ref{lem:homology-normalizer}.

In an orthogonal basis starting with \(R,S\), both
\(\operatorname{diag}(\alpha^{\pm1},\beta,1)\) represent
homologies, with \(\alpha,\beta\ne1\). Hence
\(\alpha=\beta=\alpha^{-1}=-1\) and \(p\ne2\).
Every further center is perpendicular to both \(R\) and \(S\).
Thus all elements are coordinate sign changes, and the first
two generate the Klein four group.
\end{proof}

A triangle is an unordered triple of noncollinear points.
A triangle in \(\PP^2(k)\) is \emph{self-polar} if the polar
line of each vertex is the opposite side, or equivalently if
the vertices are pairwise orthogonal \cite[Section~2, (III)]{MZ}.

\begin{lemma}\label{lem:unitary-triangle}
The setwise stabilizer in \(A_q\) of a triangle in \(\PP^2(K)\)
has order at most \(6(q+1)^2\), with equality precisely for
self-polar triangles in \(\PP^2(k)\).
\end{lemma}
\begin{proof}
Choose vectors \(v_1,v_2,v_3\) for the vertices in Fermat coordinates.
The Gram matrix \(M=((v_i^{[q]})^{\mathsf t}v_j)_{ij}\) is invertible,
so some permutation \(\pi\) satisfies \(M_{i,\pi(i)}\ne0\) for all \(i\).
A unitary lift fixing each vertex has eigenvalues \(t_i\) satisfying
\[
 t_i^q t_j=1\quad\text{if }M_{ij}\ne0,\qquad t_{\pi(i)}=t_i^{-q}.
\]
Each cycle of length \(\ell\) gives at most \(q^\ell-(-1)^\ell\)
choices for its eigenvalues. The pointwise stabilizer thus has order
at most
\[
 \frac{1}{q+1}\prod_{C\text{ cycle of }\pi}
      \bigl(q^{|C|}-(-1)^{|C|}\bigr)\le(q+1)^2,
\]
since each projective element has \(q+1\) unitary lifts.
Permuting the vertices gives the required bound.

Equality requires three cycles of length one and all choices of
norm-one \(t_i\). Hence \(M\) is diagonal. For each \(i\), both
\(v_i^{[q^2]}\) and \(v_i\) satisfy the two independent equations
\((v_j^{[q]})^{\mathsf t}X=0\) for \(j\ne i\). Thus each vertex is
\(k\)-rational and the triangle is self-polar. Conversely, for a
self-polar triangle choose orthonormal representatives over \(k\).
The unitary monomial matrices in this basis attain the bound.
\end{proof}

\begin{lemma}\label{lem:centralizers}
Let \(q\ge125\) and let \(H\le A_q\) have order \(1<d<(2q)^{1/3}\).
Assume \(\mathrm O_p(H)=1\).
If the nonidentity elements of \(H\) are not all homologies
with a common center, then
\[
       |N_{A_q}(H)/H|\le \frac{6(q+1)^2}{d}\le 2(q+1)^2 .
\]
Equality \(|N_{A_q}(H)/H|=2(q+1)^2\) holds precisely when
\(3\mid q+1\) and
\(H\) is conjugate in the Fermat model to
\(\langle\operatorname{diag}(1,\omega,\omega^2)\rangle\)
for a primitive cube root \(\omega\).
\end{lemma}
\begin{proof}
Write \(N=N_{A_q}(H)\). We have \(d\ge3\), since an involution
is either a \(p\)-element or a homology. If \(N\) preserves a
triangle, Lemma~\ref{lem:unitary-triangle} gives \(|N|\le6(q+1)^2\).

Suppose that \(N\) preserves no triangle. We will exhibit an
ordered pair \(\xi\) with at most \(9d^2\) images under \(N\)
and stabilizer of order at most \(q+1\). This gives
\[
 |N|=|N\cdot\xi|\,|N_\xi|
     \le9d^2(q+1)<6(q+1)^2,
\]
since \(d<(2q)^{1/3}\) and \(q\ge125\).

If \(p\mid d\), take \(\xi=(\sigma,\tau)\) with \(\sigma,\tau\in H\)
of order \(p\) and with distinct fixed points. If all elements of
order \(p\) in \(H\) fixed the same point, \(H\) would stabilize it.
After conjugation we would have \(H\le A(P_\infty)\), so
\(1\ne H\cap U\triangleleft H\), contrary to \(\mathrm O_p(H)=1\).
Under conjugation \(N\cdot\xi\subseteq H^2\).
Move the fixed points to \(P_\infty\) and \((0,0)\), respectively,
and write \(\sigma=[1,v,c]\). Only scalar automorphisms fix both
points, so \eqref{eq:scalar-conjugation} gives
\[
 N_\xi=C_N(\sigma)\cap C_N(\tau)
 \ \le\ \{\delta_\lambda:\lambda v=v,\ \lambda^{q+1}c=c\}.
\]
Since \((v,c)\ne(0,0)\), we have \(|N_\xi|\le q+1\).

If \(p\nmid d\), some element of \(H\) has three distinct
eigenvalues. Otherwise all nonidentity elements would be homologies
and their centers would form an \(N\)-invariant triangle by
Lemma~\ref{lem:homology-centers}. The three fixed points in
\(\PP^2(K)\) of an element with distinct eigenvalues form a
triangle \(T\). Take \(\xi\) to consist of \(T\) and a distinct
\(N\)-translate, with the vertices of each ordered.
Each such element gives the same
triangle as its inverse and has order greater than two. Hence
\[
            |N\cdot\xi|\le\bigl(6(d-1)/2\bigr)^2<9d^2 .
\]
In coordinates given by the first triangle, \(N_\xi\) is diagonal
and fixes a fourth point. Two specified diagonal entries must
therefore agree. Its nonidentity elements are homologies with a
common center, so \(|N_\xi|\le q+1\) by
Lemma~\ref{lem:homology-normalizer}.

Equality \(|N/H|=2(q+1)^2\) requires \(d=3\) and equality in
Lemma~\ref{lem:unitary-triangle}. Since \(p\ne3\), the three fixed
points of a generator form an \(N\)-invariant self-polar triangle.
Choose orthonormal representatives over \(k\). In this basis a generator of \(H\)
has diagonal entries \(1,\omega,\omega^2\) up to scalars and
permutation, so \(3\mid q+1\). Conversely, all unitary monomial
matrices normalize this projective group.
\end{proof}

Next let \(P=\mathrm O_p(H)\ne1\). Conjugate \(H\) so that \(P\)
fixes \(P_\infty\). With \(U=A_1(P_\infty)\), Lemma~\ref{lem:pcore-conjugacy}
gives \(N_{A_q}(H)\le A(P_\infty)\) and \(H\cap U=P\).
Write \(Z=Z(U)\), \(V=\mathcal V_P\) and \(W=\mathcal W_P\)
as in Section~\ref{sec:orbits}.
For \(0\ne W\le Z\), recall the field of scalars
\begin{equation}\label{eq:scalar-field}
 F_W=\{\lambda\in\F_q:\lambda W\subseteq W\}.
\end{equation}
It is a finite subring of \(\F_q\) containing \(1\), hence a
field. Its multiplicative group is the stabilizer of \(W\) in
\(\F_q^\times\). For \(\sigma\in A(P_\infty)\) put \(a=\rho(\sigma)\).
Since \(U\) acts trivially on \(U/Z\) and \(Z\), \eqref{eq:scalar-conjugation}
shows that \(u\mapsto\sigma^{-1}u\sigma\) acts on these groups by
\(a\) and \(\Nm(a)\), respectively.

\begin{lemma}\label{lem:point-normalizer}
Let \(H\le A_q\) have nontrivial \(p\)-core \(P\) fixing \(P_\infty\).
If \(H\nleq Z\), then \(\lvert N_{A_q}(H)/H\rvert<q(q+1)\).
If \(H\le Z\), then \(H=W\) and
\[
             N_{A_q}(W)=U\rtimes\Nm^{-1}(F_W^\times).
\]
\end{lemma}
\begin{proof}
Put \(N=N_{A_q}(H)\). Since \(N\le A(P_\infty)\), we have
\(|N|=|N_U(H)|\,|\rho(N)|\).
As \(P\) is characteristic in \(H\), we have \(N_U(H)\le N_U(P)\)
and \(\rho(N)V=V\).
If \(V\ne0\), then \(\rho(N)\) acts freely on \(V\setminus\{0\}\).
Hence Lemma~\ref{lem:unipotent-lift-orbits} gives
\[
     |N|\le q^2|W|(|V|-1)<q^2|P| .
\]

Suppose \(V=0\), so \(P=W\). By Lemma~\ref{lem:pcore-conjugacy}
and \eqref{eq:scalar-conjugation}, \(N_{A_q}(W)\) is the inverse
image of \(F_W^\times\) under \(\Nm\circ\rho\). This proves the
assertion for \(H=W\).
Otherwise \(N\le N_{A_q}(W)\) and we may choose \(\sigma\in H\)
with \(\rho(\sigma)=\lambda\ne1\).
For \(u\in N_U(H)\) we have
\[
 \sigma^{-1}u\sigma u^{-1}\in H\cap U=W
 \quad\Longrightarrow\quad (\lambda-1)\varphi(u)=0 .
\]
Thus \(N_U(H)\le Z\). Since \(F_W^\times\) acts freely on
\(W\setminus\{0\}\), we get
\[
       |N|\le q(q+1)|F_W^\times|<q(q+1)|W| .\qedhere
\]
\end{proof}

\begin{proof}[Proof of Proposition~\ref{prop:large-normalizer}]
By Theorem~\ref{th:main}\textup{(ii)}, \(X\cong\HH_q/H\) for some
\(H\le A_q\). Since \(q\ge125\), \eqref{eq:threshold} gives
\(2g>2g_*(q)>\tfrac56 q^{5/3}\). Thus every such presentation satisfies
\[
 d=|H|=\left\lfloor\frac{q^2}{2g}\right\rfloor
     <\tfrac65q^{1/3}<(2q)^{1/3}<q/3 .
\]
Corollary~\ref{cor:hermitian-covers} now gives
\(\Aut(X)\cong N_{A_q}(H)/H\).

Since \(g>g_*(q)>2q\), we have \(g^2>4q^2\) and
\(N(X)/2>5q^2/2>2(q+1)^2\).
Suppose \(X\) lies outside Table~\ref{tab:classification}\textup{(a)}.
Then \(H\ne1\) and its nonidentity elements are not all homologies
with a common center. If \(\mathrm O_p(H)=1\), Lemma~\ref{lem:centralizers} gives
the bound and the equality case. Otherwise conjugate \(H\)
into \(A(P_\infty)\) by Lemma~\ref{lem:pcore-conjugacy}. Since \(H\) is
not contained in \(Z\), Lemma~\ref{lem:point-normalizer}
gives \(\lvert\Aut(X)\rvert<q(q+1)\).
\end{proof}

\subsection{Reduction to an orbit of size \texorpdfstring{\(q+1\)}{q+1}}
\label{sec:orbit-reduction}

\begin{lemma}\label{lem:tame-hurwitz}
Let \(q\ge125\) and let \(X/k\) be maximal of genus \(g\ge2\).
If \(G\le\Aut(X)\) satisfies \(|G|\ge N(X)/2\), then \(p\mid |G|\).
\end{lemma}
\begin{proof}
Since \(N(X)/2>qg>84(g-1)\), the assertion follows from the
Hurwitz bound for tame automorphism groups
\cite[Theorem~11.56]{HKT2008}.
\end{proof}

We give a direct proof of the transitive case recalled in
Subsection~\ref{sec:group-list}.

\begin{lemma}\label{lem:transitive}
Let \(q\ge125\) and let \(X/k\) be a maximal curve of genus \(g\ge2\).
If \(\Aut(X)\) acts transitively on \(X(k)\), then \(X\cong \HH_q\).
\end{lemma}
\begin{proof}
Write \(G=\Aut(X)\). Transitivity gives \(|G|\ge N(X)\), so
\(p\mid |G|\) by Lemma~\ref{lem:tame-hurwitz}.
In the notation of Section~\ref{sec:models}, we have
\(\Omega=X(k)\) and \(|G|=N(X)s\mu\).
Put \(\delta=(2g-2)/N(X)<1/q\). With \(e_0\) as in
Corollary~\ref{cor:short-orbits}, \eqref{eq:short-orbits} gives
\[
                 \frac{1+\delta-\Delta}{s\mu}=-\frac{1}{e_0} .
\]
Thus \(\Delta\ge2\), and with \(I=\Delta/\mu\) as in
\eqref{pre:index} we obtain
\[
 e_0\delta=e_0(\Delta-1)-s\mu\in\mathbb Z_{>0},\qquad
 \frac{s}{e_0 I}=1-\frac{1+\delta}{\Delta}.
\]
Thus \(e_0>q\) and \(s\ge e_0 I(1-\delta)/2>(q-1)/2\).
Now \(\Delta\ge s-1\) gives
\[
 0<e_0 I-s=\frac{s(1+\delta)}{\Delta-1-\delta}
         \le\frac{s(1+\delta)}{s-2-\delta}<2 .
\]
Hence \(e_0 I=s+1\). Substituting \(e_0\Delta=(s+1)\mu\) into
\(e_0\delta=e_0(\Delta-1)-s\mu\) and using \eqref{pre:hurwitz},
we obtain
\[
 \mu=e_0(1+\delta)\ge q+2,\qquad
 (s+1)\delta=2g-2-2s\,g(X/S)\in 2\mathbb Z_{>0}.
\]
Consequently \(s\ge2q\). If \(g(X/S)>0\),
\eqref{eq:tame-genus-bound} and Ihara's bound would imply
\(2q^2\le s(\mu-2)\le4g\le2q(q-1)\).
Thus \(g(X/S)=0\), so \((s+1)\delta=2g-2\) and \(N(X)=s+1\).

The free action of \(S\) on \(X(k)\setminus\{P\}\) is therefore
transitive. By Lemma~\ref{lem:transitive-p}, we may write
\(X=\HH_q/W\) with \(W\le Z\). If \(W\ne0\), every automorphism
of \(X\) lifts to \(N_{A_q}(W)\) by Corollary~\ref{cor:central-iso}.
This normalizer fixes \(P_\infty\), the unique fixed point of \(W\).
Thus \(\Aut(X)\) fixes its rational image, contrary to transitivity.
Hence \(X\cong\HH_q\).
\end{proof}

Now suppose \(G=\Aut(X)\) satisfies at least one of the inequalities
\[
 |G|>q^3,\qquad |G|>\sqrt q\,N(X).
\]
In either case \(|G|>N(X)/2\), since \(N(X)\le q^3+1\) by
Ihara's bound. Thus \(p\mid |G|\) by Lemma~\ref{lem:tame-hurwitz}.
If \(g=g(X)>g_*(q)\), Proposition~\ref{prop:large-normalizer}
places \(X\) in Table~\ref{tab:classification}\textup{(a)}.

\phantomsection\label{nt:orbit-count}%
Henceforth \(g\le g_*(q)\). Put \(T=q-1+2g\). Then
\[
 N(X)=q+1+qT,\qquad
 N(X)+2g-2=(q+1)T\le(q+1)^2(q^{2/3}-1)<q^{8/3}.
\]
Since \(N(X)>qT\), either group order hypothesis gives
\[
                     |G|>q^{1/3}(q+1)T .
\]

Use the notation of Section~\ref{sec:models}. The Sylow \(p\)-subgroup
\(S\) fixes \(P\), \(G_P=S\rtimes C\), and \(\Omega=GP\).
Write \(s=|S|\) and \(\mu=|C|\). Then \(\mu\mid q^2-1\) and
\[
 \Delta=s-1+2g-2s\,g(X/S),\qquad I=\Delta/\mu\in\mathbb Z_{>0}.
\]

We determine the orbits on \(X(k)\setminus\Omega\) and use
their stabilizers to bound \(|\Omega|\).

\begin{lemma}\label{lem:second-orbit}
The set \(X(k)\setminus\Omega\) is a single \(G\)-orbit. Its point
stabilizers have order \(e\) dividing \(q^2-1\), and
\begin{equation}\label{eq:orbitdata}
 (q+1)T=|\Omega|\Delta,\qquad N(X)=|\Omega|+|G|/e,\qquad
 \frac sI=\frac{|G|}{(q+1)T}>q^{1/3}.
\end{equation}
\end{lemma}
\begin{proof}
Since \(g\le g_*(q)<g(\HH_q)\), Lemma~\ref{lem:transitive}
gives \(X(k)\ne\Omega\). As
\[
          \frac{N(X)+2g-2}{|G|}-\frac Is
           =\frac{(q+1)T}{|G|}-\frac Is<\frac15 ,
\]
Corollary~\ref{cor:short-orbits} gives \(u_k=1\).
A short orbit disjoint from \(X(k)\) would contribute at least
\(1/2\) to the left side. Hence \((q+1)T/|G|=I/s\).
Applying the orbit--stabilizer theorem to the two rational orbits gives
\[
                 |G|=|\Omega|s\mu=e\bigl(N(X)-|\Omega|\bigr).
\]
Together with \(I=\Delta/\mu\), this gives \eqref{eq:orbitdata}.
At a point of the second orbit the stabilizer has order prime
to \(p\) and acts faithfully on the tangent space over \(k\),
so \(e\mid q^2-1\).
\end{proof}

Put \(J=eI\). Substituting \(N(X)=q+1+qT\) in
\eqref{eq:orbitdata} gives
\begin{equation}\label{eq:keyint}
 \frac sJ-\frac q{q+1}=\frac{q+1-|\Omega|}{(q+1)T}
                       =\frac1T-\frac1\Delta .
\end{equation}

\begin{lemma}\label{lem:orbit}
Either \(X\) is a central quotient as in
Theorem~\ref{thm:group}\textup{(i)}, or \(G\) acts doubly
transitively on \(\Omega\) and
\[
            |\Omega|=q+1,\quad s=q,\quad
            g(X/S)=0,\quad I=\frac{q+1}e=\frac{q(q+1)T}{|G|} .
\]
\end{lemma}
\begin{proof}
If \(|\Omega|=1\), Lemma~\ref{lem:second-orbit} gives
\(\Delta=(q+1)T=N(X)+2g-2\). By \eqref{pre:hurwitz},
\(N(X)-1=s-2s\,g(X/S)\le s\). Since \(s\le N(X)-1\), equality
holds and Lemma~\ref{lem:transitive-p} gives the central quotient.

Suppose \(|\Omega|>1\). The free action of \(S\) on
\(\Omega\setminus\{P\}\) gives \(|\Omega|\ge s+1\).
We also have \(|\Omega|\ge q+1\), since for \(s<q\) we have
\(\Delta<T\) by \eqref{pre:hurwitz} and hence \(|\Omega|>q+1\)
by \eqref{eq:orbitdata}. Thus \eqref{eq:keyint} gives \(J\ge s+s/q\).

We claim that \(J=s+\lceil s/q\rceil\). Otherwise
\(n=J-s-1\ge s/q\), so \(n\ge1\) and
\(5\le q^{1/3}<s\le nq\) by \eqref{eq:orbitdata}.
Since \(\Delta\ge s-1\), \eqref{eq:keyint} gives
\[
 n=\frac J\Delta-1+J\left(\frac1{q+1}-\frac1T\right)
 \le\frac{n+2}{s-1}+(s+n+1)\left(\frac1{q+1}-\frac1T\right).
\]
For fixed \(n,q,T\) the right side is convex in \(s\) on \([5,nq]\).
At the two endpoints it is bounded above, respectively, by
\[
 n\left(\frac34+\frac7{q+1}\right)<n,\qquad
 n+\frac3{q-1}+\frac1{q+1}-\frac qT<n ,
\]
since \(q\ge125\) and \(T<q^{5/3}\le q^2/5\). This proves the claim.

Suppose \(s<q\), so \(eI=J=s+1\). By Lemma~\ref{lem:second-orbit},
\(e>s/I>q^{1/3}\) and \(e\mid q^2-1\).
Write \(s=p^i\) and \(q=p^h\), and put \(a=p^{\gcd(i,h)}\). Then
\[
                   e\mid\gcd(s^2-1,q^2-1)=a^2-1 .
\]
Write \(s=a^j\). If \(j\) were even, we would have
\(s\equiv1\pmod e\), contrary to \(e\mid s+1\) and \(e>2\).
Thus \(j\) is odd and \(s\equiv a\pmod e\), so \(e\mid a+1\).
It follows that \(a\ge5\) and \(q<(a+1)^3<a^4\).
As \(q\) is also a power of \(a\), the inequalities
\(q^{1/3}<s<q\) force \(s=a\) and \(q=s^2\).
By \eqref{eq:keyint},
\[
 0<\frac1{s+1}-\frac1\Delta
   =\frac1{q+1}-\frac1T
   <\frac1{s^2+1}<\frac1{s+1}-\frac1{s+3},
\]
so \(s+1<\Delta<s+3\), contrary to \(\Delta\equiv s+1\pmod2\)
by \eqref{pre:hurwitz}.

Hence \(s\ge q\), so \(q\mid s\) and \(J=s(q+1)/q\).
By \eqref{eq:keyint}, \(|\Omega|=q+1\) and \(\Delta=T\).
Thus \(q\le s\le|\Omega|-1=q\), and \eqref{pre:hurwitz} gives
\(g(X/S)=0\). The formula for \(I\) follows from \eqref{eq:orbitdata}.
Since \(S\) acts regularly on \(\Omega\setminus\{P\}\), the action
of \(G\) is doubly transitive.
\end{proof}

\section{Recovering the equations from pole orders}\label{sec:absolute}

We continue with the second case of Lemma~\ref{lem:orbit}.
Thus \(G=\Aut(X)\) acts doubly transitively on \(\Omega\), with
\(|\Omega|=q+1\), \(|S|=q\) and \(X/S\) rational. We retain
\(g\le g_*(q)\) and the assumption that \(|G|>q^3\) or
\(|G|>\sqrt q\,N(X)\). We work over \(K\).

Let \(m\) be the least positive nongap at \(P\) and take a function
\(u\) with \((u)_\infty=mP\). The group \(S\) acts by translations
on \(u\). Let \(R\) be the kernel of this action. The two-point
stabilizer determines an equation for \(K(X)^R\) over \(K(X)^S\).
If \(R=1\), this equation gives a homology quotient of \(\HH_q\).
Otherwise the norm from \(K(X)\) to \(K(X)^R\) yields a Hermitian
equation.

\subsection{Artin--Schreier equations and the tangent character}

We first show that \(m<\mu\). Every \(C\)-orbit outside
\(\Omega\) has length \(\mu\). Thus, once we choose \(u\) with
\(C\)-invariant zero divisor, the inequality forces all its zeros
to lie in \(\Omega\) (Lemma~\ref{lem:first}).

We obtain the bound from the cover \(X/S_{D+1}\to X/S\), where
\(D\) is the first ramification jump of \(S\).
To find an equation for this cover, we start with a single
subextension of degree \(p\) and take a linear combination of
the translates of a generator under \(C\).

\begin{lemma}\label{lem:AS}
Let \(Y\to\PP^1_x\) be a Galois cover over \(K\) with elementary
abelian group \(B\) of order \(b=p^a>1\). Suppose the cover is
totally ramified at infinity with a single jump \(D\) and unramified
elsewhere. Assume that \(x\mapsto\zeta x\) lifts to an automorphism
\(\tau\) of \(Y\) with
\[
 \ord(\tau)=\ord(\zeta)=\mu>D,\qquad \ord(\zeta^D)>\sqrt b-1 .
\]
Then \(p\nmid D\). After rescaling \(x\), one can choose a
generator \(y\) of \(K(Y)/K(x)\) with \(\tau^*y=\zeta^D y\) and
\begin{equation}\label{eq:AS-form}
 y^b-y=F(x)=x^D+\sum_{i,j}c_{ij}x^{jp^i},\qquad \deg F\le bD/p ,
\end{equation}
where \(0<i<a\), \(1\le j\le D\) and \(p\nmid j\).
Only exponents \(jp^i>D\) congruent to \(D\) modulo \(\mu\)
occur in the sum.
If \(\mu\ge D\sqrt b\), then \(F=x^D\).
\end{lemma}
\begin{proof}
The group \(B\rtimes\langle\tau\rangle\) fixes the unique point
above infinity. By \eqref{pre:weight}, \(\mu\mid D(b-1)\), so
\(\eta=\zeta^D\) belongs to \(\F_b^\times\). Since
\(\ord(\eta)>\sqrt b-1\), we have \(\F_p(\eta)=\F_b\).

Choose a subextension of degree \(p\) with Artin--Schreier
equation \(w^p-w=f(x)\) \cite[Remark~3.7.9(b)]{Stichtenoth}.
In the partial fraction expansion of \(f\), a term \(ct^{pj}\)
with \(j>0\) and \(t=x\) or \(t=(x-\alpha)^{-1}\) can be replaced
by \(c^{1/p}t^j\) on replacing \(w\) by \(w-c^{1/p}t^j\).
Repeat this step and remove the constant term over \(K\).
Any remaining finite pole would ramify
\cite[Proposition~3.7.8]{Stichtenoth}.
Thus \(f=\sum_{p\nmid j}f_jx^j\) is a polynomial.
By Lemma~\ref{lem:quotient-jumps} the subextension has jump \(D\),
so \(\deg f=D\) by Lemma~\ref{lem:one-pole}. In particular
\(p\nmid D\). Rescale \(x\) so that \(f_D=1\).

Put
\[
 y=\frac1\mu\sum_{\nu=0}^{\mu-1}\eta^{-\nu}(\tau^\nu)^*w .
\]
Then \(\tau^*y=\eta y\). Since \(\eta^b=\eta\) and
\(w^b-w=\sum_{i=0}^{a-1}f(x)^{p^i}\), we obtain
\[
 y^b-y=\frac1\mu\sum_{\nu=0}^{\mu-1}\eta^{-\nu}
          \sum_{i=0}^{a-1} f(\zeta^\nu x)^{p^i}
       =\sum_{\substack{0\le i<a,\ 1\le j\le D\\jp^i\equiv D\pmod\mu}}
             f_j^{p^i}x^{jp^i}.
\]
As \(D<\mu\), the only term with \(i=0\) is \(x^D\).
All other terms have degree greater than \(D\) and at most
\(bD/p\), giving \eqref{eq:AS-form}.

If \(y\in K(x)\), then \(y\) is a polynomial of degree at most
\(D/p\). Since \(p\nmid D\), this would leave no term of degree
\(D\) in \(y^b-y\). Thus the homomorphism
\[
 B\longrightarrow(\F_b,+),\qquad \sigma\longmapsto\sigma^*y-y
\]
has nonzero image. Conjugation by \(\tau\) preserves \(B\), so
the image is stable under multiplication by \(\eta\). It is
therefore \(\F_b\), and \(y\) generates \(K(Y)\) over \(K(x)\).

If a term of degree \(jp^i>D\) occurs, then \(jp^i-D\) and
\(Dp^{a-i}-j\) are positive multiples of \(\mu\), since
\(\mu\mid D(b-1)\). Hence
\(\mu<D\min\{p^i,p^{a-i}\}\le D\sqrt b\).
\end{proof}

We return to the action of \(G\) on \(X\).

\begin{lemma}\label{lem:mu}
In the second alternative of Lemma~\ref{lem:orbit}, the least
positive nongap \(m\) at \(P\) satisfies \(m<\mu\).
\end{lemma}
\begin{proof}
By Lemma~\ref{lem:orbit-nongaps}, \(q\) is a nongap at \(P\).
Thus we may assume \(\mu\le q\), whence
\(\mu\le q-1\) since \(p\nmid\mu\). Now \(|G|=q(q+1)\mu<q^3\),
so \(|G|>\sqrt q\,N(X)\). By Lemma~\ref{lem:orbit} and \eqref{eq:orbitdata},
\[
          \frac{q+1}{I}=e=\frac{|G|}{N(X)-q-1}>\sqrt q .
\]
If \(e\le I\), then \(q<e^2\le q+1\), forcing
\(q=(e-1)(e+1)\). This is impossible for a prime power since
both factors exceed two and their gcd is at most two.
Thus \(I^2+I\le q+1\), whence \(I^2\le q-2\) for \(I\ge3\)
and trivially for \(I\le2\).

Put \(b_0=[S:S_{D+1}]\).
Since \(\mu I=\Delta\ge D(q-1)\), \eqref{pre:weight} gives
\[
 \sqrt q<\frac{q-1}I\le\frac{\mu}D\le
 \frac{\mu}{\gcd(\mu,D)}\le b_0-1 .
\]
By Lemma~\ref{lem:quotient-jumps}, the elementary abelian cover
\(X/S_{D+1}\to X/S\) has a single jump \(D\).
Choose \(P_0,C,z\) as in Lemma~\ref{lem:orbit-nongaps}.
The group \(C\) normalizes \(S_{D+1}\), so a generator of \(C\)
induces an automorphism of \(X/S_{D+1}\) lifting
\(z\mapsto\zeta z\) with \(\ord(\zeta)=\mu\).
Since \(\ord(\zeta^D)>\sqrt q\ge\sqrt{b_0}\)
and \(\mu>D\sqrt{b_0}\), Lemma~\ref{lem:AS} gives
\(y^{b_0}-y=z^D\) after rescaling \(z\). Pulling \(y\) back to \(X\) gives
\[
               m\le Dq/b_0<D\sqrt q<\mu .\qedhere
\]
\end{proof}

\subsection{The least positive nongap}

Fix \(P_0\in\Omega\setminus\{P\}\) and take \(C=G_{P,P_0}\).
Choose \(z\) as in \eqref{eq:orbit-coordinate} with \(s=q\).
Adding a constant to \(u\), we may assume that \(u(P_0)=0\).

\begin{lemma}\label{lem:least-pole-action}
We have \(m<q\), and \(c^*u=\lambda(c)u\) for \(c\in C\), where
\(\lambda=\chi^{-m}\). Each \(\sigma\in S\) acts by a translation
\(\sigma^*u=u+x_\sigma\). The homomorphism
\(x\colon S\to(K,+)\), \(\sigma\mapsto x_\sigma\), has kernel \(R\)
and nonzero image \(V\). It satisfies
\[
 x_{c\sigma c^{-1}}=\lambda(c)x_\sigma\qquad(c\in C).
\]
\end{lemma}
\begin{proof}
By Lemma~\ref{lem:orbit-nongaps}, \(q\) and \(q+1\) are nongaps
at \(P\). Thus \(m\le q\). If \(m=q\), the only nongaps up to
\(q+1\) are \(0,q,q+1\), so \cite[Corollary~10.8]{HKT2008}
gives \(2g=q(q-1)>2g_*(q)\), a contradiction.

For each \(\sigma\in G_P\), we have
\[
                  \sigma^*\mathcal L(mP)=\mathcal L(mP)=K\oplus Ku .
\]
Thus \(G_P\) acts affinely on \(u\). Since \(C\) fixes \(P_0\), each
\(c^*u\) is a scalar multiple of \(u\). Comparing leading coefficients
at \(P\) gives
\(c^*u=\chi(c)^{-m}u=\lambda(c)u\).
The \(p\)-group \(S\) acts by translations. The two transformation
laws give additivity and \(C\)-equivariance.
If \(V=0\), then \(u\in K(z)\) and \(q\mid m\), a contradiction.
\end{proof}

Write \(a=|R|\), so \(|V|=q/a\).

\begin{lemma}\label{lem:first}
We have the tower
\[
 \begin{tikzcd}[column sep=12mm]
 K(X)^S=K(z) \arrow[r,hook,"{q/a}"] & K(X)^R=K(z,u)
   \arrow[r,hook,"a"] & K(X).
 \end{tikzcd}
\]
Moreover, \(m=a\delta\) for a positive integer \(\delta\).
After rescaling \(z\),
\[
 B_V(u)=\prod_{x\in V}(u-x)=z^\delta,\qquad
 \operatorname{div}(u)=\delta\left(\sum_{Q\in RP_0}Q-aP\right).
\]
\end{lemma}
\begin{proof}
Since \(R\) is the stabilizer of \(u\) in \(S\), the tower
follows from the Galois correspondence.

By \eqref{eq:orbit-coordinate}, \(z\) is finite and nonzero
outside \(\Omega\), and \(C\) acts on \(z\) by a faithful character.
Thus every \(C\)-orbit outside \(\Omega\) has length \(\mu\).
By Lemma~\ref{lem:least-pole-action}, the zero divisor of \(u\)
is \(C\)-invariant. As \(m<\mu\) by Lemma~\ref{lem:mu}, this
divisor cannot contain any such orbit. Thus all zeros of \(u\)
lie in \(\Omega\setminus\{P\}\).

Since \(S\) acts regularly on \(\Omega\setminus\{P\}\) and
\(u(\sigma P_0)=x_\sigma\), the zeros of \(u\) form the orbit
\(RP_0\). Since \(R\) fixes \(u\), these \(a\) zeros have the same
order \(\delta\), whence \(m=a\delta\).

As \(V=-V\), we have
\[
 B_V(u)=\Nm_{K(z,u)/K(z)}(u)=\prod_{\sigma R\in S/R}\sigma^*u .
\]
The zero set of \(\sigma^*u\) is \(\sigma^{-1}RP_0\). As
\(\sigma R\) runs through \(S/R\), these sets partition
\(\Omega\setminus\{P\}\). Hence
\(\operatorname{div}(B_V(u))=\delta\operatorname{div}(z)\)
by \eqref{eq:orbit-coordinate}, and rescaling \(z\) gives the equation.
\end{proof}

By double transitivity, choose \(\iota\in G\) interchanging \(P\)
and \(P_0\). We compare \(u\) and \(\iota^*u\), first when \(R=1\).

\begin{corollary}\label{cor:translation-homology}
If \(R=1\), then \(m\mid q+1\) and \(X\) is \(k\)-isomorphic
to the homology quotient \(\HH_q/C_{(q+1)/m}\).
\end{corollary}
\begin{proof}
Lemma~\ref{lem:first} gives \(\operatorname{div}(u)=m(P_0-P)\) and \(B_V(u)=z^m\).
By minimality of \(m\), the class of \(P_0-P\) has order \(m\),
so \(m\mid q+1\) by \eqref{eq:fundamental}.

The divisor of \(u\) gives \(\iota^*u=\alpha/u\) for some
\(\alpha\in K^\times\). Since \(R=1\), the map \(u\) sends
\(\Omega\setminus\{P\}\) bijectively onto \(V\). Thus
\(x\mapsto\alpha/x\) permutes \(V\setminus\{0\}\). Hence the polynomial
\[
          T^{q+1}B_V(\alpha/T)
           =\alpha T\prod_{x\in V\setminus\{0\}}(\alpha-xT)
\]
has the same \(q\) simple roots as \(B_V(T)\) and is therefore
a scalar multiple of \(B_V(T)\).

By additivity, only powers \(T^{p^i}\) can occur in \(B_V(T)\).
If \(T^{p^i}\) occurred for \(0<i<h\), then so would
\(T^{q+1-p^i}\). This is impossible since \(q+1-p^i>1\) is prime
to \(p\). Hence \(B_V(T)=T^q+cT\) with \(c\ne0\).
Rescaling \(u\) and \(z\) over \(K\) gives \(u^q+u=z^m\).
This is the homology quotient in Table~\ref{tab:classification}\textup{(a)}
with \(r=m\). Lemma~\ref{lem:descent} descends the isomorphism to \(k\).
\end{proof}

\subsection{The norm from \texorpdfstring{\(K(X)\) to \(K(X)^R\)}{K(X) to the fixed field of R}}\label{sec:norm-kernel}

Suppose now that \(a>1\). Since \(\iota\) interchanges \(P\)
and \(P_0\), it normalizes \(C\). Put \(w=u/\iota^*u\) and
\(n=(a+1)\delta\).
To compute \(\operatorname{div}(w)\), we characterize the zeros and pole of \(u\)
by the lengths of their \(C\)-orbits on \(\Omega\).

\begin{lemma}\label{lem:lower}
We have \(\operatorname{div}(w)=n(P_0-P)\), and the divisor class of \(P_0-P\)
has order \(n\). In particular,
\begin{equation}\label{eq:order-two-points}
                        (a+1)\delta\mid q+1 .
\end{equation}
\end{lemma}
\begin{proof}
Since \(m=a\delta<\mu\) by Lemma~\ref{lem:mu} and \(a\) is a power of \(p\),
\begin{equation}\label{eq:multiplier-size}
              |\lambda(C)|=\frac{\mu}{\gcd(\mu,\delta)}
                        \ge\frac{\mu}{\delta}>a .
\end{equation}
Since \(C\) normalizes \(R\) and fixes \(P,P_0\), it preserves
\(RP_0\setminus\{P_0\}\), a set of size \(a-1\).
Off \(\{P\}\cup RP_0\) the value of \(u\) is finite and nonzero,
so each orbit there has length at least \(|\lambda(C)|\). Hence
\[
 \{P\}\cup RP_0=\{Q\in\Omega:|CQ|<a\}.
\]
As \(\iota\) normalizes \(C\), it preserves this set.
Writing \(\Sigma=P+\sum_{Q\in RP_0}Q\), Lemma~\ref{lem:first} gives
\[
 \operatorname{div}(u)=\delta\Sigma-nP,\qquad \operatorname{div}(\iota^*u)=\delta\Sigma-nP_0.
\]
Hence \(\operatorname{div}(w)=n(P_0-P)\). By minimality of \(m\), the order of
\([P_0-P]\) is at least \(m\). It divides \(n=m+\delta<2m\) and
therefore equals \(n\). The fundamental equivalence
\eqref{eq:fundamental} gives \eqref{eq:order-two-points}.
\end{proof}

\begin{lemma}\label{lem:kernel-norm}
The elements of \(R\) act on \(w\) by distinct translations
\(\rho^*w=w+B_\rho\). The monic additive polynomial
\(L_R(T)=\prod_{\rho\in R}(T+B_\rho)\) satisfies
\begin{equation}\label{eq:kernel-norm}
       L_R(w)=\Nm_{K(X)/K(X)^R}(w)=\kappa u^{a+1}
\end{equation}
for some \(\kappa\in K^\times\).
\end{lemma}
\begin{proof}
For \(1\ne\rho\in R\) let \(j=i_P(\rho)-1\).
Applying \eqref{pre:weight} to \(R\rtimes C\) at the jump \(j\)
gives \(j(a-1)\ge\mu>a\delta\). Thus \(j>\delta\), and \eqref{eq:pole-jump}
gives
\[
              v_P(\rho^*w-w)\ge j-n>-m .
\]
This difference has no other possible pole, so it is constant.
Only the identity of \(R\) fixes \(P_0\), the unique zero of \(w\).
Thus the homomorphism \(\rho\mapsto B_\rho\) is injective, and
\(L_R\) is the subspace polynomial of its image
(Subsection~\ref{sec:split-central}).
On \(X\), Lemmas~\ref{lem:first} and~\ref{lem:lower} give
\[
 \operatorname{div}\left(\prod_{\rho\in R}\rho^*w\right)
   =n\left(\sum_{Q\in RP_0}Q-aP\right)=(a+1)\operatorname{div}(u).
\]
This proves \eqref{eq:kernel-norm}.
\end{proof}

\begin{lemma}\label{lem:kernel-jumps}
For each \(\sigma\in S\) we have
\(\sigma^*w-w=A_\sigma u+B_\sigma\) with \(A_\sigma,B_\sigma\in K\)
and \(A_\sigma=0\) precisely for \(\sigma\in R\).
\end{lemma}
\begin{proof}
For \(\sigma\in S\setminus R\), apply \(\sigma^*\) to
\eqref{eq:kernel-norm} and subtract. Since \(\sigma^*u=u+x_\sigma\),
\begin{equation}\label{eq:norm-translation}
 L_R(\sigma^*w-w)
    =\kappa\bigl(x_\sigma u^a+x_\sigma^a u+x_\sigma^{a+1}\bigr).
\end{equation}
The right side has pole order \(am\) at \(P\), so \(\sigma^*w-w\)
has pole order \(m\). As \(\mathcal L(mP)=K\oplus Ku\), we obtain
\[
              \sigma^*w-w=A_\sigma u+B_\sigma,\qquad A_\sigma\ne0 .
\]
For \(\sigma\in R\) the difference is constant by
Lemma~\ref{lem:kernel-norm}.
\end{proof}

\begin{lemma}\label{lem:kernel-field}
After rescaling \(u,w\) we have \(w^a+w=u^{a+1}\) and
\(V=\F_{a^2}\). In particular \(q=a^3\).
\end{lemma}
\begin{proof}
Using \(A_\sigma\) from Lemma~\ref{lem:kernel-jumps}, choose
\(\sigma_0\in S\setminus R\) and rescale
\[
 (u,w)\longmapsto
 \left(\frac{u}{x_{\sigma_0}},\frac{w}{A_{\sigma_0}x_{\sigma_0}}\right).
\]
In these coordinates \(x_{\sigma_0}=A_{\sigma_0}=1\).
With \(V,L_R,\kappa\) taken in the new coordinates, comparison of the
nonconstant terms in \eqref{eq:norm-translation} for \(\sigma_0\)
gives \(L_R(u)=\kappa(u^a+u)\). Thus \(\kappa=1\)
and \(L_R(T)=T^a+T\) since \(L_R\) is monic.
Hence \(w^a+w=u^{a+1}\) by \eqref{eq:kernel-norm}.
For \(\sigma\in S\setminus R\), comparison of the coefficients
of \(u^a\) and \(u\) in \eqref{eq:norm-translation} gives
\[
        A_\sigma^a=x_\sigma,\qquad A_\sigma=x_\sigma^a,
        \qquad\text{hence}\quad x_\sigma^{a^2}=x_\sigma .
\]
These identities also hold on \(R\), since both coefficients
vanish there. As \(1\in V\) and \(\lambda(C)V=V\),
\[
       \F_p(\lambda(C))=\F_p[\lambda(C)]\subseteq V\subseteq\F_{a^2}.
\]
By \eqref{eq:multiplier-size}, \(\F_p(\lambda(C))\) has more than
\(a\) elements, so \(V=\F_{a^2}\) and \({q=a|V|=a^3}\).
\end{proof}

\begin{proof}[Conclusion of the proofs of Theorems~\ref{thm:gap}\textup{(i)}
and~\ref{thm:group}]
It remains to identify \(X\) for \(a>1\).
The stabilizer of \(w\) in \(R\) is trivial, so
\(K(X)=K(z,u,w)\). By Lemmas~\ref{lem:first} and~\ref{lem:kernel-field},
after rescaling \(z\) we have
\[
       w^a+w=u^{a+1},\qquad z^\delta=u^{a^2}-u .
\]
By \eqref{eq:order-two-points}, \(\delta\mid(q+1)/(a+1)=a^2-a+1\).
Thus \(X_K\cong (Z_{a,d})_K\) with \(d=(a^2-a+1)/\delta\).
By Lemma~\ref{lem:descent}, this isomorphism descends to \(k\).
Together with Corollary~\ref{cor:translation-homology}
and the reductions in Subsection~\ref{sec:orbit-reduction}, this proves
Theorem~\ref{thm:gap}\textup{(i)}. When \(|G|>q^3\),
\eqref{eq:cyclic-order} gives \(d<a\), completing the classification in
Theorem~\ref{thm:group}.

By Theorem~\ref{th:gonality}, every hyperelliptic maximal curve
over \(k\) satisfies \(2g\le q\). Since \(d<a<L\) in
Theorem~\ref{thm:group}\textup{(ii)}, Lemma~\ref{lem:small-genus-quotients}
leaves only \(E_q\), whose projection onto the \(t\)-line has degree two.
\end{proof}

\subsection{Extremality of the Giulietti--Korchm\'aros curve}

\begin{proof}[Proof of Corollary~\ref{th:absolute}]
Suppose \(X\) is not a Hermitian quotient. Theorem~\ref{th:main}\textup{(ii)}
gives the genus bound in \eqref{eq:extreme-bounds} and its equality case.
We claim that
\[
 \lvert\Aut(X)\rvert
 \le \frac{q+1}{q^{1/3}+1}\bigl(N(X)-q-1\bigr)
 \le q(q+1)^2(q^{1/3}-1).
\]
Outside Table~\ref{tab:classification}, the first inequality is
strict by Theorem~\ref{thm:gap}\textup{(i)} and \eqref{eq:point-comparison}.
All curves in row~\textup{(a)} are Hermitian quotients.
In row~\textup{(b)}, \eqref{eq:cyclic-order} gives equality, and
only \(Z_{a,L}=\HH_a\) is a Hermitian quotient by the proof of
Theorem~\ref{th:gk-tower}\textup{(i)}. Thus equality in the first
step holds precisely for \(Z_{a,d}\) with \(d<L\).

Since \(N(X)-q-1=q(2g+q-1)\) and
\(2g_*(q)+q-1=(q+1)(q^{2/3}-1)\), the genus bound gives the second
inequality, with equality precisely for \(q=a^3\) and \(X\cong\GK_a\).
\end{proof}

\section{Automorphism groups without a fixed point}\label{sec:coordinates}

In this section and the next we prove Theorem~\ref{thm:gap}\textup{(ii)}.
By Theorem~\ref{thm:gap}\textup{(i)}, the curves in
Table~\ref{tab:classification} have more than \(\sqrt q\,N(X)\)
automorphisms. Among the remaining curves we classify those with at
least \(N(X)-1-q^2/2\) automorphisms.

For each odd divisor \(n\ge3\) of \(h\), write \(q=a^n\).
Take \(b=1\) or let \(\F_b\) be a proper subfield of \(\F_a\)
with \([\F_a:\F_b]\) odd. Consider the curves
\begin{equation}\label{eq:mixed-model}
 X_{a,b}:\qquad y^a+y=x^{b+1}+
    \sum_{j=1}^{(n-1)/2}\left(x^{ba^{2j}+1}+x^{b+a^{2j}}\right).
\end{equation}

\begin{theorem}\label{thm:mixed}
Let \(p\ge5\) and \(q\ge p^4\).
\begin{enumerate}
\item Let \(X/k\) be a maximal curve of genus \(g\ge2\) outside
Table~\ref{tab:classification}. Then
\(\lvert\Aut(X)\rvert\ge N(X)-1-q^2/2\) if and only if
\(X\cong X_{a,b}\) over \(k\) for some \(a,b\) as in
\eqref{eq:mixed-model}. In this case
\(N(X)-1-\lvert\Aut(X)\rvert=q^2/a=q^{2-1/n}\).
In particular, every maximal curve of genus at least two outside
the table satisfies
\begin{equation}\label{eq:mixed-bound}
   \lvert\Aut(X)\rvert\le N(X)-1-q^{5/3}=2qg+q^2-q^{5/3}.
\end{equation}
Equality holds precisely for the curves in \eqref{eq:mixed-model}
with \(n=3\).

\item Every curve \(X=X_{a,b}\) is maximal and satisfies
\begin{equation}\label{eq:mixed-size}
         2g(X)=(q/a)(a-1)b,\qquad
         \lvert\Aut(X)\rvert=(q^2/a)(a-1)(b+1).
\end{equation}
The three \(\Aut(X)\)-orbits on \(X(k)\) have lengths
\(1\), \(q^2/a\) and \(\lvert\Aut(X)\rvert\).
For fixed \(q\), either the genus or the group order determines
\(a\) and \(b\) among the curves in \eqref{eq:mixed-model}.

\item Let \(X=X_{a,b}\). Every maximal curve \(Y/k\)
with \(g(Y)=g(X)\) satisfies
\(\lvert\Aut(Y)\rvert\le\lvert\Aut(X)\rvert\), with equality if and
only if \(Y\cong X\) over \(k\).
\end{enumerate}
\end{theorem}

If \(\ell\) is the least odd prime divisor of \(h\), the smallest
difference \(N(X)-1-\lvert\Aut(X)\rvert\) outside the table is
\(q^{2-1/\ell}\), attained precisely when \(n=\ell\).
If \(h\) is a power of two, this difference always exceeds \(q^2/2\).

For the proof of Theorem~\ref{thm:mixed}\textup{(i)} we consider
curves with at least \(N(X)-1-q^2/2\) automorphisms.
Our goal in this section is to show that if \(\Aut(X)\) has no
fixed point, then \(X\) occurs in Table~\ref{tab:classification}
provided \(2g<q^{5/3}\) and the Sylow \(p\)-subgroups have order
less than \(N(X)-1\) (Proposition~\ref{prop:two-models}).
In Section~\ref{sec:mixed} we verify both bounds for curves outside
the table (Lemma~\ref{lem:mixed-fixed}) and treat the case of a
fixed point.

\subsection{Cyclic Sylow \texorpdfstring{\(p\)}{p}-subgroups}

Let \(X/k\) be maximal of genus \(g\ge2\), with \(G\le\Aut(X)\)
and \(S\in\operatorname{Syl}_p(G)\). Write \(s=|S|\).
In this subsection and the next we assume \(s>1\) and use the
notation of Section~\ref{sec:models}. Thus \(S\) fixes \(P\),
\(\Omega=G\cdot P\) is the wild orbit, and \(G_P=S\rtimes C\)
with \(|C|=\mu\). Recall that \(D\) is the first ramification jump
of \(S\) at \(P\), \(\Delta=\sum_{i\ge1}(|S_i|-1)\) and \(I=\Delta/\mu\).
The characteristic is arbitrary unless otherwise specified.

\begin{lemma}\label{lem:cyclic}
Suppose \(p\ge3\) and \(S\) is cyclic. Then
\[
 |G|<
 \begin{cases}
  3p^3(2g-2) &\text{if }s=p,\\
  3p^2(2g-2) &\text{if }s\ge p^2.
 \end{cases}
\]
\end{lemma}
\begin{proof}
Each nontrivial successive quotient in the lower ramification
filtration of \(S\) is cyclic and elementary abelian, hence of
order \(p\). Thus \(\mu\mid D(p-1)\) by \eqref{pre:weight}.
Put \(\varepsilon=(2g-2)/|G|\).

If \(s\ge p^2\), let \(D'\) be the second jump. Raising to the
\(p\)th power induces a \(C\)-equivariant isomorphism between
the first two nontrivial successive quotients. The corresponding
characters of \(C\) in \eqref{eq:character} agree, so \(\mu\mid D'-D\).
By \eqref{eq:hasse-arf}, \(p\mid D'-D\) as well. Hence
\[
 \Delta\ge D(s-1)+(D'-D)(s/p-1)\ge D(s-1)+\mu(s-p).
\]
Using \(\mu\le D(p-1)\) in \eqref{eq:hurwitz-full} gives
\[
 \varepsilon\ge -1+\frac{\Delta-1}{s\mu}
   \ge\frac{s-p(p-1)-2}{s(p-1)}
   \ge\frac{p-2}{p^2(p-1)}>\frac1{3p^2}.
\]

Suppose \(s=p\) and \(\varepsilon\le1/(3p^3)\).
Since \(\mu\mid\Delta=D(p-1)\), \eqref{eq:hurwitz-full} gives
\[
 1-2g(X/G)-\sum_j(1-1/e_j)
 =\frac{\Delta-1}{p\mu}-\varepsilon
 \ge\frac{p-2}{p(p-1)}-\frac1{3p^3}>\frac1{2p+1}.
\]
Thus \(g(X/G)=0\) and \(G\) has at most one tame short orbit.
Let \(e\) be the stabilizer order on this orbit, taking \(e=1\)
if there is none. The left side is \(1/e\), so \(e<2p\) since
\(p\nmid e\).
Set \(k_0=eI-p\). Then \(p\varepsilon=k_0/e-1/\mu>0\), so
\(k_0\mu\ge e+1\). Using \(e\le p+k_0\le(p+1)k_0\), we get
\[
 p\varepsilon\ge\frac{k_0}{e(e+1)}\ge\frac1{2p(p+1)}>\frac1{3p^2},
\]
a contradiction.
\end{proof}

\subsection{The action on the wild orbit and the order of \texorpdfstring{\(S\)}{S}}\label{sec:linear-action}

For \(|\Omega|>1\), let
\[
 \pi_\Omega\colon G\to\bar G\le\operatorname{Sym}(\Omega)
\]
be the action of \(G\) on \(\Omega\), with kernel
\(\bigcap_{R\in\Omega}G_R\). Bars denote images under \(\pi_\Omega\).
Since \(S\) acts freely on \(\Omega\setminus\{P\}\),
\(S\cap\ker\pi_\Omega=1\). Thus \(p\nmid\lvert\ker\pi_\Omega\rvert\)
and we identify \(S\) with \(\bar S\).

We apply the results of Parker and Stroth \cite{PS} to the point
stabilizer to identify a simple normal subgroup of \(\bar G\) and
its action on \(\Omega\). For a related reduction to an almost
simple quotient when distinct Sylow \(p\)-subgroups intersect
trivially, see Tafazolian \cite[Lemma~4.5]{Tpos}.

A proper subgroup \(M\) of a finite group \(A\) is
\emph{strongly \(p\)-embedded} if \(p\mid |M|\) and
\[
             p\nmid |M\cap aMa^{-1}|\qquad(a\in A\setminus M).
\]
Write \(\mathrm O_{p'}(A)\) for the largest normal subgroup of
order prime to \(p\). The \emph{generalized Fitting subgroup}
\(F^*(A)\) is generated by the normal nilpotent subgroups of \(A\)
and the subnormal subgroups \(J\) with \(J=[J,J]\) and
\(J/Z(J)\) nonabelian simple.

To apply \cite[Propositions~2.5 and~2.7]{PS}, we compute the
\(1\)-generated \(p\)-core \cite[Definition~2.4]{PS}
\[
   \Gamma_{Q,1}(A)=\langle N_A(V):1\ne V\le Q\rangle
                   \qquad(Q\in\operatorname{Syl}_p(A))
\]
for \(A=\bar G\) and \(A=F^*(\bar G)\).

\begin{lemma}\label{lem:embedded-stabilizer}
Suppose \(p\ge5\) and \(S\) is neither cyclic nor normal in \(G\).
Then \(M=\bar G_P\) is strongly \(p\)-embedded in \(\bar G\),
and \(L=F^*(\bar G)\) is nonabelian simple. With \(Q=S\cap L\)
we have \(1\ne Q\in\operatorname{Syl}_p(L)\) and
\[
 \Gamma_{S,1}(\bar G)=M,\qquad
 \Gamma_{Q,1}(L)=N_L(Q)=L\cap M,\qquad
 N_L(Q)/Q\hookrightarrow M/S .
\]
\end{lemma}
\begin{proof}
Since \(S\) is not normal, \(|\Omega|>1\).
By Lemma~\ref{lem:wild-orbit}, \(S\) is
normal in \(M\), \(M/S\) is cyclic of order prime to \(p\), and
\(S\) acts freely on \(\Omega\setminus\{P\}\). For \(R\ne P\)
in \(\Omega\), the group \(M\cap\bar G_R\) thus meets \(S\)
trivially and embeds in \(M/S\). Hence \(M\) is strongly
\(p\)-embedded. Since \(p\) is odd and \(S\) is noncyclic,
\(M\) contains \(C_p\times C_p\). By \cite[Lemma~3.2(v)]{PS},
\[
 \mathrm O_{p'}(\bar G)=\bigcap_{R\in\Omega}\bar G_R=1,
\]
since the action is faithful. Thus \(L=F^*(\bar G)\) is nonabelian
simple by \cite[Lemma~3.3(ii)]{PS}.
In particular \(p\mid |L|\), since \(L\) is normal in
\(\bar G\). Thus \(1\ne Q=S\cap L\in\operatorname{Syl}_p(L)\).

For \(1\ne V\le Q\), the unique fixed point of \(V\) gives
\(N_L(V)\le L\cap M\), while \(L\cap M\) normalizes \(Q\).
Thus \(\Gamma_{Q,1}(L)=N_L(Q)=L\cap M\), and the projection
\(N_L(Q)\to M/S\) has kernel \(Q\). Applying the same argument to
\(S\le\bar G\) gives \(\Gamma_{S,1}(\bar G)=M\).
\end{proof}

\begin{lemma}\label{lem:wild-socle}
Let \(p\ge5\) and \(|G|>375(2g-2)\). Suppose that \(S\) is
neither cyclic nor normal in~\(G\).
\begin{enumerate}
\item We have \(|\Omega|=s+1\). For every \(P_0\in\Omega\setminus\{P\}\),
we may take \(C=G_{P,P_0}\) in \eqref{eq:stabilizer}.
\item The group \(\bar G\) contains a doubly transitive subgroup
\(L\) with one of the natural actions on \(\Omega\)
listed in Table~\ref{eq:actions}. With \(C\) as in~\textup{(i)},
\[
 S\in\operatorname{Syl}_p(L),\qquad T:=L_{P,P_0}\le\bar C .
\]
\end{enumerate}
\end{lemma}

\begin{table}[htbp]
\caption{Natural doubly transitive actions of \(L\) on \(\Omega\)
for \(p\ge5\). Here \(T=L_{P,P_0}\), \(b=[S:S']\), and \(b,r\)
are powers of \(p\).}
\label{eq:actions}
\centering
\begin{tabular*}{.98\linewidth}{@{\extracolsep{\fill}}lccccc@{}}
 \toprule
 \(\Omega\) & \(L\) & \(s\) & \(|S'|\) & \(b\) & \(|T|\) \\
 \midrule
 \(\PP^1(\F_b)\) & \(\mathrm{PSL}(2,b)\) & \(b\) & \(1\) & \(b\) & \((b-1)/2\) \\
 \(\HH_r(\F_{r^2})\) & \(\mathrm{PSU}(3,r)\) & \(r^3\) & \(r\) & \(r^2\) & \((r^2-1)/\gcd(3,r+1)\) \\
 \bottomrule
\end{tabular*}
\end{table}

\begin{proof}
Take \(L,Q,M\) as in Lemma~\ref{lem:embedded-stabilizer}.
Since \(S\) contains \(C_p\times C_p\) and
\(\Gamma_{S,1}(\bar G)=M<\bar G\), we can use the list of
possibilities for \(L\) and \(\Gamma_{Q,1}(L)\) in
\cite[Propositions~2.5 and~2.7]{PS}. By the classification of
finite simple groups, every composition factor of \(\bar G\)
belongs to the list of known simple groups, as required by the
\(\mathcal K\)-group hypothesis there.

Since \(1\ne Q\triangleleft\Gamma_{Q,1}(L)\), cases \textup{(ii)}
and \textup{(ix)}, where \(\mathrm O_p(\Gamma_{Q,1}(L))=1\), are
impossible. The quotient \(\Gamma_{Q,1}(L)/Q\) embeds in the cyclic
group \(M/S\), excluding cases \textup{(vii)}, \textup{(viii)} and
\textup{(x)}. For \(p\ge5\) this leaves the two families in
Table~\ref{eq:actions} from case~\textup{(i)} and one exception.

In the exceptional case~\textup{(vi)}, \(p=5\) and
\(\bar G\cong{}^2B_2(32)\rtimes C_5\).
The simple normal subgroup of index five has cyclic Sylow
\(5\)-subgroups of order \(25\) by \cite[Proposition~2.7(vi)]{PS}.
Its inverse image \(U\) in \(G\) has isomorphic Sylow
\(5\)-subgroups. Lemma~\ref{lem:cyclic} therefore gives
\[
 |G|=5|U|<375(2g-2),
\]
a contradiction.

In case \textup{(i)}, \(p\nmid[\bar G:L]\), so \(Q=S\).
Since \(P\) is the unique fixed point of \(S\) on \(\Omega\),
we have \(N_{\bar G}(S)=\bar G_P\). Thus
\[
 \Omega\xrightarrow{\sim}\operatorname{Syl}_p(\bar G)
       =\operatorname{Syl}_p(L),\qquad \bar gP\longmapsto\bar gS\bar g^{-1}.
\]
In each action of Table~\ref{eq:actions}, the \(s+1\) points
correspond to the Sylow \(p\)-subgroups of \(L\) via their unique
fixed points. Hence the action of \(L\) on \(\Omega\) is its
natural doubly transitive action. By Lemma~\ref{lem:orbit-nongaps}
we may take \(C=G_{P,P_0}\), so
\[
 \pi_\Omega(C)=\bar G_{P,P_0}\supseteq L_{P,P_0}.\qedhere
\]
\end{proof}

We now compare \(s\) with \(q\) when \(|\Omega|=s+1\), as in
Lemma~\ref{lem:wild-socle}\textup{(i)}. The argument works in
every characteristic.

\begin{lemma}\label{lem:sylow-rigidity}
Suppose \(|\Omega|=s+1<N(X)\). If \(s\mu>6g\), then \(X/S\) is
rational and \(s\le q\).
When \(s=q\), the weaker condition \(s\mu>2g\) suffices for
\(X/S\) to be rational.
\end{lemma}
\begin{proof}
Since \(|\Omega|<N(X)\), there is at least one \(G\)-orbit in
\(X(k)\setminus\Omega\). Proposition~\ref{prop:rational-orbits}
with \(u_k\ge1\) gives
\[
  0\le \frac{N(X)+2g-2}{|G|}-\frac Is
     =\frac{2g(X/S)}{\mu}-\frac{(s-q)(s+q+2g)}{|G|}.
\]
If \(s\mu>6g\), then \(g(X/S)=0\) by \eqref{eq:tame-genus-bound}.
The inequality above then gives \(s\le q\).

Finally let \(s=q\), \(s\mu>2g\) and suppose
\(g(X/S)>0\). Then \(0<2g(X/S)/\mu<1\) by
\eqref{pre:hurwitz}. By \eqref{eq:orbit-balance} and
Corollary~\ref{cor:short-orbits}, \(u_k=1\) and
\(2g(X/S)/\mu=1-1/e_0\) for the ramification index \(e_0>1\) on the
unique short orbit disjoint from \(X(k)\). The length of the
second rational orbit, divided by the group order, is
\[
 \frac{N(X)-s-1}{|G|}=\frac{\Delta+2s\,g(X/S)}{(s+1)\mu}
                 =\frac{I+s(1-1/e_0)}{s+1}>\frac12 .
\]
The orbit thus has length \(|G|\), giving \(I=1+s/e_0\), impossible
since \(e_0>1\) is prime to \(p\).
\end{proof}

\subsection{Coordinates for the linear and unitary actions}\label{sec:action-coordinates}

In this subsection suppose \(p\ge5\) and let \(L\le\bar G\) act
on \(\Omega\) as in Table~\ref{eq:actions}, with
\(S\in\operatorname{Syl}_p(L)\).
Fix \(P_0\in\Omega\setminus\{P\}\) and take the two-point stabilizers
\(C\) and \(T\) as in Lemma~\ref{lem:wild-socle}.
If \(X/S\) is rational and \(D\le\mu\), we realize the first affine
coordinate on \(\Omega\setminus\{P\}\) as the restriction of a
function on \(X_K\). Relations among its values give geometric
models and explicit quotient maps.

For \(L=\mathrm{PSL}(2,b)\) identify \(\Omega\) with \(\PP^1(\F_b)\),
taking \(P,P_0\) to infinity and zero. The group \(S\) acts by
translations and \(T\) by multiplication by nonzero squares.

For \(L=\mathrm{PSU}(3,r)\) identify \(\Omega\) with the
\(\F_{r^2}\)-points of \(\HH_r:B^r+B=A^{r+1}\).
For \(a,c\in\F_{r^2}\) with
\(c^r+c=a^{r+1}\), write
\begin{equation}\label{eq:unitary-orbit}
 P=(0:0:1),\qquad R_{a,c}=(1:a:c),\qquad P_0=R_{0,0}.
\end{equation}
We write \((a,c)\) for the permutation in \(S\) taking \(P_0\)
to \(R_{a,c}\). In point coordinates it is given by
\begin{equation}\label{eq:unitary-translation}
 (a,c)\colon(A,B)\longmapsto(A+a,B+a^rA+c).
\end{equation}
Its pullback on the Hermitian function field is \([1,a,c]\)
in \eqref{eq:action} with \(q=r\). Thus products of these
permutations correspond to products of the triples in reverse order.
In either action let \(a(R)\in\F_b\) be the first affine coordinate
of \(R\in\Omega\setminus\{P\}\).

\begin{lemma}\label{lem:orbit-scalars}
The coordinate \(a(R)\) induces a bijection
\[
  (\Omega\setminus\{P\})/S'\xrightarrow{\ \sim\ }\F_b,\qquad
  S'\cdot R\longmapsto a(R).
\]
Here \(S/S'\) acts by translations and \(T\) acts faithfully by
scalar multiplication, with multipliers generating \(\F_b\)
over \(\F_p\).
\end{lemma}
\begin{proof}
For \(\PP^1(\F_b)\) this follows from \(S'=1\) and the given
actions. On \(\HH_r(\F_{r^2})\), Lemma~\ref{lem:abelian-subgroups-U}\textup{(i)}
with \(q=r\) gives \(S'=\{(0,c):c^r+c=0\}\), since reversing
the order of multiplication does not change the commutator subgroup.
By \eqref{eq:unitary-translation}, the \(S'\)-orbits are precisely
the fibers of the first coordinate.
The matrices fixing \(P\) and \(P_0\) preserve the orthogonal complement
of their span, so they are diagonal. Thus \(T\) acts by
\((a,c)\mapsto(\rho a,\rho^{r+1}c)\).
In both cases \(|T|>\sqrt b-1\) by Table~\ref{eq:actions}, so the
multipliers lie in no proper subfield of \(\F_b\).
\end{proof}

\begin{lemma}\label{lem:wild-coordinate}
Suppose \(X/S\) is rational and \(D\le\mu\).
Then \(S_{D+1}=S'\), and there are functions \(x,y\in K(X)\) with
\begin{equation}\label{nc:quotient}
 \begin{tikzcd}[column sep=12mm]
 K(X)^S=K(x) \arrow[r,hook,"b"] & K(X)^{S'}=K(x,y)
   \arrow[r,hook,"{|S'|}"] & K(X),
 \end{tikzcd}
\end{equation}
where \(y^b-y=F(x)\) with \(F\) as in \eqref{eq:AS-form}.
After applying a field automorphism of \(\F_b\) to the affine
coordinates, we have for all \(R\in\Omega\setminus\{P\}\)
\begin{equation}\label{nc:contact}
   (y)_\infty=|S'|(\deg F)P,\qquad y(R)=a(R),\qquad
   v_R(y-y(R))=D .
\end{equation}
\end{lemma}
\begin{proof}
The quotient \(S/S_{D+1}\) is abelian by Lemma~\ref{lem:local}\textup{(i)}.
Consequently \(S'\le S_{D+1}\), and \(S_{D+1}/S'\) is a proper
\(T\)-stable subspace of \(S/S'\cong(\F_b,+)\).
Lemma~\ref{lem:orbit-scalars} therefore gives \(S_{D+1}=S'\).
Thus \(X/S'\to X/S\) has the single jump \(D\) by
Lemma~\ref{lem:quotient-jumps}.

Choose a coordinate \(x\) on \(X/S\) as in Lemma~\ref{lem:orbit-nongaps}.
A generator \(\tau\) of \(C\) acts by \(\tau^*x=\zeta x\), where
\(\zeta=\chi(\tau)^{-s}\) has order \(\mu\).
Since the conjugation action of \(C\) on \(S/S'\) contains the
faithful action of \(T\), \eqref{eq:character} gives
\[
  \ord(\zeta^D)=\ord(\chi(\tau)^D)\ge |T|>\sqrt b-1 .
\]
In particular \(D<\mu\), so Lemma~\ref{lem:AS} gives
\eqref{nc:quotient} with \(\tau^*y=\zeta^D y\).
The equation gives the pole order of \(y\) at \(P\). At each
\(R\in\Omega\setminus\{P\}\), \(x\) has a simple zero, so
\(v_R(y-y(R))=v_R(F(x))=D\).

Since \(\tau P_0=P_0\) and \(\zeta^D\ne1\), we have \(y(P_0)=0\).
The two maps \(\sigma\mapsto a(\sigma P_0)\) and
\(\sigma\mapsto\sigma^*y-y\) both induce isomorphisms from
\(S/S'\) onto \((\F_b,+)\). Comparing them gives the additive bijection
\[
 \varphi\colon\F_b\longrightarrow\F_b,\qquad
 a(\sigma P_0)\longmapsto\sigma^*y-y=y(\sigma P_0).
\]
Rescale \(y\) by \(\varphi(1)^{-1}\in\F_b^\times\) and \(x\) so
that \(\varphi(1)=1\) and the coefficient of \(x^D\) in \(F\) is one.
If \(\bar\tau^j\) generates \(T\) with multiplier \(\rho\), then
\[
 \varphi(\rho a)=\zeta^{jD}\varphi(a)
                =\varphi(\rho)\varphi(a)\qquad(a\in\F_b).
\]
Since \(\F_p(\rho)=\F_b\), additivity extends this identity to
every multiplier in \(\F_b\). Thus \(\varphi\) is a field automorphism.
Applying \(\varphi\) to the affine coordinates of \(\Omega\)
(both \(a\) and \(c\) in \eqref{eq:unitary-orbit}) gives \eqref{nc:contact}.
In particular, \((a,c)^*y=y+a\) in the unitary case.
\end{proof}

For the rest of this subsection retain the hypotheses and notation
of Lemma~\ref{lem:wild-coordinate}.
The orders in \eqref{nc:contact} turn relations on \(\Omega\)
into identities in \(K(X)\).

\begin{corollary}\label{cor:orbit-relations}
Let \(g_1,\ldots,g_m\in G\), where \(1\le m\le2\) in the linear case
and \(1\le m\le3\) in the unitary case. Suppose that
\(M\in K[Y_1,\ldots,Y_m]\) has degree at most one in each variable
and that
\[
 M(a(g_1R),\ldots,a(g_mR))=0
\]
for every \(R\in\Omega\) with \(g_iR\ne P\) for all \(i\).
Then \(M(g_1^*y,\ldots,g_m^*y)=0\) in \(K(X)\).
\end{corollary}
\begin{proof}
Suppose \(z=M(g_1^*y,\ldots,g_m^*y)\ne0\). By \eqref{nc:contact},
\(v_R(z)\ge D\) on \(\Omega\setminus\{g_1^{-1}P,\ldots,g_m^{-1}P\}\).
The pole divisor of \(z\) is bounded by the sum of the pole divisors
of the \(g_i^*y\). Hence
\[
 (s+1-m)D\le\deg(z)_0=\deg(z)_\infty
 \le m|S'|\deg F\le msD/p<(s+1-m)D ,
\]
since \(p\ge5\) and \(s=r^3\) when \(m=3\).
\end{proof}

The next two lemmas give the models of \(X_K\) arising from
the linear and unitary actions in Table~\ref{eq:actions}, respectively.
Here \(b,r>2\) are powers of \(p\) and \(D\) is prime to \(p\).

\begin{lemma}\label{lem:linear-action}
In the linear case, take \(b=s\). Then \(X_K\) has the model
\begin{equation}\label{pre:linear}
 y^b-y=x^D,\qquad D>1 .
\end{equation}
\end{lemma}
\begin{proof}
Choose \(\iota\in G\) inducing \(a\mapsto-1/a\) on \(\PP^1(\F_b)\).
Corollary~\ref{cor:orbit-relations} applied to \(1+Y_1Y_2\) gives
\(y\,\iota^*y=-1\). Since \(\iota P_0=P\), taking orders at
\(P_0\) gives \(D=\deg F\) by \eqref{nc:contact}.
Thus \(F=x^D\), and positive genus gives \(D>1\).
\end{proof}

\begin{lemma}\label{lem:unitary-action}
In the unitary case, let \(r^3=s\). Then \(X_K\) has the model
\begin{equation}\label{pre:unitary}
 v^r+v=u^{r+1},\qquad z^D=u^{r^2}-u,\qquad D\ge1 .
\end{equation}
\end{lemma}
\begin{proof}
Use \(z,u\) for the functions \(x,y\) in \eqref{nc:quotient},
so \(u^{r^2}-u=F(z)\).
Write \(\delta=\deg F\). By \eqref{eq:AS-form},
\(D\le\delta\le r^2D/p\).
The map \((U:V:W)\mapsto(W:-V:U)\) preserves the Hermitian form
\(U^rW+UW^r-V^{r+1}\) and has determinant one. Choose \(\iota\in G\)
inducing this permutation on \(\Omega\). On \(\HH_r\) the first
affine coordinate after this transformation is \(A'=-A/B\). Thus
\(B=-A/A'\) in \(K(\HH_r)\), which leads us to put
\(u'=\iota^*u\) and \(v=-u/u'\).

For \(\sigma=(a,c)\in S\), multiply the identity
\[
 (A'\circ\sigma)(B+a^rA+c)=-(A+a)
\]
by \(A'\) and use \(BA'=-A\) to eliminate \(B\). This gives
\[
 (A+a)A'+(A'\circ\sigma)\bigl((a^rA+c)A'-A\bigr)=0
\]
wherever \(A,A'\) and \(A'\circ\sigma\) are defined.
Corollary~\ref{cor:orbit-relations} applied to
\(1,\iota,\iota\circ\sigma\) gives the same relation for
\(u,u',\sigma^*u'\). Since \(\sigma^*u=u+a\), division by
\(u'\sigma^*u'\) gives
\[
 \sigma^*v=-\frac{u+a}{\sigma^*u'}=v+a^r u+c .
\]

These automorphisms fix \(w=v^r+v-u^{r+1}\) since \(a^{r^2}=a\)
and \(c^r+c=a^{r+1}\). At \(P_0=\iota^{-1}P\), \eqref{nc:contact} gives
\[
 v_{P_0}(u)=D,\qquad v_{P_0}(v)=D+r\delta\ge(r+1)D .
\]
If \(w\ne0\), then by \(S\)-invariance and \(v=-u/u'\),
\[
 (w)_0\ge(r+1)D\sum_{R\in S P_0}R,\qquad
 (w)_\infty\le(r+1)(u)_\infty+r(u')_0 .
\]
Comparing degrees yields \(r^3D\le 2r\delta\), contrary to
\(\delta\le r^2D/p\). Hence \(v^r+v=u^{r+1}\).
Taking orders at \(P_0\) gives \(D+r\delta=(r+1)D\), so \(\delta=D\) and
\(u^{r^2}-u=z^D\). Since \(S'\) acts faithfully on \(v\) by
translations and \(K(X)^{S'}=K(z,u)\), we have \(K(X)=K(z,u,v)\).
\end{proof}

\subsection{Kummer covers of the projective line and the Hermitian curve}

Let \(X/k\) be maximal of genus at least two in arbitrary
characteristic. Consider \eqref{pre:linear} and \eqref{pre:unitary}
over \(K\), independently of the action on \(\Omega\). Here
\(b,r>2\) are powers of \(p\) and \(p\nmid D\).
The equation \(x^D=y^b-y\) in \eqref{pre:linear} gives a Kummer
extension of \(K(y)\). For \(D>1\), the equation \(z^D=u^{r^2}-u\)
in \eqref{pre:unitary} gives a Kummer extension of \(K(\HH_r)=K(u,v)\).
Both extensions have degree \(D\) since the right-hand sides have
simple zeros. For \(D=1\), \eqref{pre:unitary} gives \(\HH_r\).

\begin{lemma}\label{lem:fixed-order}
Let \(X/k\) be maximal of genus at least two. If a subgroup
\(H\le\Aut(X)\) fixes a rational point \(P\) and at least three
other geometric points, then \(|H|\mid q+1\).
\end{lemma}
\begin{proof}
Choose fixed points \(R\ne P\) and \(T\notin\{P,R,\Phi(R)\}\).
By \eqref{eq:fundamental} there is a function \(f\) with divisor
\(qR+\Phi(R)-(q+1)P\). By Lemma~\ref{lem:descent} each
\(\tau\in H\) commutes with \(\Phi\), so \(\tau^*f/f\) is
constant, with value one at \(T\).
Thus \(f\in K(X)^H\). Since \(P\) is totally ramified over
this fixed field, \(|H|\mid -v_P(f)=q+1\).
\end{proof}

\begin{lemma}\label{lem:param}
\begin{enumerate}
\item If \(X_K\) has model \eqref{pre:linear}, then \(D(b-1)\mid q^2-1\).
\item If \(X_K\) has model \eqref{pre:unitary}, then \(D(r+1)\mid q+1\) and \(q\) is an odd power of \(r\).
\end{enumerate}
\end{lemma}
\begin{proof}
Each diagonal automorphism below normalizes a nontrivial \(p\)-group
of translations, so it fixes the unique fixed point of that group.
This point lies outside the affine chart and is rational by
Lemma~\ref{lem:wild-orbit}.

In \eqref{pre:linear} take \(\lambda\) of order \(D(b-1)\).
The automorphism \(\tau(x,y)=(\lambda x,\lambda^D y)\) normalizes
the translations of \(y\) by \(\F_b\), so \(D(b-1)\mid q^2-1\)
by \eqref{eq:tame-order}.

In \eqref{pre:unitary} take \(\lambda\) of order \(D(r+1)\).
Then \((\lambda^D)^{r+1}=1\), so \(\lambda^D\in\F_{r^2}\).
It follows that the map
\((u,v,z)\mapsto(\lambda^D u,v,\lambda z)\) preserves both
equations. It commutes with translations of \(v\) by the roots
of \(V^r+V\) and fixes all \(r\) points with \(u=z=0\).
Lemma~\ref{lem:fixed-order} gives \(D(r+1)\mid q+1\).
In particular \(r+1\mid q+1\), so \(q\) is an odd power of \(r\).
\end{proof}

\begin{proposition}\label{prop:models}
Let \(X/k\) be maximal of genus at least two.
\begin{enumerate}
\item If \(X_K\) has model \eqref{pre:linear} with \(b=q\), then
\(X\cong\HH_q/C_m\) over \(k\), where \(m=(q+1)/D\) and \(C_1=1\).
\item If \(X_K\) has model \eqref{pre:unitary} with \(r^3=q\), then
\(X\cong Z_{r,d}\) over \(k\), where \(d=(r^2-r+1)/D\).
\end{enumerate}
\end{proposition}
\begin{proof}
In~\textup{(i)}, Lemma~\ref{lem:param} gives \(D(q-1)\mid q^2-1\),
so \(D\mid q+1\). Rescale the coordinates of \(\HH_q\) over \(K\)
so that \(\eta^q-\eta=\xi^{q+1}\). The map
\((\xi,\eta)\mapsto(\xi^m,\eta)\) gives the quotient by \(C_m\)
and has image \eqref{pre:linear}.
In~\textup{(ii)}, Lemma~\ref{lem:param} gives
\(D\mid(q+1)/(r+1)=r^2-r+1\), so \eqref{pre:unitary} is precisely
the model of \(Z_{r,d}\) in \eqref{eq:gk-quotient-model}.
Both isomorphisms descend to \(k\) by Lemma~\ref{lem:descent}.
\end{proof}

\subsection{Reduction to the two equations}

We return to the action of \(G\) on \(X\), with \(S\) a Sylow
\(p\)-subgroup of order \(s\). When \(s>1\) we again use the
notation of Section~\ref{sec:models}, in particular \(D\) for the
first jump of \(S\).
If \(s=N(X)-1\), then \(S\) acts regularly on \(X(k)\setminus\{P\}\)
and Lemma~\ref{lem:transitive-p} gives a central quotient of \(\HH_q\).
For \(s<N(X)-1\), we use the following proposition in the proof
of Theorem~\ref{thm:mixed}\textup{(i)}.

\begin{proposition}\label{prop:two-models}
Suppose \(p\ge5\), \(G=\Aut(X)\) has no fixed point and
\[
 s<N(X)-1,\quad q\ge p^4,\quad 2g<q^{5/3},\quad |G|\ge N(X)-1-q^2/2.
\]
Then \(X\) occurs in Table~\ref{tab:classification}.
\end{proposition}

We first verify the hypotheses of the coordinate construction.
We then show that \(s<q\) would imply \(|G|<q^2/2\).

\begin{lemma}\label{lem:models-reduction}
Under the hypotheses of Proposition~\ref{prop:two-models},
\(S\ne1\) and the action on \(\Omega\) is as in
Lemma~\ref{lem:wild-socle}. Moreover,
\[
                 g(X/S)=0,\qquad s\le q,\qquad D\le\mu .
\]
\end{lemma}
\begin{proof}
Since \(|G|\ge 2qg+q^2/2>N(X)/2\), Lemma~\ref{lem:tame-hurwitz}
gives \(S\ne1\). As \(2g<q^{5/3}\) and \(q^{1/3}\ge p^{4/3}>6\),
\[
 |G|\ge 2qg+q^2/2>2(q+3)g>6g(p^3+1).
\]
Thus Lemma~\ref{lem:cyclic} excludes cyclic \(S\). Since \(G\) has no fixed
point, \(S\) is not normal. Lemma~\ref{lem:wild-socle} now gives
one of the actions in Table~\ref{eq:actions}, with
\[
 |\Omega|=s+1,\qquad |G|=s(s+1)\mu,\qquad
 \mu\ge(s^{2/3}-1)/3\ge s^{2/3}/4 .
\]

We claim that \((s-1)\mu>2g\) and that \(s\mu>6g\) unless \(s=q\).
Suppose \(s\mu\le6g\). Then \(2(q+3)g<|G|\le6g(s+1)\)
gives \(s>q/3\), while
\(s^{5/3}\le24g<12q^{5/3}\) gives \(s<5q\). Thus \(s=q\), as both
are powers of \(p\ge5\), and
\[
 (s-1)\mu=\frac{q-1}{q(q+1)}|G|>2g
 \qquad\bigl((q-1)(q+3)>q(q+1)\bigr).
\]
This proves the claim, since \(s\mu>6g\) already implies \((s-1)\mu>2g\).

Lemma~\ref{lem:sylow-rigidity} now gives \(g(X/S)=0\) and \(s\le q\).
By \eqref{pre:hurwitz}, \((s-1)(D-1)\le2g<(s-1)\mu\), so \(D\le\mu\).
\end{proof}

\begin{lemma}\label{lem:small-sylow-models}
Under the hypotheses of Proposition~\ref{prop:two-models},
if \(s<q\), then \(|G|<q^2/2\).
\end{lemma}
\begin{proof}
Lemma~\ref{lem:models-reduction} allows us to apply
Lemmas~\ref{lem:linear-action} and~\ref{lem:unitary-action}.
Put \(m=q/s\). By Lemmas~\ref{lem:orbit-nongaps}
and~\ref{lem:wild-coordinate},
\[
 D\le 1+\frac{2g}{s-1}\le d:=\gcd(s+1,m-1),\qquad
 \mu\mid D(b-1),
\]
since \((s-1)(D-1)\le2g\), \(q+1=m(s+1)-(m-1)\), and
\eqref{pre:weight} applies with \(S_{D+1}=S'\).

We show that \(b\le m\) in both cases. In \eqref{pre:unitary},
\(q\) is an odd power of \(r\) by Lemma~\ref{lem:param}, so \(q\ge r^5=sb\).
In \eqref{pre:linear}, \(D(s-1)\mid q^2-1\), hence \(q^2=s^e\) with
\(e\ge3\). If \(e=3\), then \(d\mid\gcd(s+1,s^3-1)=2\), so
\(1<D\le d\) forces \(D=2\), impossible since \(D\) divides the odd
integer \(s^2+s+1\). Thus \(e\ge4\) and \(q\ge s^2=sb\).

Since \(p-1\mid m-1\) and \(s+1\equiv2\pmod{p-1}\), \(d\) is
a proper divisor of \(m-1\). As \(b\le s\) and \(b\le m\), we obtain
\[
 \frac{|G|}{q^2}\le\left(1+\frac1s\right)\frac{d(b-1)}{m^2}
       <\frac{db}{m^2}\le\frac{m-1}{2m}<\frac12 .\qedhere
\]
\end{proof}

\begin{proof}[Proof of Proposition~\ref{prop:two-models}]
Lemma~\ref{lem:models-reduction} gives \(g(X/S)=0\), \(s\le q\)
and \(D\le\mu\). Since \(|G|\ge 2qg+q^2/2>q^2/2\),
Lemma~\ref{lem:small-sylow-models} forces \(s=q\).

In the linear case, Lemma~\ref{lem:linear-action} gives
\eqref{pre:linear} with \(b=s=q\). In the unitary case,
Lemma~\ref{lem:unitary-action} gives \eqref{pre:unitary} with
\(r^3=s=q\). Proposition~\ref{prop:models} identifies \(X\) with
\(\HH_q/C_{(q+1)/D}\) or \(Z_{r,(r^2-r+1)/D}\), respectively.
Both occur in Table~\ref{tab:classification}.
\end{proof}

\section{The gap below \texorpdfstring{\(N(X)\)}{N(X)} and the number of rational orbits}\label{sec:mixed}

To prove Theorem~\ref{thm:mixed}, we show that a curve outside
Table~\ref{tab:classification} with at least
\(N(X)-1-q^2/2\) automorphisms has exactly three orbits on \(X(k)\).
One orbit consists of a fixed point and another is long.
For a Sylow \(p\)-subgroup \(S\) of \(\Aut(X)\), the splitting set of
\(X\to X/S\) and the first two ramification jumps of \(S\) determine
the length of the third orbit. We then recover the curve from
the splitting set of \(X\to X/S_2\) by Theorem~\ref{th:split-set}.

\subsection{The fixed point and the short orbits}\label{subsec:mixed-cases}

Let \(p\ge5\), \(q\ge p^4\) and let \(X/k\) be maximal of genus \(g\ge2\).
In this subsection we assume that \(X\) is outside
Table~\ref{tab:classification} and that
\begin{equation}\label{high}
     G=\Aut(X),\qquad |G|\ge N(X)-1-q^2/2=2qg+q^2/2 .
\end{equation}
Let \(S\) be a Sylow \(p\)-subgroup of \(G\) and \(s=|S|\).

\begin{lemma}\label{lem:mixed-fixed}
We have \(2g<q^{5/3}\) and \(1<s<N(X)-1\). The unique fixed
point \(P\) of \(S\) satisfies \(G=G_P\), and \(X/S\) is rational.
\end{lemma}
\begin{proof}
By \eqref{high} we have \(|G|>N(X)/2\).
As \(X\) lies outside Table~\ref{tab:classification},
Proposition~\ref{prop:large-normalizer} gives \(g\le g_*(q)\),
so \(2g<q^{5/3}\).

By Lemma~\ref{lem:tame-hurwitz}, \(p\mid |G|\).
Lemma~\ref{lem:wild-orbit} gives a unique fixed point \(P\in X(k)\) of \(S\), with
\(S\) acting freely off \(P\). Thus \(s\mid N(X)-1\). Equality
\(s=N(X)-1\) would give a central quotient of \(\HH_q\) by
Lemma~\ref{lem:transitive-p}.

If \(G\ne G_P\), then \(G\) has no fixed point, so
Proposition~\ref{prop:two-models} would place \(X\) in
Table~\ref{tab:classification}. Thus \(G=G_P\), and \(|G|>6g\) gives
\(g(X/S)=0\) by \eqref{eq:tame-genus-bound}.
\end{proof}

Write \(G=S\rtimes C\) with \(|C|=\mu\) as in \eqref{eq:stabilizer}.

\begin{lemma}\label{lem:mixed-normal}
The group \(G\) has exactly three orbits on \(X(k)\), of lengths
\(1\), \(s\) and \(|G|\). In particular,
\begin{equation}\label{normal}
       N(X)-1=s(\mu+1)=q(q+2g),\qquad s\le q^2/2 .
\end{equation}
\end{lemma}
\begin{proof}
By Lemma~\ref{lem:mixed-fixed}, \(k(X)^S=k(t)\) for a generator
\(t\) with pole at the place below \(P\). Let \(\mathcal S\) be the
splitting set of \(X\to X/S\cong\PP^1_t\). By
\eqref{eq:splitting-count} and \eqref{high},
\[
 1<|\mathcal S|=\frac{N(X)-1}{s}<2\mu .
\]
Thus \(\mu>1\). Taking the second fixed point of \(C\) as zero,
we see that for some \(z\in k^\times\),
\[
 \mathcal S=C\cdot z\quad\text{or}\quad
 \mathcal S=\{0\}\sqcup C\cdot z ,
\]
since \(C\) acts freely on \(k^\times\).

Suppose \(0\notin\mathcal S\). For a geometric point \(R\) above
zero, \(S\) acts freely and transitively on the fiber, so \(G_R\cong G/S\) and
\(\Phi R=\sigma R\) for some \(1\ne\sigma\in S\).
As \(\Phi\) commutes with \(G\), the points
\(\Phi^iR=\sigma^i R\) for \(0\le i<p\) are distinct and fixed by
\(G_R\), which also fixes \(P\). Thus
\[
 \begin{aligned}
 \mu&\mid q+1 &&\text{by Lemma~\ref{lem:fixed-order}},\\
 \mu&\mid q+2g &&\text{since }s\mu=N(X)-1=q(q+2g),\\
 \mu&\mid 2g+s-1 &&\text{by \eqref{pre:index}}.
 \end{aligned}
\]
This forces \(\mu\mid s\), impossible since \(\mu>1\) is prime to \(p\).

Hence \(\mathcal S=\{0\}\sqcup C\cdot z\). The inverse images of
these two \(C\)-orbits are \(G\)-orbits of lengths \(s\) and
\(s\mu\), giving \eqref{normal} by \eqref{high}.
\end{proof}

\subsection{The field determined by the first jump}

We retain the hypotheses of Subsection~\ref{subsec:mixed-cases}
and write \(D\) for the first ramification jump of \(S\) at \(P\).

\begin{lemma}\label{lem:mixed-range}
We have \(q<s\le q^2/2\). In particular, \(u=q^2/s\) is a power
of \(p\) satisfying \(p\le u\le q/p\), and
\begin{equation}\label{cong}
 \mu+1=u(1+2g/q)>u,\qquad \mu\mid(q+1)(q-u).
\end{equation}
\end{lemma}
\begin{proof}
By Lemma~\ref{lem:mixed-fixed} and \eqref{pre:hurwitz},
\(\Delta=2g+s-1\). Since \(\mu\mid\Delta\) by \eqref{pre:index},
\eqref{normal} gives \(s(s+2g)\ge q(q+2g)\), so \(s\ge q\).
If \(s=q\), then \(\mu=\Delta\), so \(S\) has a single jump \(D\)
by \eqref{pre:index}. Then \(S\) is elementary abelian and
\(\mu=D(q-1)>D\sqrt q\). In the coordinate on \(X/S\) used in
Lemma~\ref{lem:mixed-normal}, a generator of \(C\) acts by
\(t\mapsto\zeta t\) with \(\ord(\zeta)=\mu\). Lemma~\ref{lem:AS} thus gives
\(y^q-y=t^D\) over \(K\) after rescaling \(t\). Proposition~\ref{prop:models}\textup{(i)}
then gives either \(\HH_q\) or a homology quotient of \(\HH_q\).
Both cases are excluded.

Thus \(q<s\le q^2/2\) by \eqref{normal}. Substituting \(s=q^2/u\)
in that identity gives
\[
 \mu+1=u(1+2g/q),\qquad u\Delta=q\mu+(q+1)(q-u).
\]
Since \(\mu\mid\Delta\), this proves \eqref{cong}.
\end{proof}

To determine the field generated by the action of \(C\) at the
first jump, we count the elements of the splitting set of
\(X\to X/S\) that lie in \(\F_q\).

\begin{lemma}\label{lem:mixed-subfield}
Let \(m=\gcd(\mu,q-1)\). Then \(m+1\) is a power of \(p\)
and \(m\mid u-1\).
\end{lemma}
\begin{proof}
After scaling \(t\) in Lemma~\ref{lem:mixed-normal}, the splitting
set is \(\mathcal S=\{0\}\cup\{z\in k:z^\mu=1\}\).
The map \(z\mapsto z^q\) preserves \(\mathcal S\). To use this
symmetry without assuming that \(X\) descends to \(\F_q\), take
the largest extension \(L/k(t)\) with splitting set \(\mathcal S\)
given by Theorem~\ref{th:split-set}. Put \(A=\operatorname{Gal}(L/k(t))\).
By uniqueness, every \(\F_q(t)\)-conjugate of \(L\) equals \(L\).
Thus \(L/\F_q(t)\) is Galois of degree \(2|A|\). Its Galois group
contains an involution \(\tau\), necessarily nontrivial on \(k\)
since \(A\) is a \(p\)-group by Lemma~\ref{lem:split-depth}.

The fixed field \(F=L^{\langle\tau\rangle}\) has constant field
\(\F_q\) and \(Fk=L\). Since \(L\) is maximal, the reciprocal roots
of the \(L\)-polynomial of \(F\) have square \(-q\) and occur in
complex conjugate pairs. Thus \(F\) has \(q+1\) rational places
\cite[Corollary~5.1.16 and Theorem~5.2.1]{Stichtenoth}.

These places correspond to the rational places of \(L\) fixed
by \(\tau\). Apart from the unique place above infinity, they lie
over the \(m+1\) elements of \(\mathcal S\cap\F_q\).
Each such fiber has odd cardinality \(|A|\), so \(\tau\) fixes
a place \(R\) in it. For \(\sigma\in A\), we have
\(\tau(\sigma R)=(\tau\sigma\tau^{-1})R\).
Since \(A\) acts regularly on the fiber, \(\sigma R\) is fixed
if and only if \(\sigma\in C_A(\tau)\). Thus each fiber contains
exactly \(|C_A(\tau)|\) fixed places, giving
\[
                        q=(m+1)|C_A(\tau)|.
\]
Write \(m+1=p^f\). By \eqref{cong}, \(m\mid2(u-1)\).
As \(u\) is a power of \(p\), we have \(u\equiv p^i\pmod m\)
for some \(0\le i<f\). Thus \(m\mid2(p^i-1)\), and
\(0\le2(p^i-1)<m\) gives \(i=0\).
\end{proof}

\begin{proposition}\label{prop:mixed-size}
Under the assumptions of Subsection~\ref{subsec:mixed-cases},
the first jump of \(S\) is \(D=1\). For a generator \(\sigma\) of
\(C\), we have \(\F_p(\chi(\sigma))=\F_{a^2}\), where \(q=a^n\)
with \(n\ge3\) odd. Moreover,
\begin{equation}\label{equality}
 \mu\mid a^2-1,\qquad u\le a^2/p,\qquad
 2g=(q/u)(\mu+1-u).
\end{equation}
\end{proposition}
\begin{proof}
Let \(m=\gcd(\mu,q-1)\) as in Lemma~\ref{lem:mixed-subfield}.
For a generator \(\sigma\) of \(C\), put
\(\alpha=\chi(\sigma)^{-D}\) and \(\ell=\ord(\alpha)=\mu/\gcd(\mu,D)\).
If \(D=1\), then \(\ell=\mu>u-1\) by \eqref{cong}.
If \(D\ge2\), then \(2g\ge(D-1)(s-1)\) gives
\[
 \ell\ge\frac{\mu}{D}>\frac{D-1}{D}\frac{u(s-1)}q
 >\frac{q-1}{2}>u-1 .
\]
Thus \(\ell>u-1\ge m\), so \(\alpha\notin\F_q\).

Since \(P\in X(k)\) and \(\sigma\) is defined over \(k\),
we have \(\alpha\in k\). By \eqref{eq:character}, the image of
\(S/S_{D+1}\) in \((K,+)\) is a nonzero vector space over
\(\F_p(\alpha)\). Its order is at most \(s<q^2\), so
\(\F_p(\alpha)\) is a proper subfield of \(k\). As it is not contained
in \(\F_q\), it has order \(a^2\) with \(q\) an odd power of \(a\)
and \(a\le q^{1/3}\). Hence
\(\ell\le a^2-1<(q-1)/2\), forcing \(D=1\) and \(\mu=\ell\).

By \eqref{cong}, \(u\le\mu\le a^2-1\). As \(u\) is a power of
\(p\), we have \(u\le a^2/p\), proving \eqref{equality}.
\end{proof}

\subsection{Big actions and ramification jumps}\label{sec:big}

In this subsection let \(X/k\) be any maximal curve of genus
\(g\ge2\) in characteristic \(p\ge5\), and let \(S\le\Aut(X)\)
be a \(p\)-group of order \(s\).

\begin{definition}
Following Matignon and Rocher \cite[Definition~2.1]{MR}, we call \((X_K,S)\)
a \emph{big action} if
\[
                      2g<(1-1/p)s .
\]
\end{definition}

For the rest of this subsection suppose that \((X_K,S)\) is a big
action and that \(S\) is a normal Sylow \(p\)-subgroup of
\(G\le\Aut(X)\). By
Lemma~\ref{lem:wild-orbit}\textup{(i)}, \(G=G_P=S\rtimes C\), where
\(P\in X(k)\) is the unique fixed point of \(S\) and \(C\) is cyclic
of order \(\mu\) prime to \(p\). We write \(S_i\) for the \(i\)-th
ramification group of \(S\) at \(P\) and put
\[
 H=S_2,\qquad c=|H|,\qquad v=[S:H]=s/c .
\]

We describe the action of \(S/H\) on \(X/H\) over \(k\)
as in \cite[Proposition~2.2]{MR} and also determine the action of \(C\).
The resulting lower bounds on the first jump of \(H\) and on
\(g\) will determine \(|H|\) and the parameter \(b\) in
\eqref{eq:mixed-model} (Lemma~\ref{lem:mixed-parameters}).

\begin{lemma}\label{lem:second-affine}
We have \(1<H<S\) and a tower
\begin{equation}\label{eq:second-tower}
  X\xrightarrow[\,c\,]{H} X/H\cong \PP^1_x
   \xrightarrow[\,v\,]{S/H} X/S\cong \PP^1_t .
\end{equation}
In a suitable coordinate \(x\) on \(X/H\) with the image of
\(P\) at infinity, the images of \(S\) and \(C\) in
\(\Aut(X/H)\) are
\begin{equation}\label{eq:affine}
 S/H=\{x\mapsto x+z:z\in V\},\qquad
 CH/H=\langle x\mapsto\alpha x\rangle .
\end{equation}
Here \(V\subseteq k\) is an \(\F_p\)-subspace of order \(v\),
\(\alpha V=V\) and \(\ord(\alpha)=\mu\mid v-1\).
We identify \(C\) with its image \(CH/H\).
\end{lemma}
\begin{proof}
By \eqref{pre:hurwitz} and the big action hypothesis,
\[
 0<2g=2s g(X/S)+\sum_{i\ge2}(|S_i|-1)<s-1 .
\]
Thus \(g(X/S)=0\) and \(1<H<S\). Since \(H=S_2\), the equality
criterion in Lemma~\ref{lem:one-point-genera} gives \(g(X/H)=0\).
Both quotients have a rational point below \(P\), giving
\eqref{eq:second-tower}. Since \(G=G_P\), the subgroup \(H=G_2\)
is normal in \(G\). Taking the image of \(P\) as infinity on
\(X/H\), we obtain a faithful action of \(G/H\) by affine
transformations over \(k\). Its \(p\)-subgroup \(S/H\) acts by
translations. If \(\mu>1\), take the second fixed point of \(C\)
as the origin.
Write a generator of \(C\) as \(x\mapsto\alpha x\).
Conjugation multiplies the translation parameters by \(\alpha\),
so \(\alpha V=V\) and \(\mu\mid v-1\).
\end{proof}

\begin{corollary}\label{cor:big-jumps}
Let \(1+r\) be the first jump of \(H\), and set
\(c_1=[H:S_{r+2}]\). Then \(r\) is a power of \(p\) and
\begin{equation}\label{eq:first-layer}
    \sqrt v\le r,\qquad
    \mu\mid(r+1)(c_1-1).
\end{equation}
The genus satisfies
\begin{equation}\label{eq:big-min}
                 2g\ge(c-1)r\ge(c-1)\sqrt v .
\end{equation}
\end{corollary}
\begin{proof}
By \eqref{eq:character}, \(S\) acts trivially on \(H/S_{r+2}\).
The inverse image \(J\) of any hyperplane in this quotient is
therefore normal in \(S\). Put \(Y=X/J\). Since
\(S_{r+2}\le J\le S_{r+1}=H\), Lemma~\ref{lem:quotient-jumps}
gives the jumps \(1\) and \(1+r\) of \(S/J\), with
\((S/J)_2=H/J\) of order \(p\). Since \(Y/(H/J)=X/H\) is
rational, \eqref{eq:genus-one-point} gives
\[
 2g(Y)=(p-1)r\le\frac{2g}{|J|}<(1-1/p)|S/J|.
\]
As \(p\ge5\), we have \(g(Y)\ge2\). Thus \((Y_K,S/J)\) is a
big action, and \cite[Proposition~2.5(1),(4)]{MR} gives
\(r=p^e\) and \(v=[S:H]\le p^{2e}=r^2\).
The divisibility in \eqref{eq:first-layer} follows from
\eqref{pre:weight} at the jump \(1+r\). Since \(S_i=H\) for
\(2\le i\le r+1\), \eqref{eq:genus-one-point} gives \eqref{eq:big-min}.
\end{proof}

\subsection{Recovering the curve from completely split places}\label{sec:mixed-split}

We return to the hypotheses of Subsection~\ref{subsec:mixed-cases}
and pass from \(X/S\) to \(X/H\), where \(H=S_2\).
Write \(c=|H|\) and \(v=[S:H]\) as in \eqref{eq:second-tower}.
\phantomsection\label{nt:trace-mixed}%
With \(q=a^n\) as in Proposition~\ref{prop:mixed-size}, put
\(w=q/a\) and \(T=\Tr_{k/\F_{a^2}}\).
For each \(b\) allowed in \eqref{eq:mixed-model}, define
\begin{equation}\label{eq:mixed-split}
 \Lambda_b=\{\lambda\in \F_{a^2}^\times:\lambda^{b+1}\in\F_a\},\qquad
 \mathcal S_b=T^{-1}(\{0\}\cup \Lambda_b).
\end{equation}
Since \(b+1\mid a+1\), we have \(|\Lambda_b|=(a-1)(b+1)\).

The first jump of \(H\) will determine both \(u\) and \(b\).

\begin{lemma}\label{lem:mixed-parameters}
The pair \((X_K,S)\) is a big action with \(u=c=a\) and \(v=w^2\).
For some \(b\) as in \eqref{eq:mixed-model}, we have
\begin{equation}\label{eq:mixed-parameters}
 s=q^2/a,\qquad \mu=(a-1)(b+1),\qquad 2g=w(a-1)b .
\end{equation}
The only jump of \(H\) is \(1+wb\).
\end{lemma}
\begin{proof}
By \eqref{equality},
\[
 2g\le(q/u)(a^2-u),\qquad 2g/s\le(a^2-u)/q<1/a .
\]
Thus \((X_K,S)\) is a big action. The multiplier \(\alpha\) in
\eqref{eq:affine} has order \(\mu\), so it generates the same field
\(\F_{a^2}\) over \(\F_p\) as \(\chi(\sigma)\) in Proposition~\ref{prop:mixed-size}.
Hence \(V\) is a proper \(\F_{a^2}\)-subspace of \(k\), since \(v\le s<q^2\).
Thus \(v\le w^2\). If \(v<w^2\), then \(v\le w^2/a^2\) and
\eqref{eq:big-min} gives
\[
 2g\ge s/\sqrt v-\sqrt v\ge(q/u)(a^2-u/a^2),
\]
a contradiction. Hence \(v=w^2\) and \(c=a^2/u\).

Write \(1+r\) for the first jump of \(H\) and \(c_1=[H:S_{r+2}]\).
By Corollary~\ref{cor:big-jumps}, \(r\) is a power of \(p\) and
\(r\ge\sqrt v=w\). Thus \(r=wb\) with \(b=p^i\), \(i\ge0\).
By \eqref{equality} and \(2g\ge(c-1)wb\),
\[
 \mu\ge u-1+(a-u/a)b>\frac ap(b+1),
\]
since \(u\le a^2/p\), \(p\ge5\) and \(b\ge1\).

As \(w\equiv1\pmod{a^2-1}\), \eqref{eq:first-layer} gives
\(\mu\mid(b+1)(c_1-1)\). Here \(1<c_1\le c<a^2\) and \(c_1\mid a^2\).
Multiplying by \(a^2/c_1\) and using \(\mu\mid a^2-1\) gives
\(\mu\mid(b+1)(a^2/c_1-1)\) as well. Thus \(c_1\) and \(a^2/c_1\)
are powers of \(p\) greater than \(a/p\). Both are therefore at
least \(a\), so \(c_1=a\).

Now \(a=c_1\le c=a^2/u\), so \(u\le a\). Since \(q\equiv a\pmod\mu\),
Lemma~\ref{lem:mixed-subfield} gives
\(\gcd(\mu,a-1)=\gcd(\mu,q-1)\mid u-1\).
Together with \(\mu\mid(b+1)(a-1)\), this gives
\(\mu\mid(b+1)(u-1)\). The same lower bound on \(\mu\) gives
\(u>a/p\), hence \(u=a\). Thus \(c=c_1=a\) and \(S_{r+2}=1\).
For \(u=a\) the lower bound becomes \(\mu\ge(a-1)(b+1)\),
so equality holds by divisibility. This proves
\eqref{eq:mixed-parameters}. As \(\mu\mid a^2-1\),
we have \(b+1\mid a+1\) and \(b\le a\).
If \(b=a\), then \(N(X)-1=aq^2=q^2|H|\), so
Lemma~\ref{lem:split-central} would make \(X\) a central quotient.
Hence \(b<a\), and either \(b=1\) or \(a\) is an odd power of \(b\).
\end{proof}

\begin{corollary}\label{cor:mixed-splitting}
With \(a,b\) as in Lemma~\ref{lem:mixed-parameters}, one can choose
a generator \(x\) of \(k(X)^H/k\) such that the cover
\(X\to\PP^1_x\) has splitting set \(\mathcal S_b\).
\end{corollary}
\begin{proof}
By trace duality we can scale \(x\) so that the \(\F_{a^2}\)-hyperplane
\(V\subset k\) is \(\ker T\). The splitting set is a union
\(T^{-1}(\mathcal B)\) of translation orbits. By Lemma~\ref{lem:second-affine},
\eqref{eq:splitting-count} and \eqref{normal},
\[
 \langle\alpha\rangle=\Lambda_b,\qquad
 \Lambda_b \mathcal B=\mathcal B,\qquad |\mathcal B|=\frac{N(X)-1}{a|V|}=1+|\Lambda_b|,
\]
where the two groups coincide by equality of their orders.
Thus \(\mathcal B=\{0\}\sqcup\beta\Lambda_b\) for some \(\beta\in \F_{a^2}^\times\).
Replacing \(x\) by \(x/\beta\) gives \eqref{eq:mixed-split}.
\end{proof}

\begin{lemma}\label{lem:mixed-model-data}
For any \(a,b\) as in \eqref{eq:mixed-model}, the curve \(X_{a,b}\)
is maximal of genus \(w(a-1)b/2\).
The cover \(X_{a,b}\to\PP^1_x\) is Galois with group
\(W=\ker\Tr_{\F_{a^2}/\F_a}\) acting by translations of \(y\).
Only infinity ramifies, with a single jump \(1+wb\).
Its splitting set is \(\mathcal S_b\).
\end{lemma}
\begin{proof}
Let \(F(x)\) be the right-hand side of \eqref{eq:mixed-model}.
Its degree is \(1+wb\), prime to \(p\), with leading coefficient
\(2\) if \(b=1\) and \(1\) otherwise. The roots of \(Y^a+Y\)
form the group \(W\) of order \(a\). Lemma~\ref{lem:one-pole}
gives the genus, the Galois group and the ramification.

Since \(T(y^a+y)=T(y)^a+T(y)\), we have
\[
             \{y^a+y:y\in k\}=T^{-1}(\F_a),
\]
the two sets having cardinality \(q^2/a\).
For \(\xi\in k\), write \(\xi_i=\xi^{a^{2i}}\) with indices modulo
\(n\). For each \(j\) in \eqref{eq:mixed-model}, the two terms
in parentheses contribute \(\sum_i\xi_i^b(\xi_{i-j}+\xi_{i+j})\)
to the trace. Since \(0,\pm1,\ldots,\pm(n-1)/2\) run through all
residues modulo \(n\), we have
\[
 T(F(\xi))=\sum_{i=0}^{n-1}\xi_i^b\sum_{j=0}^{n-1}\xi_j
          =T(\xi)^{b+1}.
\]
Thus the fiber over \(\xi\) has \(a\) rational points if
\(\xi\in\mathcal S_b\) and none otherwise. Including the point
above infinity gives
\[
 N(X_{a,b})=1+a|\mathcal S_b|
           =1+(q^2/a)(1+|\Lambda_b|)=q^2+1+2qg(X_{a,b}).\qedhere
\]
\end{proof}

\begin{proposition}\label{prop:mixed-recognize}
Under the assumptions of Subsection~\ref{subsec:mixed-cases},
\(X\cong X_{a,b}\) for the parameters \(a,b\) of
Lemma~\ref{lem:mixed-parameters}.
\end{proposition}
\begin{proof}
By Lemma~\ref{lem:mixed-parameters}, Corollary~\ref{cor:mixed-splitting}
and Lemma~\ref{lem:mixed-model-data}, the two covers
\[
 X\longrightarrow X/H\cong \PP^1_x\longleftarrow X_{a,b}
\]
have the same splitting set \(\mathcal S_b\) and single jump
\(1+wb<q+1\). Their \((q+1)\)-st ramification groups at infinity
are therefore trivial. By Theorem~\ref{th:split-set}, the covers
are isomorphic over \(\PP^1_x\).
\end{proof}

By \eqref{normal} and \eqref{eq:mixed-parameters}, the difference
\(N(X)-1-|G|\) in \eqref{high} is \(s=q^2/a=q^{2-1/n}\).
Since \(n\ge3\) and \(q^2/2>q^{5/3}\), this proves
\eqref{eq:mixed-bound}. We now show that every model in
\eqref{eq:mixed-model} occurs.

\subsection{Automorphisms and rational orbits of \texorpdfstring{\(X_{a,b}\)}{X(a,b)}}\label{sec:extremal-orbits}

\begin{proof}[Completion of the proof of Theorem~\ref{thm:mixed}]
Let \(\pi\colon X=X_{a,b}\to\PP^1_x\) be the cover in
Lemma~\ref{lem:mixed-model-data}. The affine group
\[
 B=\{x\mapsto\lambda x+z:\lambda\in\Lambda_b,\ z\in\ker T\}
\]
preserves \(\mathcal S_b\) since \(T(\lambda\xi+z)=\lambda T(\xi)\).
For each \(\beta\in B\), the covers \(\pi\) and \(\beta\circ\pi\)
have the same splitting set \(\mathcal S_b\) and a single jump
\(1+wb<q+1\) at infinity. Thus \(\beta\) lifts to \(X\) by
Theorem~\ref{th:split-set}. Let \(\Gamma\) be the group of all such
lifts. Since \(\pi\) has Galois group \(W\), descent along \(\pi\)
gives the exact sequence
\[
 1\longrightarrow W\longrightarrow\Gamma\longrightarrow B\longrightarrow1 .
\]
Hence
\[
 |\Gamma|=|W|\,|B|=(q^2/a)(a-1)(b+1)=N(X)-1-q^2/a .
\]

By Lemma~\ref{lem:mixed-model-data}, \(2g=w(a-1)b\).
No curve in Table~\ref{tab:classification} has this genus.
Indeed, the identities
\[
 \gcd(2g,q)=wb<q,\qquad \gcd(2g,q-1)=a-1<q-1
\]
exclude the central and homology quotients, respectively.
If \(q=z^3\), then \(z\ge a\) and \eqref{eq:genus-gk-quotient}
gives \(z-1\mid 2g(Z_{z,d})\). Thus \(g=g(Z_{z,d})\) would imply
\(z-1\mid\gcd(2g,q-1)=a-1\), so \(z=a\). But then
\[
 (a+1)^2\frac{a^2-a+1}{d}
 =\frac{2g+q-1}{a-1}=a^2+a+1+a^2b\equiv b+1\pmod{a+1},
\]
impossible since \(b<a\).

Let \(Y/k\) be maximal of genus \(g\) with
\(\lvert\Aut(Y)\rvert\ge|\Gamma|\). Since \(N(Y)=N(X)\) and
\(q^2/a<q^2/2\), the curve \(Y\) satisfies \eqref{high}.
By Proposition~\ref{prop:mixed-recognize}, \(Y\) has one of the
models in \eqref{eq:mixed-model}. The genus determines
\(a=1+\gcd(2g,q-1)\) and then \(b\), so \(Y\cong X_{a,b}\).
By \eqref{eq:mixed-parameters} its group has order \(|\Gamma|\).
Taking \(Y=X\) gives \(\Aut(X)=\Gamma\), and
Lemma~\ref{lem:mixed-normal} gives the three orbit lengths.
The \(p\)-part of \(|\Gamma|\) is \(q^2/a\), so the group
order also determines \(a\) and \(b\) among these models.
\end{proof}

\subsection{A criterion for at most two rational orbits}\label{sec:orbit-criterion}

\begin{proof}[Proof of Theorem~\ref{thm:gap}\textup{(ii)}]
Let \(p\ge5,\ h\ge4\) and let \(X/k\) be maximal of genus \(g\ge2\).
Write \(G=\Aut(X)\). For the curves in Table~\ref{tab:classification},
Theorem~\ref{thm:gap}\textup{(i)} gives \(|G|>\sqrt q\,N(X)\).
For all other curves, Theorem~\ref{thm:mixed} gives
\eqref{eq:mixed-bound} and the stated differences, since the odd
divisors \(n\ge3\) of \(h\) give precisely the choices of \(a\)
and \(b=1\) is always allowed.
It remains to distinguish the two ranges by the number of orbits.

If \(|G|>\sqrt q\,N(X)\), then \(p\mid |G|\) by
Lemma~\ref{lem:tame-hurwitz}. Since \(\sqrt q\,N(X)>N(X)+2g-2\),
Corollary~\ref{cor:short-orbits} gives \(\orb(X)\le2\).

Conversely, suppose \(\orb(X)\le2\) and \(|G|\le N(X)\).
Some orbit has length at least \(N(X)/2\), so
Lemma~\ref{lem:tame-hurwitz} again gives \(p\mid |G|\).
Let \(S\) be a Sylow \(p\)-subgroup of \(G\).
By \eqref{eq:stabilizer}, \(|\Omega|=|G|/(s\mu)\le N(X)/5\).
The complementary orbit has length at least \(4N(X)/5>|G|/2\),
hence length \(|G|\). By \eqref{eq:mixed-bound}, we have
\[
 |\Omega|=N(X)-|G|\ge1+q^{5/3},
\]
so \(S\) is not normal. Since \(q\ge p^4\), we have
\[
 |G|\ge4N(X)/5>\max\{3p^3,375\}(2g-2).
\]
Lemmas~\ref{lem:cyclic} and~\ref{lem:wild-socle} give
\(|\Omega|=s+1\), contradicting
\[
 q^{10/3}\le s^2<s(s+1)\mu=|G|\le N(X)\le q^3+1 .\qedhere
\]
\end{proof}


\paperpart{IV}{The Hermitian and Giulietti--Korchm\'aros curves as sources}

For the curves in Theorem~\ref{thm:main}, we determine the
source uniquely and the defining subgroup up to conjugacy.
Once the quotient maps are fixed, a single coset specifies each
separable cover. For \(q\ge125\) and a fixed maximal target \(X\)
with \(2g(X)-1\ge g_*(q)\), we also classify the separable covers
\(Y\to X\) with \(Y/k\) any maximal curve.


\section{Uniqueness of the source}\label{sec:maps}

We assume \(q\ge125\) throughout this part. When \(q=a^3\),
write \(L=a^2-a+1\).
Since \(2g_*(q)>q\), Lemma~\ref{lem:small-genus-quotients}
shows that the condition \(2g(X)>q\) in \eqref{range} excludes
precisely \(E_q\) and, when \(q=a^3\), \(\HH_a\).
Combining this with Theorems~\ref{th:main}\textup{(ii)}
and~\ref{thm:gap}\textup{(i)} gives the following corollary.

\begin{corollary}\label{cor:source-families}
Let \(q\ge125\). A maximal curve \(X/k\) satisfies \eqref{range}
if and only if it is \(k\)-isomorphic to a curve in one of the
following families.
\begin{enumerate}
\item The quotients \(\HH_q/V\) with \(g(\HH_q/V)>g_*(q)\),
together with the central and homology quotients in
Table~\ref{tab:classification}\textup{(a)} with \(r\ge3\).
\item When \(q=a^3\), the quotients \(Z_{a,d}=\GK_a/C_d\)
in \eqref{eq:gk-tower} with \(d\mid L\) and \(d<L\).
\end{enumerate}
\end{corollary}

To separate the two families we compare lower bounds for the degree of
a map from \(\HH_q\) with restrictions on maps from \(\GK_a\).

\subsection{Degree bounds for maps from plane curves}

We represent maps from a smooth plane curve by forms of small degree
and use B\'ezout's theorem to bound the degree of a quotient of two
such forms.

\begin{lemma}\label{lem:plane-series}
Let \(C\) be a smooth geometrically integral plane curve of
degree \(Q\) over \(k_0\). Let \(f\colon C\to\PP^n\) be a nonconstant
morphism over \(k_0\), and let \(m\) be the degree of the pullback
of a hyperplane not containing \(f(C)\). If \(s=\lfloor\sqrt{2m}\rfloor<Q\),
then
\[
 f=[P_0:\cdots:P_n],\qquad P_i\in k_0[X,Y,Z]_t,\qquad 1\le t\le s ,
\]
where the homogeneous forms \(P_i\) have no common factor of
positive degree over \(\overline{k}_0\).
\end{lemma}
\begin{proof}
After reordering coordinates write \(f=[1:h_1:\cdots:h_n]\)
with \(h_i\in k_0(C)\).
The pullback \(E=f^*(X_0=0)\) is the least effective divisor
bounding the poles of all \(h_i\), and \(\deg E=m\).

Let \(A\) be the section of \(C\) by a line \(\ell=0\) over \(k_0\).
Since \(C\) is smooth,
forms of degree \(j<Q\) cut out the complete series \(|jA|\)
\cite[Theorems~6.42, 6.50 and~6.51]{HKT2008}.
As \(s<Q\), we have
\[
 \dim\mathcal L(sA-E)\ge\dim\mathcal L(sA)-m
    =\binom{s+2}{2}-m>0
\]
by \cite[Lemma~1.4.8]{Stichtenoth}. Take \(0\ne u\in\mathcal L(sA-E)\).
Then \(u,uh_1,\ldots,uh_n\in\mathcal L(sA)\). Writing these
functions as forms of degree \(s\) divided by \(\ell^s\) and
canceling the greatest common divisor of the numerators over \(k_0\)
gives the required representation. The forms remain coprime over
\(\overline{k}_0\) by Gauss's lemma for polynomials, applied one
variable at a time.
\end{proof}

\begin{lemma}\label{lem:maps-plane}
Let \(C\) be a smooth geometrically integral plane curve of
degree \(Q\) over a field \(k_0\).
\begin{enumerate}
\item Let \(h\in k_0(C)\) be nonconstant of degree \(m\), with
\(s=\lfloor\sqrt{2m}\rfloor<Q\). Then \(h\) is a quotient of
coprime forms over \(k_0\) of the same degree \(t\), where
\[
              1\le t\le s,\qquad t(Q-t)\le m .
\]
In particular, if \(Q\ge16\) and \(m<2(Q-2)\), the map given by
\(h\) is projection from a point, up to a change of coordinate
on the line.
\item If \(D/k_0\) has positive genus and admits an integral plane model
of degree \(r\ge4\) over \(\overline{k}_0\), every cover
\(f\colon C\to D\) over \(k_0\) has degree at least \(Q^2/r^2\).
\end{enumerate}
\end{lemma}
\begin{proof}
For coprime forms \(U,V\) of the same degree \(1\le t<Q\),
we cancel their common zeros on \(C\) and apply B\'ezout's theorem
to obtain
\[
 tQ-\deg(U/V)
 =\sum_{P\in C}\min\{I_P(C,U),I_P(C,V)\}
 \le\sum_{P\in C} I_P(U,V)\le t^2 .
\]
Here \(I_P\) denotes intersection multiplicity and the sums run over
geometric points. For the first inequality, let \(c\) be a local
equation of \(C\) in \(A=\mathcal O_{\PP^2,P}\) over \(\overline{k}_0\).
The ring \(A/(U,V)\) has length \(I_P(U,V)\) and maps onto
\(A/(c,U,V)\). Since \(A/(c)\) is a discrete valuation ring, the
latter quotient has length \(\min\{I_P(C,U),I_P(C,V)\}\).
In \textup{(i)}, apply this estimate to the representation of
\([1:h]\) given by Lemma~\ref{lem:plane-series}.
If \(Q\ge16\) and \(m<2(Q-2)\), we have \(s<Q/2\).
Hence \(t(Q-t)\le m<2(Q-2)\) forces \(t=1\).

In \textup{(ii)} work over \(\overline{k}_0\) and let
\(\nu\colon D\to D_0\) be the normalization of the plane model.
Put \(m=r\deg f\). We may assume \(m\le Q^2/r\).
By Lemma~\ref{lem:plane-series}, \(\nu\circ f=[P_0:P_1:P_2]\) with
\[
     t\le\lfloor\sqrt{2m}\rfloor\le Q\sqrt{2/r}<Q(1-1/r).
\]
If \(F\) defines \(D_0\), the form \(F(P_0,P_1,P_2)\) vanishes on
\(C\) but is not identically zero. Otherwise a general line would
map nontrivially to \(D_0\), contrary to \(g(D)>0\) by
L\"uroth's theorem \cite[Proposition~3.5.9]{Stichtenoth}.
Thus \(rt\ge Q\).

For a general smooth point \(R=(1:u:v)\in D_0\), the forms
\(U=P_1-uP_0\) and \(V=P_2-vP_0\) are coprime. Indeed, any common
irreducible factor divides \(F(P_0,P_1,P_2)\) and determines \(R\)
uniquely since it cannot divide \(P_0\).
The function \(U/V\) gives the composite of \(\nu\circ f\) with projection
from \(R\). Thus \((r-1)\deg f=\deg(U/V)\ge t(Q-t)\).
Since \(Q/r\le t<Q(1-1/r)\), we obtain
\(\deg f\ge t(Q-t)/(r-1)\ge Q^2/r^2\).
\end{proof}

\subsection{Descent through the cyclic projection}\label{sec:cyclic-descent}

For \(q=a^3\), write \(\rho_d\colon Z_{a,d}\to\HH_a\) for
the projection of degree \(L/d\) in \eqref{eq:gk-quotient-model}.
We shall use the same factorization criterion both to separate
the two families and to classify the separable covers among the \(Z_{a,d}\).

\begin{lemma}\label{lem:maps-descent}
Suppose \(q=a^3\) and \(d\mid L\). A cover
\(w\colon Z_{a,d}\to T\) factors through \(\rho_d\) if
\begin{equation}\label{eq:maps-descent}
             2\frac{\deg w}{\deg\rho_d}(L+2g(T))<q+1 .
\end{equation}
\end{lemma}
\begin{proof}
Let \(F=\rho_d^*k(\HH_a)\,w^*k(T)\) be the compositum in
\(k(Z_{a,d})\). The degrees are indicated on the arrows.
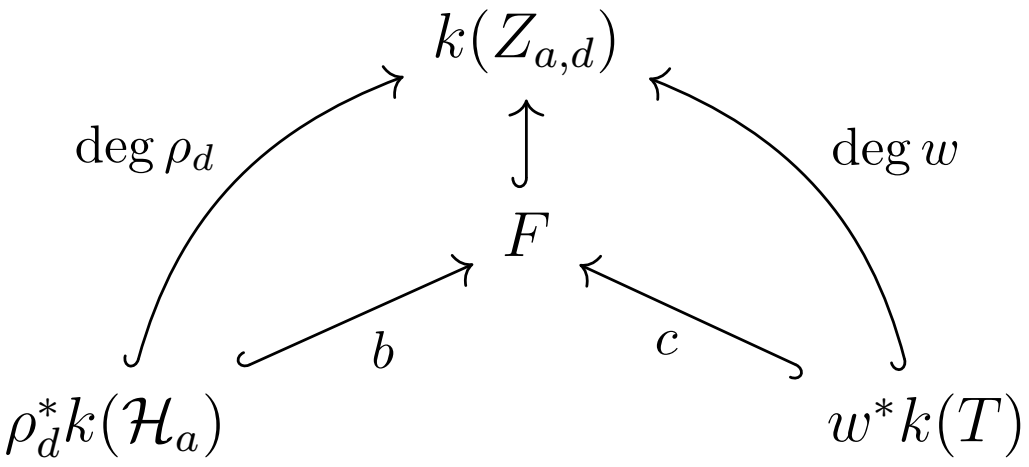
\[
 \begin{tikzcd}[column sep=10mm,row sep=6mm]
 & k(Z_{a,d}) & \\
 & F \arrow[u,hook] & \\
 \rho_d^*k(\HH_a) \arrow[ur,hook,"b"'] \arrow[uur,hook,bend left=27,"\deg\rho_d"] &&
 w^*k(T) \arrow[ul,hook,"c"] \arrow[uul,hook,bend right=27,"\deg w"']
 \end{tikzcd}
\]
Thus \(c/b=\deg w/\deg\rho_d\).
As \(b\mid L/d\) and \(\rho_d\) is cyclic, \(F\) is the function
field of \(Z_{a,L/b}\). If \(b>1\), \eqref{eq:genus-gk-quotient} and the
Castelnuovo--Severi inequality \cite[Theorem~3.11.3]{Stichtenoth} give
\[
 g(F)-b\,g(\HH_a)=\frac{(b-1)(q-1)}2
       \le c g(T)+(b-1)(c-1).
\]
Since \(2\le b\le\deg\rho_d=L/d\), this gives
\[
 q+1\le 2\frac cb\left(b+\frac{b}{b-1}g(T)\right)
       \le 2\frac cb(L+2g(T)),
\]
contradicting \eqref{eq:maps-descent}. Hence \(b=1\), so
\(w^*k(T)\subseteq\rho_d^*k(\HH_a)\).
\end{proof}

\begin{lemma}\label{lem:maps-separation}
Let \(q=a^3\). There is no separable cover \(\HH_q\to Z_{a,d}\)
for \(d\mid L\) with \(d<L\), nor is there a separable cover
from \(\GK_a\) to any of the quotients in
Corollary~\ref{cor:source-families}\textup{(i)}.
\end{lemma}
\begin{proof}
Since \(L\) is odd, every proper divisor \(d\) satisfies \(d\le L/3\).
If \(f\colon\HH_q\to Z_{a,d}\) were a separable cover, the Hurwitz genus formula and
\eqref{eq:genus-gk-quotient} would give
\[
 \deg(\rho_d\circ f)\le\frac{(q-2)L}{a^2-1-d}<\frac{3q}{2}<L^2 .
\]
Here \(a^2-1>L\) and \(a\ge5\). On the other hand,
Lemma~\ref{lem:maps-plane}\textup{(ii)} gives
\(\deg(\rho_d\circ f)\ge(q+1)^2/(a+1)^2=L^2\).

Since \(g(\GK_a)=g_*(q)\), no curve of larger genus admits
a separable cover by \(\GK_a\). Suppose there is a separable
cover \(\GK_a\to X\) with \(X\) in Table~\ref{tab:classification}\textup{(a)}
and \(r\ge3\). The functions \(x\) and \(y\) induce maps of
degree \(r\) to \(\PP^1\) on the central and homology quotients,
respectively. Composing with the corresponding map gives a function
\(w\) on \(\GK_a\). Since \(r\ge3\), the Hurwitz genus formula gives
\[
 \frac{2\deg w}{q+1}\le\frac{2r(a^2-2)}{(q-1)(r-1)-2}
            \le\frac{3(a^2-2)}{q-2}<1 .
\]
Thus Lemma~\ref{lem:maps-descent} gives \(w=w_0\circ\rho_1\) with
\(\deg w_0<(q+1)/(2L)=(a+1)/2\), contradicting
\(\gamma(\HH_a)=a\) by Theorem~\ref{th:gonality}.
\end{proof}

Corollary~\ref{cor:source-families} gives the existence of a
source for every curve satisfying \eqref{range}. When \(q=a^3\),
uniqueness follows from Lemma~\ref{lem:maps-separation}.
This proves Theorem~\ref{thm:main}\textup{(i)}.

\section{Lifting covers between quotients}\label{sec:lifting}

For the quotients in Corollary~\ref{cor:source-families}\textup{(i)},
Theorem~\ref{th:wide} applies except to the homology quotients
with \(r=3\). We treat these after the curves \(Z_{a,d}\).

\subsection{Covers of quotients of \texorpdfstring{\(\GK_a\)}{GK(a)}}

\begin{theorem}\label{th:gk-tower}
Let \(q=a^3\ge125\) and let \(d,e\) divide \(L=a^2-a+1\).
\begin{enumerate}
\item There is a separable cover \(\HH_q\to Z_{a,e}\) if and only
if \(e=L\).
\item There is a separable cover \(Z_{a,d}\to Z_{a,e}\) if and
only if \(d\mid e\). If \(d\mid e\) and \(e<L\), every such cover
is the natural projection
\[
 Z_{a,d}\longrightarrow Z_{a,e},\qquad (u,v,z)\longmapsto(u,v,z^{e/d}),
\]
followed by a unique automorphism of \(Z_{a,e}\). Each of these
covers is cyclic Galois of degree \(e/d\) with group \(C_e/C_d\).
\item The subgroup \(C_L\) is central in \(\Aut(\GK_a)\).
For every \(d\mid L\), the quotient map induces an isomorphism
\[
             \Aut(\GK_a)/C_d\cong\Aut(Z_{a,d}).
\]
\end{enumerate}
\end{theorem}
\begin{proof}
For \textup{(i)}, Lemma~\ref{lem:maps-separation} excludes \(e<L\).
For \(e=L\), the map
\[
 (u,w)\longmapsto(u^L,w^L)
\]
in Fermat coordinates gives a Galois cover \(\HH_q\to\HH_a\)
of degree \(L^2\) with group \(C_L\times C_L\) acting by independent
scalings of the two coordinates.

For \(d\mid e\), the inclusion \(C_d\le C_e\) gives the projection
in \textup{(ii)}, including \(\rho_d\) when \(e=L\).

By \cite[Theorem~2.2]{FanaliGK}, \(C_L\) is central in
\(\Aut(\GK_a)\) and has index \(\lvert\mathrm{PGU}(3,a)\rvert\).
Thus every automorphism of \(\GK_a\) descends to each \(Z_{a,d}\).
Descent along \(\rho_1\) has kernel \(C_L\) and is surjective
since \(\Aut(\HH_a)=\mathrm{PGU}(3,a)\). Hence for every \(d\mid L\)
we have the exact sequence
\[
 1\longrightarrow C_L/C_d\longrightarrow\Aut(\GK_a)/C_d
   \longrightarrow\Aut(\HH_a)\longrightarrow1 .
\]

Suppose now that \(e<L\), so \(e\le L/3\).
Given a separable cover \(f\colon Z_{a,d}\to Z_{a,e}\),
apply the Hurwitz genus formula and
\eqref{eq:genus-gk-quotient} to obtain
\[
 \frac{\deg(\rho_e\circ f)}{\deg\rho_d}
       =\frac{d\deg f}{e}\le\frac{a^2-1-d}{a^2-1-e}<\frac32 .
\]
Since \(L+2g(\HH_a)=2L-1\) and \(q+1\ge6L\),
Lemma~\ref{lem:maps-descent} gives \(\rho_e\circ f=\alpha\circ\rho_d\).
Now \(\deg\alpha=d\deg f/e<3/2\), so \(\alpha\) is an automorphism
and \(d\deg f=e\).

By the exact sequence for \(e\), choose a lift of \(\alpha\) in
\(\Aut(\GK_a)/C_e\) and denote its action on \(Z_{a,e}\) by \(\beta\).
Write \(\pi\colon Z_{a,d}\to Z_{a,e}\) for the natural projection. Then
\[
  \rho_e\circ\beta^{-1}\circ f=\rho_d=\rho_e\circ\pi .
\]
Since \(\rho_e\) is Galois with group \(C_L/C_e\), we have
\(\beta^{-1}\circ f=\sigma\circ\pi\) for some \(\sigma\in C_L/C_e\).
Thus \(f=(\beta\circ\sigma)\circ\pi\), and \(\beta\circ\sigma\)
is unique by surjectivity of \(\pi\). This proves \textup{(ii)}.

For \(e=d<L\), the projection is the identity and both \(\beta\)
and \(\sigma\) lift to \(\GK_a\). Thus every automorphism of \(Z_{a,d}\)
lifts to \(\GK_a\). For \(d=L\) this follows directly from the exact
sequence. Since the kernel of descent to \(Z_{a,d}\) is \(C_d\),
we obtain the isomorphism in \textup{(iii)}.
\end{proof}

Giulietti, Quoos and Zini \cite{GQZ2016} ruled out Galois covers
by \(\HH_q\) for several families of quotients of \(\GK_a\).
We now consider subgroups of \(\Aut(\GK_a)\) whose image in
\(\Aut(\HH_a)\) has order at most \(a/3\).

\begin{proposition}\label{prop:gk-small}
Let \(q=a^3\ge125\), \(L=a^2-a+1\) and \(B=\GK_a\).
For \(V\le\Aut(B)\), let \(\bar V\) be its image in
\(\Aut(\HH_a)\). Suppose that
\(C_L\nleq V\) and \(3|\bar V|\le a\).
Then there is no cover \(\HH_q\to B/V\), even over \(K\).
For every \(U\le\Aut(B)\), the rule \eqref{eq:cover-lifts} gives a bijection
\[
 \{V\beta:\beta\in\Aut(B),\ \beta U\beta^{-1}\le V\}
 \longrightarrow \{\text{separable covers }B/U\to B/V\}.
\]
In particular, \(B/U\cong B/V\) if and only if \(U\) and \(V\) are
conjugate in \(\Aut(B)\), and \(\Aut(B/V)\cong N_{\Aut(B)}(V)/V\).
\end{proposition}
\begin{proof}
Put \(X=B/V\), \(W=\HH_a/\bar V\), \(d_0=|V\cap C_L|\) and \(b=|\bar V|\).
Since \(C_L\) is central by Theorem~\ref{th:gk-tower}\textup{(iii)},
its action on \(X\) gives a cyclic cover
\[
 w\colon X\longrightarrow W,\qquad
 \deg w=L/d_0,\qquad w\circ\pi_V=\pi_{\bar V}\circ\rho_1 .
\]
Every element of \(\bar V\) is defined over \(\F_{a^2}\), so \(W\)
is maximal over this field. Put \(t=2g(W)\). Applying
Lemma~\ref{lem:hermitian-degrees} to \(\pi_{\bar V}\) gives
\[
 2a\le a(a-b)/b\le t,\qquad bt\le L+2b-3<a^2 .
\]

By Lemma~\ref{lem:tower-orders}, each \(\bar V\)-orbit in
\(\HH_a(\F_{a^2})\) lifts to a single \(V\)-orbit on \(B\).
Thus \(w\) is totally ramified over at least \((q+1)/b\) points.
The Hurwitz genus formula gives
\[
 d_0(2g(X)-2)\ge L(t-2)+(L-d_0)(q+1)/b>2(a^2-2)(L+t).
\]
Since \((a+1)L=q+1\), the strict inequality is equivalent to
\[
 (L-d_0-2b(a-1))(q+1)>bt(a^2+a-5).
\]
Since \(bt<a^2\), the right-hand side is less than \((a+1)q\).
It therefore suffices to show that \(L-d_0-2b(a-1)\ge a+1\).
If \(3b\le a-2\), then \(d_0\le L/3\) gives the lower bound
\((4a-2)/3\ge a+1\). Otherwise \(a\ge7\) and \(a\equiv0,1\pmod3\),
so \(3\nmid L\). Since \(L\) is odd and \(5\nmid L\), we have
\(d_0\le L/7\), giving the lower bound \(4L/21+2/3\ge a+1\).

For any separable cover \(f\colon Y\to X\), the Hurwitz genus formula now gives
\[
 \deg(w\circ f)\le\frac{L(2g(Y)-2)}{d_0(2g(X)-2)}
      <\frac{L(2g(Y)-2)}{2(a^2-2)(L+t)} .
\]
For \(Y=\HH_q\) this is less than
\((q+1)(q-2)/(2(a^2-2))<L^2\).
By the theorem of Korchm\'aros and Torres used in \eqref{eq:KT},
\(W\) admits an embedding of degree \(a+1\) over \(\F_{a^2}\).
Over \(K\), choose two linear forms \(\ell_0,\ell_1\) with no
common zero on \(W\). Then \(u=\ell_1/\ell_0\) has degree \(a+1\),
which is prime to \(p\). Hence \(K(W)/K(u)\) is separable.
Since the ratios
\(\ell/\ell_0\) generate \(K(W)\), a general \(\ell_2/\ell_0\)
avoids the finitely many fields \(K(u)\subseteq F\subsetneq K(W)\).
Thus \([\ell_0:\ell_1:\ell_2]\) gives a birational plane model of
degree \(a+1\). By Lemma~\ref{lem:maps-plane}\textup{(ii)},
\(\deg(w\circ f)\ge(q+1)^2/(a+1)^2=L^2\), a contradiction.
Lemmas~\ref{lem:descent} and~\ref{lem:hermitian-degrees} therefore
exclude every cover by \(\HH_q\), even over \(K\).

For \(Y=B\) we have \(2g(B)-2=(q+1)(a^2-2)\), so
\(2\deg(w\circ f)(L+t)/L<q+1\).
Lemma~\ref{lem:maps-descent} gives \(w\circ f=\alpha\circ\rho_1\)
for a separable cover \(\alpha\colon\HH_a\to W\).
By Lemma~\ref{lem:descent}, \(\alpha\) descends to \(\F_{a^2}\).
Applying Theorem~\ref{th:wide} to \(\pi_{\bar V}\) gives
\(\alpha=\pi_{\bar V}\circ\gamma\) for some \(\gamma\in\Aut(\HH_a)\).
Lift \(\gamma\) to \(\beta_0\in\Aut(B)\) by
Theorem~\ref{th:gk-tower}\textup{(iii)}. Then
\(w\circ f=w\circ\pi_V\circ\beta_0\). Since \(w\) is the quotient
by the image of \(C_L\), we have \(f=\pi_V\circ\sigma\circ\beta_0\)
for some \(\sigma\in C_L\).

Applying this to the composite of \(\pi_U\) with a separable cover
\(B/U\to B/V\) gives the bijection by \eqref{eq:cover-lifts}.
For isomorphisms the subgroup inclusion is an equality, giving the
last two assertions.
\end{proof}

\subsection{Covers from the Hermitian curve}

For the homology quotient \(X=\HH_q/C_m\) with \(r=(q+1)/m\ge2\),
write \(X\colon u^q+u=z^r\) and use the maps
\[
          \pi_{C_m}(x,y)=(y,x^m),\qquad \ell(u,z)=u .
\]

\begin{lemma}\label{lem:homology-lift}
Let \(f\colon\HH_q\to \HH_q/C_m\) be a separable cover. If
\(\ell\circ f=\alpha\circ y\) for some \(\alpha\in\operatorname{PGL}_2(k)\),
then \(f=\pi_{C_m}\circ\beta\) for a lift \(\beta\in\Aut(\HH_q)\) of \(\alpha\).
\end{lemma}
\begin{proof}
The Kummer covers \(y=\ell\circ\pi_{C_m}\) and \(\ell\) are both
ramified precisely over \(\Sigma=\ker\Tr_{k/\F_q}\cup\{\infty\}\).
Since \(\ell\circ f=\alpha\circ y\) is ramified over every point of
\(\Sigma\), we have \(\Sigma\subseteq\alpha\Sigma\), hence equality.

The \(y\)-line is the quotient of \(\HH_q\) by \(C_{q+1}\).
Thus \(N_{A_q}(C_{q+1})\) acts on this line with kernel \(C_{q+1}\)
and preserves \(\Sigma\). By
Lemma~\ref{lem:homology-normalizer}, its image has order
\((q+1)q(q-1)\). This is also an upper bound for the order of the
stabilizer of \(\Sigma\) in \(\operatorname{PGL}_2(k)\), since a
projectivity is determined by the images of three distinct points
of \(\Sigma\). Thus \(\alpha\) lifts to some
\(\beta_0\in N_{A_q}(C_{q+1})\).

Now \(\ell\circ f=\ell\circ\pi_{C_m}\circ\beta_0\).
Since \(\ell\) is Galois with group \(C_{q+1}/C_m\), the two
covers \(f\) and \(\pi_{C_m}\circ\beta_0\) differ by an element
of this group. Taking a representative \(\sigma\in C_{q+1}\)
gives \(f=\pi_{C_m}\circ\sigma\circ\beta_0\), so
\(\beta=\sigma\circ\beta_0\) is the required lift.
\end{proof}

\begin{lemma}\label{lem:maps-hermitian}
\begin{enumerate}
\item Let \(X=\HH_q/V\) be a quotient as in
Corollary~\ref{cor:source-families}\textup{(i)}. Every separable cover
\(f\colon\HH_q\to X\) equals \(\pi_V\circ\beta\) for some \(\beta\in A_q\).
\item If \(X=\HH_q/C_m\) is the homology quotient with \(r=2\),
then every automorphism of \(X\) lifts to \(\HH_q\).
\end{enumerate}
\end{lemma}
\begin{proof}
For \textup{(i)}, Theorem~\ref{th:wide} applies whenever \(3|V|\le q\).
By Proposition~\ref{prop:large-normalizer} and
Table~\ref{tab:classification}\textup{(a)}, the only remaining case
is the homology quotient with \(r=3\).
Here \(3m=q+1\) and \(g(X)=q-1\), so the Hurwitz genus formula gives
\[
 \deg(\ell\circ f)\le\frac{3(q^2-q-2)}{2q-4}
               =\frac{3(q+1)}2<2(q-1).
\]
Lemma~\ref{lem:maps-plane}\textup{(i)} now gives
\(\ell\circ f\) as a projection defined by two lines meeting at
a point \(R\in\PP^2(k)\).
If \(R\in \HH_q\), removing the simple base point gives degree \(q\),
impossible since \(3\mid\deg(\ell\circ f)\) and \(3\mid q+1\).
Thus \(R\notin \HH_q\). Since \(\Aut(\HH_q)\) acts transitively on the
nonisotropic points of \(\PP^2(k)\), we may precompose \(f\)
with an automorphism of \(\HH_q\) so that \(\ell\circ f=\alpha\circ y\) for some
\(\alpha\in\operatorname{PGL}_2(k)\). Lemma~\ref{lem:homology-lift}
now gives the assertion.

For \textup{(ii)}, let \(X=\HH_q/C_m\) with \(r=2\).
Two distinct rational subfields of index two in \(k(X)\) would
generate \(k(X)\), so the Castelnuovo--Severi inequality
\cite[Theorem~3.11.3]{Stichtenoth} would give \(g(X)\le1\).
Thus every \(\tau\in\Aut(X)\) preserves \(k(\ell)\), and
\(\ell\circ\tau=\alpha\circ\ell\) for some
\(\alpha\in\operatorname{PGL}_2(k)\).
Lemma~\ref{lem:homology-lift} applied to \(\tau\circ\pi_{C_m}\)
gives the desired lift.
\end{proof}

\subsection{Proof of Theorem~\texorpdfstring{\ref{thm:main}}{\getrefnumber{thm:main}} and the genus restriction}\label{sec:proof-main}

\begin{proof}
Let \(f\colon Y\to X\) be a separable cover between curves
satisfying \eqref{range}. Let \(B\) be the source of \(Y\).
Composing a quotient map \(B\to Y\) with \(f\) gives a separable
cover \(B\to X\). Hence \(B\) is also the source of \(X\) by
Lemma~\ref{lem:maps-separation}.

Choose a presentation \(X=B/V_0\) as in
Corollary~\ref{cor:source-families} and let \(\pi_0\colon B\to X\)
be the quotient map.
Now take arbitrary presentations \(Y=B/U\) and \(X=B/V\).
Both \(f\circ\pi_U\) and \(\pi_V\) are separable covers \(B\to X\).
If \(B=\HH_q\), Lemma~\ref{lem:maps-hermitian}\textup{(i)} applies to both covers.
If \(B=\GK_a\), then \(X=Z_{a,e}\) with \(e<L\).
By Theorem~\ref{th:gk-tower}\textup{(ii)} with \(d=1\), each cover
is \(\pi_0\) followed by an automorphism of \(X\), which lifts
to \(B\) by part~\textup{(iii)}.
In either case there exist \(\alpha,\gamma\in\Aut(B)\) such that
\[
 f\circ\pi_U=\pi_0\circ\alpha,\qquad \pi_V=\pi_0\circ\gamma .
\]
Thus \(V=\gamma^{-1}V_0\gamma\). Taking \(\beta=\gamma^{-1}\alpha\)
gives \(f\circ\pi_U=\pi_V\circ\beta\). Since \(f\circ\pi_U\)
is \(U\)-invariant, \(U\le\beta^{-1}V\beta\).
By \eqref{eq:cover-lifts}, the lifts of \(f\) form the right coset
\(V\beta\), and conversely each such coset determines a cover.

Since \(f\circ\pi_U\) is Galois, the intermediate curves of \(f\)
and the curve corresponding to its Galois closure all have the
form \(B/J\) with \(J\le\beta^{-1}V\beta\). Since \(V\) is
conjugate to \(V_0\), Corollary~\ref{cor:source-families} shows
that they also satisfy \eqref{range}. Indeed, \(g(B/J)\ge g(X)\),
and passing to a subgroup in Table~\ref{tab:classification}
can only increase \(r\) or decrease \(d\).

Suppose \(\lvert\Aut(X)\rvert>N(X)\). If \(X\) were outside
Table~\ref{tab:classification}, Corollary~\ref{cor:source-families}
would give \(g(X)>g_*(q)\) and Proposition~\ref{prop:large-normalizer}
would give \(\lvert\Aut(X)\rvert<N(X)/2\), a contradiction.
Thus we may take \(V\) from the table. Since \(\beta U\beta^{-1}\le V\),
\(Y\) also occurs in the table, so \(\lvert\Aut(Y)\rvert>\sqrt q\,N(Y)\)
by Theorem~\ref{thm:gap}\textup{(i)}. As \(V\) is cyclic of order
prime to \(p\) or an elementary abelian \(p\)-group, \(f\) is
Galois with group \(V/(\beta U\beta^{-1})\) of the stated type.
\end{proof}

In degree one the inclusion \(\beta U\beta^{-1}\le V\) in
Theorem~\ref{thm:main} is an equality. Taking \(V=U\) also gives
the automorphism group.

\begin{corollary}\label{cor:maps-conjugacy}
Fix a source \(B\) in Theorem~\ref{thm:main}.
Two quotients \(B/U\) and \(B/V\) satisfying \eqref{range} are isomorphic
if and only if \(U\) and \(V\) are conjugate in \(\Aut(B)\). Moreover,
\[
                  \Aut(B/U)\cong N_{\Aut(B)}(U)/U .
\]
\end{corollary}

The following example shows why Theorem~\ref{thm:main} requires
\(2g(X)>q\).

\begin{example}\label{cor:exception}
Lemma~\ref{lem:small-genus-quotients} gives a quotient map
\(\HH_q\to E_q\) of degree \(\lceil q/2\rceil\).
In the Fermat model \(u^{q+1}+w^{q+1}=1\), put \(t=uw\) and
\(v=u^{q+1}\). Then \(v(1-v)=t^{q+1}\), giving another cover of
\(E_q\) in either characteristic. Since \(w=t/u\) and \(u^{q+1}=v\),
its degree is at most \(q+1\). The \(q+1\) automorphisms
\((u,w)\mapsto(\zeta u,\zeta^{-1}w)\), with \(\zeta^{q+1}=1\),
fix \(t\) and \(v\), so the cover is separable of degree \(q+1\).

For \(q=a^3\), the other excluded target \(\HH_a=Z_{a,L}\) is a
Galois subcover of both sources. The projection \(\GK_a\to\HH_a\)
in \eqref{eq:gk-tower} has degree \(L\), and the cover
\(\HH_q\to\HH_a\) in Fermat coordinates from
Theorem~\ref{th:gk-tower}\textup{(i)} has degree \(L^2\).
\end{example}

\subsection{Automorphism groups and rational orbits in Table~\texorpdfstring{\ref{tab:classification}}{\getrefnumber{tab:classification}}}\label{sec:table-actions}

We use the lifting results to verify the orders of the full
automorphism groups and the orbit lengths in Table~\ref{tab:classification},
including the cases excluded by the genus restriction in
Theorem~\ref{thm:main}.

\begin{proposition}\label{prop:table-actions}
Let \(q\ge125\). The orders and orbit lengths in
Table~\ref{tab:classification} hold for the full automorphism
groups. In each row the quotient map takes the rational points
of the indicated source onto \(X(k)\).
\end{proposition}
\begin{proof}
The group \(A_q\) has order \eqref{eq:unitary-order} and acts
transitively on \(\HH_q(k)\). In each remaining row write
\(X=B/V\) with \(B\) the indicated source.

For a central quotient \(X=\HH_q/W\), every automorphism lifts
by Corollary~\ref{cor:central-iso}. Thus
Lemma~\ref{lem:point-normalizer} gives the order
in the table. For \(r=2\) we have \(p=2\) and \(F_W=\F_2\),
since \([F_W:\F_2]\) divides both \(h\) and \(h-1\).

For a homology quotient \(X=\HH_q/V\) with \(V=C_m\),
Lemma~\ref{lem:homology-normalizer} gives
\(|N_{A_q}(V)|=q(q-1)(q+1)^2\). We have
\(\Aut(X)=N_{A_q}(V)/V\) by Corollary~\ref{cor:maps-conjugacy}
for \(r\ge3\) and Lemma~\ref{lem:maps-hermitian}\textup{(ii)} for \(r=2\).
In particular, in both characteristics
\[
             \lvert\Aut(E_q)\rvert=4q(q+1)\lfloor q/2\rfloor .
\]

For \(X=Z_{a,d}\) we have \(B=\GK_a\) and \(V=C_d\).
By Theorem~\ref{th:gk-tower}\textup{(iii)}, every automorphism
of \(X\) lifts to \(\GK_a\). Applying the theorem to \(d\) and
to \(L\) gives
\[
 \lvert\Aut(X)\rvert=\frac{\lvert\Aut(\GK_a)\rvert}{d}
        =\frac Ld\lvert\Aut(\HH_a)\rvert
        =\frac{q(q+1)^2(a-1)}d ,
\]
recovering \eqref{eq:cyclic-order}.

For \(B=\HH_q\), let \(F\) be the fixed point set of \(V\)
on \(B(k)\). It consists of \(P_\infty\) in the central case
and of the \(q+1\) points on the axis in the homology case.
For \(B=\GK_a\), put \(F=\rho_1^{-1}(\HH_a(\F_{a^2}))\).
By Lemma~\ref{lem:tower-orders}, these are the \(q+1\) totally
ramified points of \(\rho_1\), all \(k\)-rational. They form the
fixed point set of the central subgroup \(C_L\) containing \(V\).
In all three cases \(V\) fixes \(F\) pointwise and acts freely
on its complement. By the genus formulas in
Lemmas~\ref{lem:listed-quotients} and~\ref{lem:tower-orders},
\[
          \#\pi_V(B(k))=\#F+\frac{N(B)-\#F}{|V|}=N(X).
\]

Every automorphism of \(X\) lifts to an automorphism of \(B\)
preserving \(F\). Thus \(\pi_V(F)\) is invariant under \(\Aut(X)\).
The group orders above are divisible by \(p\), and
Theorem~\ref{thm:gap}\textup{(i)} and maximality give
\[
 \lvert\Aut(X)\rvert>\sqrt q\,N(X)>N(X)+2g(X)-2.
\]
By Corollary~\ref{cor:short-orbits} there are at most two rational
orbits. Hence \(\pi_V(F)\) and its complement in \(X(k)\) are
the two orbits, of the lengths given in the table.
\end{proof}

\subsection{Maximal curves covering a fixed target}\label{sec:targets}

\begin{theorem}\label{cor:abelian-target}
Let \(q\ge125\) and let \(X/k\) be maximal with \(2g(X)-1\ge g_*(q)\).
Consider separable covers \(f\colon Y\to X\) with \(Y/k\) maximal, up
to isomorphism over \(X\). If \(\deg f>1\), then \(g(Y)>g_*(q)\).
If \(X\) is not a Hermitian quotient, the only such cover is the identity.

Otherwise fix any presentation \(X=\HH_q/V\). The natural projections
\[
           f_J\colon\HH_q/J\longrightarrow X\qquad (J\le V)
\]
give all such covers, one for each \(V\)-conjugacy class of
subgroups of \(V\). In particular, all these covers are Galois
if and only if every subgroup of \(V\) is normal in \(V\).
\end{theorem}
\begin{proof}
Let \(f\colon Y\to X\) be such a cover of degree greater than one.
The Hurwitz genus formula gives
\[
 2g(Y)-2\ge(\deg f)(2g(X)-2)\ge 2g_*(q)-2 .
\]
Equality throughout would give an unramified double cover with
\(q=a^3\) and \(Y\cong\GK_a\) by Theorem~\ref{th:main}\textup{(ii)}.
Since \(L=a^2-a+1\) is odd, the involution in \(\Aut_X(Y)\)
induces an involution of \(\HH_a\) by Theorem~\ref{th:gk-tower}.
It fixes a point of \(\HH_a(\F_{a^2})\), by parity in characteristic
two and because it is a homology in odd characteristic. The unique
point of \(\GK_a\) above it would then be fixed, contradicting
the absence of ramification.

Thus \(g(Y)>g_*(q)\), so \(Y=\HH_q/U\) by
Theorem~\ref{th:main}\textup{(ii)}. Since \(2g(X)\ge g_*(q)+1>3q\),
Lemma~\ref{lem:hermitian-degrees} gives \(\deg(f\circ\pi_U)<q/3\).

By Theorem~\ref{th:wide}, \(f\circ\pi_U\) is Galois, so \(X\) is
a Hermitian quotient. For any presentation \(X=\HH_q/V\), the same
theorem gives \(f\circ\pi_U=\pi_V\circ\beta\) for some \(\beta\in A_q\).
Thus \(f\) is isomorphic over \(X\) to \(f_J\) for
\(J=\beta U\beta^{-1}\le V\).

All intermediate curves of \(\pi_V\) are maximal, and \(J=V\)
gives the identity. By the Galois correspondence, \(f_J\) is Galois
precisely when \(J\) is normal in \(V\). Moreover, \(f_J\) and
\(f_{J'}\) are isomorphic over \(X\) precisely when \(J\) and \(J'\)
are conjugate in \(V\), since every \(k(X)\)-isomorphism between
intermediate fields extends to an element of \(V\).
\end{proof}

By Theorem~\ref{cor:abelian-target}, a curve in this range
which is not a Hermitian quotient admits no separable cover of
degree greater than one to or from another curve in the range.
This applies in particular
to \(\GK_a\) for \(q=a^3\ge125\).


\paperpart{V}{Recognition, genus spectra and counting}

How many maximal curves have the same genus and isomorphic
automorphism groups? In Section~\ref{sec:groups} we give conditions
under which the abstract group alone determines the curve up to
Frobenius conjugacy. We then count genera among all quotients
of the two sources and isomorphism classes in the range of
Theorem~\ref{thm:main}. For fixed characteristic, almost every
class in this range shares both invariants with
curves in many distinct Frobenius orbits.


\section{Automorphism groups and Frobenius conjugacy}\label{sec:groups}

Recall that \(X\) and \(Y\) are Frobenius conjugate if
\(Y\cong X^\sigma\) over \(k\) for some \(\sigma\in\operatorname{Gal}(k/\F_p)\).
For \(q\ge125\) and \(g(X)\ge g_*(q)\), we show that the abstract
group \(\Aut(X)\) determines \(X\) up to Frobenius conjugacy
whenever it has at most two orbits on \(X(k)\)
(Corollary~\ref{cor:recognize}). We first characterize
these curves in terms of \(g(X)\) and \(\lvert\Aut(X)\rvert\).

\subsection{Curves with at most two rational orbits}\label{sec:two-orbits}

For \(q=p^h\ge125\), consider two sets of \(k\)-isomorphism
classes of maximal curves over \(k\),
\begin{equation}\label{eq:families}
 \mathcal C_q=\{[X]:g(X)\ge g_*(q)\},\qquad
 \mathcal D_q=\{[X]:X\text{ satisfies }\eqref{range}\}.
\end{equation}
Since \(2g_*(q)>q\), we have \(\mathcal C_q\subseteq\mathcal D_q\).
Recall that \(\orb(X)\) counts the \(\Aut(X)\)-orbits on \(X(k)\).

For \(3\mid q+1\) and \(q\ge11\), Beelen, Montanucci and Vicino
\cite[Lemma~2.6 and Theorems~6.5 and~6.8]{BMV2} computed the
automorphism group of a maximal curve of the third largest genus.
We show that its order \(2(q+1)^2\) bounds \(\lvert\Aut(X)\rvert\) for
every \([X]\in\mathcal C_q\) with \(\orb(X)>2\), and determine
when equality holds.

\begin{theorem}\label{th:large-genus-groups}
Let \(q\ge125\), \([X]\in\mathcal C_q\) and \(G=\Aut(X)\). Then
\[
 \orb(X)\le2
 \quad\Longleftrightarrow\quad |G|>N(X)
 \quad\Longleftrightarrow\quad |G|>\sqrt q\,N(X)
 \quad\Longleftrightarrow\quad |G|\ge g(X)^2.
\]
These conditions hold precisely when \(X\) is a central or
homology quotient of \(\HH_q\) as in
Table~\ref{tab:classification}\textup{(a)}, or when \(q=a^3\)
and \(X\cong\GK_a\).

If \(\orb(X)>2\), then
\begin{equation}\label{eq:small-groups}
                         |G|\le 2(q+1)^2 .
\end{equation}
Equality holds precisely when \(3\mid q+1\) and \(g(X)\) is
the third largest genus.
\end{theorem}

\begin{proof}
Write \(g=g(X)\). For the curves in Table~\ref{tab:classification}\textup{(a)}
and, when \(q=a^3\), for \(\GK_a\), we have
\(\orb(X)\le2\) and \(|G|>\sqrt q\,N(X)\) by
Proposition~\ref{prop:table-actions} and Theorem~\ref{thm:gap}\textup{(i)}.
In Table~\ref{tab:classification}\textup{(a)} we have
\(|G|\ge q(q+1)(2g+q-1)>g^2\) by \eqref{eq:two-lower} and
the bound \(2g\le q(q-1)\). For \(q=a^3\),
\[
          \lvert\Aut(\GK_a)\rvert=q(q+1)^2(a-1)>a^{10}/4>g(\GK_a)^2 .
\]

For any other \([X]\in\mathcal C_q\), Theorem~\ref{th:main}\textup{(ii)}
gives \(X\cong\HH_q/H\) and \(g>g_*(q)\).
By Proposition~\ref{prop:large-normalizer}, \eqref{eq:small-groups}
holds and \(|G|<\min\{g^2,N(X)/2\}\).
Thus \(\orb(X)\ge N(X)/|G|>2\).

By the same proposition, equality in \eqref{eq:small-groups}
requires \(3\mid q+1\) and \(H\) conjugate
to the diagonal group of order three in Lemma~\ref{lem:centralizers}.
A generator fixes exactly three points of \(\PP^2(K)\), all off
\(\HH_q\). Hence \(H\) acts freely on \(\HH_q\) and
\(g=(q^2-q+4)/6=\gamma_3\). Conversely, when \(3\mid q+1\)
this quotient attains equality and is the unique maximal curve of
genus \(\gamma_3\) by Theorem~\ref{th:third}.
\end{proof}

\subsection{The commutator pairing of \texorpdfstring{\(U/W\)}{U/W}}\label{sec:recognition}

In Table~\ref{tab:classification} the order of the automorphism group
determines the parameter in each of the families \(\HH_q/C_m\)
and \(Z_{a,d}\). For a central quotient with \(0\ne W<Z\), the
order depends on \(W\) only through \(|W|\) and \(|F_W|\).
We recover \(W\) up to multiplication by a scalar and the action
of Frobenius from the commutator pairing. For the isomorphism
problem for quotients of Heisenberg groups of odd order, see
Lewis and Wilson \cite{LW}.

Let \(q=p^h\ge3\), \(U=A_1(P_\infty)\) and
\(Z=Z(U)=\ker\Tr_{k/\F_q}\). By \eqref{eq:comm}, the commutator
pairing on \(U/Z\simeq(k,+)\) is \([v,w]=vw^q-v^qw\).
For \(W\le Z\) it induces the pairing
\[
  k\times k\longrightarrow Z/W,\qquad
  (v,w)\longmapsto[v,w]+W
\]
on \((U/W)/(Z/W)\). We write \(W^{[p^i]}=\{w^{p^i}:w\in W\}\).

\begin{lemma}\label{prop:recover}
Let \(W,W'\le Z\). If \(U/W\cong U/W'\), then
\(W'=\lambda W^{[p^i]}\) for some \(\lambda\in\F_q^\times\)
and \(0\le i<h\). In particular, \(\HH_q/W\) and \(\HH_q/W'\)
are Frobenius conjugate.
\end{lemma}
\begin{proof}
We may assume \(W,W'<Z\), since their orders agree.
By \eqref{eq:comm}, \([v,k]=Z\) for \(0\ne v\in k\), so
\(Z(U/W)=(U/W)'=Z/W\). For \(0\ne s\in Z\) we have
\(sZ=\F_q\). Hence \((s,t)\mapsto\Tr_{\F_q/\F_p}(st)\)
is a perfect pairing on \(Z\). It identifies the \(\F_p\)-dual
of \(Z/W\) with \(L=W^\perp\). Composing the commutator pairing
of \(U/W\) with these linear forms gives the alternating forms
\[
           B_s(v,w)=\Tr_{\F_q/\F_p}(s[v,w])\qquad(s\in L).
\]
The isomorphism \(U/W\to U/W'\) induces \(\F_p\)-linear
isomorphisms \(A\colon k\to k\) on the quotients by the centers and
\(D\colon L\to L'=(W')^\perp\) by pullback along the inverse on
the centers. Compatibility with commutators gives
\[
 B_{D(s)}(Av,Aw)=B_s(v,w)\qquad(s\in L).
\]
Fix \(0\ne s_0\in L\) and write \(m_c\) for multiplication
by \(c\in\F_q\). Since \(B_{s_0}\) is nondegenerate and
\(B_s(v,w)=B_{s_0}(m_{s/s_0}v,w)\), we obtain
\[
              A m_{s/s_0} A^{-1}=m_{D(s)/D(s_0)} .
\]
Conjugation by \(A\) thus induces an \(\F_p\)-embedding
\(\F_p(s_0^{-1}L)\hookrightarrow\F_q\), necessarily a power of
Frobenius. Hence for some \(0\le i<h\)
\[
 L'=\frac{D(s_0)}{s_0^{p^i}}L^{[p^i]}
 \quad\Longrightarrow\quad
 W'=\frac{s_0^{p^i}}{D(s_0)}W^{[p^i]},
\]
by Frobenius invariance of the pairing. The scalar \(\lambda\)
in the formula for \(W'\) lies in \(\F_q^\times\), being a ratio
of nonzero elements of \(Z\). Choose \(u\in k^\times\) with
\(u^{q+1}=\lambda\). By \eqref{eq:scalar-conjugation},
\(\delta_u^{-1}W^{[p^i]}\delta_u=W'\). Thus
\(\HH_q/W'\cong\HH_q/W^{[p^i]}\), the twist
\((\HH_q/W)^{(p^i)}\).
\end{proof}

\subsection{Recognition by the automorphism group}

For \(W<Z\), Theorem~\ref{th:gonality} identifies \(U/W\) as
a Sylow \(p\)-subgroup of \(\Aut(\HH_q/W)\). A faithful action
of this group on a maximal curve of genus at least two determines
the curve up to Frobenius conjugacy.

\begin{theorem}\label{th:sylow-test}
Let \(q=p^h\ge3\) and let \(Y/k\) be maximal of genus at least two.
For every \(W<Z\),
\[
 U/W\hookrightarrow\Aut(Y)
 \quad\Longleftrightarrow\quad
 Y\cong (\HH_q/W)^\sigma\ \text{for some }
 \sigma\in\operatorname{Gal}(k/\F_p).
\]
\end{theorem}
\begin{proof}
Suppose \(G\le\Aut(Y)\) is isomorphic to \(U/W\). Then
\([G:G']=q^2\) and \(|G'|=q/|W|>1\) by \eqref{eq:comm}.
Lemma~\ref{lem:elementary-quotient} shows that \(G\) is a
Sylow \(p\)-subgroup of \(\Aut(Y)\). By Theorem~\ref{th:gonality}
we have \(Y\cong\HH_q/W'\) for some \(W'<Z\) and hence
\(U/W\cong G\cong U/W'\). Lemma~\ref{prop:recover} gives the
claimed Frobenius conjugacy. Conversely, conjugating the action
of \(U/W\) on \(\HH_q/W\) by \(\sigma\) gives the required embedding.
\end{proof}

\begin{corollary}\label{cor:recognize}
Let \(q\ge125\) and let \(X,Y\) be maximal curves over \(k\)
of genus at least two. Suppose that \(\lvert\Aut(X)\rvert>q^3\) or that
\(p\ge5\), \(h\ge4\) and \(\lvert\Aut(X)\rvert>N(X)\). Then
\[
 \Aut(Y)\cong\Aut(X)
 \quad\Longleftrightarrow\quad
 [Y]\in\operatorname{Gal}(k/\F_p)\cdot[X].
\]
In particular, the conclusion holds if \([X]\in\mathcal C_q\)
and \(\orb(X)\le2\).
\end{corollary}
\begin{proof}
Frobenius conjugacy preserves the abstract automorphism group.
Conversely, suppose \(\Aut(X)\cong\Aut(Y)\). If the common order
exceeds \(q^3\), Theorem~\ref{thm:group} puts both curves in
Table~\ref{tab:classification}. Otherwise \(p\ge5\) and \(h\ge4\).
By Theorem~\ref{thm:gap}\textup{(i), (ii)}, \(X\) occurs in
Table~\ref{tab:classification}. Since \(\lvert\Aut(X)\rvert\le q^3\),
Lemma~\ref{lem:listed-quotients} excludes part~\textup{(a)}.
Thus \(q=a^3\) and \(X\cong Z_{a,d}\).
If \(Y\) were outside the table, Proposition~\ref{prop:large-normalizer}
for \(g(Y)>g_*(q)\) and \eqref{eq:mixed-bound} for \(g(Y)\le g_*(q)\)
would give
\[
 \begin{aligned}
 \lvert\Aut(Y)\rvert&\le\max\{2(q+1)^2,\,2qg_*(q)+q^2-q^{5/3}\}\\
          &=q^2(a^2-1)<q(q+1)(a^2-1)\le\lvert\Aut(X)\rvert,
 \end{aligned}
\]
where the last inequality uses \(d\mid a^2-a+1\) in \eqref{eq:cyclic-order}.

If either curve is a central quotient, Theorem~\ref{th:sylow-test}
gives the claimed Frobenius conjugacy. Among the remaining curves,
\(q(q^2-1)\) divides the group order precisely for the homology
quotients, since \(q-1\nmid(q+1)(a-1)\) when \(q=a^3\)
(see \eqref{eq:cyclic-order}). Within each family the group order
determines the parameter by Table~\ref{tab:classification}.

Finally, if \([X]\in\mathcal C_q\) and \(\orb(X)\le2\), then
\(\lvert\Aut(X)\rvert>q^3\) by Theorems~\ref{th:large-genus-groups}
and~\ref{thm:group}.
\end{proof}

\section{Quotients of the two sources and the genus spectrum}\label{sec:spectrum}

We bound the number of genera of Galois quotients of the two
sources in Theorem~\ref{thm:main}, with no restriction on the
genus or the degree of the quotient map. For \(\mathcal D_q\)
we obtain a more precise bound. Quotients of \(\HH_q\) by
\(p\)-subgroups give a lower bound already in \(\mathcal C_q\)
(Corollary~\ref{cor:spectrum-lower}).

\subsection{The number of distinct genera}

Recall from Subsection~\ref{sec:classification} that
\(\mathcal G_q(d)\) consists of the genera of the quotients
\(\HH_q/H\) with \(|H|=d\). Write \(\tau(d)\) for the number of
positive divisors of \(d\).

\begin{theorem}\label{th:spectrum}
For \(q>2\) and every integer \(d\ge1\),
\[
 \#\mathcal G_q(d)\le 2\tau(d)^{22},\qquad
 \#\bigcup_{d\mid |A_q|}\mathcal G_q(d)\le 2\tau(|A_q|)^{23}.
\]
For \(q\ge125\),
\[
 \#\{g(X):[X]\in\mathcal D_q\}
       \le 2\tau(|A_q|)^{23}+\tau(q+1).
\]
As \(q\) runs through the prime powers, only \(q^{o(1)}\) distinct
genera occur among all Galois quotients of \(\HH_q\) and, when
\(q=a^3\), of \(\GK_a\). The same holds for \(\mathcal D_q\).
\end{theorem}

For fixed \(|H|\), the number of central collineations in \(H\)
determines the genus of \(\HH_q/H\) up to two consecutive values.
We bound the number of possibilities for this count by studying
the action of \(H\) on their centers.

\begin{lemma}\label{lem:genus-center-error}
Let \(H\le A_q\) have order \(d\), let \(g=g(\HH_q/H)\) and
let \(c-1\) be the number of central collineations (homologies
and elations) in \(H\).
Then
\begin{equation}\label{eq:genus-fine}
                 -\frac12<g-\frac{q(q-c)}{2d}<1 .
\end{equation}
For fixed \(d,c\) at most two genera occur. If there are two,
they are consecutive.
\end{lemma}
\begin{proof}
By Lemma~\ref{lem:unitary-different}, a homology contributes
\(q+1\) to the degree of the different, an elation \(q+2\), and every other
nonidentity element at most three. The Hurwitz genus formula gives
\[
 (c-1)(q+1)\le q^2-q-2-d(2g-2)
       \le (c-1)(q+2)+3(d-c).
\]
Rearranging and dividing by \(2d\) gives \eqref{eq:genus-fine} since \(c\ge1\).
The interval has length \(3/2\), so it contains at most two integers.
\end{proof}

For each center \(P\) of a central collineation in \(H\), let
\(h_P\) be the order of the subgroup of \(H_P\) consisting of
the identity and the central collineations in \(H\) with center
\(P\). For elations this is \(H\cap Z\) after conjugating \(P\)
to \(P_\infty\). For homologies the subgroup is cyclic of order
dividing \(q+1\) by Lemma~\ref{lem:homology-normalizer}.

\begin{lemma}\label{lem:orbits-centers}
For every \(H\le A_q\) there are at most eleven \(H\)-orbits
of centers of central collineations in \(H\).
\end{lemma}
\begin{proof}
For a finite \(J\le\mathrm{PGL}_2(K)\) with stabilizer orders \(e_i\)
on its short orbits, the Hurwitz genus formula gives
\(\sum_i(1-1/e_i)\le2-2/|J|<2\), with equality in the first
inequality for a tame action. Two tame short orbits with
\(e_1,e_2\ge4\) contribute at least \(3/2\), excluding any further
short orbit. The action is then tame, so \(|J|/e_1+|J|/e_2=2\)
and both orbits are singletons.

The elation centers form at most one orbit by Lemma~\ref{lem:wild-orbit}.
We count the orbits of homology centers according to \(h_P\).

Let \(P,Q\) be centers of homologies in distinct \(H\)-orbits
with \(h_P,h_Q\ge4\). The homologies with center \(P\) or \(Q\)
preserve the line \(L=PQ\). Let \(J\le\Aut(L)\) be the
group generated by their restrictions to \(L\). The subgroups
of orders \(h_P,h_Q\) act faithfully on \(L\), since neither
axis contains its center. Every element of \(J_P\) fixes both
\(P\) and \(L\cap P^{\perp_{\mathrm H}}\), so \(J_P\) is cyclic
of order prime to \(p\). The same holds for \(J_Q\).
Since \(P,Q\) lie in distinct \(J\)-orbits, the preceding
observation shows that \(J\) fixes both points. Thus
\(Q\in P^{\perp_{\mathrm H}}\). There are at most
three such orbits since their representatives are pairwise
orthogonal and nonisotropic.

For \(\ell=2,3\), let \(m_\ell\) count the \(H\)-orbits of homology
centers with \(h_P=\ell\). Assume \(m_\ell>0\), so \(\ell\mid q+1\).
By Sylow's theorems, we may choose representatives whose homologies lie
in a fixed Sylow \(\ell\)-subgroup \(T\) of \(H\). An element of
order \(\ell\) in \(Z(T)\) fixes all these representatives.
It either fixes exactly three points of \(\PP^2(K)\) or is a
homology with center \(R\) and \(T\)-invariant axis
\(R^{\perp_{\mathrm H}}\). In the latter case all representatives
except possibly \(R\) lie on the axis in distinct \(T\)-orbits.
Their homologies act faithfully on the axis. Applying the Hurwitz
genus formula to the image of \(T\) on this line gives
\[
                  (m_\ell-1)(1-1/\ell)<2 .
\]
Thus in either case \(m_2\le4\) and \(m_3\le3\), giving at most
\(1+3+4+3=11\) orbits.
\end{proof}

\begin{proof}[Proof of Theorem~\ref{th:spectrum}]
Fix \(H\le A_q\) of order \(d\) and let \(c-1\) count its central
collineations. With \(P\) running through representatives of the orbits of
centers and \(s_P=[H:H_P]\), we have
\[
 c-1=\sum_{P\bmod H}s_P(h_P-1),\qquad s_Ph_P\mid d .
\]
By Lemma~\ref{lem:orbits-centers}, eleven pairs of divisors
\((s_P,h_P)\) of \(d\) suffice to determine the sum, using
\((1,1)\) for any unused pair. By Lemma~\ref{lem:genus-center-error}
each sum gives at most two genera, proving the first bound.
Sum over \(d\mid |A_q|\) and use \(\tau(d)\le\tau(|A_q|)\) to
obtain the second.

For \(q\ge125\), Corollary~\ref{cor:source-families} shows that
the only additional genera in \(\mathcal D_q\) come from the
curves \(Z_{a,d}\) with \(q=a^3\).
There are at most \(\tau(q+1)\) such genera, since
\(d\mid a^2-a+1\mid q+1\).

Suppose now that \(q=a^3\ge125\) and let \(V\le\Aut(\GK_a)\) have
order \(d\). Write \(L=a^2-a+1\), \(d_0=|V\cap C_L|\) and \(M=L/d_0\).
Let \(H=\bar V\) be the image of \(V\) in \(A_a\).
By Theorem~\ref{th:gk-tower}\textup{(iii)}, \(|H|=d/d_0\)
and \(C_L\) is central. Thus the induced cover
\[
              X=\GK_a/V\longrightarrow W=\HH_a/H
\]
is cyclic of degree \(M\), prime to \(p\).

By Lemma~\ref{lem:tower-orders}, the projection \(\rho_1\colon\GK_a\to\HH_a\)
is totally ramified over \(R=\HH_a(\F_{a^2})\) and unramified elsewhere.
Each of the \(r\) orbits of \(H\) on \(R\) lifts to a single \(V\)-orbit,
so the ramification index of \(X\to W\) at each of their images is \(M\).
Let \(P_i\) represent the short \(H\)-orbits in \(\HH_a(K)\setminus R\)
and put \(t_i=|H_{P_i}|\). By multiplicativity of ramification indices,
the only other possible branch points of \(X\to W\) are the images
of the \(P_i\), with ramification indices \(e_i\mid t_i\).
The Hurwitz genus formula gives
\[
 2g(X)-2=M(2g(W)-2)+(M-1)r+M\sum_i(1-1/e_i).
\]

A homology fixes exactly the \(a+1\) points where its axis meets
\(\HH_a\), all in \(R\), and an elation fixes only its center, also in \(R\).
By Lemma~\ref{lem:unitary-different}, every involution is of one of
these two types, so \(t_i\ge3\). Every nonidentity element of \(H\)
fixes at most three points outside \(R\). Counting pairs consisting of
such an element and a fixed point outside \(R\) gives
\[
 \sum_i\frac{|H|}{t_i}(t_i-1)\le 3(|H|-1)<3|H|.
\]
Since \(1-1/t_i\ge2/3\), there are at most four such orbits.

For fixed \(d_0\), the eleven pairs \((s_P,h_P)\) for \(H\) determine
\(g(W)\) up to two values. They also determine the number \(j\) of
homologies in \(H\), since the homology centers are precisely those
with \(p\nmid h_P\). Burnside's formula for the action on \(R\) gives
\[
            0\le |H|r-|R|-(a+1)j\le 3(|H|-1),
\]
leaving at most three values of \(r\). To specify \(d_0\), the eleven
pairs and up to four indices \(e_i\), we need only \(1+22+4=27\)
divisors of \(d\), filling unused entries with ones. Hence
\[
 \#\{g(\GK_a/V):V\le\Aut(\GK_a),\ |V|=d\}\le 6\tau(d)^{27}.
\]
Summing as before gives at most \(6\tau(|\Aut(\GK_a)|)^{28}\) genera
among all quotients of \(\GK_a\). The asymptotic assertions follow
from \eqref{eq:unitary-order}, \eqref{eq:cyclic-order} and the divisor
bound \(\tau(m)\ll_\eta m^\eta\) for every \(\eta>0\).
\end{proof}

\subsection{Genera of quotients by \texorpdfstring{\(p\)}{p}-subgroups}

Fix an integer \(2\le D\le q^{1/3}\). By
Corollary~\ref{cor:degree-intervals}, the genus of a maximal
curve in \(I_d\) determines the subgroup order \(d\) for
\(1\le d\le D\). It also determines the number of central
collineations in the subgroup. To describe the genera for
\(d=p^j\), write
\begin{equation}\label{eq:genus-power}
               g_{j,b}=\frac{q(q-p^b)}{2p^j},\qquad 0\le b\le j.
\end{equation}

\begin{proposition}\label{prop:within}
Let \(1\le d\le D\). For each \(g\in\mathcal G_q\cap I_d\) there
is a unique integer \(1\le c\le d\) satisfying \eqref{eq:genus-fine}.
Every subgroup \(H\le A_q\) of order \(d\) with \(g(\HH_q/H)=g\)
contains exactly \(c-1\) central collineations.

If \(d=p^j\), then for some integer \(b_0\) we have
\[
 \mathcal G_q\cap I_{p^j}=\{g_{j,b}:b_0\le b\le j\},
\]
where \(g_{j,b}\) is given by \eqref{eq:genus-power}.
For odd \(p\) we have \(b_0=0\), and for \(p=2\) we have
\(0\le b_0\le\lceil j/2\rceil\).
\end{proposition}
\begin{proof}
Existence follows from Corollary~\ref{cor:degree-intervals} and
Lemma~\ref{lem:genus-center-error}. Uniqueness follows since
\(q/(2d)\ge2\) exceeds the interval length \(3/2\) in
\eqref{eq:genus-fine}.

Now let \(d=p^j\). Conjugate \(H\) into \(A_1(P_\infty)\).
With \(V=\mathcal V_H\) and \(W=\mathcal W_H\) as in
Section~\ref{sec:orbits}, we have \(c=|W|=p^b\) and
\(g=g_{j,b}\) by \eqref{eq:p-genus}. For odd \(p\), the
construction in \cite[Theorem~3.2]{GSX2000} realizes every
\(0\le b\le j\) by choosing \(V\le\F_q\) and \(W\le Z\) of
dimensions \(j-b\) and \(b\) over \(\F_p\).

For \(p=2\), the condition on \(V,W\) is
\(\Nm(V)=\{v^{q+1}:v\in V\}\subseteq W\)
by \cite[Theorem~3.3]{GSX2000} or \eqref{eq:subgroup-criterion}.
Taking \(V\le\F_q\) gives \(\Nm(V)=V^{[2]}\), so a subspace \(W\)
of dimension \(b\) containing \(V^{[2]}\) exists whenever \(b\ge j-b\).
If \(b<j\) occurs, replace \(V\) by a hyperplane and enlarge \(W\)
by one dimension. The inclusion still holds, so \(b+1\) occurs
as well.
\end{proof}

\begin{corollary}\label{cor:spectrum-lower}
Let \(q=p^h\ge125\) and \(n=\lfloor h/3\rfloor\). Then
\[
 \#\{g(X):[X]\in\mathcal D_q\}
 \ge \#\{g(X):[X]\in\mathcal C_q\}
 \ge
 \begin{cases}
  \binom{n+2}{2} & \text{if }p\text{ is odd},\\[3pt]
  \lfloor(n+2)^2/4\rfloor & \text{if }p=2 .
 \end{cases}
\]
\end{corollary}
\begin{proof}
Take \(D=\lfloor q^{1/3}\rfloor\). Since \(p^n\le D\) and
\(T_D(q)\ge g_*(q)\), Corollary~\ref{cor:degree-intervals} gives
\[
 \#\{g(X):[X]\in\mathcal C_q\}
 \ge\sum_{j=0}^n\#\mathcal G_q(p^j).
\]
By Proposition~\ref{prop:within}, for odd \(p\) the sum equals
\(\sum_{j=0}^n(j+1)=\binom{n+2}{2}\). For \(p=2\) it is at least
\(\sum_{j=0}^n(\lfloor j/2\rfloor+1)=\lfloor(n+2)^2/4\rfloor\).
\end{proof}

\begin{example}\label{ex:spectrum}
Let \(q=p^{3n}\ge125\) with \(p\) odd. Since \(T_{p^n}(q)=g_*(q)\),
Corollary~\ref{cor:degree-intervals} and Proposition~\ref{prop:within}
give
\[
 \mathcal G_q\cap[g_*(q),g_{n,0}]
   =\{g_*(q)\}\cup\{g_{n,b}:0\le b\le n\}.
\]
The smallest and largest genera in \(I_{p^n}\) form an arithmetic
progression with the genus of \(\GK_{p^n}\), since
\eqref{eq:threshold} and \eqref{eq:genus-power} give
\[
 g_{n,0}-g_{n,n}=g_{n,n}-g_*(q)=\frac{q-p^{2n}}2 .
\]
For \(q=125\) the progression consists of three consecutive
elements of \(\mathcal G_{125}\), namely \(1450,1500,1550\).
\end{example}

\subsection{Examples of genus spectra and covers}

\begin{example}\label{ex:upper-genera}
Let \(q\) be a prime power with \(125\le q\le181\).
By \eqref{eq:genus-interval} and \eqref{eq:threshold},
\[
 12\bigl(g_*(q)-R_6\bigr)=(q+1)(6q^{2/3}-q-10)>0,
\]
since \(6q^{2/3}-q-10\) is decreasing on this interval and
positive at \(q=181\). Thus \(R_d\le R_6<g_*(q)\le T_5(q)\)
for \(d\ge6\). Theorem~\ref{th:main}\textup{(ii)}
and Corollary~\ref{cor:degree-intervals} give
\[
 \mathcal G_q\cap(g_*(q),\gamma_3]
      =\bigsqcup_{d=3}^5\mathcal G_q(d).
\]
Table~\ref{tab:upper-genera} includes the endpoint \(g_*(125)\)
and counts the isomorphism classes at each genus. By
Corollary~\ref{cor:hermitian-covers}, for each \(d=3,4,5\)
it suffices to count conjugacy classes of subgroups of order \(d\)
in \(A_q\). We compute the genera by the Hurwitz genus formula.

Since \(3\nmid q\) throughout this range, Lemmas~\ref{lem:homology-normalizer},
\ref{lem:unitary-different} and~\ref{lem:tame-small-orders} give
one class for each genus in \(\mathcal G_q(3)\).
For \(d=4\), the larger genus gives one class by
Lemma~\ref{lem:order-three}\textup{(ii)}. For odd \(q\),
Lemmas~\ref{lem:unitary-different} and~\ref{lem:tame-small-orders}
give \((q-1)(q-3)/8\) as the only other possible genus.
By Proposition~\ref{prop:same-genus} below, this genus occurs for
one class if \(q\equiv1\pmod4\) and two if \(q\equiv3\pmod4\).

For \(q=128\), conjugate a subgroup of order four into
\(U=A_1(P_\infty)\). By \eqref{eq:abelian-structure}, every
involution in \(U\) lies in \(Z\). Thus the Klein four groups
in \(U\) are the two-dimensional \(\F_2\)-subspaces of \(Z\).
Their quotients have genus \(1984\) by \eqref{eq:p-genus}.
The action of \(\F_{128}^\times\) on these subspaces is free,
since each nonidentity scalar has order \(127\) and each subspace
has just three nonzero vectors. By Corollary~\ref{cor:central-iso}
the number of classes is
\[
             \frac{127\cdot126}{(3\cdot2)\cdot127}=21 .
\]

For \(q=125\), conjugate a subgroup of order five into \(U\).
The subgroups in \(Z\) give one class of genus \(1500\) by
Corollary~\ref{cor:central-iso}, since \(\F_q^\times\) acts
transitively on the \(\F_5\)-lines in \(Z\).
By \eqref{eq:scalar-conjugation} and \eqref{eq:comm}, the generators
of the subgroups not contained in \(Z\) are conjugate, since
\([v,k]=Z\) for \(v\ne0\). Thus the corresponding quotients are
all isomorphic. Their genus is \(1550\) by \eqref{eq:p-genus}.

For \(125<q\le181\), we have \(5\mid |A_q|\) precisely when
\(q\equiv\pm1\pmod5\) by \eqref{eq:unitary-order}.
If \(q\equiv1\pmod5\), the cyclic group
\(\{\delta_\lambda:\lambda\in\F_q^\times\}\) contains a Sylow
\(5\)-subgroup of \(A_q\). Thus the subgroups of order five form
one conjugacy class, and each fixes two points of \(\HH_q\).
If \(q\equiv-1\pmod5\), the diagonal subgroup of order \((q+1)^2\)
in Fermat coordinates contains a Sylow \(5\)-subgroup.
Up to a scalar, a generator of a diagonal subgroup of order five
has entries on the diagonal that are fifth roots of unity.
A repeated eigenvalue gives a homology, hence a subgroup conjugate
to \(C_5\) by Lemma~\ref{lem:homology-normalizer}.
If the eigenvalues are distinct, the action is free since none
of the three coordinate points lies on \(\HH_q\). To prove conjugacy,
write the eigenvalues as powers of a primitive fifth root of unity.
By changing the generator and scaling its matrix, we may apply
any affine transformation to the exponents in \(\F_5\).
These transformations act transitively on the three-element
subsets by passage to their complements, and we may permute
the coordinates.
\end{example}

\begin{table}[htbp]
\caption{Genera and \(k\)-isomorphism classes of maximal curves in
\(J_q=[\lceil g_*(q)\rceil,\gamma_3]\cap\mathbb Z\) for \(125\le q\le181\).
The columns \(\mathcal G_q(d)\) give all genera except
\(\mathbf{1450}=g(\GK_5)\) for \(q=125\).
A superscript \(\times m\) indicates \(m\) classes of that genus.
Each unmarked genus gives one class.}
\label{tab:upper-genera}
\centering\footnotesize
\renewcommand{\arraystretch}{1.11}
\setlength{\tabcolsep}{2.9pt}
\begin{tabular*}{\linewidth}{@{\extracolsep{\fill}}rcccccc@{}}
\toprule
\(q\)& \(J_q\)& \(\mathcal G_q(3)\) & \(\mathcal G_q(4)\) & \(\mathcal G_q(5)\)& Genera & Classes\\
\midrule
\(125\) & \([\mathbf{1450},2584]\) & \(2584,\,2583,\,2542\) & \(1922,\,1891\) & \(1550,\,1500\) & \(8\) of \(1135\) & \(8\) \\
\(127\) & \([1491,2667]\) & \(2667\) & \(1985,\,1953^{\times 2}\) & \(\varnothing\) & \(3\) of \(1177\) & \(4\) \\
\(128\) & \([1511,2710]\) & \(2710,\,2709,\,2667\) & \(2016,\,1984^{\times 21}\) & \(\varnothing\) & \(5\) of \(1200\) & \(25\) \\
\(131\) & \([1572,2839]\) & \(2839,\,2838,\,2795\) & \(2113,\,2080^{\times 2}\) & \(1703\) & \(6\) of \(1268\) & \(7\) \\
\(137\) & \([1697,3106]\) & \(3106,\,3105,\,3060\) & \(2312,\,2278\) & \(\varnothing\) & \(5\) of \(1410\) & \(5\) \\
\(139\) & \([1740,3197]\) & \(3197\) & \(2381,\,2346^{\times 2}\) & \(1919,\,1863\) & \(5\) of \(1458\) & \(6\) \\
\(149\) & \([1959,3676]\) & \(3676,\,3675,\,3626\) & \(2738,\,2701\) & \(2206,\,2146\) & \(7\) of \(1718\) & \(7\) \\
\(151\) & \([2005,3775]\) & \(3775\) & \(2813,\,2775^{\times 2}\) & \(2265\) & \(4\) of \(1771\) & \(5\) \\
\(157\) & \([2143,4082]\) & \(4082\) & \(3042,\,3003\) & \(\varnothing\) & \(3\) of \(1940\) & \(3\) \\
\(163\) & \([2284,4401]\) & \(4401\) & \(3281,\,3240^{\times 2}\) & \(\varnothing\) & \(3\) of \(2118\) & \(4\) \\
\(167\) & \([2381,4621]\) & \(4621,\,4620,\,4565\) & \(3445,\,3403^{\times 2}\) & \(\varnothing\) & \(5\) of \(2241\) & \(6\) \\
\(169\) & \([2430,4732]\) & \(4732\) & \(3528,\,3486\) & \(2840,\,2772\) & \(5\) of \(2303\) & \(5\) \\
\(173\) & \([2529,4960]\) & \(4960,\,4959,\,4902\) & \(3698,\,3655\) & \(\varnothing\) & \(5\) of \(2432\) & \(5\) \\
\(179\) & \([2680,5311]\) & \(5311,\,5310,\,5251\) & \(3961,\,3916^{\times 2}\) & \(3187,\,3115\) & \(7\) of \(2632\) & \(8\) \\
\(181\) & \([2731,5430]\) & \(5430\) & \(4050,\,4005\) & \(3258\) & \(4\) of \(2700\) & \(4\) \\
\bottomrule
\end{tabular*}
\end{table}

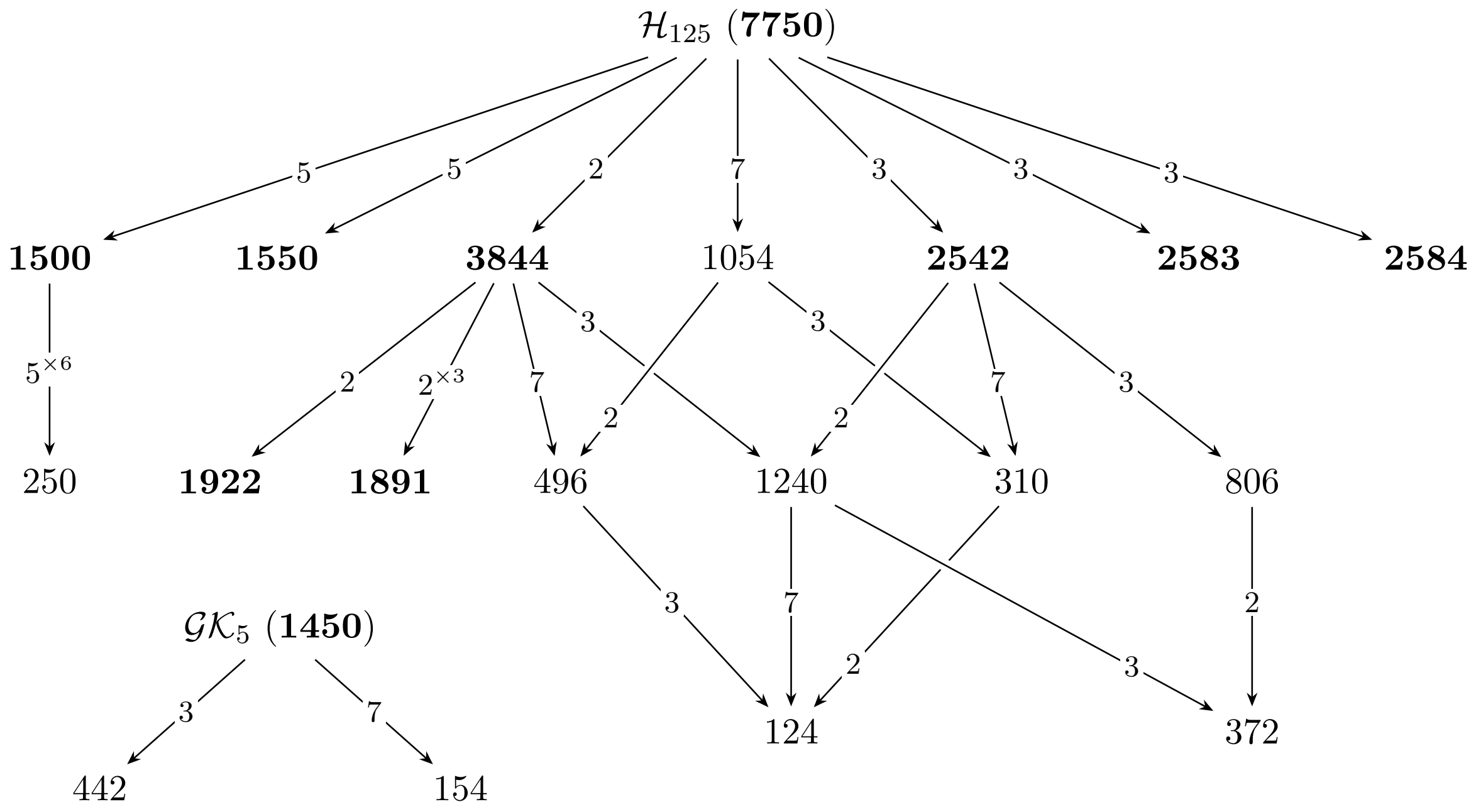
\begin{figure}[htbp]
\capstart
\centering
\begin{tikzpicture}[x=1pt,y=-1pt,
  vtx/.style={inner xsep=2.3pt,inner ysep=3pt,font=\small},
  edge/.style={-{Stealth[length=4.1pt,width=3.2pt]},line width=.49pt,shorten <=1pt,shorten >=1pt},
  over/.style={preaction={draw=white,line width=3.6pt,-}},
  deg/.style={font=\scriptsize,inner sep=1.15pt,fill=white}]
\def\genusvertex#1#2#3{%
  \node[vtx] (n#1) at (#2,#3)
    {\ifnum#1<1450 \(#1\)\else \(\mathbf{#1}\)\fi};}
\def\coveredge#1#2#3#4#5{%
  \draw[edge,#5] (n#1) -- node[deg,pos=#4]{\(#3\)} (n#2);}
\node[vtx] (n7750) at (220,0) {\(\HH_{125}\ (\mathbf{7750})\)};
\genusvertex{1500}{14}{69}
\genusvertex{1550}{82}{69}
\genusvertex{3844}{151}{69}
\genusvertex{1054}{220}{69}
\genusvertex{2542}{289}{69}
\genusvertex{2583}{358}{69}
\genusvertex{2584}{426}{69}
\genusvertex{250}{14}{136}
\genusvertex{1922}{65}{136}
\genusvertex{1891}{116}{136}
\genusvertex{496}{167}{136}
\genusvertex{1240}{236}{136}
\genusvertex{310}{305}{136}
\genusvertex{806}{374}{136}
\genusvertex{124}{236}{211}
\genusvertex{372}{374}{211}
\node[vtx] (n1450) at (83,180) {\(\GK_5\ (\mathbf{1450})\)};
\genusvertex{442}{29}{228}
\genusvertex{154}{137}{228}
\coveredge{7750}{1500}{5}{.63}{}
\coveredge{7750}{1550}{5}{.63}{}
\coveredge{7750}{2584}{3}{.63}{}
\coveredge{7750}{2583}{3}{.63}{}
\coveredge{7750}{3844}{2}{.63}{}
\coveredge{7750}{1054}{7}{.63}{}
\coveredge{7750}{2542}{3}{.63}{}
\coveredge{1500}{250}{5^{\times 6}}{.5}{}
\coveredge{3844}{1922}{2}{.57}{}
\coveredge{3844}{1891}{2^{\times 3}}{.57}{}
\coveredge{3844}{496}{7}{.57}{}
\coveredge{3844}{1240}{3}{.23}{}
\coveredge{1054}{310}{3}{.23}{}
\coveredge{2542}{1240}{2}{.77}{over}
\coveredge{1054}{496}{2}{.77}{over}
\coveredge{2542}{310}{7}{.57}{}
\coveredge{2542}{806}{3}{.57}{}
\coveredge{496}{124}{3}{.48}{}
\coveredge{1240}{124}{7}{.48}{}
\coveredge{310}{124}{2}{.78}{}
\coveredge{1240}{372}{3}{.78}{over}
\coveredge{806}{372}{2}{.48}{}
\coveredge{1450}{442}{3}{.5}{}
\coveredge{1450}{154}{7}{.5}{}
\end{tikzpicture}
\caption{The classes in \(\mathcal D_{125}\), labelled by genus.
Boldface marks \(\mathcal C_{125}\). A downward path from \(Y\)
to \(X\) exists if and only if there is a separable cover
\(Y\to X\). An edge \(Y\to X\) labelled \(d^{\times m}\)
represents \(m\) classes of separable covers of degree \(d\)
up to isomorphism over \(X\). We write \(d\) when \(m=1\).}
\label{fig:cover-poset}
\end{figure}

\begin{example}\label{ex:cover-poset}
Let \(q=125\). By Table~\ref{tab:upper-genera} and
Corollary~\ref{cor:four-genera}, the ten classes in \(\mathcal C_{125}\)
have distinct genera. By Corollary~\ref{cor:source-families},
Table~\ref{tab:classification} contributes fifteen classes to
\(\mathcal D_{125}\), namely
\[
 \HH_{125}/C_m\ (m\mid126,\ m\le42),\qquad
 \HH_{125}/W\ (|W|=5,25),\qquad Z_{5,d}\ (d=1,3,7).
\]
By trace duality, \(\F_{125}^\times\) acts transitively on the
\(\F_5\)-planes in \(Z\) as well as on the \(\F_5\)-lines.
Thus each value of \(|W|\) gives one class by
Corollary~\ref{cor:central-iso}.

The five classes in \(\mathcal C_{125}\) outside this list
have genera \(2584,2583,1922,1891,1550\). The first two come
from the two conjugacy classes of subgroups of order three
without homologies, attaining the bound of two genera in
Lemma~\ref{lem:genus-center-error} for \(d=3\) and \(c=1\).
The next two come from a cyclic group of order four and a Klein
four group, respectively. The last comes from a subgroup of
order five in \(U\) not contained in \(Z\).

Thus the twenty classes in \(\mathcal D_{125}\) have distinct genera.
By Theorem~\ref{thm:main}\textup{(ii)}, the inclusions of subgroups
up to conjugacy give the Hasse diagram in Figure~\ref{fig:cover-poset}.
The parameters \(m\) and \(d\) are each ordered by divisibility.
The central quotients form a chain, and both types of subgroups of
order four contain an involution.

For an edge from \(Y\) to \(X=B/V\), the separable covers
\(Y\to X\) up to isomorphism over \(X\) correspond to the subgroups
\(J\le V\) with \(B/J\cong Y\). This follows from
Theorem~\ref{thm:main}\textup{(ii)} and the Galois correspondence,
since \(V\) is abelian in every case. If \(V\) is cyclic, there
is just one such subgroup. For \(g(X)=1891\), \(V\) is a Klein
four group with three subgroups of order two. For \(g(X)=250\),
\(V=W\cong C_5^2\) has six subgroups of order five. In each of
these two cases the subgroups are conjugate in \(A_{125}\).
\end{example}

\section{The mass formula and counts of isomorphism classes}\label{sec:counts}

For \(2\le d\le q^{1/3}\), counting maximal curves of genus in
\(I_d\) amounts to counting conjugacy classes of subgroups of
order \(d\) in \(A_q\). Weighting each curve by \(1/\lvert\Aut(X)\rvert\)
counts the subgroups themselves up to a common factor. We compare
normalized mass with the uniform distribution at a single genus,
then fix \(p\) and count isomorphism classes in \(\mathcal C_q\)
and \(\mathcal D_q\).

\subsection{The mass in a genus interval}\label{sec:mass}

\begin{definition}\label{def:mass}
For a finite family \(\mathcal F\) of \(k\)-isomorphism classes of
maximal curves of genus at least two, its \emph{mass} is
\[
 \operatorname{mass}(\mathcal F)
   =\sum_{[X]\in\mathcal F}\frac{1}{\lvert\Aut(X)\rvert}.
\]
For \(\mathcal F\ne\varnothing\), the \emph{normalized mass}
is the probability measure assigning to \([X]\) the weight
\(1/(\lvert\Aut(X)\rvert\operatorname{mass}(\mathcal F))\).
We use \emph{almost every} with respect to the uniform measure
on classes. Thus along a sequence of nonempty families the
proportion of classes with the stated property tends to one.
\end{definition}

\begin{theorem}\label{th:mass}
Let \(2\le d\le q^{1/3}\) be an integer. Then
\begin{equation}\label{eq:intro-mass}
 \sum_{\substack{[X]\ {\rm maximal}\\T_d(q)<g(X)\le T_{d-1}(q)}}
       \frac1{\lvert\Aut(X)\rvert}
   =\frac{d}{|A_q|}\,\#\{H\le A_q:|H|=d\}.
\end{equation}
If subgroups of order \(d\) exist and \(H\) is chosen uniformly
among them, then \([\HH_q/H]\) has the normalized mass distribution.
\end{theorem}
\begin{proof}
By Corollary~\ref{cor:degree-intervals} and \eqref{eq:spectrum-thresholds},
the maximal curves with \(T_d(q)<g(X)\le T_{d-1}(q)\) are precisely
the quotients of \(\HH_q\) by subgroups of order \(d\).
Since \(3d\le q\), Corollary~\ref{cor:hermitian-covers} identifies
their isomorphism classes with the conjugacy classes of these
subgroups in \(A_q\).
For \(X=\HH_q/H\), \eqref{eq:normalizer-quotient}
gives \(\Aut(X)\cong N_{A_q}(H)/H\).
Thus the number of subgroups giving \([X]\) is
\[
        [A_q:N_{A_q}(H)]=\frac{|A_q|}{d\,\lvert\Aut(X)\rvert}.
\]
Summing over \([X]\) gives \eqref{eq:intro-mass}. The proportion of
subgroups of order \(d\) giving \([X]\) is therefore its normalized mass.
\end{proof}

The two curves in \cite[p.~165 and Remark~4.1(ii)]{CHKT} for
\(q\equiv3\pmod4\) illustrate how the two distributions can differ
even at a fixed genus.

\begin{proposition}\label{prop:same-genus}
Let \(q\ge64\) be odd and \(g=(q-1)(q-3)/8\). Up to
\(k\)-isomorphism there is exactly one maximal curve of genus
\(g\) if \(q\equiv1\pmod4\), and there are exactly two if
\(q\equiv3\pmod4\). The Fermat curve
\[
            X_1:\quad x^{(q+1)/2}+y^{(q+1)/2}+1=0
\]
occurs in both cases. The additional curve is
\[
            X_2=\HH_q/C_4:\quad y^q+y=x^{(q+1)/4}.
\]
\end{proposition}
\begin{proof}
Let \(X/k\) be maximal of genus \(g\). Since \(g=L_4+3/8\in I_4\)
and \(4\le q^{1/3}\), Corollary~\ref{cor:degree-intervals}
gives \(X\cong\HH_q/H\) with \(|H|=4\).
By Proposition~\ref{prop:within}, we have \(c=4\) in
\eqref{eq:genus-fine}. Thus all three nonidentity elements of
\(H\) are homologies, since \(p\nmid4\).

If two centers are distinct, Lemma~\ref{lem:homology-centers}
gives the Klein four group of coordinate sign changes in the Fermat
model. This group exists for every odd \(q\), and squaring the
coordinates gives \(X_1\). If all centers coincide,
Lemma~\ref{lem:homology-normalizer} gives \(H=C_4\) up to
conjugacy. This case occurs precisely when \(4\mid q+1\)
and gives \(X_2\).

The normalizer of the Klein four group is the stabilizer of the
self-polar triangle of its centers. Since \(4\le q/3\),
Lemmas~\ref{lem:unitary-triangle} and~\ref{lem:homology-normalizer}
together with \eqref{eq:normalizer-quotient} give
\[
 \lvert\Aut(X_1)\rvert=\frac{3(q+1)^2}{2},\qquad
 \lvert\Aut(X_2)\rvert=\frac{q(q-1)(q+1)^2}{4}\quad(4\mid q+1).
\]
The two orders are distinct.
\end{proof}

For \(q\equiv3\pmod4\), the uniform probability of \([X_2]\) at this
genus is \(1/2\), whereas its normalized mass is \(6/(q(q-1)+6)\),
which tends to zero.

\subsection{Counting isomorphism classes in fixed characteristic}\label{sec:count-setup}

Recall the groups of Section~\ref{sec:orbits},
\[
 Z=Z(U)\le E=\varphi^{-1}(\F_q)
   \le U=A_1(P_\infty)\le A(P_\infty),
\]
where \(\varphi\colon[1,v,c]\mapsto v\) identifies \(U/Z\) with \((k,+)\).
\phantomsection\label{nt:sampling}%
For a finite group \(G\) write
\[
 \mathcal P_n(G)=\{P\le G:|P|=p^n\},\qquad s_n(G)=\#\mathcal P_n(G).
\]

Theorem~\ref{th:mass} gives the normalized mass distribution by
sampling subgroups of a prescribed order uniformly in \(A_q\).
To approximate the uniform distributions on \(\mathcal C_q\)
and \(\mathcal D_q\), we sample subgroups of order \(p^n\)
uniformly in \(E\), where \(n=\lfloor h/3\rfloor\).

\begin{theorem}\label{th:count}
Fix \(p\) and let \(h\to\infty\). Then
\begin{equation}\label{eq:count-main}
 \#\mathcal C_q\sim\frac{s_n(E)}{q(q-1)}
     =p^{\kappa_p h^2+O_p(h)},
\end{equation}
where \(\kappa_p=5/9\) for odd \(p\) and \(\kappa_2=5/18\).
For almost every \([X]\in\mathcal C_q\) there is a presentation
\(X\cong\HH_q/P\) with \(P\in\mathcal P_n(E)\) and \(N_{A_q}(P)=E\).
If \(P\) is chosen uniformly from \(\mathcal P_n(E)\), then
\begin{equation}\label{eq:uniform-classes}
 \max_{\mathcal S\subseteq\mathcal C_q}
 \left|\Pr\bigl([\HH_q/P]\in\mathcal S\bigr)
             -\frac{\#\mathcal S}{\#\mathcal C_q}\right|=O_p(q^{-2/3}).
\end{equation}
\end{theorem}

The maximum in \eqref{eq:uniform-classes} is the total variation
distance. The factor \(q(q-1)\) in \eqref{eq:count-main} counts the
subgroups of \(E\) representing each class with the stated normalizer.

\begin{lemma}\label{lem:count-cores}
Let \(q\ge125\), \(n=\lfloor h/3\rfloor\). The map
\(H\mapsto[\HH_q/H]\) gives a bijection from the conjugacy
classes of subgroups \(H\le A_q\) with \(g(\HH_q/H)>g_*(q)\)
onto \(\mathcal C_q\) with \([\GK_a]\) omitted when \(q=a^3\).
Every subgroup of order at most \(p^n\) occurs. Among the
subgroups giving these classes the following bounds hold.
\begin{enumerate}
\item At most \(|A_q|^4\) have trivial \(p\)-core.
\item Each remaining subgroup is conjugate to one with
\(1\ne P=\mathrm O_p(H)\le U\) and \(|P|\le p^n\).
For each such \(P\) there are at most \(|A(P_\infty)|\) choices of \(H\).
If \(P\) is abelian we may further arrange \(P\le E\).
\end{enumerate}
\end{lemma}
\begin{proof}
Theorem~\ref{th:main} gives the presentations. Taking
\(D=\lfloor q^{1/3}\rfloor\) in part~\textup{(i)} and using
\eqref{eq:large-quotient-degree}, we have
\[
 |H|\le p^n\quad\Longrightarrow\quad g(\HH_q/H)>g_*(q)
       \quad\Longrightarrow\quad |H|<(2q)^{1/3}\le p^{n+1}.
\]
As \((2q)^{1/3}<q/3\), Corollary~\ref{cor:hermitian-covers} gives
injectivity on conjugacy classes.

For \textup{(i)}, the inverse image of \(H\) in \(\mathrm{GL}_3(k)\)
also has trivial \(p\)-core, since the scalar kernel has order
prime to \(p\). It acts faithfully on the direct sum of the
composition factors of its natural module, as the kernel of this
action is a normal \(p\)-subgroup. The generator bound of
Kov\'acs and Robinson \cite[p.~357]{KR} in dimension three gives
at most four generators. Their projective images generate \(H\).

For \textup{(ii)}, we have \(|P|\le p^n\) since \(P\) is a
\(p\)-group and \(|H|<p^{n+1}\). By Lemma~\ref{lem:pcore-conjugacy},
after conjugation we have \(P\le U\), \(H\le A(P_\infty)\) and
\(H/P\) cyclic. Hence \(H=\langle P,\sigma\rangle\) for some
\(\sigma\in A(P_\infty)\). If \(P\) is abelian, we may
conjugate it into \(E\) by Lemma~\ref{lem:abelian-subgroups-U}\textup{(i)}.
\end{proof}

\begin{lemma}\label{lem:line-conjugates}
Suppose \(1\ne P\le E\) and \(N_{A_q}(P)=E\). Then \(H=P\) for
every \(H\le A_q\) with \(\mathrm O_p(H)=P\), and precisely \(q(q-1)\)
conjugates of \(P\) in \(A_q\) are contained in \(E\).
\end{lemma}
\begin{proof}
Since \(H\le N_{A_q}(P)=E\), the group \(H\) is a \(p\)-group,
so \(H=P\).
We have \(P\nleq Z\), since \(U\) normalizes every subgroup of
\(Z\). By Lemma~\ref{lem:pcore-conjugacy}, any element conjugating
\(P\) into \(E\) belongs to \(A(P_\infty)\). It preserves the
\(\F_q\)-line spanned by \(\mathcal V_P\), which is \(\F_q\)
itself. Thus the conjugates in \(E\) form a single orbit under
\(U\rtimes\F_q^\times\), of length
\([U\rtimes\F_q^\times:E]=q(q-1)\).
\end{proof}

It remains to show that nonabelian \(p\)-cores and subgroups
\(P\le E\) with \(N_{A_q}(P)>E\) contribute negligibly and that
the main term comes from subgroups of order \(p^n\) in \(E\).

\subsection{Subgroups of the abelian group \texorpdfstring{\(E\)}{E}}\label{sec:free}

For a prime power \(w\), the Gaussian binomial coefficient
\(\qbinom rs_{\!w}\) counts the \(s\)-dimensional subspaces of
\(\F_w^r\). For \(0\le s\le r\),
\begin{equation}\label{eq:gaussian-count}
 \qbinom rs_{\!w}=\prod_{i=0}^{s-1}\frac{w^r-w^i}{w^s-w^i}
    \asymp w^{s(r-s)} .
\end{equation}
The constants are absolute since
\(\prod_{i\ge1}(1-w^{-i})\ge\prod_{i\ge1}(1-2^{-i})>0\).
We set \(\qbinom rs_{\!w}=0\) for \(s<0\) or \(s>r\).

For \(P\le U\) write \(V=\mathcal V_P\), \(W=\mathcal W_P\)
and \(a,b\) for their \(\F_p\)-dimensions, so \(j=a+b\)
as in \eqref{eq:dims}. Write
\[
 f(j)=\begin{cases}
       2jh-j^2,&p\text{ odd},\\
       jh-j^2/2,&p=2 .
      \end{cases}
\]
\begin{lemma}\label{lem:abelian-sizes}
Let \(a,b\ge0\) with \(j=a+b\le n\). Then
\begin{equation}\label{eq:line-count}
 \#\{P\in\mathcal P_j(E):\dim_{\F_p}(P\cap Z)=b\}
 \asymp_p
 \begin{cases}
  p^{f(j)-b(h-a)},&p\text{ odd},\\
  2^{f(j)-(b-a)^2/2},&p=2,\ b\ge a .
 \end{cases}
\end{equation}
For \(p=2\) there are no such subgroups when \(b<a\).
In both cases,
\begin{equation}\label{eq:abelian-count}
              s_j(E)\asymp_p p^{f(j)}\qquad(0\le j\le n).
\end{equation}
\end{lemma}
\begin{proof}
There are \(\qbinom ha_{\!p}\) choices for \(V\le\F_q\).
By \eqref{eq:subgroup-criterion},
for odd \(p\) we may take any \(b\)-dimensional subspace \(W\le Z\).
For \(p=2\) we require \(W\supseteq V^{[2]}\), where
\(V^{[2]}=\{v^2:v\in V\}\) has dimension \(a\).
Thus for each \(V\) the number of choices for \(W\) is
\[
 \begin{cases}
  \displaystyle\qbinom hb_{\!p},&p\text{ odd},\\[10pt]
  \displaystyle\qbinom{h-a}{b-a}_{\!2},&p=2 .
 \end{cases}
\]
Each pair \((V,W)\) gives \(p^{a(h-b)}\) subgroups by \eqref{eq:graphcount}.
Multiplying these counts and applying \eqref{eq:gaussian-count} gives
\eqref{eq:line-count}.
The sum over \(b\) is comparable to its first nonzero term,
at \(b=0\) for odd \(p\) and \(b=\lceil j/2\rceil\) for \(p=2\).
\end{proof}

\subsection{Normalizers and the main term}\label{sec:plane-count}

For \(P\le U\) put \(R_P=\varphi(N_U(P))\). If \(P\) is nonabelian,
then \(V\) spans \(k\) over \(\F_q\) by \eqref{eq:comm} and
\(V\subseteq R_P\).
If \(P\le E\) and \(N_U(P)>E\), then \(R_P\) strictly contains
\(\F_q\). In either case choose \(r,s\in R_P\) linearly independent
over \(\F_q\). By \eqref{eq:lift-orbits} the \(\F_q\)-linear isomorphism
\[
 k\longrightarrow Z\oplus Z,\qquad v\longmapsto([v,r],[v,s])
\]
takes \(V\) into \(W\oplus W\). For \(p=2\) we also have
\(\Nm(V)\subseteq W\) by \eqref{eq:subgroup-criterion}. In these
coordinates the norm is an anisotropic quadratic form on \(\F_q^2\).

\begin{lemma}\label{lem:quadratic-pairs}
Let \(q=2^h\), let \(Q\) be an anisotropic quadratic form on
\(\F_q^2\), and suppose \(a+b\le h/3\). The number of pairs
of \(\F_2\)-subspaces satisfying
\[
 W\le\F_q,\qquad V\le W\oplus W,\qquad
 \dim_{\F_2}W=b,\quad \dim_{\F_2}V=a,\quad Q(V)\subseteq W
\]
is at most \(2^{bh-a^2-b^2+O(h)}\).
\end{lemma}
\begin{proof}
Choose an ordered basis of \(W\), giving a linear injection
\(\phi\colon\F_2^b\to\F_q\) with image \(W\). Put
\[
 V_0=(\phi\oplus\phi)^{-1}V,\qquad
 T=\operatorname{pr}_1 V_0+\operatorname{pr}_2 V_0,\qquad
 t=\dim_{\F_2}T .
\]
Since \(V_0\le T\oplus T\), we have \(2t\ge a\). For fixed \(t\)
the number of choices of \(T,V_0\) is at most
\[
 \qbinom bt_{\!2}\qbinom{2t}a_{\!2}
        \ll 2^{t(b-t)+a(2t-a)}
\]
by \eqref{eq:gaussian-count}.

For fixed \(V_0\) we use \(m=\lceil t/2\rceil\) quadratic equations
to bound the number of choices of \(\phi\). Each equation will
replace a factor \(q\) by \(2\) in the bound, at the cost of
choosing one vector in \(\F_2^b\).
Choose \(m\) vectors
\((c_i,d_i)\in V_0\) successively so that
\(T_i=\langle c_1,d_1,\ldots,c_i,d_i\rangle_{\F_2}\)
strictly increases at each step, starting with \(T_0=0\).
This is possible since each step adds at most two dimensions
and the coordinates of \(V_0\) span \(T\). For some
\(e_1,\ldots,e_m\in\F_2^b\) we have
\[
         Q(\phi c_i,\phi d_i)=\phi e_i\qquad(1\le i\le m).
\]
Fix the \(e_i\) and let \(z_1,\ldots,z_b\) be the images under
\(\phi\) of a basis of \(\F_2^b\) adapted to the \(T_i\).
Put \(t_i=\dim T_i\). The left side of the \(i\)-th equation
involves only \(z_1,\ldots,z_{t_i}\). The coefficient of
\(z_{t_i}^2\) is \(Q(\alpha,\beta)\ne0\), since the last
coordinates \(\alpha,\beta\) of \(c_i,d_i\) in \(T_i\) are
not both zero.

Give \(z_j\) weight \(b+j\). In the \(i\)-th equation the unique
term of highest weight is a multiple of \(z_{t_i}^2\), since the
right side is linear. Substitution for each such square and the
relations \(z_j^q=z_j\) for the other variables strictly decrease
the weight. Thus the polynomial functions on the solution set in
\(\F_q^b\) are spanned by monomials with exponents less than \(2\)
on the \(m\) distinct variables \(z_{t_i}\) and less than \(q\)
on the others. Every function on this set is polynomial by
interpolation, so there are at most \(2^m q^{b-m}\) solutions.

There are \(2^{bm}\) choices of the \(e_i\). Multiplying the
bounds and dividing by \(\lvert\mathrm{GL}_b(\F_2)\rvert\asymp 2^{b^2}\)
for the ordered bases of \(W\), we obtain an upper bound for
fixed \(t\) in which the exponent of \(2\) is
\[
 bh-a^2-b^2+\underbrace{t(b-t)+2at-m(h-b)}_{\le0}+O(h).
\]
Indeed, \(m\ge t/2\) and \(h\ge3(a+b)\) bound the indicated
term by \(t(a/2-t)\le0\). Summing over \(t\) proves the assertion.
\end{proof}

\begin{lemma}\label{lem:exceptional-normalizers}
For some \(c>0\), the number of subgroups \(P\le U\) of order
at most \(p^n\) that are nonabelian or satisfy
\(P\le E\) and \(N_{A_q}(P)>E\) is \(O_p(p^{f(n)-ch^2})\).
\end{lemma}
\begin{proof}
Fix \(a,b\) with \(j=a+b\le n\). First suppose that \(P\) is
nonabelian or that \(P\le E\) and \(N_U(P)>E\). There are at most
\(q^4\) choices for \(r,s\) above and \(p^{a(h-b)}\) subgroups for
each admissible pair \((V,W)\) by \eqref{eq:graphcount}.
For odd \(p\), \eqref{eq:gaussian-count} gives the bound
\[
 q^4\qbinom hb_{\!p}\qbinom{2b}a_{\!p}p^{a(h-b)}
   \ll_p q^4p^{jh-a^2+ab-b^2}
   \le q^4p^{f(j)-j^2/4},
\]
since \(jh-3ab\ge j^2/4\). For \(p=2\),
Lemma~\ref{lem:quadratic-pairs} gives the bound
\[
 q^4 2^{bh-a^2-b^2+a(h-b)+O(h)}
      =2^{f(j)-(a^2+b^2)/2+O(h)}
      \le 2^{f(j)-j^2/4+O(h)} .
\]

It remains to count \(P\le E\) with \(N_U(P)=E<N_{A_q}(P)\).
Then \(P\nleq Z\), so \(a>0\), and
\(N_{A_q}(P)\le A(P_\infty)\) by Lemma~\ref{lem:pcore-conjugacy}.
Fix \(\sigma\in A(P_\infty)\setminus U\) and count the subgroups
it normalizes. By \eqref{eq:scalar-conjugation},
\(\lambda=\rho(\sigma)\ne1\) satisfies \(\lambda V=V\) and
\(\lambda^{q+1}W=W\). Since \(0\ne V\subseteq\F_q\), we have
\(\lambda\in\F_q^\times\), so \(\lambda^{q+1}=\lambda^2\).
Thus conjugation \(u\mapsto\sigma^{-1}u\sigma\) acts by
\(\lambda\) on \(V\) and by \(\lambda^2\) on \(Z/W\).

For each such pair \((V,W)\), fix a \(\sigma\)-invariant complement
in \eqref{eq:subgroup-splitting} if one exists. The invariant
complements are then the graphs of the \(\F_p\)-linear maps
\(L\colon V\to Z/W\) satisfying
\[
                    L(\lambda v)=\lambda^2L(v).
\]
If \(\lambda\in\F_p\), only \(L=0\) is possible. Otherwise \(L\)
is determined by its values on a basis of \(V\) over
\(\F_p(\lambda)\), of size at most \(a/2\).
By \eqref{eq:graphcount} at most a fraction \(p^{-a(h-b)/2}\)
of the complements are invariant. Thus \eqref{eq:line-count}
gives \(O_p(p^{f(j)-j^2/4})\) subgroups for each \(\sigma\), since
\(h\ge3j\) implies
\[
 \min\{b(h-a),(b-a)^2/2\}+a(h-b)/2
             \ge (a^2+b^2)/2\ge j^2/4 .
\]

Finally \(f(n)-f(j)\ge n^2-j^2\). Summing over \(a,b\) and the
\(p^{O(h)}\) choices of \(\sigma\) gives at most
\(p^{f(n)-n^2/4+O_p(h)}\) subgroups, as required.
\end{proof}

\begin{proof}[Proof of Theorem~\ref{th:count}]
By Lemma~\ref{lem:count-cores} we count conjugacy classes of
subgroups \(H\) according to \(P=\mathrm O_p(H)\). If \(1\ne P\le E\)
and \(N_{A_q}(P)=E\), Lemma~\ref{lem:line-conjugates} gives
\(H=P\) and exactly \(q(q-1)\) representatives per class in \(E\).
Lemma~\ref{lem:exceptional-normalizers} bounds the number of
remaining nontrivial \(p\)-cores up to conjugacy, including the
subgroups to be excluded from \(s_j(E)\).
There are at most \(|A(P_\infty)|\) choices of \(H\) for each
such \(P\), and at most \(|A_q|^4\) subgroups \(H\) with
\(\mathrm O_p(H)=1\). These factors are \(p^{O(h)}\).
Including the possible class of \(\GK_a\) and decreasing \(c>0\)
if necessary, we obtain
\[
 \#\mathcal C_q=\frac{1}{q(q-1)}\sum_{j=1}^n s_j(E)
                    +O_p\bigl(p^{f(n)-ch^2}\bigr).
\]

Since \(f(n)-f(j)\ge(n-j)(h-n)\), \eqref{eq:abelian-count} gives
\(\sum_{j<n}s_j(E)\ll_p p^{-(h-n)}s_n(E)\).
As \(n=\lfloor h/3\rfloor\) gives \(f(n)=\kappa_p h^2+O(h)\)
and \(q(q-1)=p^{2h+O(1)}\), this proves \eqref{eq:count-main}.
By these estimates and Lemma~\ref{lem:exceptional-normalizers},
both distributions in \eqref{eq:uniform-classes} give probability
\(1-O_p(p^{-(h-n)})\) to the set of classes represented by
\(P\in\mathcal P_n(E)\) with \(N_{A_q}(P)=E\).
Conditional on this set both are uniform. Since \(h-n\ge2h/3\),
this proves \eqref{eq:uniform-classes}.
\end{proof}

We now include the curves of smaller genus in Theorem~\ref{thm:main}.
The main contribution to the number of additional classes comes
from central quotients of \(\HH_q\).

\begin{corollary}\label{cor:count-range}
Fix \(p\) and let \(h\to\infty\). Then
\begin{equation}\label{eq:count-range}
 \#(\mathcal D_q\setminus\mathcal C_q)=p^{h^2/4+O_p(h)},\qquad
 \#\mathcal D_q\sim\#\mathcal C_q\sim\frac{s_n(E)}{q(q-1)} .
\end{equation}
The assertion about the presentation of almost every class in
Theorem~\ref{th:count} and the approximation \eqref{eq:uniform-classes}
hold with \(\mathcal D_q\) in place of \(\mathcal C_q\).
\end{corollary}
\begin{proof}
By Corollary~\ref{cor:source-families}, every class in
\(\mathcal D_q\setminus\mathcal C_q\) occurs in
Table~\ref{tab:classification}. Every central quotient
has the form \(\HH_q/W\) for some \(\F_p\)-subspace \(W\) of
\(Z\cong\F_p^h\). The homology quotients contribute at most
\(\tau(q+1)\) classes, as do the curves \(Z_{a,d}\) when \(q=a^3\).
Thus \eqref{eq:gaussian-count} gives
\[
 \#(\mathcal D_q\setminus\mathcal C_q)
 \le\sum_{j=0}^h\qbinom hj_{\!p}+2\tau(q+1)
 \ll_p p^{h^2/4},
\]
since \(j(h-j)=h^2/4-(j-h/2)^2\).

For a lower bound, let \(m=\lfloor h/2\rfloor\). For each
\(m\)-dimensional subspace \(W\le Z\), the curve \(X=\HH_q/W\)
satisfies
\[
 2g(X)=q(p^{h-m}-1)\asymp_p q^{3/2}.
\]
Hence \(q<2g(X)<2g_*(q)\) for all sufficiently large \(h\).
By Table~\ref{tab:classification}, \(\lvert\Aut(X)\rvert>\sqrt q\,N(X)\),
so \([X]\in\mathcal D_q\setminus\mathcal C_q\).
By Corollary~\ref{cor:central-iso}, each isomorphism class
arises from at most \(q-1\) such subspaces. Hence there are at
least \(\qbinom hm_{\!p}/(q-1)\) classes.
This proves the first estimate in \eqref{eq:count-range}.

Dividing the first estimate in \eqref{eq:count-range} by
\eqref{eq:count-main}, we obtain
\[
 \frac{\#(\mathcal D_q\setminus\mathcal C_q)}{\#\mathcal C_q}
   =p^{-(\kappa_p-1/4)h^2+O_p(h)}=O_p(q^{-2/3}),
\]
since \(\kappa_p\ge5/18>1/4\). Hence \(\#\mathcal D_q\sim\#\mathcal C_q\),
and the total variation distance between the two uniform measures is
\(1-\#\mathcal C_q/\#\mathcal D_q=O_p(q^{-2/3})\).
Thus the stated presentations still account for almost every class,
and the triangle inequality gives \eqref{eq:uniform-classes} for
\(\mathcal D_q\).
\end{proof}

\begin{corollary}\label{cor:typical-coverings}
Fix \(p\) and let \(h\to\infty\). For almost every \([X]\) in
either \(\mathcal C_q\) or \(\mathcal D_q\), every separable cover
\(f\colon Y\to X\) with \(Y/k\) maximal is Galois, and each
automorphism of \(X\) lifts along \(f\).
\end{corollary}
\begin{proof}
By Corollary~\ref{cor:count-range} it suffices to consider
\(\mathcal C_q\). By Theorem~\ref{th:count}, almost every class
in \(\mathcal C_q\) has a representative \(X=\HH_q/P\) with
\(P\le E\) and \(N_{A_q}(P)=E\). Let \(f\colon Y\to X\) be a separable
cover with \(Y/k\) maximal. The Hurwitz genus formula gives
\(g(Y)\ge g(X)\ge g_*(q)\), so \([Y]\in\mathcal C_q\) as well.
By Theorem~\ref{thm:main}\textup{(ii)}, \(f\) is isomorphic over
\(X\) to the projection \(\HH_q/J\to\HH_q/P\) for some \(J\le P\).
Since \(E\) is abelian, it normalizes \(J\). In particular,
\(J\) is normal in \(P\), so \(f\) is Galois.
By Corollary~\ref{cor:maps-conjugacy}, each \(\alpha\in\Aut(X)\)
is induced by some \(\beta\in E\). The automorphism
\(\widetilde\alpha\) of \(Y\cong\HH_q/J\) induced by \(\beta\)
satisfies \(f\circ\widetilde\alpha=\alpha\circ f\).
\end{proof}

\subsection{Curves of given genus and automorphism group}\label{sec:distributions}

For \([X]\in\mathcal C_q\) with \(\orb(X)\le2\), the abstract
automorphism group determines the Frobenius orbit by
Corollary~\ref{cor:recognize}. Beelen, Montanucci, Niemann and
Quoos \cite[Theorems~4.9, 5.2 and~5.3]{BMNQ} gave examples in
odd characteristic of nonisomorphic maximal curves of genus
\((q-1)/2\) with isomorphic automorphism groups. We now count
the Frobenius orbits on which the pair \((g(X),\Aut(X))\) occurs
for a typical curve \(X\) in the range of Theorem~\ref{thm:main}.

\begin{corollary}\label{cor:typical-orbits}
Fix \(p\), let \(h\to\infty\) and write \(n=\lfloor h/3\rfloor\).
For almost every \([X]\in\mathcal D_q\), the set of classes \([Y]\)
of maximal curves over \(k\) with \(g(Y)=g(X)\) and
\(\Aut(Y)\cong\Aut(X)\) is a union of
\(p^{\kappa_p h^2+O_p(h)}\) distinct Frobenius orbits, with
\(\kappa_p\) as in Theorem~\ref{th:count}.

If \(p\) is odd, almost every \([X]\in\mathcal D_q\) satisfies
\[
              g(X)=\frac{q(q-1)}{2p^n},\qquad
              \Aut(X)\cong C_p^{2h-n}.
\]
In characteristic two, at most \(\lfloor n/2\rfloor+1\) pairs
\((g(X),\Aut(X))\), with groups taken up to isomorphism, account for
almost all classes. All these assertions also hold for \(\mathcal C_q\).
\end{corollary}
\begin{proof}
By Corollary~\ref{cor:count-range} it suffices to prove the
assertions for \(\mathcal C_q\). If \([X]\in\mathcal C_q\), then
every maximal curve \(Y/k\) of the same genus also belongs to this
family. By Theorem~\ref{th:count} we may restrict to \(X=\HH_q/P\)
with \(P\in\mathcal P_n(E)\) and \(N_{A_q}(P)=E\).
Write \(|P\cap Z|=p^b\).
By \eqref{eq:normalizer-quotient},
\begin{equation}\label{eq:typical-two}
 \Aut(X)\cong E/P\cong
 \begin{cases}
     C_p^{2h-n},&p\text{ odd},\\
     C_4^{h-b}\times C_2^{2b-n},&p=2 .
 \end{cases}
\end{equation}
For \(p=2\), the number of cyclic factors of order four follows
from \((E/P)^2\cong Z/(P\cap Z)\) by Lemma~\ref{lem:abelian-subgroups-U}\textup{(ii)}.

By \eqref{eq:p-genus}, \(2g(X)=q(q-p^b)/p^n\). Thus \(b\)
determines both invariants. For \(p=2\), Lemma~\ref{lem:abelian-sizes}
gives \(\lceil n/2\rceil\le b\le n\).

Suppose \(p\) is odd. By Lemma~\ref{lem:abelian-subgroups-U}\textup{(ii)},
\(\mathcal P_n(E)\) consists of all \(n\)-dimensional subspaces
of \(E\cong\F_p^{2h}\). Choose \(P\) uniformly from this set.
By symmetry, each nonzero vector of \(E\) has probability
\((p^n-1)/(q^2-1)\) of lying in \(P\). Summing over the \(q-1\)
nonzero vectors of \(Z\) gives
\[
 \Pr(P\cap Z\ne1)\le(q-1)\frac{p^n-1}{q^2-1}
            =\frac{p^n-1}{q+1}=o(1).
\]
By \eqref{eq:uniform-classes}, the genus \(g_{n,0}\) therefore
occurs on a proportion \(1-o(1)\) of the classes in \(\mathcal C_q\).
Together with \eqref{eq:typical-two} this proves the assertion
for odd \(p\).

In either case at most \(\lfloor n/2\rfloor+1\) pairs of invariants
account for almost all classes. Each Frobenius orbit has length
at most \(2h=[k:\F_p]\).
Among these pairs, those occurring on fewer than \(\#\mathcal C_q/q\)
orbits therefore account for at most
\[
       2h(\lfloor n/2\rfloor+1)\#\mathcal C_q/q=o(\#\mathcal C_q)
\]
classes. The bounds \(\#\mathcal C_q/q\) and \(\#\mathcal C_q\)
for the remaining orbit counts give the same exponent by
\eqref{eq:count-main}.
\end{proof}

\begin{example}\label{ex:three-genera}
Let \(q=p^{3n}\ge125\) with \(p\) odd. For the three equally
spaced genera in Example~\ref{ex:spectrum}, we compare the least
surface degree \(s\) of Subsection~\ref{sec:two-thresholds} and
the number of \(k\)-isomorphism classes of maximal curves.
In the last row \(p\) is fixed and \(n\to\infty\).
\par\smallskip
\begin{center}
\renewcommand{\arraystretch}{1.27}
\begin{tabular*}{\linewidth}{@{\extracolsep{\fill}}lccc@{}}
\toprule
Genus \(g\) & \(g(\GK_{p^n})\) & \(g_{n,n}\) & \(g_{n,0}\)\\
\midrule
\(g-g_*(q)\) & \(0\) & \((q-p^{2n})/2\) & \(q-p^{2n}\)\\
\(g\) for \(q=125\) & \(1450\) & \(1500\) & \(1550\)\\
\(\lfloor q^2/(2g)\rfloor\) & \(p^n\) & \(p^n\) & \(p^n\)\\
\(s\) & \(p^n+1\) & \(p^n\) & \(p^n\)\\
Number of classes & \(1\) & \(p^{2n^2+O_p(n)}\) & \(p^{5n^2+O_p(n)}\)\\
\bottomrule
\end{tabular*}
\end{center}
\smallskip
\noindent
Theorem~\ref{th:main}\textup{(ii)} gives uniqueness at \(g_*(q)\).
By Corollary~\ref{cor:degree-intervals} and \eqref{eq:p-genus},
the curves of genus \(g_{n,n}\) are precisely the central quotients
\(\HH_q/W\) with \(|W|=p^n\). By Corollary~\ref{cor:central-iso}
their classes correspond to the \(\F_q^\times\)-orbits on the
\(\qbinom{3n}{n}_{\!p}\) \(n\)-dimensional \(\F_p\)-subspaces of \(Z\).
Each orbit has size at most \(q-1\), so \eqref{eq:gaussian-count}
gives the middle estimate. Finally, by Theorem~\ref{th:count} and
Corollary~\ref{cor:typical-orbits}, a proportion \(1-o(1)\) of
the \(p^{5n^2+O_p(n)}\) classes in \(\mathcal C_q\) have genus \(g_{n,0}\).
\end{example}

\begin{example}
Let \(q=3^9\).\label{ex:many-classes} By Example~\ref{ex:spectrum}, exactly five of the
\(18\,955\) integers from \(7\,155\,135\) to \(7\,174\,089\) occur
as genera of maximal curves over \(k\). Their successive differences
are in the ratio \(13:9:3:1\).
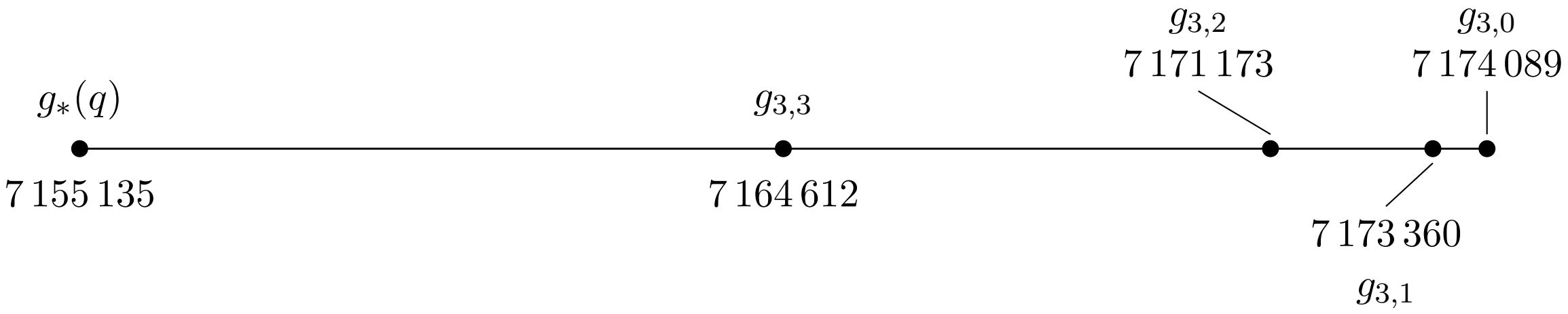
\begin{center}
\begin{tikzpicture}[x=1pt,y=1pt,font=\small]
\draw[line width=.55pt] (0,0) -- (390,0);
\foreach \x in {0,195,330,375,390}
  {\fill (\x,0) circle (2.35pt);}
\node[above] at (0,4) {\(g_*(q)\)};
\node[below] at (0,-5) {\(7\,155\,135\)};
\node[above] at (195,4) {\(g_{3,3}\)};
\node[below] at (195,-5) {\(7\,164\,612\)};
\draw[thin] (330,4)--(310,16) (375,-4)--(362,-16) (390,4)--(390,16);
\node[above,align=center] at (310,16) {\(g_{3,2}\)\\\(7\,171\,173\)};
\node[below,align=center] at (362,-16) {\(7\,173\,360\)\\\(g_{3,1}\)};
\node[above,align=center] at (390,16) {\(g_{3,0}\)\\\(7\,174\,089\)};
\end{tikzpicture}
\end{center}
More than \(10^{13}\) pairwise nonisomorphic maximal curves satisfy
\[
        g(X)=7\,174\,089,\qquad \Aut(X)\cong C_3^{15}.
\]
To count such curves, let \(V\le\F_q\) be a three-dimensional
\(\F_3\)-subspace which is not an \(\F_{27}\)-line. By \eqref{eq:graphcount},
there are \(q^3\) complements \(P\) to \(Z\) in
\(U_V=\varphi^{-1}(V)\le E\). Each gives a quotient of genus
\(g_{3,0}\) by \eqref{eq:p-genus}, and \(N_U(P)=E\) by \eqref{eq:comm}.

By Lemma~\ref{lem:pcore-conjugacy} and \eqref{eq:scalar-conjugation},
any \(\sigma\in N_{A_q}(P)\setminus E\) lies in \(A(P_\infty)\)
and satisfies \(\lambda V=V\) for \(\lambda=\rho(\sigma)\ne1\).
Since \([\F_3(\lambda):\F_3]\) divides \(3\), our choice of \(V\)
forces \(\lambda=-1\). The set \(\rho^{-1}(-1)\) consists of
\([U:E]=q\) cosets of \(E\). Elements in the same coset induce the
same action on \(U_V\), since \(E\) is abelian. This action is
trivial on \(Z\) and induces multiplication by \(-1\) on \(V\).
Thus the only possible invariant complement is the
\((-1)\)-eigenspace in the elementary abelian group \(U_V\).

For each \(V\), at least \(q^3-q\) complements therefore satisfy
\(N_{A_q}(P)=E\). For these, \eqref{eq:normalizer-quotient} gives
\(\Aut(\HH_q/P)\cong E/P\cong C_3^{15}\).
By Corollary~\ref{cor:hermitian-covers} and
Lemma~\ref{lem:line-conjugates}, each such class is represented by
\(q(q-1)\) subgroups of \(E\). Excluding the \((q-1)/26\)
\(\F_{27}\)-lines from the choices of \(V\), we obtain at least
\[
 \left(\qbinom{9}{3}_{\!3}-\frac{q-1}{26}\right)
 \frac{q^3-q}{q(q-1)}=13\,354\,965\,352\,092
\]
distinct \(k\)-isomorphism classes.
\end{example}

\addtocontents{toc}{\protect\addvspace{8pt}}
\bookmarksetup{startatroot}

\section*{Use of artificial intelligence}
The authors used OpenAI's ChatGPT (GPT~5.6~Sol, GPT~6~Astra,
GPT~6.2~Astra, and GPT~6.3~Astra) to assist with literature
searches, the construction of examples, the development and
verification of proofs, and the preparation of the manuscript.
They also used Anthropic's Claude Fable~5.2 to polish the English.
The authors take responsibility for the mathematical content
and the final text.

\bookmarksetup{startatroot}


\newcommand{\notationentry}[4]{%
  \makebox[82pt][l]{\hyperref[#4]{\normalcolor\(#1\)}} &
  #2 & \mbox{\ref{#3}} & \mbox{\pageref{#4}}\\}
\newcommand{\notationgroup}[2]{%
  \addlinespace[5pt]%
  \multicolumn{4}{@{}l@{}}{\pdfbookmark[2]{#2}{index.#1}\scshape #2}\\[1pt]}
\newenvironment{notationtable}[1][1.00]{%
  \small
  \renewcommand{\arraystretch}{#1}%
  \setlength{\tabcolsep}{0pt}%
  \noindent\begin{tabular*}{\linewidth}{@{}l@{\hspace{10pt}}l@{\extracolsep{\fill}\hspace{6pt}}r@{\extracolsep{0pt}\hspace{12pt}}r@{}}
  \toprule
  Symbol & Meaning & \S & Page\\
  \midrule
}{%
  \bottomrule
  \end{tabular*}\par}
\AtEndDocument{%
\clearpage
\bookmarksetup{startatroot}
\section*{Index of notation}\label{sec:notation-index}
\begin{notationtable}
\notationgroup{base}{Fields, curves and covers}
\notationentry{q,k,K}{\(q=p^h\), the base field \(k=\F_{q^2}\) and its algebraic closure \(K\)}{sec:introduction}{sec:introduction}
\notationentry{g(X),N(X)}{Genus and number of \(k\)-rational points of \(X\)}{sec:introduction}{sec:introduction}
\notationentry{[X],X_F}{Isomorphism class of \(X\) and base change to \(F/k\)}{sec:foundations}{nt:classes-base-change}
\notationentry{\Aut_X(Y)}{Automorphisms of \(Y\) over \(X\) for a cover \(Y\to X\)}{sec:foundations}{nt:aut-over}
\notationentry{U,V,\pi_U}{Subgroups defining \(B/U,B/V\) and the map \(B\to B/U\)}{sec:intro-maps}{sec:intro-maps}
\notationentry{\mathcal S_X}{Values \(t\in k\) for which \(P_t\) splits completely in \(k(X)/k(x)\)}{sec:splitting-set}{sec:splitting-set}
\notationentry{B_D,A_W}{Subspace polynomials of \(D\) and \(B_W(Z)\), respectively}{sec:split-central}{nt:subspace-polynomial}
\notationentry{\gamma(X),S_X}{Geometric gonality and a Sylow \(p\)-subgroup of \(\Aut(X)\)}{sec:gonality}{sec:gonality}
\notationgroup{families}{Source curves and their quotients}
\notationentry{\HH_q,A_q}{Hermitian curve and \(A_q=\Aut(\HH_q)\) for \(q>2\)}{sec:introduction}{nt:unitary}
\notationentry{\HH_q/W}{Central quotient by \(y\mapsto y+w\) in \(k(\HH_q)\), \(w\in W\le Z\)}{sec:group-list}{nt:central-quotient}
\notationentry{\HH_q/C_m}{Homology quotient by \(x\mapsto\zeta x\), \(\zeta^m=1\)}{sec:group-list}{nt:scalings}
\notationentry{r}{Degree of the projection by \(x\) or \(y\), \(q/|W|\) or \((q+1)/m\)}{sec:group-list}{nt:projection-degrees}
\notationentry{E_q}{Hyperelliptic quotient with \(r=2\), \(v(1-v)=t^{q+1}\)}{sec:orbit}{nt:hyperelliptic}
\notationentry{\GK_a}{Equations of the Giulietti--Korchm\'aros curve for \(q=a^3\)}{sec:group-list}{eq:gk-genus}
\notationentry{Z_{a,d},C_d}{Quotient \(\GK_a/C_d\) by the group of order \(d\) scaling \(z\)}{sec:group-list}{nt:gk-tower}
\notationentry{L,\rho_d}{\(L=a^2-a+1\) and projection \(Z_{a,d}\to\HH_a\) of degree \(L/d\)}{sec:cyclic-descent}{sec:cyclic-descent}
\notationgroup{bounds}{Genus and automorphism bounds}
\notationentry{T_D(q)}{Threshold in Theorem~\ref{th:main}\textup{(i)}, given by \eqref{eq:cut} for real \(D\ge1\)}{sec:high}{eq:cut}
\notationentry{g_*(q)}{Threshold \(T_{q^{1/3}}(q)\), equal to \(g(\GK_a)\) for \(q=a^3\)}{sec:high}{eq:threshold}
\notationentry{D_0(q)}{Largest \(j\) with \(j^2(j+\sqrt j+2)\le2q\) for \(q\ge1000\)}{sec:two-thresholds}{eq:extended-cutoff}
\notationentry{\orb(X)}{Number of \(\Aut(X)\)-orbits on \(X(k)\) for maximal \(X\), \(g\ge2\)}{sec:group-list}{nt:orbits}
\notationentry{X_{a,b}}{Curves in Theorem~\ref{thm:mixed} for \(q=a^n\), \(n\ge3\) odd}{sec:coordinates}{eq:mixed-model}
\notationgroup{geometry}{Frobenius and the geometry of the embedding}
\notationentry{\Phi,A^{[r]},f^{(r)},X^\sigma}{Frobenius, entrywise powers and twists of \(f\) and \(X\)}{sec:fundamental}{nt:frobenius}
\notationentry{\mathcal D}{Frobenius linear series \(|(q+1)P_0|\) for \(P_0\in X(k)\)}{sec:fundamental}{eq:fundamental}
\notationentry{h_\Gamma}{Projective height over \(K(\Gamma)\)}{sec:form-heights}{def:height}
\notationentry{H,N}{Plane Hermitian curve \(H=\HH_q\) and its degree \(N=q+1\)}{sec:lift}{nt:plane-degree}
\notationentry{C,N,s}{Curve of degree \(N=q+1\) and least surface degree \(s\)}{sec:dimension}{sec:dimension}
\notationentry{S,Y}{Surface of degree \(s\) containing \(C\) and its twist \(Y=S^{(q)}\)}{sec:incidence-sections}{sec:incidence-sections}
\notationentry{I,Y_x,S_y}{Incidence divisor in \(S\times Y\) and its two families of fibers}{sec:incidence-sections}{nt:incidence}
\notationentry{V,U_x,\sigma_x}{\(V=K^{m+1}\), \(\PP(U_x)=\TT_x S\) and the tangent map}{sec:chow}{nt:direction-map}
\notationentry{A_x,B_x,\ell}{Pl\"ucker vectors of \(\TT_xS\) and \(\TT_xC\), with \(\ell=h_C(B_x)\)}{sec:chow}{nt:tangent-vectors}
\notationentry{X\to S,H}{Resolution and pullback of the hyperplane class}{sec:chow}{nt:resolution}
\notationentry{\pi}{Sectional genus \(p_a(H)\) of \((X,H)\)}{sec:sectional-genus}{nt:sectional}
\notationentry{J,f}{Normalization of the strict transform of \(S_y\) and \(f\colon J\to X\)}{sec:tangent-lift}{sec:tangent-lift}
\notationentry{\beta,\widehat f}{Tangent lift \(\beta\colon W\to\PP(T_X)\) with \(\beta|_J=\widehat f\)}{sec:tangent-lift}{eq:tangent-family}
\notationentry{D_J,r,R}{Zero divisor of \(df\), its degree and Jacobian divisor of \(\beta\)}{sec:tangent-lift}{nt:jacobian}
\notationentry{e,d}{Intersection numbers \(-K_X\cdot H\) and \((K_X+3H)\cdot H=3s-e\)}{sec:tangent-lift}{eq:sectional-data}
\end{notationtable}
\clearpage
{\centering\large\bfseries Index of notation \normalfont\large(continued)\par}
\vspace{11pt}
\begin{notationtable}[0.95]
\notationgroup{expansions}{Local expansions and pole divisors}
\notationentry{\tau,\tau^*,c_j,c_j^*}{Slopes and coefficients in the two local expansions}{sec:finite-jets}{eq:graphseries}
\notationentry{\eta_x,T}{Inverse of \(\sigma_x\) and rational parameter on \(J\)}{sec:section-coordinate}{sec:section-coordinate}
\notationentry{B_j,b,b_C}{Pole divisor and degrees before and after cancellation on \(C\)}{sec:test}{nt:pole-degrees}
\notationentry{Q_0,Q_\Gamma}{Factor canceled on \(C\) and binary form defining the poles}{sec:denom-heights}{nt:pole-forms}
\notationentry{U_\Gamma,W_\Gamma}{Heights of \(\mathcal Q\) and \((\mathcal D_j,\mathcal P_j)\) on \(\Gamma=J,C\)}{sec:denom-heights}{nt:coefficient-heights}
\notationgroup{actions}{Group actions and ramification}
\notationentry{S,s,P,\Omega}{Sylow \(p\)-subgroup, \(s=|S|\), fixed point and wild orbit}{sec:wild-stabilizer}{eq:stabilizer}
\notationentry{C,\mu,\chi}{\(G_P=S\rtimes C\), \(\mu=|C|\) and tangent character of \(G_P\)}{sec:wild-stabilizer}{nt:tangent-character}
\notationentry{e(P\mid Q),d(P\mid Q)}{Ramification index and different exponent of \(P\) over \(Q\)}{sec:wild-stabilizer}{nt:places}
\notationentry{S_i,D}{Lower ramification groups of \(S\) and first positive jump}{sec:wild-stabilizer}{nt:jumps}
\notationentry{i_P(\sigma)}{Local ramification number \(v_P(\sigma^*t-t)\)}{sec:wild-stabilizer}{nt:jumps}
\notationentry{\Delta,I}{Wild part of the different exponent and \(I=\Delta/\mu\)}{sec:jumps}{pre:index}
\notationentry{e_0}{Ramification index on the short orbit off \(X(k)\), or \(1\) if none}{sec:jumps}{eq:short-orbits}
\notationentry{T,e,J}{\(T=q-1+2g\), \(e=|G_Q|\) for \(Q\in X(k)\setminus\Omega\), \(J=eI\)}{sec:orbit-reduction}{nt:orbit-count}
\notationentry{\bar G,\pi_\Omega}{Group induced by \(G\) on \(\Omega\) and projection \(G\to\bar G\)}{sec:linear-action}{sec:linear-action}
\notationentry{H,V,c,v}{For a big action, \(H=S_2\), \(V\simeq S/H\), \(c=|H|\), \(v=|V|\)}{sec:big}{eq:second-tower}
\notationgroup{unitary}{Subgroups of the unitary group}
\notationentry{A(P_\infty)}{Decomposition group of \(P_\infty\) in \(A_q\)}{sec:orbits}{eq:action}
\notationentry{U,Z}{First ramification group \(U=A_1(P_\infty)\) and its center}{sec:orbits}{nt:decomposition}
\notationentry{[a,b,c],\delta_a}{Action on \(x,y\) and scalar automorphism \(\delta_a=[a,0,0]\)}{sec:orbits}{eq:action}
\notationentry{\rho,\varphi}{Homomorphisms \([a,b,c]\mapsto a\) and \([1,v,c]\mapsto v\)}{sec:orbits}{nt:decomposition}
\notationentry{\mathrm O_p(H)}{Largest normal \(p\)-subgroup of \(H\)}{sec:orbits}{lem:pcore-conjugacy}
\notationentry{V,W}{Translation space \(\mathcal V_P\) and central space \(\mathcal W_P\) of \(P\le U\)}{sec:unitary-subgroups}{sec:unitary-subgroups}
\notationentry{a,b,j}{Dimensions of \(V,W\) over \(\F_p\) and \(j=a+b=\log_p|P|\)}{sec:unitary-subgroups}{eq:dims}
\notationentry{E}{Abelian subgroup \(\varphi^{-1}(\F_q)\) of order \(q^2\)}{sec:unitary-subgroups}{nt:abelian-E}
\notationentry{i(\sigma)}{Contribution of \(1\ne\sigma\in A_q\) to the degree of the different}{sec:different}{lem:unitary-different}
\notationentry{F_W}{Field of scalars \(\{\lambda\in\F_q:\lambda W\subseteq W\}\) for \(0\ne W\le Z\)}{sec:normalizers}{eq:scalar-field}
\notationgroup{equations}{Trace maps and splitting sets}
\notationentry{w,T}{\(w=q/a\) and \(T=\Tr_{k/\F_{a^2}}\) for \(q=a^n\), \(n\ge3\) odd}{sec:mixed-split}{nt:trace-mixed}
\notationentry{\Lambda_b,\mathcal S_b}{Multipliers and splitting set of \(X_{a,b}\to\PP^1_x\)}{sec:mixed-split}{eq:mixed-split}
\notationgroup{counting}{Genus spectra and counting}
\notationentry{\mathcal G_q,\gamma_i}{Genus spectrum over \(k\) and the \(i\)-th largest genus}{sec:classification}{nt:genus-spectrum}
\notationentry{\mathcal G_q(d),I_d}{Genera of \(\HH_q/U\) with \(|U|=d\) and the enclosing interval \(I_d\)}{sec:classification}{nt:degree-genus}
\notationentry{\mathcal C_q,\mathcal D_q}{Classes satisfying \(g\ge g_*(q)\) and \eqref{range}, respectively}{sec:two-orbits}{eq:families}
\notationentry{g_{j,b}}{Genus of \(\HH_q/P\) for \(P\le U\), \(|P|=p^j\), \(|P\cap Z|=p^b\)}{sec:spectrum}{eq:genus-power}
\notationentry{\operatorname{mass}(\mathcal F)}{Sum of \(1/\lvert\Aut(X)\rvert\) over the classes \([X]\in\mathcal F\)}{sec:mass}{def:mass}
\notationentry{\mathcal P_n(G),s_n(G)}{Subgroups of \(G\) of order \(p^n\) and their number}{sec:count-setup}{nt:sampling}
\notationentry{n}{\(\lfloor h/3\rfloor\) in \S\ref{sec:intro-spectrum}, \S\ref{sec:spectrum} and from \S\ref{sec:count-setup} onward}{sec:count-setup}{sec:count-setup}
\notationentry{\kappa_p}{Coefficient of \(h^2\) in \(\log_p\#\mathcal C_q\) and \(\log_p\#\mathcal D_q\)}{sec:count-setup}{eq:count-main}
\end{notationtable}
}
\end{document}